\documentclass[10pt,a4paper]{article}
\usepackage{amsmath,amssymb,amsthm,amsfonts}
\usepackage{graphicx}
\usepackage{tabularx}
\usepackage{booktabs}
\usepackage[margin=1in]{geometry}
\usepackage[hidelinks]{hyperref}
\usepackage[
backend=biber,
style=alphabetic,
giveninits=true,
sortlocale=auto,
date=year,
natbib=true,
url=false,
doi=true,
isbn=false,
eprint=false,
maxnames=999,
maxbibnames=999,
maxcitenames=50
]{biblatex}
\appto{\bibsetup}{\sloppy}
\renewbibmacro{in:}{\ifentrytype{article}{}{\printtext{\bibstring{in}\intitlepunct}}}

\newtheorem{theorem}{Theorem}[section]
\newtheorem{proposition}[theorem]{Proposition}
\newtheorem{lemma}[theorem]{Lemma}
\newtheorem{corollary}[theorem]{Corollary}
\theoremstyle{definition}
\newtheorem{definition}[theorem]{Definition}
\theoremstyle{remark}
\newtheorem{remark}[theorem]{Remark}

\newcommand{\R}{\mathbb{R}}
\newcommand{\C}{\mathbb{C}}

\newcommand{\E}{\mathbb{E}}
\newcommand{\Var}{\operatorname{Var}}

\newcommand{\dd}{\mathrm{d}}
\newcommand{\dist}{\mathrm{dist}}

\DeclareMathOperator{\supp}{supp}
\renewcommand{\P}{\mathbb{P}}
\newcommand{\average}{\operatorname{avg}}

\newcommand{\hypanchor}[1]{\phantomsection\label{hyp:#1}}
\newcommand{\hypdef}[1]{\hypanchor{#1}\textup{(#1)}}
\newcommand{\hyp}[1]{\textup{(\hyperref[hyp:#1]{#1})}}
\newcommand{\evdef}[1]{\phantomsection\label{ev:#1}\textup{(#1)}}
\newcommand{\ev}[1]{\textup{(\hyperref[ev:#1]{#1})}}

\numberwithin{equation}{section}
\title{The Spherical Sherrington--Kirkpatrick Model\\at Complex Temperatures: Phase Diagram and Zero Density}

\makeatletter
\renewcommand*{\@fnsymbol}[1]{\@alph{#1})}
\makeatother
\author{Anton Klimovsky\thanks{Julius-Maximilians-Universit\"at W\"urzburg, Institut f\"ur
Mathematik, Emil-Fischer-Str.~40, 97074 W\"urzburg, Germany.} \and Thu Hien Nguyen\footnotemark[1]}

\date{}

\begin{document}
\maketitle

\begin{abstract}
We determine the complex-temperature phase diagram and limiting Fisher-zero
density of the spherical Sherrington--Kirkpatrick model, a mean-field spin glass
with GOE pairwise interactions. We prove that the log-partition function
$\Phi_N(\beta):=\frac1N\log|Z_N(\beta)|$ converges in probability in
$L^1_{\mathrm{loc}}(\mathbb C)$ to an explicit deterministic potential $\Phi$.
The plane splits into a high-temperature disc $\{|\beta|<\frac12\}$ and two
glassy half-planes $\{|\operatorname{Re}\beta|>\frac12\}$, where $\Phi$ is
harmonic, and a fluctuation phase $F := \{|\operatorname{Re}\beta|<\frac12,
|\beta|>\frac12\}$, where $\Delta\Phi=4$. Consequently, the normalised
Fisher-zero counting measures converge vaguely, in probability, to the measure
of constant density $\frac2\pi$ with respect to the 2D Lebesgue measure on $F$.
The main challenge is to exclude exponential cancellations between contributions
from the bulk spectrum in Phase $F$.

\end{abstract}



\setcounter{tocdepth}{3}
\tableofcontents

\section{Introduction}

The zeros of the finite-volume partition function at complex temperature provide a classical probe
of phase transitions: in the thermodynamic limit, their accumulation near the real axis can mark
nonanalyticities of the free energy. For the Ising model, the Lee--Yang circle theorem locates the
zeros of the partition function in a complex magnetic field on the unit circle; their accumulation
on the real field axis encodes the onset of spontaneous magnetisation~\cite{LeeYang1952}. Its
temperature analogue concerns the \emph{Fisher zeros}, the zeros of the partition function as a
function of the complex inverse temperature $\beta$; their accumulation near the positive real
$\beta$-axis can signal nonanalyticities of the thermodynamic free energy and hence
temperature-driven phase transitions. For mean-field spin glasses, however, the analytic structure
at complex temperature is far less understood than the real-temperature behaviour.

In this paper, we determine the complex-temperature phase diagram and macroscopic Fisher-zero
distribution of the spherical Sherrington--Kirkpatrick (SSK) model; here macroscopic refers to the
scale of $\frac1N\log|Z_N|$ and to zero counting measures normalised by $N$. The three phases correspond to
different probabilistic mechanisms: a saddle or annealed regime, a spectral-edge or ground-state
regime, and a bulk fluctuation regime.

\subsection{Background and motivation}

The Sherrington--Kirkpatrick (SK) model~\cite{SherringtonKirkpatrick1975} is the paradigmatic
mean-field spin glass. Its spherical variant, introduced by Kosterlitz, Thouless and
Jones~\cite{Kosterlitz1976spherical}, replaces the Ising spins by continuous variables constrained to
a sphere. Although the model remains non-trivial, it admits an exact spectral representation,
providing a natural setting for exploring how spin-glass phases, random-matrix statistics, and
complex zeros interact.

At real inverse temperature, the limiting free energy of the spherical model was computed by the
replica method in~\cite{Kosterlitz1976spherical} and proved rigorously by Talagrand~\cite{Talagrand2010}
and by Baik and Lee~\cite{BaikLee2016}. Baik and Lee represented the partition function as a complex
contour integral whose exponent is determined by the empirical spectral measure of a Gaussian
Orthogonal Ensemble (GOE) matrix. Their representation is the starting point of our analysis.

At complex inverse temperature the contour integral becomes
oscillatory, its steepest-descent geometry depends on the location of $\beta$, and lower bounds cannot
in general be obtained from modulus estimates. In the fluctuation phase, many microscopic gaps in the
GOE spectrum contribute at the same exponential order, with alternating branch coefficients. The
problem is therefore not only to find the largest contribution, but to exclude cancellation to
exponential precision.

\subsection{Model and main results}
\label{sec:intro-results}

We consider the spherical SK model with Hamiltonian
\begin{equation}\label{eq:hamiltonian-intro}
	H_N(\sigma) = \langle \sigma, M \sigma \rangle
	= \frac{2}{\sqrt{N}} \sum_{1 \le i < j \le N} g_{ij} \sigma_i \sigma_j
	+ \frac{1}{\sqrt{N}} \sum_{i=1}^{N} g_{ii} \sigma_i^2 ,
\end{equation}
where $M=(g_{ij}/\sqrt N)_{i,j=1}^N$ is a GOE matrix: $g_{ji}=g_{ij}$, and
$\{g_{ij}\}_{1\le i\le j\le N}$ are independent centred Gaussians with
$\E[g_{ij}^2]=1+\mathbf 1_{i=j}$. Hence, for all $\sigma,\tau\in\mathcal S_{N}(\sqrt N)$,
\begin{equation}\label{eq:H-covariance}
	\E\bigl[H_{N}(\sigma)H_{N}(\tau)\bigr]=2N\,R(\sigma,\tau)^{2},
	\qquad R(\sigma,\tau):=\frac{1}{N}\langle\sigma,\tau\rangle\in[-1,1],
\end{equation}
which fixes the covariance normalisation used throughout.\footnote{All constants below (the phase
boundaries, the saddle point, the zero density $\frac2\pi$) refer to this normalisation; a
Hamiltonian with $\E[H_{N}(\sigma)H_{N}(\tau)]=N\kappa R^{2}$ amounts to replacing $\beta$ by
$\beta\sqrt{\kappa/2}$.}
The partition function at complex inverse temperature $\beta \in \mathbb{C}$ is
\begin{equation}\label{eq:partition-intro}
	Z_N(\beta) = \int_{\mathcal{S}_N(\sqrt{N})} \exp\bigl(\beta H_N(\sigma)\bigr) \, \dd\omega_N(\sigma),
\end{equation}
where $\mathcal{S}_N(\sqrt{N}) = \{\sigma \in \mathbb{R}^N : \|\sigma\|_2^2 = N\}$ and $\dd\omega_N$ denotes the
normalised surface measure (uniform probability measure) on the sphere.
Thus $Z_N$ is an entire function of $\beta$ with $Z_N(0)=1$, as in~\cite{BaikLee2016}. We write
\begin{align}\label{eq:PhiN}
	\Phi_N(\beta):=\frac1N\log|Z_N(\beta)|
\end{align}
for its normalised logarithmic modulus, a subharmonic function on $\C$, and use the three open phases
\begin{align}
E:=\{|\beta|<\tfrac12\},\qquad
G:=\{|\operatorname{Re}\beta|>\tfrac12\},\qquad
F:=\{|\beta|>\tfrac12,\ |\operatorname{Re}\beta|<\tfrac12\}.
\end{align}
These phases come from the steepest-descent geometry of the limiting exponent
$G_\beta(z)=2\beta z-\int\log(z-x)\,\mu_{\mathrm{sc}}(\dd x)$ of the Baik--Lee representation, where $\mu_{\mathrm{sc}}$ is the semicircle law on $[-2,2]$,
derived in \S\ref{subsec:saddle}; we summarise it here. For $0<|\beta|<\frac12$ it has the nondegenerate saddle point
\begin{align}\label{eq:saddle-intro}
	z_{\star}(\beta)=2\beta+\frac{1}{2\beta}
\end{align}
off the spectral cut $[-2,2]$, and this saddle governs $Z_N$; the map $\beta\mapsto z_\star(\beta)$
sends the circle $|\beta|=\frac12$ onto $[-2,2]$. For $|\beta|>\frac12$ there is no saddle off the
cut, the contour collapses onto $[-2,2]$, and the real part of the exponent on the cut,
$2(\operatorname{Re}\beta)x-\frac{x^2}4+\frac12$, has its unconstrained maximum at
$x=4\operatorname{Re}\beta$. In $G$ this point lies outside $[-2,2]$ and the spectral edge dominates;
in $F$ it lies in the bulk, no single point dominates, and $Z_N$ is governed by bulk spectral
fluctuations.

\begin{theorem}[Limiting logarithmic potential]\label{thm:freeenergy}
The functions $\Phi_N$ of \eqref{eq:PhiN} satisfy
\begin{align}
    \Phi_N \xrightarrow[N\to\infty]{} \Phi
    \qquad\text{in }L^1_{\mathrm{loc}}(\C)
    \text{ in probability,}
\end{align}
where
\begin{align}
\label{eq:limiting-free-energy}
    \Phi(\beta)
    =
    \begin{cases}
        \Phi_E(\beta):=\operatorname{Re}(\beta^2),
        & \beta\in E,
        \\[0.4em]
        \Phi_G(\beta):=2|\operatorname{Re}\beta|-\tfrac34-\tfrac12\log|2\beta|,
        & \beta\in G,
        \\[0.6em]
        \Phi_F(\beta):=2(\operatorname{Re}\beta)^2-\tfrac14-\tfrac12\log|2\beta|,
        & \beta\in F,
    \end{cases}
\end{align}
extended continuously to the phase boundaries, where the adjacent formulae agree.
\end{theorem}

Well in the interior of each phase, the mode of convergence is stronger.

\begin{proposition}[Convergence in each phase]\label{prop:phasewise}
For every $\varepsilon\in(0,\frac1{10})$: on compacts of $E$, $\Phi_N\to\Phi_E$ almost surely uniformly, at the rate
$N^{-1/2+\varepsilon}$; on compacts of $G$, $\Phi_N\to\Phi_G$ uniformly in probability; at each fixed
$\beta\in F$, $\Phi_N(\beta)\to\Phi_F(\beta)$ in probability. For every compact $K\Subset E\cup G$ the
probability that $Z_N$ has no zero in $K$ tends to one.
\end{proposition}

The zero-freeness does not follow from Theorem~\ref{thm:freeenergy}, since convergence in
$L^1_{\mathrm{loc}}$ allows $o(N)$ zeros. It follows instead from the uniform two-sided bounds in
Propositions~\ref{prop:free-energy-E} and \ref{prop:free-energy-G}\textup{(ii)}, which also yield the
stated locally uniform convergence. Proposition~\ref{prop:phasewise} collects
Propositions~\ref{prop:free-energy-E}, \ref{prop:free-energy-G}\textup{(ii)} and
Corollary~\ref{cor:F-pointwise}.

\begin{figure}[t]
	\centering
	\includegraphics[width=0.4\textwidth]{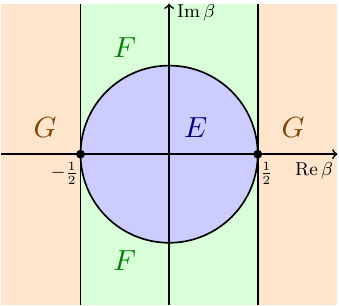}
	\caption{Phase diagram of the SSK model at complex temperature. The three regions
	$E$ (high-temperature, inner disc), $F$ (fluctuation, the two components of the
	vertical strip $|\operatorname{Re}\beta|<\frac12$ lying outside that disc),
	and $G$ (glassy, two half-planes) are shaded.
	Phase boundaries are $|\beta|=\tfrac12$ and $|\operatorname{Re}\beta|=\tfrac12$; they touch at
	the marked real transition points $\beta=\pm\tfrac12$.}
	\label{fig:phase}
\end{figure}

The three formulae have a direct probabilistic interpretation. In $E$ the limiting exponential scale
is the annealed scale, $\E Z_N(\beta)=e^{N\beta^2}$. In $G$ the partition function is governed by the
spectral edge, hence by the ground-state scale. In $F$ its logarithmic scale agrees with that of the
standard deviation,
\begin{align}
\Phi_F(\beta)=\lim_{N\to\infty}\frac1{2N}\log\Var\bigl(Z_N(\beta)\bigr),
\end{align}
locally uniformly on compacts of $F$ (Proposition~\ref{prop:annealed-second-moment}). On $F\cup G$
the two formulae combine into a single envelope formula: with $u=\operatorname{Re}\beta$ and
$U_{\mathrm{sc}}(x)=\int\log|x-y|\,\mu_{\mathrm{sc}}(\dd y)=\frac{x^2}4-\frac12$ on $[-2,2]$, the
logarithmic potential of the semicircle law,
\begin{align}\label{eq:envelope-intro}
	\Phi(\beta)
	=\max_{x\in[-2,2]}\Bigl\{ux-\tfrac12U_{\mathrm{sc}}(x)\Bigr\}
	\;-\;\tfrac12-\tfrac12\log|2\beta| ,
	\qquad \beta\in F\cup G .
\end{align}
The maximiser is the bulk point $x_0=4u$ on $F$ and the spectral edge $2\operatorname{sgn}u$ on $G$,
and the two meet at $|u|=\frac12$ (Remark~\ref{rem:envelope-form}).
Table~\ref{tab:phases} collects the three interpretations, and Figure~\ref{fig:phase} shows the
phase diagram.

\begin{table}[t]
\centering\small
\renewcommand{\arraystretch}{1.15}
\begin{tabularx}{\textwidth}{@{}>{\raggedright\arraybackslash}X>{\raggedright\arraybackslash}X
  >{\raggedright\arraybackslash}p{1.5cm}>{\raggedright\arraybackslash}X>{\raggedright\arraybackslash}p{1.3cm}@{}}
\toprule
Phase and region & $\log|Z_N|$ asymptotic behaviour & $\Phi$ &
Convergence of $\Phi_N$ & Zero density \\
\midrule[\heavyrulewidth]
$E$ (high temperature): $|\beta|<\frac12$ &
$\log|\E Z_N|$ (expectation scale) &
harmonic &
locally uniform, almost surely &
$0$ \\[0.3em]
\midrule
$G$ (glassy): $|\operatorname{Re}\beta|>\frac12$ &
$\max_\sigma\operatorname{Re}\beta\,H_N(\sigma) - N\bigl(\frac34+\frac12\log|2\beta|\bigr)$ (extreme value scale) &
harmonic &
locally uniform, in probability &
$0$ \\[0.3em]
\midrule
$F$ (fluctuation): $|\beta|>\frac12$, $|\operatorname{Re}\beta|<\frac12$ &
$\frac12\log\Var Z_N$ (fluctuation scale) &
$\Delta\Phi=4$ &
pointwise and $L^1_{\mathrm{loc}}$, in probability &
$\frac2\pi$ \\
\bottomrule
\end{tabularx}
\caption{The three complex-temperature phases and their dominant mechanisms.}
\label{tab:phases}
\end{table}

\begin{proposition}[Regularity of the limiting logarithmic potential]\label{prop:Phi-C1}
	The function $\Phi$ of \eqref{eq:limiting-free-energy} belongs to $C^1(\C)$, and
	\begin{align}\label{eq:laplacian-Phi}
		\Delta\Phi=4\cdot\mathbf 1_F
	\end{align}
	in the sense of distributions.
\end{proposition}

Proposition~\ref{prop:Phi-C1} is proved in \S\ref{subsec:C1-matching} by matching the three
formulae and their gradients across the two boundaries; along the real axis the matching at
$\beta=\pm\frac12$ is $C^2$ but not $C^3$ (Remark~\ref{rem:transition-order}).

Let $\mu_N:=\sum_{\beta:\,Z_N(\beta)=0}m_\beta\,\delta_\beta$ be the zero counting measure of $Z_N$,
counted with multiplicities $m_\beta$.

\begin{theorem}[Limiting Fisher-zero measure]\label{thm:zeros-intro}
	The normalised zero (Fisher) counting measures
	$N^{-1}\mu_N$ of $Z_N(\beta)$ converge vaguely, in probability, to the deterministic measure
	\begin{equation}\label{eq:density-intro}
		\rho(\dd\beta)
		=
		\frac{1}{2\pi}\Delta \Phi(\beta)\,\dd^2\beta
		=
		\frac{2}{\pi}\,\mathbf 1_F(\beta)\,\dd^2\beta,
	\end{equation}
	so that its density against planar Lebesgue measure is $0$ on $E\cup G$ and $2/\pi$ on $F$.
	The limiting measure has no component supported on the phase boundaries.
\end{theorem}

The density is constant on $F$, although $\Phi_F$ depends on both $\operatorname{Re}\beta$ and
$|\beta|$: the term $-\frac12\log|2\beta|$ is harmonic away from the origin, so only
$\Delta\bigl(2(\operatorname{Re}\beta)^2\bigr)=4$ contributes.

Theorem~\ref{thm:zeros-intro} follows from Theorem~\ref{thm:freeenergy}, the Poincar\'e--Lelong
identity $\frac1N\mu_N=\frac1{2\pi}\Delta\Phi_N$, and Proposition~\ref{prop:Phi-C1}; the $C^1$
matching ensures that the distributional Laplacian of $\Phi$ has no component supported on the
phase boundaries. Since the limiting zero
measure assigns positive density to every open subset of $F$, the number of zeros there is
asymptotically of order $N$, so locally uniform convergence cannot hold there, and
$L^1_{\mathrm{loc}}$ is the natural topology on the whole plane.

The main probabilistic estimate is the following matching lower bound in the fluctuation phase.

\begin{theorem}[Fixed-temperature lower bound in the fluctuation phase]\label{thm:anchor-fixed}
	For every $\beta\in F$ and every $\delta_0>0$, with $\Phi_F$ as in \eqref{eq:limiting-free-energy},
	\begin{equation}\label{eq:anc-thm}
		\P\Bigl(\Phi_N(\beta)\ge\Phi_F(\beta)-\delta_0\Bigr)\;\xrightarrow[N\to\infty]{}\;1 .
	\end{equation}
\end{theorem}

\subsection{Related work}

For mean-field spin glasses, the three-phase structure we establish was
predicted by Obuchi and Takahashi \cite{ObuchiTakahashi2012}, with earlier
analyses for the REM by Moukarzel and Parga \cite{Moukarzel1991} and Derrida
\cite{Derrida_zeros} and, via the replica method, by Takahashi
\cite{Takahashi2011}. Rigorously, the complex-temperature partition function was
first understood in the random energy model: Kabluchko and Klimovsky
\cite{KaKli14} established the three-phase structure for the complex REM and
extended this to the GREM \cite{KabluchkoKlimovsky2014}; their REM result is the
one closest in spirit to Theorem~\ref{thm:zeros-intro}. For logarithmically
correlated energies the phase diagram was determined by Hartung and Klimovsky
\cite{HK15,hartklim18}, and for the continuous REM with weak correlations in
\cite{Klimovsky2023crem}. For mean-field spin glasses with Gaussian couplings,
including the SK model and its spherical version, Bencs, Huang, Lee, Liu and
Regts \cite{BencsHuangLeeLiuRegts2025} showed that with high probability $Z_N$
has no zeros in a disc around $\beta=0$ whose radius approaches the
second-moment threshold, and used this zero-free disc for deterministic
approximation algorithms. In contrast to models with independent energy levels,
the spherical SK model combines genuine pairwise interactions with strongly
correlated energies, and its fluctuation phase requires control of microscopic
spectral cancellation; to our knowledge, this is the first rigorous
determination of both the full complex-temperature plane phase diagram and the
Fisher-zero density for a mean-field spin-glass model with genuine pairwise
interactions. The high-temperature and glassy phases follow by extending the
Baik--Lee contour scheme to the complex $\beta$-plane. 

The new difficulty is the fluctuation phase. There, the second moment identifies
the candidate scale $\Phi_F$ (Proposition~\ref{prop:annealed-second-moment}) but
does not exclude cancellation among the bulk gap contributions due to
interference. Our lower bound (Theorem~\ref{thm:anchor-fixed}) excludes it by
varying one bulk eigenvalue while holding the others fixed, and the zero density
(Theorem~\ref{thm:zeros-intro}) then follows by subharmonic compactness. In
REM-type models, (conditional) independence makes the complex partition function
directly accessible; in the spherical SK model the spectral representation
\eqref{eq:BLrep} provides a different route.

\subsection{Organisation of the paper}

Section~\ref{sec:prelim} fixes the normalisation, the Baik--Lee representation, and the saddle
geometry of its limiting exponent. Section~\ref{sec:free-energy} opens with the proof strategy
(\S\ref{subsec:strategy}) and treats the three phases: the asymptotics on $E$ and $G$, the upper
bound and the variance scale on $F$, the regularity of $\Phi$, and the subharmonic reduction.
Section~\ref{sec:F-lower} proves Theorem~\ref{thm:anchor-fixed}, and Section~\ref{sec:zeros-rigorous}
derives the zero measure. The appendices contain the deferred proofs: the branch analysis, the
random-matrix estimates, the exponential-moment bound for height increments, the estimates for the proof of
Theorem~\ref{thm:anchor-fixed}, the analytic lemmata of the nonvanishing argument, and the contour
deformations for the three phases.

\section{Preliminaries}
\label{sec:prelim}

The entries $m_{ij}=g_{ij}/\sqrt N$ of the GOE matrix $M$ of \eqref{eq:hamiltonian-intro} have
covariance
\begin{equation}\label{eq:goe-cov}
	\E[m_{ij}m_{kl}]=\frac{1}{N}\bigl(\delta_{ik}\delta_{jl}+\delta_{il}\delta_{jk}\bigr),
\end{equation}
which yields \eqref{eq:H-covariance}. We order the eigenvalues of $M$ as
$\lambda_1\le\dots\le\lambda_N$; they are almost surely distinct, and the empirical spectral
distribution $\widehat\mu_{N}=\frac{1}{N}\sum_{i}\delta_{\lambda_{i}}$ converges almost surely to
the semicircle law $\mu_{\mathrm{sc}}(\dd x)=\rho_{\mathrm{sc}}(x)\dd x$,
$\rho_{\mathrm{sc}}(x)=\frac1{2\pi}\sqrt{4-x^2}\,\mathbf 1_{[-2,2]}(x)$.

\subsection{The Baik--Lee representation}
\label{subsec:BL}

For real $\beta>0$ and every $\gamma>\lambda_N$, Baik and Lee \cite[\S1]{BaikLee2016} write
\begin{equation}\label{eq:BLrep}
	Z_{N}(\beta)=C_{N}\int_{\gamma-i\infty}^{\gamma+i\infty}\exp\Bigl(\frac{N}{2}G_{N,\beta}(z)\Bigr)\,\dd z,
	\qquad
	G_{N,\beta}(z):=2\beta z-\frac{1}{N}\sum_{i=1}^{N}\log(z-\lambda_{i}),
\end{equation}
with $C_{N}=\frac{\Gamma(N/2)}{2\pi i (N\beta)^{N/2-1}}$ and principal branches of the logarithm and
of the power. For non-real $\beta$ the vertical line is not an admissible contour, since
$|e^{N\beta z}|=e^{N(\gamma\operatorname{Re}\beta-t\operatorname{Im}\beta)}$ on $z=\gamma+it$
grows exponentially in one of the two directions. Write
\begin{align}
	F_N(z) &:=e^{\frac N2G_{N,\beta}(z)}=e^{N\beta z}\prod_{i=1}^N(z-\lambda_i)^{-1/2},
	\qquad
	\mathcal N_N(x):=\#\{i:\lambda_i\le x\},
	\\
	\widetilde C_N & :=2iC_N=\frac{\Gamma(N/2)}{\pi(N\beta)^{N/2-1}} .
\end{align}
For complex $\beta$, the contour is replaced by a closed contour around the spectrum plus an
exterior ray. The branch structure of $F_N$ and these representations are deterministic.

\begin{lemma}[Branch structure and contour representations]\label{lem:branch}
Fix $N$, $\beta\neq0$ and $\lambda_1<\dots<\lambda_N$.
\begin{enumerate}
\item[\textup{(i)}] $F_N$ is analytic on $D_N:=\C\setminus(-\infty,\lambda_N]$ (it is the continuation of the
      positive function on $(\lambda_N,\infty)$ for real $\beta$). For $x<\lambda_N$ not an eigenvalue,
      put $q(x):=N-\mathcal N_N(x)$, the number of eigenvalues to the right of $x$. The boundary
      values are
      \begin{align}\label{eq:branch-bv}
          F_N(x\pm i0)&=e^{\mp i\frac\pi2 q(x)}\,e^{N\beta x}\prod_{i=1}^N|x-\lambda_i|^{-1/2},
          \\
          F_N(x-i0)-F_N(x+i0)&=2i\sin\Bigl(\frac{\pi q(x)}2\Bigr)e^{N\beta x}
          \prod_{i=1}^N|x-\lambda_i|^{-1/2}.
      \end{align}
      In particular $F_N$ extends analytically across every gap with $q$ even, and the complete cut
      set is the closure of $\{x<\lambda_N:\ q(x)\ \text{odd}\}$: the gaps
      $(\lambda_{N-1},\lambda_N),(\lambda_{N-3},\lambda_{N-2}),\dots$, together with the exterior ray
      $(-\infty,\lambda_1)$ if and only if $N$ is odd. On the exterior ray $q=N$.
\item[\textup{(ii)}] \textbf{(Hankel form.)} For $N\ge3$ and $\operatorname{Re}\beta\ge0$,
      \begin{align}\label{eq:hankel}
          Z_N(\beta)
          &=C_N\int_{-\infty}^{\lambda_N}\bigl[F_N(x-i0)-F_N(x+i0)\bigr]\dd x
          \\
          &=\widetilde C_N\int_{-\infty}^{\lambda_N}\sin\Bigl(\frac{\pi q(x)}2\Bigr)
             e^{N\beta x}\prod_{i=1}^N|x-\lambda_i|^{-1/2}\,\dd x,
      \end{align}
      the integrals converging absolutely.
\item[\textup{(iii)}] \textbf{(Closed contours.)} Let $N\ge3$, $\operatorname{Re}\beta\ge0$, and let $\Gamma$ be a closed
      rectifiable curve in $\C\setminus[\lambda_1,\lambda_N]$ which meets $(-\infty,\lambda_1)$ in
      exactly one point $x_c$ and such that $\Gamma\setminus\{x_c\}$ is a path in $D_N$ running from
      $x_c-i0$ on the lower side of the cut to $x_c+i0$ on the upper side (so $\Gamma$ winds once counterclockwise
      around $[\lambda_1,\lambda_N]$). Then
      \begin{align}\label{eq:closed-contour}
          Z_N(\beta)&=C_N\oint_\Gamma F_N(z)\,\dd z+\mathcal J_{\rm ext}(x_c),
          \\
          \mathcal J_{\rm ext}(x_c)&:=\widetilde C_N\sin\Bigl(\frac{\pi N}2\Bigr)
          \int_{-\infty}^{x_c}e^{N\beta x}\prod_{i=1}^N|x-\lambda_i|^{-1/2}\,\dd x,
      \end{align}
      so $\mathcal J_{\rm ext}\equiv0$ for even $N$, and for all $N\ge3$, with $u=\operatorname{Re}\beta$
      (and $1/(Nu):=\infty$ if $u=0$),
      \begin{align}\label{eq:Jext-bound}
          |\mathcal J_{\rm ext}(x_c)|
          &\le 2|C_N|\,e^{\frac N2\operatorname{Re}G_{N,\beta}(x_c)}
          \min\Bigl\{\frac1{Nu},\ \frac{2(\lambda_N-x_c)}{N-2}\Bigr\},
          \\
          \operatorname{Re}G_{N,\beta}(x_c)&=2ux_c-\frac1N\sum_{i=1}^N\log(\lambda_i-x_c).
      \end{align}
\item[\textup{(iv)}] \textbf{(Reflection.)} $Z_N(\beta;M)=Z_N(-\beta;-M)$, and $-M\overset{d}{=}M$. Every statement below
      about $\operatorname{Re}\beta<0$ therefore follows from the one for $\operatorname{Re}\beta>0$
      applied to $-M$, whose spectrum is $\{-\lambda_i\}$.
\end{enumerate}
\end{lemma}

The proof, by Cauchy's theorem in $\C\setminus(-\infty,\lambda_N]$ starting from \eqref{eq:BLrep},
is in Appendix~\ref{app:branch}. Collapsing the Hankel contour of (ii) onto the cut gives a real
integral whose amplitude is positive and whose phase is explicit.

\begin{lemma}[Representation on the cut]\label{lem:cut-rep}
Let $\mathcal N_N(x):=\#\{i:\lambda_i\le x\}$ and, for $\beta=u+iv$,
\begin{align}
    \psi_N(x):=ux-\frac1{2N}\sum_{i=1}^N\log|x-\lambda_i|,
    \qquad
    \chi_N(x):=\sin\Bigl(\frac\pi2\bigl(N-\mathcal N_N(x)\bigr)\Bigr)\in\{0,\pm1\}.
\end{align}
Then, for $N\ge3$ and $u\ge0$ (for $u<0$ use Lemma~\ref{lem:branch}(iv)), with $\widetilde
C_N=\Gamma(N/2)\pi^{-1}(N\beta)^{-N/2+1}$ as in Lemma~\ref{lem:branch},
\begin{align}\label{eq:cut-rep}
    Z_N(\beta)
    =\widetilde C_N(\beta)\int_{-\infty}^{\lambda_N}
      \chi_N(x)\,e^{\,N\psi_N(x)}\,e^{\,iNvx}\,\dd x .
\end{align}
The \emph{gap sign} $\chi_N$ is constant on each gap and vanishes on every second gap; on the topmost gap $(\lambda_{N-1},\lambda_N)$ it equals
$+1$ for every $N$, and on the exterior ray $(-\infty,\lambda_1)$ it equals $\sin(\pi N/2)$.
\end{lemma}
\begin{proof}
This is the second identity in \eqref{eq:hankel}, since
$e^{N\beta x}\prod_i|x-\lambda_i|^{-1/2}=e^{N\psi_N(x)}e^{iNvx}$ and $q(x)=N-\mathcal N_N(x)$. For the
last assertions, $q=1$ on $(\lambda_{N-1},\lambda_N)$ and $q=N$ on $(-\infty,\lambda_1)$. (As a
normalisation check, the same formal identity at $N=1$, for $u>0$, reads
$\pi^{-1}\sqrt{\pi\beta}\int_{-\infty}^{\lambda_1}e^{\beta x}(\lambda_1-x)^{-1/2}\dd
x=e^{\beta\lambda_1}=Z_1(\beta)$.)
\end{proof}

Since $C_N=\Gamma(N/2)(2\pi i)^{-1}(N\beta)^{-N/2+1}$ and
$\frac1N\log\Gamma(N/2)=\frac12\log(N/2)-\frac12+O(\frac{\log N}N)$ by Stirling's formula,
uniformly on compact subsets of $\C\setminus\{0\}$
\begin{align}\label{eq:C-N-asymptotics}
	\frac1N\log|C_N(\beta)|=-\frac12-\frac12\log|2\beta|+O\Bigl(\frac{\log N}N\Bigr).
\end{align}

\subsection{The limiting exponent and its saddle geometry}
\label{subsec:saddle}

The deterministic limit of $G_{N,\beta}$ is
\begin{align}\label{eq:G-beta}
	G_{\beta}(z)=2\beta z-\int\log(z-x)\,\mu_{\mathrm{sc}}(\dd x),
\end{align}
analytic on $\C\setminus(-\infty,2]$ with the principal logarithm. Across $(-\infty,-2)$ it jumps by
the constant $-2\pi i$ (upper minus lower boundary value), as $G_{N,\beta}$ jumps by $-2\pi i$ across
$(-\infty,\lambda_1)$ (Lemma~\ref{lem:branch}(i), odd $N$). Hence $\operatorname{Re}G_\beta$ and
$G_\beta'$ are single-valued on $\C\setminus[-2,2]$, and $G_{N,\beta}-G_\beta$ is analytic on
$\C\setminus[\min(\lambda_1,-2),\max(\lambda_N,2)]$ and tends to $0$ at infinity. The saddle-point
equation $\partial_{z}G_{\beta}(z)=0$ reads $m_{\mathrm{sc}}(z)=2\beta$, where the Stieltjes transform
$m_{\mathrm{sc}}(z):=\int(z-x)^{-1}\mu_{\mathrm{sc}}(\dd x)=\frac12\bigl(z-\sqrt{z^2-4}\bigr)$, with
$\sqrt{z^2-4}\sim z$ at infinity, maps
$\C\setminus[-2,2]$ conformally onto the punctured unit disc, with inverse $m\mapsto m+1/m$. Hence
for $0<|\beta|<\frac12$ the equation has the unique solution $z_\star(\beta)$ of
\eqref{eq:saddle-intro} in $\C\setminus[-2,2]$, and for $|\beta|\ge\frac12$ it has none there. We
use the formula \eqref{eq:saddle-intro} for every $\beta\ne0$; on $|\beta|=\frac12$ it parametrises
the cut. The logarithmic potential of $\mu_{\mathrm{sc}}$ is
\begin{align}\label{eq:log-stieltjes}
	\int\log(z-x)\,\mu_{\mathrm{sc}}(\dd x)
	=\frac{z^2}{4}-\frac{z}{4}\sqrt{z^2-4}-\frac12
	+\log\Bigl(\frac{z+\sqrt{z^2-4}}{2}\Bigr),
	\qquad z\in\C\setminus(-\infty,2],
\end{align}
Indeed, both sides are primitives of $m_{\mathrm{sc}}$ on $\C\setminus(-\infty,2]$, so they differ by a
constant. As $z\to\infty$, the left-hand side equals $\log z+\int\log(1-\frac xz)\,\mu_{\mathrm{sc}}(\dd x)=\log z+O(z^{-2})$,
since $\mu_{\mathrm{sc}}$ has mean zero. On the right-hand side, $\sqrt{z^2-4}=z-\frac2z+O(z^{-3})$ gives
$\frac{z^2}4-\frac z4\sqrt{z^2-4}-\frac12=O(z^{-2})$ and $\log\frac{z+\sqrt{z^2-4}}2=\log z+O(z^{-2})$.
Hence the constant vanishes. On the cut, with $\sqrt{z^2-4}\to\pm i\sqrt{4-x^2}$ as $z\to x\pm i0$, it gives
$\operatorname{Re}G_\beta(x\pm i0)=2(\operatorname{Re}\beta)x-\frac{x^2}4+\frac12$ for $|x|\le2$,
whose unconstrained maximiser $x=4\operatorname{Re}\beta$ lies in $(-2,2)$ if and only if
$|\operatorname{Re}\beta|<\frac12$. The three phases $E$, $G$, $F$ of \S\ref{sec:intro-results}
therefore correspond to a saddle off the cut, a maximum at the spectral edge, and a maximum in the
bulk, respectively, and the steepest-descent analysis of \eqref{eq:closed-contour} has three
regimes accordingly.

\subsection{Random-matrix estimates}\label{subsec:rm-inputs}

We use two properties of the GOE spectrum. Their proofs are in
Appendix~\ref{app:technical}, together with the rigidity estimates and the local semicircle law on
which the contour lemmata of \S\ref{sec:free-energy} rest.

\begin{lemma}[Edge confinement and edge rigidity]\label{lem:edge}
	Let $\lambda_1\le\dots\le\lambda_N$ be the eigenvalues of the GOE matrix $M$, normalised as in
	\eqref{eq:goe-cov}, and $\lambda_{\max}:=\lambda_N$.
	\begin{enumerate}
		\item[\textup{(i)}] \textbf{(Macroscopic confinement.)}  For every $h\in(0,1]$ there is $c(h)>0$ such that
		      $\P\bigl(\operatorname{spec}(M)\not\subset[-2-h,2+h]\bigr)\le e^{-c(h)N}$ for all large $N$.
		\item[\textup{(ii)}] \textbf{(Edge rigidity.)}  For every $\delta>0$ and every $D>0$ there is
		      $N_0(\delta,D)$ with
		      $\P\bigl(|\lambda_{\max}-2|>N^{-2/3+\delta}\bigr)\le N^{-D}$ for $N\ge N_0(\delta,D)$.
	\end{enumerate}
	Both statements apply to $-M$, which is again GOE, and hence to $\lambda_1$.
\end{lemma}

\begin{lemma}[Minimal eigenvalue gap]\label{lem:min-gap}
Let $\ell_j:=\lambda_{j+1}-\lambda_j$. For every $j$ and every $s>0$,
\begin{align}\label{eq:min-gap}
	\P\bigl(\ell_j\le s,\ \max_l|\lambda_l|\le3\bigr)\;\le\;e^2sN^2 ,
\end{align}
and consequently $\P\bigl(\min_j\ell_j<N^{-5}\bigr)\le CN^{-2}$.
\end{lemma}

\section{Free-energy asymptotics and phase diagram}
\label{sec:free-energy}

This section proves the estimates in each phase behind Theorem~\ref{thm:freeenergy}, the regularity of
$\Phi$ (Proposition~\ref{prop:Phi-C1}), and the reduction of Theorem~\ref{thm:freeenergy} to a lower
bound on discs in $F$; the lower bound on $F$ itself is proved in \S\ref{sec:F-lower}.

\subsection{Proof strategy}
\label{subsec:strategy}

The starting point is the representation of Baik and Lee \cite{BaikLee2016} of $Z_N$ as a contour
integral whose exponent depends on $M$ only through its empirical spectral measure
(\S\ref{sec:prelim}); eigenvalue rigidity and the local semicircle law \cite{ErdosYauYin2012}
replace that measure by the semicircle law, uniformly in $\beta$ on compacts. In phase $E$ the
deterministic saddle lies off the spectral cut, and a uniform complex steepest-descent argument
applies. In phase $G$ the dominant contribution comes from the spectral edge: collapsing the contour
onto the cut leaves a nonvanishing leading term from the topmost eigenvalue gap. In both phases a
single point of the contour fixes the exponential scale, and the lower bound is proved together with
the upper bound.

In phase $F$ no single point dominates: a mesoscopic family of bulk gaps contributes at the same
exponential scale, with alternating signs. We localise a near-maximal microscopic cell; after
rescaling by the local mean spacing, the GOE point process and a normalised characteristic-polynomial
ratio field converge jointly to a limit described by the $\mathrm{Sine}_1$ process, and a
Fourier-support argument shows that the limiting local functional is nonzero. Conditioning on all
but one eigenvalue and applying an analytic Remez inequality then excludes exponentially precise
cancellation at finite $N$. This gives Theorem~\ref{thm:anchor-fixed}, proved in
\S\ref{sec:F-lower}. The varied eigenvalue $\lambda_i$ ranges over the gap $(\lambda_{i-1},\lambda_{i+1})$
between its neighbours, and its index may be selected after observing the whole spectrum: the
conditional bound holds for each fixed $i$, and a union bound over the $N$ indices loses only a factor
$N$, since the conditional failure probability is $CN^{7}e^{-N^{\varepsilon}/C}$ for some $\varepsilon>0$ (Lemma~\ref{lem:random-index}). The
conditional density of $\lambda_i$ given the other eigenvalues is explicit from the joint GOE density,
and on a gap event of probability tending to one it is bounded by $CN^{7}$ times the uniform density
on the gap (Lemma~\ref{lem:cond-density}). Four properties of the GOE are used: rigidity and the
local semicircle law; the soft-edge limit of Ram\'irez, Rider and Vir\'ag~\cite{RamirezRiderVirag2011}
for the top gaps, in the lower bound on $G$ (Lemma~\ref{lem:gap-lower}); the joint limit of the bulk eigenvalues rescaled by the local mean spacing (the
$\mathrm{Sine}_1$ process) and of the ratio field (Proposition~\ref{prop:local-limit}), derived from the bulk limit of Valk\'o and
Vir\'ag~\cite{ValkoVirag2009}; and this conditional density. The last two are used only in the lower
bound on $F$.

These estimates combine into the main theorems as follows. A deterministic compactness lemma for subharmonic functions
(Lemma~\ref{lem:subharmonic-id}) reduces Theorem~\ref{thm:freeenergy} to two hypotheses on
$\Phi_N$ (Proposition~\ref{prop:anchor-reduction}), a locally uniform upper bound \hyp{U} and a
lower bound on discs \hyp{L}, together with the normalisation $\Phi_N(0)=0$, which holds since $Z_N(0)=1$. The contour estimates in each phase give
\hyp{U} and, on $E\cup G$, also \hyp{L} (Corollary~\ref{cor:reduction-F}); on $F$, \hyp{L} follows
from Theorem~\ref{thm:anchor-fixed} (Corollary~\ref{cor:F-anchor}). Theorem~\ref{thm:zeros-intro}
then follows from Theorem~\ref{thm:freeenergy} and Proposition~\ref{prop:Phi-C1}.

\subsection{Phase \texorpdfstring{$E$}{E}: the high-temperature region}
\label{sec:phase-E}

On $E$ the saddle point \eqref{eq:saddle-intro} stays uniformly away from the cut $[-2,2]$, so the
exponent is analytic near the saddle and steepest descent applies.

\begin{proposition}[Free energy in Phase $E$]
\label{prop:free-energy-E}
Fix a compact set $K\Subset E$ and a sufficiently small $\varepsilon>0$. There are $c_K,C_K>0$ and
$N_0$, all depending on $K$ and $\varepsilon$ only, such that for every $N\ge N_0$, with probability
at least $1-e^{-c_KN^\varepsilon}$ and uniformly in $\beta\in K$,
\begin{align}\label{eq:E-twosided}
	\exp\Bigl(N\bigl(\operatorname{Re}(\beta^2)-C_KN^{-1/2+\varepsilon}\bigr)\Bigr)
	\;\le\;|Z_N(\beta)|\;\le\;
	\exp\Bigl(N\bigl(\operatorname{Re}(\beta^2)+C_KN^{-1/2+\varepsilon}\bigr)\Bigr).
\end{align}
In particular, on this event $Z_N$ has no zero in $K$ and
$\sup_K|\Phi_N-\Phi_E|\le C_KN^{-1/2+\varepsilon}$; by Borel--Cantelli, almost surely $Z_N$ is
eventually zero-free on $K$ and $\sup_K|\Phi_N-\Phi_E|\to0$.
\end{proposition}

\noindent\textit{Proof sketch.}
The full proof is in Appendix~\ref{app:contour-E}; it is a saddle-point argument on a closed contour of
Lemma~\ref{lem:branch}(iii). Near $\beta=0$ a rescaled saddle-point estimate applies directly. On the
rest of a compact subset of $E$, the saddle $z_\star(\beta)$ and the confocal ellipse $\Gamma_\beta$
through it stay uniformly away from the cut, $|G_\beta''(z_\star)|$ is bounded below, and
$\operatorname{Re}G_\beta$ attains on $\Gamma_\beta$ a strict quadratic maximum at $z_\star(\beta)$.
With probability at least $1-e^{-c_KN^\varepsilon}$ the random exponent lies within $CN^{-1/2+\varepsilon}$ of $G_\beta$
near $\Gamma_\beta$, so the random saddle moves by $O(N^{-1/2+\varepsilon})$, Laplace asymptotics
along the translated ellipse give the log-partition function, and the exterior-ray term is
exponentially smaller.

\begin{remark}[Annealed scale]\label{rem:annealed-E}
The exponential scale on $E$ is the annealed one: $\E Z_N(\beta)=e^{N\beta^2}$, so
$\Phi_E(\beta)=\lim_{N\to\infty}\frac1N\log|\E Z_N(\beta)|$. Proposition~\ref{prop:free-energy-E}
shows that the quenched and annealed scales coincide on $E$.
\end{remark}

\subsection{Phase \texorpdfstring{$G$}{G}: the glassy region}
\label{sec:phase-G}

On $G$ the spherical integral is dominated by configurations near the maximum of $H_N$, that is,
by the spectral edge. After the contour is deformed to run just above and below the cut
(Appendix~\ref{app:contour-G}), the real part of the deterministic exponent is controlled by the
boundary function
\begin{align}
    f_\beta(x)
    :=
    2(\operatorname{Re}\beta)\,x-\frac{x^2}{4}+\frac12,
    \qquad x\in[-2,2].
\end{align}
It is strictly concave, and its unconstrained maximiser $4\operatorname{Re}\beta$ lies outside
$[-2,2]$ when $|\operatorname{Re}\beta|>\frac{1}{2}$, so its maximiser on $[-2,2]$ is the edge
$x_\ast=2\operatorname{sgn}(\operatorname{Re}\beta)$, with $f_\beta(x_\ast)=4|\operatorname{Re}\beta|-\frac12$.

\begin{proposition}[Free energy in Phase $G$]
\label{prop:free-energy-G}
Fix a compact set $K \Subset G$, and let $\Phi_G$ be as in \eqref{eq:limiting-free-energy}.
\begin{enumerate}
\item[\textup{(i)}] \textbf{(Upper bound, uniform.)}  Fix a sufficiently small $\varepsilon>0$. There
is a constant $C_K>0$ such that, for every $D>0$ and all large $N$, with probability at least
$1-N^{-D}$,
\begin{align}\label{eq:G-upper}
    \sup_{\beta\in K}
    \Bigl(
        \frac1N\log|Z_N(\beta)|
        -
        \Phi_G(\beta)
    \Bigr)
    \le
    C_K N^{-1/3+\varepsilon}.
\end{align}
\item[\textup{(ii)}] \textbf{(Matching lower bound, uniform on compacts.)}  For every compact
$K\Subset G$,
\begin{align}\label{eq:G-lower-prop}
    \sup_{\beta\in K}\Bigl|\frac1N\log|Z_N(\beta)|-\Phi_G(\beta)\Bigr|
    \ \longrightarrow\ 0
    \qquad\text{in probability,}
\end{align}
and $\P(Z_N\text{ has no zero in }K)\to1$.
\end{enumerate}
\end{proposition}

\noindent\textit{Proof sketch.}
Both parts are proved in Appendix~\ref{app:contour-G}. For (i), the contour of
Lemma~\ref{lem:branch}(iii) is placed at the spectral edge, where the exponent is maximised: the
bound follows from the supremum of the integrand on the contour and the length of the contour; the
error $N^{-1/3+\varepsilon}$ is the spectral approximation at the edge scale. For (ii), the
contour is collapsed onto the cut and the representation \eqref{eq:cut-rep} is
evaluated on the topmost gap $(\lambda_{N-1},\lambda_N)$, on which the gap sign equals $+1$ for
every $N$. In Phase $G$ the regularised exponent has a uniform positive drift towards
$\lambda_N$ on an edge regularity event, so the integral concentrates in a left neighbourhood of
$\lambda_N$ of width $O(1/N)$, inside a gap of length of order $N^{-2/3}$. With $x=\lambda_N-t$ and $s_N:=\frac1N\sum_{i<N}(\lambda_N-\lambda_i)^{-1}\to1$, the
integrand there is, up to a factor independent of $t$, $t^{-1/2}e^{-N(u-\frac12s_N+iv)t}$, and
\begin{align*}
	\int_0^\infty t^{-1/2}e^{-N(u-\frac12s_N+iv)t}\,\dd t
	=\sqrt\pi\,\bigl(N(u-\tfrac12s_N+iv)\bigr)^{-1/2},
\end{align*}
which does not vanish since $u-\frac12s_N>0$ for $u>\frac12$; the prefactor is polynomial in $N$. This is controlled on an edge regularity event, whose probability tends to one by the
weak convergence of the rescaled top gap $N^{2/3}(\lambda_N-\lambda_{N-1})$ to a law without atom
at $0$; no rate is available, so the convergence in (ii) is in probability, uniformly on compacts
and up to the real axis. For real $\beta$, almost sure convergence is classical
\cite{Kosterlitz1976spherical,BaikLee2016}.

\subsection{Phase \texorpdfstring{$F$}{F}: the fluctuation region}
\label{sec:phase-F}

For $\beta\in F$ the boundary function $f_\beta(x)=\operatorname{Re}G_\beta(x+i0^+)$ attains its
maximum over $[-2,2]$ at the interior point $x_0=4\operatorname{Re}\beta$. A window of width
$N^{-1/2+\varepsilon}$ about $x_0$, containing about $N^{1/2+\varepsilon}$ eigenvalues, contributes
at the same exponential scale, and the contour cannot be collapsed to a single point. We deform it
instead to a rectangle whose horizontal sides run at height $\eta_N=N^{-1/2+\varepsilon}$ above
and below the real axis, and replace $G_{N,\beta}$ by $G_\beta$ there by the local semicircle law;
this gives the upper bound.

\begin{lemma}[Contour and uniform approximation in Phase $F$]
\label{lem:contour-appendix}
Fix a compact set $K \Subset F$ and $\varepsilon\in(0,1/4)$, and put $\eta_N:=N^{-1/2+\varepsilon}$,
$h_N:=N^{-2/3+\varepsilon}$. Since $F$ is invariant under $\beta\mapsto-\beta$, the set
$K_+:=(K\cup(-K))\cap\{\operatorname{Re}\beta\ge0\}$ is a compact subset of $F$, and
$u_K:=\max_{K_+}\operatorname{Re}\beta<\frac12$. Fix $\delta_K\in(0,1]$ with
$m_{\mathrm{sc}}(2+\delta_K)>2u_K$, possible since $m_{\mathrm{sc}}$
decreases on $[2,\infty)$ from $m_{\mathrm{sc}}(2)=1$. Then, for every $D>0$, there is an event
$\Omega_{N,K}^{(F)}$, invariant under $M\mapsto-M$, with
$\P((\Omega_{N,K}^{(F)})^c)\le N^{-D}$ for $N\ge N_0(D,K,\varepsilon)$, on which the following hold.

\begin{enumerate}
    \item[\textup{(i)}] The spectrum is localised: $\operatorname{spec}(M) \subset [-2-h_N,2+h_N]$.

    \item[\textup{(ii)}] Let $\Gamma_N$ be the boundary of the rectangle with vertices
    $-4\pm i\eta_N$ and $2+\delta_K\pm i\eta_N$, oriented counterclockwise. Then, $|\Gamma_N|\le16$,
    $\dist(\Gamma_N,\operatorname{spec}(M))\ge\eta_N$, and $\Gamma_N$ meets $(-\infty,\lambda_1)$ only at $x_c=-4$.

    \item[\textup{(iii)}] For every $\beta\in K_+$,
    \begin{align}
        Z_N(\beta)
        =
        C_N \oint_{\Gamma_N}
        \exp\!\Bigl(\frac{N}{2}G_{N,\beta}(z)\Bigr)\,\dd z
        +
        \mathcal Y_{N,\beta},
        \qquad
        |\mathcal Y_{N,\beta}| \le |C_N|\,e^{-4N\operatorname{Re}\beta},
    \end{align}
    where $\mathcal Y_{N,\beta}=\mathcal J_{\rm ext}(-4)$ is the exterior-ray term of
    Lemma~\ref{lem:branch}(iii). For $\beta\in K$ with $\operatorname{Re}\beta<0$ the same holds
    with $(\beta,M)$ replaced by $(-\beta,-M)$, by Lemma~\ref{lem:branch}(iv).

    \item[\textup{(iv)}] The difference $G_{N,\beta}-G_\beta$ does not depend on $\beta$, and
    $\sup_{z\in\Gamma_N}|G_{N,\beta}(z)-G_\beta(z)|\le8N^{-1/2}$.

    \item[\textup{(v)}] Consequently, the \emph{one-sided} (upper) bound
    \begin{align}
        \sup_{\beta\in K}
        \Bigl\{
            \frac{1}{N}\log|Z_N(\beta)| - \Phi_F(\beta)
        \Bigr\}
        \le
        C_K N^{-1/2+\varepsilon},
        \qquad
        \Phi_F(\beta)
        =
        2(\operatorname{Re}\beta)^2 - \frac14 - \frac12\log|2\beta| ,
    \end{align}
    holds for $N\ge N_0(K,\varepsilon)$.
    No two-sided bound uniform on $K$ is asserted, and none holds when $K$ has nonempty
    interior: $Z_N$ has zeros in the interior of $F$, so $\inf_K\frac1N\log|Z_N|=-\infty$ for
    large $N$ and the convergence on $F$ is not locally uniform. For a fixed deterministic $\beta\in F$
    the matching lower bound is Theorem~\ref{thm:anchor-fixed}; in the $L^1_{\mathrm{loc}}$ sense it
    comes from Corollary~\ref{cor:F-anchor}.

    \item[\textup{(vi)}] Deterministically, for every $\beta\in K_+$, with
    $u=\operatorname{Re}\beta\in[0,u_K]$,
\begin{align*}
        \sup_{z\in\Gamma_N}\operatorname{Re}G_\beta(z)
        \;\le\;
        4u^2+\tfrac12+(2|\beta|+1)\eta_N ,
    \end{align*}
    the maximum of $\operatorname{Re}G_\beta$ over $[-4,2+\delta_K]$ being $4u^2+\frac12$, attained
    at $x_0=4u\in[0,2)$.
\end{enumerate}
\end{lemma}

The proof is in Appendix~\ref{app:contour-F}. The event $\Omega_{N,K}^{(F)}$ is the intersection of
edge rigidity, bulk rigidity and the local semicircle law for $M$ and $-M$; part (iii) is
Lemma~\ref{lem:branch}(iii) applied to $\Gamma_N$, and $\eta_N$ is the smallest height at which the
local law gives a decaying error, $N^\varepsilon/(N\eta_N)=N^{-1/2}$, in (iv).

\begin{proposition}[Phase $F$: exponential upper bound]\label{prop:free-energy-F}
For every compact $K\Subset F$, every $\delta>0$ and every $D>0$,
\begin{align}
    \P\Bigl(
        \sup_{\beta\in K}
        \Bigl\{\tfrac1N\log|Z_N(\beta)|-\Phi_F(\beta)\Bigr\}
        >\delta
    \Bigr)
    \;\le\;N^{-D}
    \qquad\text{for } N\ge N_0(K,\delta,D),
\end{align}
with $\Phi_F$ as in \eqref{eq:limiting-free-energy}.
\end{proposition}

\begin{proof}
Fix $\varepsilon:=\frac18$. On the event $\Omega^{(F)}_{N,K}$ of Lemma~\ref{lem:contour-appendix}, whose complement has
probability at most $N^{-D}$, part~(v) of that lemma bounds the closed-contour representation
\eqref{eq:closed-contour} by
$\sup_{\beta\in K}\{\frac1N\log|Z_N(\beta)|-\Phi_F(\beta)\}\le C_KN^{-1/2+\varepsilon}$, using
\eqref{eq:C-N-asymptotics} for $C_N$. Hence, once $N$ is so large that
$C_KN^{-1/2+\varepsilon}<\delta$, the event in the display is contained in
$(\Omega^{(F)}_{N,K})^c$.
\end{proof}

\subsection{The fluctuation scale in Phase \texorpdfstring{$F$}{F}}
\label{subsec:F-completion}

The term \emph{fluctuation phase} reflects the identification of $\Phi_F$ with the
standard-deviation scale of $Z_N$. For a complex random variable $X$ write
$\Var(X):=\E|X-\E X|^2$.

\begin{proposition}[Annealed second moment and variance scale]\label{prop:annealed-second-moment}\leavevmode
\begin{enumerate}
\item[\textup{(i)}] for $\beta\in F$,
\begin{align}
    \frac1N\log\E|Z_N(\beta)|^2
    =4(\operatorname{Re}\beta)^2-\tfrac12-\log|2\beta|+o(1)
    =2\Phi_F(\beta)+o(1),
\end{align}
with the $o(1)$ uniform on compacts of $F$;
\item[\textup{(ii)}] $\displaystyle\lim_{N\to\infty}\frac1{2N}\log\Var(Z_N(\beta))=\Phi_F(\beta)$,
uniformly on compacts of $F$.
\end{enumerate}
\end{proposition}

\begin{proof}
\textbf{(i)} Since $(H_N(\sigma),H_N(\tau))$ is a centred Gaussian vector, \eqref{eq:H-covariance}
gives $\E\exp(\beta H_N(\sigma)+\bar\beta H_N(\tau))=e^{2N\operatorname{Re}(\beta^2)+2N|\beta|^2R(\sigma,\tau)^2}$,
and by Fubini
\begin{align}
    \E|Z_N(\beta)|^2
    =e^{2N\operatorname{Re}(\beta^2)}\iint e^{2N|\beta|^2R(\sigma,\tau)^2}\,\dd\omega_N(\sigma)\dd\omega_N(\tau)
    =e^{2N\operatorname{Re}(\beta^2)}\int_{-1}^1e^{2N|\beta|^2q^2}c_N(1-q^2)^{(N-3)/2}\,\dd q,
\end{align}
since the overlap $q=R(\sigma,\tau)$ of two independent uniform points has density
$c_N(1-q^2)^{(N-3)/2}$ on $[-1,1]$, with $c_N=\Gamma(\tfrac N2)/(\sqrt\pi\,\Gamma(\tfrac{N-1}2))=\Theta(\sqrt N)$.
The Laplace exponent is $2|\beta|^2s+\frac12\log(1-s)$ in $s=q^2$. On
$K\Subset F$ the saddle $s_*=1-\frac1{4|\beta|^2}$ lies in $(0,1)$, bounded away from both endpoints
($s_*\ge c_K$ since $|\beta|$ is bounded away from $1/2$ on $K$, and $s_*\le1-\frac1{4\sup_K|\beta|^2}$),
and the density $c_N(1-q^2)^{(N-3)/2}\le C\sqrt N$ is uniformly dominated on the near-maximal range.
Laplace's method therefore gives, uniformly on $K$,
\begin{align}
    \frac1N\log\E|Z_N(\beta)|^2
     &= 2\operatorname{Re}(\beta^2) + 2|\beta|^2s_* + \tfrac12\log(1-s_*) + o(1) \\
    \nonumber &= 2\operatorname{Re}(\beta^2) + 2|\beta|^2\Bigl(1-\tfrac{1}{4|\beta|^2}\Bigr)
       + \tfrac12\log\tfrac{1}{4|\beta|^2} + o(1) \\
    \nonumber &= 2\operatorname{Re}(\beta^2) + 2|\beta|^2 - \tfrac12 - \log(2|\beta|) + o(1) \\
    \nonumber &= 2\Phi_F(\beta) + o(1),
\end{align}
where $s_*=1-\frac{1}{4|\beta|^2}$ was substituted in the second line, and in the third
$2|\beta|^2s_*=2|\beta|^2-\frac12$ and $\frac12\log(1-s_*)=\frac12\log\frac{1}{4|\beta|^2}=-\log(2|\beta|)$
($c_N=\Theta(\sqrt N)$ contributes nothing at scale $1/N$). The $o(1)$ is uniform on $K$
since the saddle and the curvature are uniform there. This proves (i).

\textbf{(ii)}
Since $\E Z_N(\beta)=e^{N\beta^2}$,
$|\E Z_N(\beta)|^2=e^{2N\operatorname{Re}(\beta^2)}$.  On the other hand, with
$x:=2|\beta|$,
\begin{align}
	2\Phi_F(\beta)-2\operatorname{Re}(\beta^2)
	\;=\;2|\beta|^2-\tfrac12-\log(2|\beta|)
	\;=\;\frac{x^2-1}2-\log x ,
\end{align}
and the last expression vanishes at $x=1$ and has derivative $x-x^{-1}>0$ for $x>1$; hence it is
strictly positive throughout $F$, where $x>1$.  Therefore, with
$c(\beta):=\frac{x^2-1}2-\log x>0$ bounded away from $0$ on compacts of $F$,
\begin{align}
	\frac{|\E Z_N(\beta)|^2}{\E|Z_N(\beta)|^2}
	\;=\;e^{-N(c(\beta)+o(1))}\;\longrightarrow\;0 ,
\end{align}
so $\Var(Z_N(\beta))=\E|Z_N(\beta)|^2(1+o(1))$ on the exponential scale, with the $o(1)$
uniform on $K$ (the second-moment asymptotic is uniform by (i), and $c(\beta)\ge c_K>0$), and
$b_N(\beta):=\sqrt{\E|Z_N(\beta)|^2}$ satisfies $\frac{1}{N}\log b_N(\beta)\to\Phi_F(\beta)$ uniformly on $K$.
This proves (ii).
\end{proof}

\begin{remark}[The two outer phases in one envelope formula]
\label{rem:envelope-form}
With $u=\operatorname{Re}\beta$ and $U_{\mathrm{sc}}$ as in \eqref{eq:envelope-intro}, the
limiting log-partition function takes the form \eqref{eq:envelope-intro} on both phases $F$ and
$G$, and only the location of the maximiser distinguishes them. For $|u|<\frac12$, which is $F$, the
maximiser is the interior point $x_0=4u$, the maximum is $2u^2+\frac14$, and \eqref{eq:envelope-intro}
yields $\Phi_F$. For $|u|>\frac12$ the unconstrained maximiser $4u$ lies outside $[-2,2]$, so the
constrained maximum is attained at the endpoint $2\operatorname{sgn}u$. Its value is $2|u|-\frac14$,
and \eqref{eq:envelope-intro} yields $\Phi_G$. The term $-\frac14$ is $-\frac12U_{\mathrm{sc}}(2)$, the
contribution of the semicircle potential at the spectral edge. The trailing $-\frac12-\frac12\log|2\beta|$ is the normalisation of the spherical
measure, identical on $F$ and on $G$; the Stirling estimate of $\frac1N\log|C_N|$ is
\eqref{eq:C-N-asymptotics}.
\end{remark}

\subsection{Continuity and \texorpdfstring{$C^1$}{C1} regularity}
\label{subsec:C1-matching}

\begin{proof}[Proof of Proposition~\ref{prop:Phi-C1}]
Write $\beta=u+iv$ and $r=|\beta|=\sqrt{u^2+v^2}$.

The three formulae are $\Phi_E=u^2-v^2$, $\Phi_F=2u^2-\frac14-\frac12\log(2r)$ and
$\Phi_G=2|u|-\frac34-\frac12\log(2r)$, with gradients
\begin{align}
    \nabla\Phi_E=(2u,-2v),\qquad
    \nabla\Phi_F=\Bigl(4u-\frac u{2r^2},\,-\frac v{2r^2}\Bigr),\qquad
    \nabla\Phi_G=\Bigl(2\operatorname{sgn}(u)-\frac u{2r^2},\,-\frac v{2r^2}\Bigr)
\end{align}
(the last on each connected component of $G$). On the circle $r=\frac12$, where $E$ meets $F$,
$u/(2r^2)=2u$ and $v/(2r^2)=2v$, so $\nabla\Phi_F=(2u,-2v)=\nabla\Phi_E$; on the lines
$u=\pm\frac12$, where $F$ meets $G$, $4u=2\operatorname{sgn}(u)$, so
$\partial_u\Phi_F=\partial_u\Phi_G$, and the $v$-derivatives agree identically. The values match on
both boundaries by the same two substitutions. Therefore, the three phase formulae paste to a $C^1$
function on $\C$. Since $\Phi$ is $C^1$ the distributional Laplacian carries no line measure on
$\partial F$, so it is given by the classical interior Laplacians: $0$ on $E$ and on $G$, where
$\Phi$ is harmonic, and $\Delta(2u^2)=4$ on $F$, since $\log r$ is harmonic away from the origin
and $0\notin F$. This is \eqref{eq:laplacian-Phi}.
\end{proof}

\begin{remark}[Order of the transition and the role of $C^1$]\label{rem:transition-order}
A continuous gradient across the real-analytic curve $\partial F$ contributes no line measure to
$\Delta\Phi$, so the limiting zero measure \eqref{eq:density-intro} has no component on the phase
boundaries. The real-temperature transition sits at the points $\beta=\pm\tfrac12$, where all three
phases meet. Along the real axis one crosses from $E$ to $G$, both harmonic, and the matching is of
higher order than $C^1$: along the real axis $\beta=u$, at
$u=\tfrac12$ the $E$ and $G$ formulae give $\Phi=\tfrac14$, $\partial_u\Phi=1$ and
$\partial_u^2\Phi=2$ on both sides, and the first derivative that jumps is the third
($\partial_u^3\Phi=0$ on $E$ against $-8$ on $G$). The real-axis restriction of $\Phi$ is
therefore $C^2$ but not $C^3$ at $\beta=\tfrac12$. Since every neighbourhood of $\beta=\pm\tfrac{1}{2}$
meets $F$, it contains order-$N$ Fisher zeros asymptotically, as Corollary~\ref{cor:local-zero-counts} makes precise once the zero density on $F$ is established.
\end{remark}

\subsection{Reduction to a lower bound on discs}
\label{subsec:reduction}

The estimates in each phase are combined into the $L^1_{\mathrm{loc}}$ limit by a compactness argument
for subharmonic functions. Its deterministic core is the following lemma. Let $\mathcal R$ be the
countable family of closed discs $\bar D_{r'}(\beta')$ with $\beta'\in\mathbb Q+i\mathbb Q$ and
$r'\in\mathbb Q\cap(0,\infty)$ that are contained in one of $E$, $F$, $G$.

\begin{lemma}[Identification of subharmonic limits]\label{lem:subharmonic-id}
Let $u_1,u_2,\dots$ be subharmonic functions on $\C$ such that
\begin{enumerate}
\item[\textup{(a)}] $\sup_j\sup_Ku_j<\infty$ for every compact $K\subset\C$;
\item[\textup{(b)}] $\inf_ju_j(0)>-\infty$;
\item[\textup{(c)}] $\limsup_j\sup_K(u_j-\Phi)\le0$ for every compact $K$ contained in one of $E$, $F$, $G$;
\item[\textup{(d)}] $\liminf_j\sup_{\bar D}(u_j-\Phi)\ge0$ for every $\bar D\in\mathcal R$.
\end{enumerate}
Then $u_j\to\Phi$ in $L^1_{\mathrm{loc}}(\C)$.
\end{lemma}

The lemma follows from the compactness theorem for subharmonic functions and Hartogs' lemma
\cite[Thm.~4.1.9]{Hormander1983}; the proof is in Appendix~\ref{subsec:subharmonic-proof}.

Besides the estimates in each phase, the reduction uses a crude upper bound.

\begin{lemma}[Crude upper bound]\label{lem:U-crude}
Let $\Omega^{\mathrm{sp}}_N:=\{\operatorname{spec}(M)\subset[-3,3]\}$. Then
$\P(\Omega^{\mathrm{sp}}_N)\ge1-e^{-cN}$, and on $\Omega^{\mathrm{sp}}_N$
\begin{align}
	\Phi_N(\beta)\;\le\;3|\operatorname{Re}\beta|,\qquad\text{for every }\beta\in\C .
\end{align}
\end{lemma}

\begin{proof}
In \eqref{eq:partition-intro} the integrand has modulus
$\exp\bigl(\operatorname{Re}\beta\,H_N(\sigma)\bigr)$, $|H_N(\sigma)|=|\langle\sigma,M\sigma\rangle|\le
N\max_i|\lambda_i|$ on $\mathcal S_N(\sqrt N)$, and $\omega_N$ is a probability measure; hence $\Phi_N(\beta)\le|\operatorname{Re}\beta|\max_i|\lambda_i|$ for every
real symmetric $M$. The probability bound is Lemma~\ref{lem:edge}\textup{(i)} with $h=1$.
\end{proof}

\begin{proposition}[Reduction to a lower bound on discs]\label{prop:anchor-reduction}
Since $Z_N(0)=1$ we have $\Phi_N(0)=0$. Assume furthermore:
\begin{enumerate}
\item[\hypdef{U}] for every compact $K\subset\C$ there is $C_K<\infty$ with
$\P(\sup_K\Phi_N\le C_K)\to1$, and for every compact $K$ contained in one of $E$, $F$, $G$
and every $\delta>0$, $\P\bigl(\sup_K(\Phi_N-\Phi)\le\delta\bigr)\to1$;
\item[\hypdef{L}] for every closed disc $\bar D$ contained in one of $E$, $F$, $G$ and every
$\delta>0$, $\P\bigl(\sup_{\bar D}(\Phi_N-\Phi)\ge-\delta\bigr)\to1$.
\end{enumerate}
Then $\Phi_N\to\Phi$ in $L^1_{\mathrm{loc}}(\mathbb C)$ in probability.
\end{proposition}

\begin{proof}
Since $L^1_{\mathrm{loc}}(\C)$ is metrisable, it suffices to show that every subsequence has a
further subsequence along which $\Phi_N\to\Phi$ in $L^1_{\mathrm{loc}}$ almost surely. Fix an
exhaustion $K_1\subset K_2\subset\cdots$ of $\C$ by compacts with
$K_n\subset\operatorname{int}K_{n+1}$, and, for each phase $P\in\{E,F,G\}$, an exhaustion
$K^P_1\subset K^P_2\subset\cdots$ of $P$ of the same kind. The events
\begin{align}
    \Bigl\{\sup_{K_n}\Phi_N\le C_{K_n}\Bigr\},\qquad
    \Bigl\{\sup_{K^P_n}(\Phi_N-\Phi)\le\tfrac1m\Bigr\},\qquad
    \Bigl\{\sup_{\bar D}(\Phi_N-\Phi)\ge-\tfrac1m\Bigr\}\quad(\bar D\in\mathcal R),
\end{align}
with $n,m\ge1$, form a countable family; enumerate it as $A^{(1)}_N,A^{(2)}_N,\dots$. By
\hyp{U} and \hyp{L}, $\P(A^{(l)}_N)\to1$ for each $l$. Given a subsequence, choose
$N_1<N_2<\cdots$ in it such that $\P\bigl((A^{(l)}_{N_j})^c\bigr)\le2^{-j}$ for
$l=1,\dots,j$; this is possible because at stage $j$ only finitely many events are involved.
For each fixed $l$, $\sum_{j\ge l}\P\bigl((A^{(l)}_{N_j})^c\bigr)<\infty$, so by
Borel--Cantelli, almost surely $A^{(l)}_{N_j}$ occurs for all large $j$, simultaneously
for all $l$.

Fix such a realisation and put $u_j:=\Phi_{N_j}$. Each $u_j$ is subharmonic on $\C$,
since $Z_{N_j}$ is entire and nonzero at the origin. We verify the hypotheses of
Lemma~\ref{lem:subharmonic-id}. (a): given a compact $K$, choose $n$ with $K\subset K_n$;
for large $j$, $u_j\le C_{K_n}$ on $K_n$ by \hyp{U}, and the finitely many remaining $u_j$
are bounded above on $K_n$ by upper semicontinuity. (b): $u_j(0)=\Phi_{N_j}(0)=0$ since
$Z_{N_j}(0)=1$. (c): a compact $K$ in a phase $P$ lies in some $K^P_n$, on which
$\sup(u_j-\Phi)\le\frac1m$ eventually for every $m$, by \hyp{U}. (d): holds by
construction of the subsequence. Lemma~\ref{lem:subharmonic-id} gives $u_j\to\Phi$ in
$L^1_{\mathrm{loc}}$.
\end{proof}

\begin{corollary}[Reduction to phase $F$]\label{cor:reduction-F}
Hypothesis \hyp{U} holds, and \hyp{L} holds for every closed disc contained in $E$ or
in $G$. Consequently, if \hyp{L} holds for every closed disc contained in $F$, then
$\Phi_N\to\Phi$ in $L^1_{\mathrm{loc}}(\C)$ in probability.
\end{corollary}

\begin{proof}
The first part of \hyp{U} is Lemma~\ref{lem:U-crude}, with $C_K=3\sup_K|\operatorname{Re}\beta|$;
the second part is Propositions~\ref{prop:free-energy-E}, \ref{prop:free-energy-G}\textup{(i)}
and~\ref{prop:free-energy-F}. For a closed disc $\bar D$ in $E$
or in $G$, Propositions~\ref{prop:free-energy-E} and~\ref{prop:free-energy-G}\textup{(ii)} give
$\sup_{\bar D}|\Phi_N-\Phi|\to0$ in probability, which implies \hyp{L} on $\bar D$. The last
statement is Proposition~\ref{prop:anchor-reduction}.
\end{proof}

\section{The Phase-\texorpdfstring{$F$}{F} lower bound}
\label{sec:F-lower}

Throughout this section and Appendices~\ref{app:scale-increments} and~\ref{app:F-estimates},
$\varepsilon\in(0,\frac1{10})$ is fixed. This section proves Theorem~\ref{thm:anchor-fixed}, and with it \hyp{L} on discs in $F$
(Corollary~\ref{cor:F-anchor}). Subsection~\ref{subsec:F-tools} states the analytic and
probabilistic tools. Subsection~\ref{sec:anchor-fixed} proves Theorem~\ref{thm:anchor-fixed} in five
steps: the one-eigenvalue Remez reduction (\S\ref{sec:anc-remez}), localisation of the penalised
maximiser (\S\ref{sec:anc-localise}), joint microscopic convergence of the ratio field
(\S\ref{sec:anc-ratio}), nonvanishing of the limit functional (\S\ref{sec:anc-nonvanishing}), and
assembly of the bound (\S\ref{sec:anchor-proof}).

\subsection{Tools}\label{subsec:F-tools}

The proof combines three scales. At the microscopic scale $w\asymp N^{-1}$, the local
mean eigenvalue spacing, analytic control of the partition function in one eigenvalue
gap is established via the Remez inequality. At the intermediate scale
$r\in[w,N^{-1/4+2\varepsilon}]$, stochastic comparison of the log-characteristic
polynomial at two heights bounds the fluctuations of the amplitude $A_w(x):=|F_N(x+iw)|$. At the
mesoscopic scale $\eta_N=N^{-1/2+\varepsilon}$, the height of the contour of
Lemma~\ref{lem:contour-appendix}, the distance to the spectrum fixes the disc geometry and gives
the growth bound of Lemma~\ref{lem:disk-bound}.

\begin{lemma}[Remez inequality with controlled analytic degree]\label{lem:remez}
There is an absolute constant $C_{\mathrm R}<\infty$ with the following property. Let $f$ be
analytic, bounded and not identically zero on the disc $D(\beta_0,8\varrho)\subset\mathbb C$, let
$I\subset\bar D(\beta_0,\varrho)$ be a nondegenerate closed line segment, and set
\begin{align}\label{eq:localdegree}
    m:=\sup_I|f|, \qquad \mathfrak M:=\sup_{D(\beta_0,8\varrho)}|f|.
\end{align}
The \emph{local analytic degree} is $\mathcal D:=\log\frac{\mathfrak M}m\in[0,\infty)$.
Then, for every measurable $E\subset I$ of positive length,
\begin{align}\label{eq:remez}
    \sup_I|f|
    \;\le\;
    \Bigl(\frac{C_{\mathrm R}\varrho}{|E|}\Bigr)^{C_{\mathrm R}(1+\mathcal D)}\sup_E|f| ,
\end{align}
and consequently, for every $\theta>0$,
\begin{align}\label{eq:remez-sublevel}
    \Bigl|\bigl\{z\in I:\ |f(z)|\le e^{-\theta}\sup_I|f|\bigr\}\Bigr|
    \;\le\;C_{\mathrm R}\,\varrho\,\exp\Bigl(-\frac{\theta}{C_{\mathrm R}(1+\mathcal D)}\Bigr) .
\end{align}
\end{lemma}
This is \cite[Lemma~1]{Kovrijkine2001} in the geometry used here: a segment in any direction
inside $\bar D(\beta_0,\varrho)$ and analyticity on $D(\beta_0,8\varrho)$ only. The proof follows
Kovrijkine (Jensen's formula to count the zeros near $I$, a Blaschke factorisation, Harnack's
inequality, and the Remez inequality for polynomials) and is given in
Appendix~\ref{subsec:remez-proof}.

\begin{remark}[The local degree in \eqref{eq:remez}]\label{rem:remez}
The exponent in \eqref{eq:remez} is governed by $\mathcal D$, which by Jensen's formula bounds the
number of zeros of $f$ near $I$, as in \cite{Nazarov1993,Kovrijkine2001}. In the application
(Lemma~\ref{lem:remez-sublevel}) $\mathcal D=O(N^{1/2+\varepsilon})$, and
\eqref{eq:remez-sublevel} gives a bad set of relative measure $e^{-cN^\varepsilon}$.
\end{remark}

The following upper bound on the logarithmic potential of the eigenvalues, that is, a lower bound
on the amplitude $e^{N\psi_N}$ in \eqref{eq:cut-rep}, is deterministic on the rigidity event.

\begin{lemma}[Far-field lower bound]\label{lem:far-field}
Fix an edge margin $\varsigma\in(0,1)$, write $\gamma_k$ for the classical locations
of $\rho_{\mathrm{sc}}$ and $\hat k:=\min(k,N+1-k)$, and let
$\mathcal R_N(\varepsilon):=\{|\lambda_k-\gamma_k|\le N^{-2/3+\varepsilon}\hat k^{-1/3}\text{ for all }k\}$,
so that $\mathbb P(\mathcal R_N(\varepsilon))\to1$ \cite[Thm.~2.2, (2.25)]{ErdosYauYin2012} (the
restriction $\varepsilon<\frac1{10}$ is their range condition (2.18) for the parameter choice
$L=\varepsilon\log N/\log\log N$, so that $(\log N)^{L}=N^{\varepsilon}$). On $\mathcal R_N(\varepsilon)$,
for $N\ge N_0(\varepsilon,\varsigma)$, every $t\in[-2+\varsigma,2-\varsigma]$ and every set of
indices $I$,
\begin{align}\label{eq:far-field}
    \sum_{k\notin I}\log|t-\lambda_k|
    \;\le\;N\!\int\log|t-y|\,\rho_{\mathrm{sc}}(y)\,\dd y\;+\;\#I\,\log N\;+\;N^{3\varepsilon} .
\end{align}
\end{lemma}
\begin{proof}
Put $\delta_k:=N^{-2/3+\varepsilon}\hat k^{-1/3}\ge N^{-1+\varepsilon}$; on $\mathcal R_N(\varepsilon)$,
$|t-\lambda_k|\le|t-\gamma_k|+\delta_k$. For $k\in I$, $\log(|t-\gamma_k|+\delta_k)\ge\log\delta_k\ge
-\log N$, so the left-hand side of \eqref{eq:far-field} is at most
$\sum_k\log(|t-\gamma_k|+\delta_k)+\#I\log N$, the sum now running over \emph{all} $k$. Split it
at $|t-\gamma_k|=N^{-1+2\varepsilon}$. The near terms, $O(N^{2\varepsilon})$ in number, are nonpositive:
for them $|t-\gamma_k|\le N^{-1+2\varepsilon}\le\varsigma/2$, so $\hat k\ge cN$ and
$\delta_k\le CN^{-1+\varepsilon}$, whence $|t-\gamma_k|+\delta_k\le N^{-1+2\varepsilon}+CN^{-1+\varepsilon}<1$
for $N$ large and $\log(|t-\gamma_k|+\delta_k)\le0$; being nonpositive, they are discarded in the
upper bound. For the far terms $\log(|t-\gamma_k|+\delta_k)\le\log|t-\gamma_k|+\delta_k/|t-\gamma_k|$, and
$\sum_k\delta_k/|t-\gamma_k|\le CN^{\varepsilon}\log N$: when $|\gamma_k-t|\le\varsigma/2$ one has
$\hat k\ge cN$ and $\delta_k\le CN^{-1+\varepsilon}$, and otherwise $|t-\gamma_k|\ge\varsigma/2$ while
$\sum_k\delta_k\le CN^{\varepsilon}$. Finally put $f(y):=\log|t-y|$ and $\gamma_0:=-2$, so that
$\int_{\gamma_{k-1}}^{\gamma_k}\rho_{\mathrm{sc}}=\frac1N$ for $1\le k\le N$ (and $\gamma_N=2$). On $y>t$, $f$ is
increasing, so a far $\gamma_k>t$ with $k<N$ satisfies $f(\gamma_k)\le N\int_{\gamma_k}^{\gamma_{k+1}}f\rho_{\mathrm{sc}}$;
on $y<t$, $f$ is decreasing, so a far $\gamma_k<t$ with $k>1$ satisfies
$f(\gamma_k)\le N\int_{\gamma_{k-1}}^{\gamma_k}f\rho_{\mathrm{sc}}$. Let $k_-$ be the largest index
with $\gamma_{k_-}<t-N^{-1+2\varepsilon}$ and $k_+$ the smallest with
$\gamma_{k_+}>t+N^{-1+2\varepsilon}$; the used cells cover $[\gamma_1,\gamma_{k_-}]\cup[\gamma_{k_+},2]$
disjointly, and the indices $k\in\{1,N\}$ contribute at most $2\log 4$. The omitted complement in
$[-2,2]$ is $[-2,\gamma_1]\cup[\gamma_{k_-},\gamma_{k_+}]$. On $[-2,\gamma_1]$ one has
$f(y)\ge\log(\varsigma/2)$ and $\int_{-2}^{\gamma_1}\rho_{\mathrm{sc}}=\frac1N$, so
$-N\int_{-2}^{\gamma_1}f\rho_{\mathrm{sc}}\le\log(2/\varsigma)=O_\varsigma(1)$. Since
$[\gamma_{k_-},\gamma_{k_+}]\subset\{|y-t|\le 2N^{-1+2\varepsilon}\}$ for $N$ large, its omitted
integral $N\int_{\gamma_{k_-}}^{\gamma_{k_+}}f\rho_{\mathrm{sc}}$ is negative and
$-O(N^{2\varepsilon}\log N)$. Hence the far sum of $\log|t-\gamma_k|$ exceeds
$N\int f\rho_{\mathrm{sc}}$ by at most $O(N^{2\varepsilon}\log N)$,
which together with the previous error terms is at most $N^{3\varepsilon}$ for $N$ large. This gives
\eqref{eq:far-field}.
\end{proof}

The fluctuations of $\log|F_N|$ near the real axis are those of the centred log-characteristic
polynomial of the disorder. For $\eta>0$ and real $x\in(-2,2)$ put
\begin{align}\label{eq:anc-field}
	\mathcal L_N(z):=\sum_{j=1}^N\log(z-\lambda_j)-N\!\int\!\log(z-t)\,\rho_{\mathrm{sc}}(t)\,\dd t ,
	\qquad
	X^{(\eta)}(x):=-\tfrac12\operatorname{Re}\mathcal L_N(x+i\eta),
\end{align}
and, with $g(z):=\frac1N\operatorname{tr}(z-M)^{-1}$ and $m:=m_{\mathrm{sc}}$,
\begin{align}\label{eq:anc-Ydef}
	Y(z)\;:=\;N\operatorname{Im}z\,(g-m)(z),
\end{align}
the centred resolvent trace at height $\operatorname{Im}z$. Both are independent of $\beta$, and
$\partial_xX^{(\eta)}(x)=-\frac N2\operatorname{Re}(g-m)(x+i\eta)$, so
$|\partial_xX^{(\eta)}|\le|Y|/(2\eta)$.

\begin{proposition}[Exponential moments of scale increments]\label{prop:Ew}
Fix $\kappa_0\in(0,1)$, $\varepsilon\in(0,\frac18)$ and $c>0$, and put $r_0:=N^{-1/4+2\varepsilon}$. There are constants
$\theta_0\in(0,\frac14)$, $C_0>0$, $\varepsilon_0>0$, $\tilde\eta>0$, $C<\infty$, $C_t<\infty$
($0<t<\varepsilon_0$), $C_s<\infty$ ($s\in\mathbb R$) and $N_0$, depending only on $\kappa_0$, $\varepsilon$ and $c$, such that for
$N\ge N_0$ and every $|x|\le2-\kappa_0$ the following hold.
\begin{enumerate}
\item[\textup{(a)}] \textbf{(Resolvent moments.)} For $z=x+i\eta$ with $0<\eta\le\tilde\eta$,
\begin{align}\label{eq:anc-bmp}
	\E e^{t|Y(z)|^2}\le C_t\quad(0<t<\varepsilon_0),
	\qquad
	\E e^{s|Y(z)|}\le C_s\quad(s\in\mathbb R).
\end{align}
\item[\textup{(b)}] \textbf{(Height increments.)} The increment of the field $X^{(\eta)}(x)$ between
the microscopic height $\eta=w$ and a mesoscopic height $\eta=r$ satisfies, for every
$w\ge c/N$ and every $r\in[w,r_0]$,
\begin{align}\label{eq:Ew}
	\E\exp\Bigl(\pm\theta_0\bigl[X^{(w)}-X^{(r)}\bigr](x)\Bigr)\;\le\;C\,\Bigl(\frac rw\Bigr)^{C_0}.
\end{align}
\end{enumerate}
\end{proposition}

Part (a) is the local law of \cite{BourgadeModyPain2022} for Gaussian $\beta$-ensembles, whose
moments grow like $(Cq)^{q/2}$; summing the series gives the square-exponential moment. Part (b)
uses the matrix Ornstein--Uhlenbeck interpolation along two matched semicircle characteristics, one
from height $r$ and one from height $w$, and controls the drift of $\log\det$ along them by (a).
The proof is in Appendix~\ref{app:scale-increments}. In (b) only the finiteness of $C_0$ is used.
Moments of averages of $|Y|$ are reduced to (a) by the bound
\begin{align}\label{eq:jensen-finite-random}
	\E\exp\Bigl(s\!\int\! f\,\dd\nu\Bigr)\;\le\;\frac1{\|\nu\|}\int\E\,e^{s\|\nu\|f}\,\dd\nu
	\;\le\;\sup_{\sigma}\E\,e^{s\|\nu\|f(\sigma)}\qquad(s>0)
\end{align}
for every finite positive measure $\nu$ with $\|\nu\|>0$ and every jointly measurable random field
$f\ge0$, which follows from Jensen's inequality for the probability measure $\nu/\|\nu\|$ and
Tonelli's theorem.

\noindent\textbf{Finite differences.}  We write
$\Delta_h^kf(t):=\sum_{j=0}^k(-1)^{k-j}\binom{k}{j}f(t+jh)$ for the $k$-th forward difference.
For $f\in C^k$,
\begin{align}\label{eq:fd-lower}
	\Delta_h^kf(t)\;=\;\int_{[0,h]^k}f^{(k)}(t+s_1+\dots+s_k)\,\dd s_1\cdots\dd s_k
	\;=\;\int_0^{kh}f^{(k)}(t+s)\,B_k(s)\,\dd s ,
\end{align}
where $B_k\ge0$ is the cardinal B-spline of mass $h^k$, i.e.\ $h^k$ times the probability
density of $s_1+\cdots+s_k$ for independent $s_i$ uniform on $[0,h]$ (a rescaled Irwin--Hall
density).

\subsection{The lower bound at a fixed temperature}\label{sec:anchor-fixed}

Throughout this subsection, $\beta=u+iv\in F$ is fixed, so $|u|<\frac12$ and $|\beta|>\frac12$. The disorder satisfies
$M\stackrel{d}{=}-M$ and has a real
integrand, so $Z_N(-\beta)\stackrel{d}{=}Z_N(\beta)$ and $Z_N(\bar\beta)=\overline{Z_N(\beta)}$;
since $\Phi_F(-\beta)=\Phi_F(\bar\beta)=\Phi_F(\beta)$, it suffices to prove the results of this
subsection under
\begin{align}\label{eq:anc-wlog}
	0\le u<\tfrac12,\qquad v>0 ,
\end{align}
the general case following by applying them to $-\beta$ and to $\bar\beta$. Put
\begin{align}\label{eq:anc-setup}
	x_0:=4u\in(-2,2),\qquad
	\varrho_0:=\rho_{\mathrm{sc}}(x_0)=\tfrac1\pi\sqrt{1-4u^2}>0,\qquad
	w:=\frac1{N\varrho_0},
\end{align}
and recall $\psi(x)=ux-\frac{x^2}8+\frac14$, $\psi(x_0)=\varphi_M=2u^2+\frac14$, $\psi''(x_0)=-\frac14$,
$\varphi_C=-\frac12-\frac12\log|2\beta|$ with $(1/N)\log|C_N|=\varphi_C+O(\log N/N)$, and
$\Phi_F=\varphi_C+\varphi_M$. The phase condition $\beta\in F$ enters the argument through the positive parameter
\begin{align}\label{eq:anc-margin}
	b_-:=\frac{v}{\varrho_0}-\frac\pi2
	\;>\;0\qquad\Bigl(\;v>\tfrac\pi2\varrho_0=\tfrac12\sqrt{1-4u^2}
	\;\Longleftrightarrow\;u^2+v^2>\tfrac14\;\Longleftrightarrow\;|\beta|>\tfrac12\;\Bigr).
\end{align}
It is the slope of the deterministic phase of the lower-line ratio field in
Proposition~\ref{prop:local-limit}. Its sign is used only in the final step of the proof of
Theorem~\ref{thm:psi-nonvanishing}; the other steps hold for every $\beta$ with $|u|<\frac12$.

Let $\eta_N:=N^{-1/2+\varepsilon}$ and let $K$ be a compact
neighbourhood of $\beta$ in $F$. Recall the rigidity event $\mathcal R_N(\varepsilon)$ of
Lemma~\ref{lem:far-field} and the event $\Omega_{N,K}^{(F)}$ of Lemma~\ref{lem:contour-appendix}
(with any fixed $D>0$, say $D=1$), and set
\begin{align}\label{eq:anc-omega}
	\Omega_N:=\mathcal R_N(\varepsilon)\;\cap\;\Omega_{N,K}^{(F)},
	\qquad
	\P(\Omega_N^c)\to0
\end{align}
by Lemmata~\ref{lem:far-field} and \ref{lem:contour-appendix}.

\subsubsection*{Outline of the proof}
 Write
$S_i:=\sup_{[\lambda_{i-1},\lambda_{i+1}]}|f_i|$ for the one-eigenvalue functional of
Lemma~\ref{lem:moving-eig}, and
\begin{align}\label{eq:anc-SN}
	\mathcal S_N:=\Bigl\{\exists i\in\{2,\dots,N-1\}:\ S_i\ge|C_N|\,e^{N\varphi_M-N^{3\varepsilon}}N^{-2}\Bigr\}.
\end{align}
The proof of Theorem~\ref{thm:anchor-fixed} (\S\ref{sec:anchor-proof}) combines two statements.
\begin{enumerate}
\item[\textbf{(A)}] $\P(\mathcal S_N)\to1$. The penalised maximiser $x_\star$ of $A_w$
is localised near $x_0$ and $A_w$ grows at most polynomially away from it
(Lemmata~\ref{lem:penalised-argmax} and \ref{lem:shell-count}); the far part of the finite
differences of $f_i$ is then negligible (Lemma~\ref{lem:far-truncation} and \eqref{eq:fd-lower}).
To apply the local limit at a deterministic centre, we partition a neighbourhood of $x_0$ into
deterministic cells and condition on the cell containing $x_\star$ (Lemma~\ref{lem:cells-holder}).
At a deterministic centre the point process and the ratio field converge jointly
(Proposition~\ref{prop:local-limit}), the limiting functional is positive
(Corollary~\ref{cor:local-nonvanishing}; the hypothesis $b_->0$ is used here), and
the portmanteau theorem bounds the limiting probability of the exceptional event.
\item[\textbf{(B)}] Conditional anti-concentration: with probability $1-o(1)$,
$|f_i(\lambda_i)|\ge e^{-N^{1/2+2\varepsilon}}S_i$ simultaneously for every $i$ with
$S_i\ge|C_N|e^{N\varphi_M-N^{3\varepsilon}}N^{-2}$. Conditionally on the other eigenvalues, $f_i$
is analytic with controlled growth on a disc (Lemmata~\ref{lem:moving-eig} and
\ref{lem:disk-bound}), so a Remez inequality confines its small values to a set of exponentially
small relative measure (Lemma~\ref{lem:remez-sublevel}), and the conditional density of $\lambda_i$
is at most polynomial in $N$ (Lemma~\ref{lem:cond-density}). Since the index in (A) is measurable with respect to the full
eigenvalue configuration, we first obtain a simultaneous conditional estimate for all $i$, and then
take a union bound (Lemmata~\ref{lem:random-index} and \ref{lem:one-eig-transfer}).
\end{enumerate}
On the intersection of the two events, $|Z_N(\beta)|=|f_i(\lambda_i)|\ge e^{-N^{1/2+2\varepsilon}}S_i$, so
$\Phi_N(\beta)\ge\Phi_F(\beta)-N^{-1/2+2\varepsilon}-O(N^{-1+3\varepsilon})$.

\bigskip
\noindent\textbf{The fluctuation field.}
With the centred log-characteristic polynomial $X^{(w)}$ of \eqref{eq:anc-field}, decompose
\begin{align}
    \log A_w(x) := \log|F_N(x+iw)| = \mathcal{E}(x) + X^{(w)}(x),
\end{align}
where the deterministic profile is
\begin{align}
    \mathcal{E}(x)
    := Nu x - Nvw
       - \tfrac{N}{2}\!\int\!\operatorname{Re}\log(x+iw-t)\,\rho_{\mathrm{sc}}(t)\,\dd t
    = N\psi(x) + O(1),
\end{align}
using $Nvw = v/\varrho_0$ and the identity
$\int\operatorname{Re}\log(x+iw-t)\rho_{\mathrm{sc}}(t)\,\dd t
 = \frac{x^2}{4} - \frac{1}{2} + O(w)$ for $x\in(-2,2)$.
All dependence on $\beta$ is contained in $\mathcal{E}$.

\bigskip
\subsubsection{The one-eigenvalue Remez reduction}\label{sec:anc-remez}

\begin{lemma}[Moving-eigenvalue representation]\label{lem:moving-eig}
Fix $\beta\in F$ satisfying \eqref{eq:anc-wlog}.  On $\Omega_N$, for
$N\ge N_0(\beta,\varepsilon)$, the following holds for every $i\in\{2,\dots,N-1\}$.  Put
$a:=\lambda_{i-1}$, $b:=\lambda_{i+1}$, $\rho:=(b-a)/2$, $c:=(a+b)/2$, and let
\begin{align}
	f_i(t):=Z_N\bigl(\beta;\lambda_1,\dots,\lambda_{i-1},t,\lambda_{i+1},\dots,\lambda_N\bigr),
	\qquad
	S_i:=\sup_{[a,b]}|f_i| .
\end{align}
Let $U:=D(c,9\rho)$ be the open disc. Then $\bar U$ lies at distance $\ge\eta_N/2$ from
$\Gamma_N$ and satisfies $\operatorname{Re}t\ge-3$ on it, and $f_i$ is entire in $t$. Define
$\mathfrak J_i$ by
\begin{align}\label{eq:anc-frep}
	\mathfrak J_i(t)
	=C_N\oint_{\Gamma_N}F_N(z)\Bigl(\frac{z-\lambda_i}{z-t}\Bigr)^{1/2}\dd z
	+\widetilde C_N\sin\Bigl(\frac{\pi N}2\Bigr)\int_{-\infty}^{-4}e^{N\beta x}
	\prod_{k\ne i}(\lambda_k-x)^{-1/2}(t-x)^{-1/2}\,\dd x,
\end{align}
with the powers continued holomorphically from real $t$. Then $\mathfrak J_i$ is
holomorphic on $U\supset\bar D(c,8\rho)$ and equals $f_i$ on $U$.
\end{lemma}

The geometry of $U$ follows from rigidity on $\Omega_N$, which gives $9\rho\le\eta_N/4$. For real
$t\in(a,b)$, \eqref{eq:anc-frep} is the closed-contour representation of
Lemma~\ref{lem:branch}(iii) for the configuration in which $t$ replaces $\lambda_i$; both terms
continue holomorphically to $U$, and the identity theorem gives $\mathfrak J_i=f_i$ on $U$. The proof
is in Appendix~\ref{app:F-estimates}.

\begin{lemma}[Disc bound]\label{lem:disk-bound}
In the setting of Lemma~\ref{lem:moving-eig}, there is $C_K<\infty$, depending on $\beta$ only, such that
\begin{align}\label{eq:anc-Mi}
	\mathfrak M_i:=\sup_{\bar D(c,8\rho)}|f_i|\;\le\;18\,|C_N|\,e^{N\varphi_M+C_KN\eta_N}.
\end{align}
\end{lemma}

\begin{proof}
For $z\in\Gamma_N$, $|z-\lambda_i|\ge\eta_N$ (Lemma~\ref{lem:contour-appendix}(ii)) and
$|z-t|\ge\eta_N/2$ for $t\in\bar D(c,8\rho)$ by Lemma~\ref{lem:moving-eig}, so
\begin{align}
	\Bigl|\frac{z-\lambda_i}{z-t}\Bigr|^{1/2}
	\le\Bigl(1+\frac{9\rho}{|z-t|}\Bigr)^{1/2}
	\le\Bigl(1+CN^{-1/6}\Bigr)^{1/2}\le e^{CN^{-1/6}} .
\end{align}
Next, $F_N=e^{\frac N2G_{N,\beta}}$, so parts (iv) and (vi) of Lemma~\ref{lem:contour-appendix}
give, for $z\in\Gamma_N$,
\begin{align}
	\log|F_N(z)|=\tfrac N2\operatorname{Re}G_{N,\beta}(z)
	\le\tfrac N2\operatorname{Re}G_\beta(z)+4N^{1/2}
	\le N\varphi_M+C_KN\eta_N+4N^{1/2},
\end{align}
since $\varphi_M=\psi(4u)=\frac12\bigl(4u^2+\frac12\bigr)$; as $\eta_N=N^{-1/2+\varepsilon}$, the
term $4N^{1/2}\le4N\eta_N$ is absorbed into $C_KN\eta_N$. For the ray term in \eqref{eq:anc-frep},
for complex $t\in\bar D(c,8\rho)$ and $x\le-4$ one has $|t-x|^{-1/2}\le2(\lambda_i-x)^{-1/2}$
(since $\operatorname{Re}t\ge-3$ and $|\lambda_i-t|\le9\rho\le1$), so taking moduli inside the
integral bounds it by $2$ times the same integral bound \eqref{eq:Jext-bound} that yields
$|\mathcal J_{\rm ext}(-4)|\le|C_N|e^{-4Nu}\le|C_N|e^{N\varphi_M}$ (Lemma~\ref{lem:contour-appendix}(iii),
with $u\ge0$). Combining with $|\Gamma_N|\le16$ (Lemma~\ref{lem:contour-appendix}(ii)) gives
$\mathfrak M_i\le16|C_N|e^{N\varphi_M+C_KN\eta_N}(1+CN^{-1/6})+2|C_N|e^{N\varphi_M}
\le18|C_N|e^{N\varphi_M+C_KN\eta_N}$.
\end{proof}

\begin{lemma}[Remez sublevel estimate]\label{lem:remez-sublevel}
In the setting of Lemma~\ref{lem:moving-eig}, fix a constant $C_1<\infty$ and put
$\theta:=N^{1/2+2\varepsilon}$.  If $S_i\ge|C_N|e^{N\varphi_M-N^{3\varepsilon}}N^{-C_1}$, then
$\mathcal D_i:=\log(\mathfrak M_i/S_i)\le C_KN^{1/2+\varepsilon}+N^{3\varepsilon}+C\log N$, and the bad set
$B_i:=\{t\in[a,b]:|f_i(t)|\le e^{-\theta}S_i\}$ satisfies
\begin{align}\label{eq:anc-Bi}
	\frac{|B_i|}{b-a}\;\le\;C\exp\Bigl(-\frac{N^{\varepsilon}}{C}\Bigr).
\end{align}
\end{lemma}

\begin{proof}
If $S_i\ge|C_N|e^{N\varphi_M-N^{3\varepsilon}}N^{-C_1}$ then, by Lemma~\ref{lem:disk-bound},
$\mathcal D_i=\log(\mathfrak M_i/S_i)\le C_KN\eta_N+N^{3\varepsilon}+C\log N+\log18
=C_KN^{1/2+\varepsilon}+N^{3\varepsilon}+C\log N$. Lemma~\ref{lem:remez} with $I=[a,b]$,
$\varrho=\rho$, $\theta=N^{1/2+2\varepsilon}$ and degree $1+\mathcal D_i$ gives
$|B_i|\le C_{\mathrm R}\rho\exp\bigl(-\theta/(C_{\mathrm R}(1+\mathcal D_i))\bigr)$, and since
$\theta/(C_{\mathrm R}(1+\mathcal D_i))\ge N^\varepsilon/C$ for all sufficiently large $N$, this
yields \eqref{eq:anc-Bi}.
\end{proof}

The final step transfers a conditional bound on one eigenvalue to a statement about an index
that is \emph{selected from the whole configuration}, hence depends on that eigenvalue too. The
transfer is the following abstract union bound.

\begin{lemma}[Simultaneous conditional anti-concentration]\label{lem:random-index}
Let $X=(X_1,\dots,X_N)$ be a random vector in $\mathbb R^N$ and $X_{-i}$ the vector with the $i$-th
coordinate removed. For each $i$ let $G_i\in\sigma(X_{-i})$ be an event and $B_i\subset\mathbb R$ a
random Borel set determined by $X_{-i}$ (that is, $\{(\omega,t):t\in B_i(\omega)\}$ is
$\sigma(X_{-i})\otimes\mathcal B(\mathbb R)$-measurable), and suppose that for some $\epsilon_N\ge0$
\begin{align}\label{eq:anc-random-index}
	\P\bigl(X_i\in B_i\bigm|X_{-i}\bigr)\,\mathbf 1_{G_i}\;\le\;\epsilon_N\qquad\text{a.s., for every }i.
\end{align}
Then $\P(\exists i:\ G_i\text{ occurs and }X_i\in B_i)\le N\epsilon_N$. In particular, for every
random index $\iota$ (any $\{1,\dots,N\}$-valued random variable, measurable with respect to the
whole of $X$), $\P(G_\iota\cap\{X_\iota\in B_\iota\})\le N\epsilon_N$.
\end{lemma}

\begin{proof}
By the tower property, $\P(G_i\cap\{X_i\in B_i\})=\E\bigl[\mathbf 1_{G_i}\P(X_i\in B_i\mid X_{-i})\bigr]\le\epsilon_N$
for each fixed $i$; sum over $i$. The second statement follows from
$G_\iota\cap\{X_\iota\in B_\iota\}\subset\bigcup_i\bigl(G_i\cap\{X_i\in B_i\}\bigr)$.
\end{proof}

For a random index $\iota$ the conditional bound \eqref{eq:anc-random-index} itself can fail,
since $\iota$ may be chosen where $X_\iota\in B_\iota$; the factor $N$ in the lemma is absorbed below
by $e^{-N^\varepsilon/C}$.

\noindent\textbf{Measurability.}  Write $\lambda_{-i}:=(\lambda_1,\dots,\widehat{\lambda_i},\dots,\lambda_N)$. The whole function
$t\mapsto f_i(t)$ depends on the remaining coordinates only as parameters: the $N-1$ numbers
$\lambda_1,\dots,\widehat{\lambda_i},\dots,\lambda_N$ enter as parameters and $t$ replaces the
deleted one. The same is true of $a=\lambda_{i-1}$, $b=\lambda_{i+1}$, hence of $\rho$ and $c$.
Consequently
\begin{align}\label{eq:anc-measurable}
	S_i,\quad \mathfrak M_i,\quad \mathcal D_i=\log(\mathfrak M_i/S_i),\quad B_i,\quad|B_i|
	\qquad\text{are all }\sigma(\lambda_{-i})\text{-measurable}.
\end{align}
Hence, given $\lambda_{-i}$, $B_i$ is a fixed set and $\P(\lambda_i\in B_i\mid\lambda_{-i})=\int_{B_i}q$,
where $q$ is the conditional density of $\lambda_i$ given $\lambda_{-i}$, which the next lemma bounds.

\begin{lemma}[Conditional density of one eigenvalue]\label{lem:cond-density}
In the setting of Lemmata~\ref{lem:moving-eig} and \ref{lem:remez-sublevel}, conditional on $\lambda_{-i}$,
the density of $\lambda_i$ on $(a,b)$ is
$q(t)\propto(t-a)(b-t)R(t)$ with
$R(t):=e^{-Nt^2/4}\prod_{|k|\ge2,\,1\le i+k\le N}|t-\lambda_{i+k}|$, and with
$\Lambda:=\sup_{(a,b)}|(\log R)'|$,
\begin{align}\label{eq:anc-cond}
	\P(\lambda_i\in B_i\mid\lambda_{-i})\;\le\;C\bigl(1+\Lambda(b-a)\bigr)\frac{|B_i|}{b-a},
	\qquad
	\Lambda(b-a)\le N^{7}
\end{align}
on the $\sigma(\lambda_{-i})$-measurable event
$\mathcal M_{-i}:=\{\min_{j\ne i-1,i}(\lambda_{j+1}-\lambda_j)\ge N^{-5}\}\cap
\{\max_{l\ne i}|\lambda_l|\le3\}$, which contains
$\Omega_N\cap\{\min_j(\lambda_{j+1}-\lambda_j)\ge N^{-5}\}$, so
$\P(\mathcal M_{-i}^c)\le CN^{-2}+\P(\Omega_N^c)$ uniformly in $i$.
Hence, on the $\sigma(\lambda_{-i})$-measurable event
\begin{align}\label{eq:anc-Gi}
	\mathcal G_i:=\mathcal M_{-i}\cap\Bigl\{\frac{|B_i|}{b-a}\le C\exp\Bigl(-\frac{N^\varepsilon}C\Bigr)\Bigr\},
	\qquad
	\P(\lambda_i\in B_i\mid\lambda_{-i})\le C'N^7e^{-N^\varepsilon/C}=:\epsilon_N ,
\end{align}
with $C$ the constant of \eqref{eq:anc-Bi} and $C'$ absorbing the universal constant in \eqref{eq:anc-cond}.
\end{lemma}

The proof is in Appendix~\ref{app:F-estimates}: the joint eigenvalue density gives $q$, and a
local argument around the maximiser of $q$ bounds $\sup q$ by $C((b-a)^{-1}+\Lambda)$.

\begin{lemma}[Conditional anti-concentration for one eigenvalue]\label{lem:one-eig-transfer}
In the setting of Lemmata~\ref{lem:moving-eig} and \ref{lem:remez-sublevel}, if, with probability tending to one, there exists a measurably selected
index $i\in\{2,\dots,N-1\}$ such that
$S_i\ge|C_N|e^{N\varphi_M-N^{3\varepsilon}}N^{-C_1}$, then
$\Phi_N(\beta)\ge\Phi_F(\beta)-N^{-1/2+2\varepsilon}-N^{-1+3\varepsilon}-O(\frac{\log N}N)$ with probability tending to one.
\end{lemma}

\begin{proof}
For $i\in\{2,\dots,N-1\}$ write
$\mathcal H_i:=\{S_i\ge|C_N|e^{N\varphi_M-N^{3\varepsilon}}N^{-C_1}\}$, a $\sigma(\lambda_{-i})$-measurable
event by \eqref{eq:anc-measurable}; set $\mathcal G_1=\mathcal G_N=\varnothing$. The event $\Omega_N$ of Lemma~\ref{lem:remez-sublevel} depends on $\lambda_i$, but the
conclusion of that lemma is $\sigma(\lambda_{-i})$-measurable. With $\mathcal E_N':=\Omega_N\cap\{\min_j(\lambda_{j+1}-\lambda_j)\ge N^{-5}\}$,
\begin{align}\label{eq:anc-Hi-in-Gi}
	\mathcal H_i\cap\mathcal E_N'\;\subset\;\mathcal G_i\qquad\text{for every }i\in\{2,\dots,N-1\},
\end{align}
since $\mathcal E_N'\subset\mathcal M_{-i}$ by Lemma~\ref{lem:cond-density}, and on $\mathcal H_i\cap\Omega_N$
Lemma~\ref{lem:remez-sublevel} gives the bound on $|B_i|/(b-a)$ in \eqref{eq:anc-Gi}. By
\eqref{eq:anc-Gi}, Lemma~\ref{lem:random-index} applies to $X=\lambda$ with the events
$\mathcal G_i$ and the sets $B_i$, and gives
\begin{align}
	\P\bigl(\exists i\in\{2,\dots,N-1\}:\ \mathcal H_i\text{ occurs and }\lambda_i\in B_i\bigr)
	&\;\le\;\P\bigl(\exists i:\ \mathcal G_i\text{ occurs and }\lambda_i\in B_i\bigr)+\P(\mathcal E_N'^c)
	\\
	&\;\le\;CN^{8}e^{-N^\varepsilon/C}+CN^{-2}+\P(\Omega_N^c)\;\longrightarrow\;0 .
\end{align}
On the complement of this event, \emph{every} index $i$ with $\mathcal H_i$ satisfies
$\lambda_i\in(a,b)\setminus B_i$, hence $|Z_N|=|f_i(\lambda_i)|\ge e^{-\theta}S_i$. If moreover
with probability tending to one some index, possibly selected using all of $\lambda$, satisfies
$\mathcal H_i$, then on the intersection (probability tending to one)
\begin{align}
	|Z_N|\ge e^{-\theta}\,|C_N|\,e^{N\varphi_M-N^{3\varepsilon}}N^{-C_1},\qquad
	e^{-\theta}=e^{-N^{1/2+2\varepsilon}},
\end{align}
so $\Phi_N(\beta)=\frac1N\log|Z_N|\ge\varphi_M-N^{-1/2+2\varepsilon}-N^{-1+3\varepsilon}-O(\frac{\log N}N)+\frac1N\log|C_N|
=\varphi_C+\varphi_M-N^{-1/2+2\varepsilon}-N^{-1+3\varepsilon}-O(\frac{\log N}N)
=\Phi_F(\beta)-N^{-1/2+2\varepsilon}-N^{-1+3\varepsilon}-O(\frac{\log N}N)$.
\end{proof}

\subsubsection{Localising the penalised maximiser}\label{sec:anc-localise}

\noindent\textbf{The penalised maximiser and the local functional.}
Let
\begin{align}\label{eq:anc-domain}
	I:=[-4,\,2+\delta_K]\subset\mathbb R
\end{align}
be the projection of the contour $\Gamma_N$ of Lemma~\ref{lem:contour-appendix}. For an integer
$k\ge4$, a real $\gamma'\in(1,k-1)$ and a truncation parameter $T\ge2$, define the penalised
maximiser
\begin{align}\label{eq:anc-argmax}
	x_\star:=\operatorname*{argmax}_{x\in I}\Bigl[\log A_w(x)-\gamma'\log\Bigl(1+\frac{|x-x_0|}{w}\Bigr)\Bigr],
\end{align}
taken to be the leftmost maximiser, which exists because the penalised functional is continuous on the
compact $I$; let $i$ be the index with $\lambda_i\le x_\star<\lambda_{i+1}$, so that $x_\star$
lies in the gap $(\lambda_{i-1},\lambda_{i+1})$ (on $\Omega_N$, $|x_\star-x_0|\le r_0$ by Lemma~\ref{lem:shell-count}(i), so
$2\le i\le N-1$). The local functional is
\begin{align}\label{eq:anc-xi}
	\Xi_i^{(k)}:=\frac{1}{|C_N|\,w\,A_w(x_\star)}
	\sup\Bigl\{\bigl|\Delta_h^k f_{i,\mathrm{near}}(t)\bigr|:
	\,[t,t+kh]\subset(\lambda_{i-1},\lambda_{i+1})\cap\bigl[y-\tfrac{Tw}2,y+\tfrac{Tw}2\bigr],\,
	0<h\le\tfrac{w}{k}\Bigr\},
\end{align}
where $y\in I$ is a deterministic centre with $|x_\star-y|\le w$ (in the application below, the left
endpoint of the cell containing $x_\star$), $\Delta_h^kf_{i,\mathrm{near}}$ is the near part of
$\Delta_h^kf_i$ defined in Lemma~\ref{lem:far-truncation} below, and the window $[y-\frac{Tw}2,y+\frac{Tw}2]$ is $[-\frac T2,\frac T2]$
in the units of \S\ref{sec:anc-ratio}.

\begin{lemma}[Lower bound at a reference point]\label{lem:reference-point}
Fix $\beta\in F$ satisfying \eqref{eq:anc-wlog}. On $\Omega_N$,
for $N\ge N_0(\beta,\varepsilon)$, there is a point $x_0'\in[x_0,x_0+w]$ at distance
$\ge\frac{w}{4(n+1)}$ from every eigenvalue, where
$n:=\#\{\lambda_j\in[x_0-w,x_0+2w]\}\le C(1+N^\varepsilon)$, such that
\begin{align}\label{eq:anc-target}
	\log A_w(x_0')\;\ge\;N\varphi_M-N^{3\varepsilon}.
\end{align}
\end{lemma}

The point $x_0'$ is the midpoint of a longest subinterval into which the eigenvalues cut
$[x_0,x_0+w]$, and \eqref{eq:anc-target} follows from the far-field bound of
Lemma~\ref{lem:far-field} at $x_0'$, the identity
$\int\log|x-t|\rho_{\mathrm{sc}}(t)\,\dd t=\frac{x^2}4-\frac12$ on $(-2,2)$ and $\psi'(x_0)=0$. The
proof is in Appendix~\ref{app:F-estimates}.

\begin{lemma}[Localisation of the penalised maximum]\label{lem:penalised-argmax}
Fix $\beta\in F$ satisfying \eqref{eq:anc-wlog}, $k\ge4$ and
$\gamma'\in(1,k-1)$. On $\Omega_N$, for $N\ge N_0(\beta,\varepsilon)$:
\begin{enumerate}
\item[\textup{(i)}] deterministically,
$A_w(x)\le A_w(x_\star)\bigl(1+\frac{|x-x_\star|}{w}\bigr)^{\gamma'}$ for all $x\in I$, and
$A_w(x_\star)\ge A_w(x_0)$;
\item[\textup{(ii)}] for the point $x_0'$ of Lemma~\ref{lem:reference-point},
\begin{align}\label{eq:anc-xstar-lower}
	A_w(x_\star)\;\ge\;2^{-\gamma'}A_w(x_0'),
	\qquad\text{so}\qquad
	\log A_w(x_\star)\;\ge\;N\varphi_M-N^{3\varepsilon}-\gamma'\log2 .
\end{align}
\end{enumerate}
\end{lemma}

\begin{proof}
\textbf{(i).}  From $1+|a|\le(1+|b|)(1+|a-b|)$ and the definition of $x_\star$,
\begin{align}
	\log A_w(x)&\le\log A_w(x_\star)+\gamma'\Bigl[\log\Bigl(1+\frac{|x-x_0|}w\Bigr)
	-\log\Bigl(1+\frac{|x_\star-x_0|}w\Bigr)\Bigr]
	\\
	&\le\log A_w(x_\star)+\gamma'\log\Bigl(1+\frac{|x-x_\star|}w\Bigr),
\end{align}
the last step since $\bigl(1+\frac{|x-x_0|}w\bigr)/\bigl(1+\frac{|x_\star-x_0|}w\bigr)
\le1+\frac{|x-x_\star|}w$, for every $x\in I$. Taking $x=x_0$ in the definition gives
$A_w(x_\star)\ge A_w(x_0)$.

\textbf{(ii).}  The penalised functional at $x_\star$ dominates its value at $x_0'$, so
\begin{align*}
	\log A_w(x_\star)\;\ge\;\log A_w(x_0')-\gamma'\log\Bigl(1+\frac{|x_0'-x_0|}w\Bigr)
	\;\ge\;\log A_w(x_0')-\gamma'\log2,
\end{align*}
since $|x_0'-x_0|\le w$; with \eqref{eq:anc-target} this gives \eqref{eq:anc-xstar-lower}.
\end{proof}

\begin{lemma}[Far-field truncation of the finite differences]\label{lem:far-truncation}
In the setting of Lemma~\ref{lem:penalised-argmax}, fix $T\ge2$ and a centre $y\in I$ with
$|x_\star-y|\le w$. Split $\Delta_h^kf_i(t)$ into a near part, the integral in
\eqref{eq:anc-krep} below over the two horizontal lines restricted to $|\operatorname{Re}z-y|\le2Tw$,
and a far part $\Delta_h^kf_{i,\mathrm{far}}(t)$, comprising the two horizontal lines over
$|\operatorname{Re}z-y|>2Tw$, the two vertical sides of $\Gamma^{(w)}$ and the ray term. There is
$C_{k,\gamma',\beta}$, depending only on $k$, $\gamma'$ and $\beta$, such that on $\Omega_N$ and for
$N\ge N_0(\beta,\varepsilon,T)$,
\begin{align}\label{eq:anc-far}
	\bigl|\Delta_h^k f_{i,\mathrm{far}}(t)\bigr|\big/\bigl(|C_N|\,w\,A_w(x_\star)\bigr)
	\;\le\;C_{k,\gamma',\beta}T^{\gamma'+1-k}
\end{align}
for every $i\in\{2,\dots,N-1\}$ with $|\lambda_i-y|\le\frac{Tw}2$, every $0<h\le w/k$, and every $t$ with
$[t,t+kh]\subset(\lambda_{i-1},\lambda_{i+1})\cap[y-\frac{Tw}2,y+\frac{Tw}2]$.
\end{lemma}

\begin{proof}
Deform $\Gamma_N$ to the closed contour $\Gamma^{(w)}$ whose upper and lower horizontal parts run at
heights $+w$ and $-w$ over $I$, the ray crossing remaining at $x_c=-4$. This is admissible by
Lemma~\ref{lem:branch}(iii). By Cauchy's theorem (the integrand is holomorphic between the two
contours, in $\mathbb C\setminus[\lambda_1,\lambda_N]$ with the crossing at $-4$), the integral is
unchanged. For $s$ real in a gap, \eqref{eq:anc-frep} holds at $t=s$ along $\Gamma^{(w)}$; taking
the $k$-th difference in $s$ (only the factor $(z-s)^{-1/2}$ depends on $s$),
\begin{align}\label{eq:anc-krep}
	\Delta_h^kf_i(t)=C_N\oint_{\Gamma^{(w)}}F_N(z)(z-\lambda_i)^{1/2}\,
	\Delta_h^k\bigl[(z-\cdot)^{-1/2}\bigr](t)\,\dd z+\Delta_h^k\mathcal J_{\rm ext}(-4).
\end{align}
In rescaled coordinates about $y$ ($z=y+w\zeta$, $\tau:=(t-y)/w$, $\tilde h:=h/w$,
$p_i:=(\lambda_i-y)/w$), with $R_N^{(\pm)}(s):=F_N(y+w(\pm i+s))/F_N(y\pm iw)$,
\begin{align}\label{eq:anc-Gk}
	\Delta_h^kf_i(t)=-C_N\,w\,F_N(y+iw)\bigl[G_T^{+}(\tau,\tilde h)+e^{i\theta_N}\kappa\,G_T^{-}(\tau,\tilde h)\bigr]
	+\Delta_h^kf_{i,\mathrm{far}}(t),
\end{align}
where $\kappa=e^{2v/\varrho_0}=|F_N(y-iw)|/|F_N(y+iw)|$ is deterministic (the product factor of
$F_N$ has the same modulus at $z$ and $\bar z$, and $|e^{N\beta z}|$ changes by $e^{2Nvw}$),
$e^{i\theta_N}$ is a random phase (it absorbs the relative orientation sign of the two lines; the
overall sign comes from the upper line running from right to left), and
\begin{align}\label{eq:anc-gdiff}
	G_T^{\pm}(\tau,\tilde h):=\Delta^k_{\tilde h}\Bigl[\int_{|s|\le2T}
	R_N^{(\pm)}(s)(s\pm i-p_i)^{1/2}(s\pm i-\cdot)^{-1/2}\,\dd s\Bigr](\tau),
\end{align}
the difference acting on the factor $(s\pm i-\cdot)^{-1/2}$; the factors $(z-\lambda_i)^{1/2}$,
$(z-t)^{-1/2}$ and $\dd z$ contribute $w^{1/2}w^{-1/2}w=w$.

We bound the three pieces of the far part. Write $A:=A_w(x_\star)$; on both horizontal lines
$|F_N(x\pm iw)|\le(1+\kappa)A_w(x)$, and $A_w(x)\le A\bigl(1+\frac{|x-x_\star|}w\bigr)^{\gamma'}$ by
Lemma~\ref{lem:penalised-argmax}(i).

\textbf{Horizontal lines.}  By the B-spline identity,
$\Delta_h^kg(t)=\int_0^{kh}g^{(k)}(t+s)B_k(s)\,\dd s$ with $B_k\ge0$ of mass $h^k$, applied to the
kernel $g=(z-\cdot)^{-1/2}$. For $t'\in[t,t+kh]$ one has $|t'-y|\le\frac{Tw}2$, and on the far
window $|x-y|>2Tw$ one has $|z-t'|\ge|x-t'|\ge\frac{|x-y|}2$, so
$|\partial_{t'}^k(z-t')^{-1/2}|\le C_k|x-y|^{-1/2-k}$; since $|\lambda_i-y|\le\frac{Tw}2$, also
$|z-\lambda_i|^{1/2}\le2|x-y|^{1/2}$; and $1+\frac{|x-x_\star|}w\le2+\frac{|x-y|}w$. With
$h^k\le w^k$ and the substitution $u=(x-y)/w$,
\begin{align}
	\bigl|\text{horizontal far part}\bigr|
	\le C_k(1+\kappa)|C_N|\,w\,A\int_{|u|>2T}(2+|u|)^{\gamma'}|u|^{-k}\,\dd u
	\;\le\;C_{k,\gamma',\beta}|C_N|\,w\,A\,T^{\gamma'+1-k},
\end{align}
using $\gamma'<k-1$.

\textbf{Vertical sides.}  They lie at $x\in\{-4,2+\delta_K\}$, have length $2w$, and are at distance
$\ge c_\beta$ from the spectrum and from $[t,t+kh]$. There $|F_N(x+i\eta)|\le C_\beta A_w(x)\le
C_\beta A(C/w)^{\gamma'}$ for $|\eta|\le w$, $|z-\lambda_i|^{1/2}\le C$, and the $k$-th difference
of the kernel is $\le C_kh^k\le C_kw^k$. Each side is therefore
$\le C_{k,\gamma',\beta}|C_N|\,w\,A\,w^{k-\gamma'}$, which is $\le|C_N|\,w\,A\,T^{\gamma'+1-k}$ for
$N\ge N_0(\beta,\varepsilon,T)$ since $k>\gamma'$ and $w\to0$.

\textbf{Ray term.}  $|\Delta_h^k\mathcal J_{\rm ext}(-4)|\le C_k|C_N|$, since every
$s\in[t,t+kh]\subset(\lambda_{i-1},\lambda_{i+1})\subset[-2-h_N,2+h_N]$ satisfies $|-4-s|\ge1$ on
$\Omega_N$. This is exponentially smaller than $|C_N|\,w\,A$, since
$\log A\ge N\varphi_M-N^{3\varepsilon}-\gamma'\log2$ by Lemma~\ref{lem:penalised-argmax}(ii) and
$\varphi_M\ge\frac14>0$.

Adding the three pieces gives \eqref{eq:anc-far}, with no dependence on the gap length, on $t$, or
on $N$.
\end{proof}

\bigskip
\noindent\textbf{The shell count.}
Let $L$ be the unique integer with $e^Lw\le r_0<e^{L+1}w$. Set
$\mathcal S_0:=\{x\in\mathbb R:\ |x-x_0|<ew\}$, for $1\le l<L$ let the \emph{shell} $l$ be
$\mathcal S_l:=\{x\in\mathbb R:\ e^lw\le|x-x_0|<e^{l+1}w\}$, and truncate the last one at $r_0$: 
$\mathcal S_L:=\{x:\ e^Lw\le|x-x_0|\le r_0\}$, so
the shells cover every point $x$ with $|x-x_0|\le r_0$. The comparison height of shell $l$ is
$r_l:=e^{l+1}w$ for $l<L$ and $r_L:=r_0$; in both cases $w\le r_l\le r_0$, the range of
Proposition~\ref{prop:Ew}. Write $x_m:=x_0+mw$ and $c_m:=[x_m,x_m+w)$ for $|m|\le m_N:=N^{3/4+2\varepsilon}$. At most
$Ce^l$ cells meet $\mathcal S_l$, and their left endpoints satisfy $|x_m-x_0|\le2r_l$. Write
$l(x):=\log(1+|x-x_0|/w)$.

Proposition~\ref{prop:Ew} is applied with $\kappa_0:=\frac14(2-x_0)$ and $c:=1/\varrho_0$, so that $|x_m|\le2-\kappa_0$ for
every $|m|\le m_N$ once $N$ is large; let $\theta_0,C_0$ be the constants of \eqref{eq:Ew}. Fix
$\delta>1$ and $a,a',d>0$ with
\begin{align}\label{eq:anc-shellconst}
	\theta_0a>1+C_0+\delta,\qquad\theta_0a'>C_0+\delta,\qquad d>1+\delta,
	\qquad
	\gamma':=a+a'+2d+1,\qquad k:=\lceil\gamma'\rceil+2,
\end{align}
so that $1<\gamma'<k-1$. For a shell $l$ put $r:=r_l$, let $x_m$ range over the left endpoints of
the cells meeting $\mathcal S_l$, and define the four events
\begin{itemize}
\item $\mathcal A_l$: $\bigl[X^{(w)}-X^{(r)}\bigr](x_m)\ge a\,l$ for some such $x_m$;
\item $\mathcal A'_l$: $\bigl[X^{(w)}-X^{(r)}\bigr](x_0)\le-a'\,l$;
\item $\mathcal B_l$: $X^{(r)}(x_m)-X^{(r)}(x_0)\ge d\,l$ for some such $x_m$;
\item $\mathcal C_l$: $\sup_{y\in c_m}|X^{(w)}(y)-X^{(w)}(x_m)|\ge d\,l$ for some such $x_m$.
\end{itemize}
They control an upward height increment in the shell, a downward one at $x_0$, the spatial
variation at height $r$ and the variation within a cell.

\begin{lemma}[Shell events]\label{lem:shell-events}
Fix $\beta\in F$ satisfying \eqref{eq:anc-wlog}. There is $C<\infty$ such that for $N\ge N_0(\beta,\varepsilon)$
and every $2\le l\le L$,
\begin{align}
	\P(\mathcal A_l)+\P(\mathcal A'_l)+\P(\mathcal B_l)+\P(\mathcal C_l)\;\le\;Ce^{-\delta l}.
\end{align}
\end{lemma}

The bounds for $\mathcal A_l,\mathcal A'_l$ follow from \eqref{eq:Ew} by Chernoff's inequality and a
union bound over the cells of the shell. Those for $\mathcal B_l,\mathcal C_l$ follow from
$|\partial_xX^{(\eta)}|\le|Y|/(2\eta)$, which writes the spatial increments as averages of $|Y|$
against a measure of mass at most one, from \eqref{eq:jensen-finite-random} and from the linear
exponential moments of \eqref{eq:anc-bmp}. The proof is in Appendix~\ref{app:F-estimates}.

\begin{lemma}[Deterministic upper bound for the field]\label{lem:upper-field}
Fix $\beta\in F$ satisfying \eqref{eq:anc-wlog} and put
$\tilde\psi(x):=ux-\tfrac12\!\int\!\log|x-t|\,\rho_{\mathrm{sc}}(t)\,\dd t$. On $\Omega_N$, for
$N\ge N_0(\beta,\varepsilon)$ and every $x\in I$,
\begin{align}\label{eq:anc-upperfield}
	\log A_w(x)\;\le\;N\tilde\psi(x)+CN^{1/2+2\varepsilon}.
\end{align}
Moreover $\tilde\psi=\psi=\varphi_M-\frac18(x-x_0)^2$ on $[-2,2]$, and
$\sup_{I\setminus[-2,2]}\tilde\psi\le\max\{\psi(-2),\psi(2)\}<\varphi_M$.
\end{lemma}

The bound \eqref{eq:anc-upperfield} compares the heights $w$ and $\eta_N$, at which
Lemma~\ref{lem:contour-appendix}(iv) applies; the shape of $\tilde\psi$ follows from
$\tilde\psi'=u-\frac12m$. The proof is in Appendix~\ref{app:F-estimates}.

\begin{lemma}[Localisation inequality and shell estimate]\label{lem:shell-count}
Fix $\beta\in F$ satisfying \eqref{eq:anc-wlog}, and let $\delta,a,a',d,\gamma',k$ be as in
\eqref{eq:anc-shellconst}. For $N\ge N_0(\beta,\varepsilon)$:
\begin{enumerate}
\item[\textup{(i)}] \textbf{(coarse localisation.)} on $\Omega_N$,
$|x_\star-x_0|\le r_0=N^{-1/4+2\varepsilon}$;
\item[\textup{(ii)}] \textbf{(displacement inequality.)} on $\Omega_N$,
\begin{align}\label{eq:anc-force}
	X^{(w)}(x_\star)\;\ge\;X^{(w)}(x_0)+\gamma'\,l(x_\star)+\tfrac N8|x_\star-x_0|^2-o(1);
\end{align}
\item[\textup{(iii)}] \textbf{(microscopic shell tails.)} for $2\le l\le L$,
\begin{align}\label{eq:anc-shell}
	\P\bigl(\{x_\star\in\mathcal S_l\}\cap\Omega_N\bigr)\;\le\;C e^{-\delta l}.
\end{align}
\end{enumerate}
\end{lemma}

\begin{proof}
\textbf{(i).}  By Lemmata~\ref{lem:penalised-argmax}(ii) and \ref{lem:reference-point},
$\log A_w(x_\star)\ge N\varphi_M-N^{3\varepsilon}-\gamma'\log2$, and by
Lemma~\ref{lem:upper-field}, $\log A_w(x_\star)\le N\tilde\psi(x_\star)+CN^{1/2+2\varepsilon}$. Hence
$\varphi_M-\tilde\psi(x_\star)\le CN^{-1/2+2\varepsilon}$. Since
$\sup_{I\setminus[-2,2]}\tilde\psi<\varphi_M$, this forces $x_\star\in[-2,2]$ for $N$ large, and
then $\frac18(x_\star-x_0)^2=\varphi_M-\psi(x_\star)\le CN^{-1/2+2\varepsilon}$, so
$|x_\star-x_0|\le CN^{-1/4+\varepsilon}\le r_0$.

\textbf{(ii).}  The penalised functional at $x_\star$ dominates its value at $x_0$, where the penalty vanishes:
by the definition \eqref{eq:anc-argmax} of the penalised maximiser (evaluated at $x=x_0$),
$\log A_w(x_\star)\ge\log A_w(x_0)+\gamma'l(x_\star)$. Since
$\log A_w=\mathcal E+X^{(w)}$, and since $x_\star$ lies in the bulk by (i),
$\mathcal E(x_0)-\mathcal E(x_\star)=N[\psi(x_0)-\psi(x_\star)]+c(x_\star)-c(x_0)
=\frac N8|x_\star-x_0|^2+o(1)$
($\psi$ is a quadratic with $\psi'(x_0)=0$, and the deterministic Poisson correction
$c(x):=\frac N4\int\log(1+\frac{w^2}{(x-t)^2})\rho_{\mathrm{sc}}\dd t$ is $O(1)$-Lipschitz near
$x_0$, its derivative being $\frac N2\operatorname{Re}(m_{\mathrm{sc}}(x+iw)-\frac x2)=O(1)$, so
$|c(x_\star)-c(x_0)|\le C|x_\star-x_0|\le Cr_0=o(1)$ by (i)), we get
$X^{(w)}(x_\star)\ge X^{(w)}(x_0)+\gamma'l(x_\star)+\frac N8|x_\star-x_0|^2-o(1)$.

\textbf{(iii).}  Suppose that $\Omega_N$ holds and $x_\star\in\mathcal S_l$ with $2\le l\le L$, and let
$c_m$ be the cell containing $x_\star$; it meets $\mathcal S_l$. Put $r:=r_l$. Writing
\begin{align*}
	X^{(w)}(x_\star)-X^{(w)}(x_0)
	&=\bigl[X^{(w)}(x_\star)-X^{(w)}(x_m)\bigr]
	+\bigl[X^{(w)}-X^{(r)}\bigr](x_m)-\bigl[X^{(w)}-X^{(r)}\bigr](x_0)\\
	&\quad+\bigl[X^{(r)}(x_m)-X^{(r)}(x_0)\bigr],
\end{align*}
we find that if none of $\mathcal A_l,\mathcal A'_l,\mathcal B_l,\mathcal C_l$
holds, then by (ii) and $l(x_\star)\ge\log(1+e^l)\ge l$,
\begin{align*}
	\gamma'l-o(1)\;\le\;X^{(w)}(x_\star)-X^{(w)}(x_0)\;<\;d\,l+a\,l+a'l+d\,l=(\gamma'-1)\,l,
\end{align*}
a contradiction for $N$ large. Hence
$\{x_\star\in\mathcal S_l\}\cap\Omega_N\subset\mathcal A_l\cup\mathcal A'_l\cup\mathcal B_l\cup\mathcal C_l$,
and Lemma~\ref{lem:shell-events} gives \eqref{eq:anc-shell}.
\end{proof}

\bigskip
\subsubsection{The microscopic limit of the ratio field}\label{sec:anc-ratio}

\noindent\textbf{Cells and H\"older.}

\begin{lemma}[Reduction to deterministic microscopic centres]\label{lem:cells-holder}
Fix $\beta\in F$ satisfying \eqref{eq:anc-wlog}, $T\ge2$, and let $k,\gamma',a,a',d,\delta$ be as in
\eqref{eq:anc-shellconst}. With the cells $c_m=[x_m,x_m+w)$ of the shell count, define the events $\mathrm{sel}_m:=\{x_\star\in c_m\}$, and
\begin{align}
	E_m:=\Bigl[\mathcal G_T\cap\bigl\{\kappa\Phi^-_{T,1}-\Phi^+_T\le2\epsilon_T\bigr\}\Bigr]\cup
	\mathrm{Long}_T
	\qquad\text{with }\epsilon_T:=2C_{k,\gamma',\beta}T^{\gamma'+1-k},
\end{align}
where the functionals are computed from the local configuration at the deterministic centre
$x_m$: the rescaled points $p_j^{(m)}:=(\lambda_j-x_m)/w$; the ratio field
$R_N^{(m)}(s):=F_N(x_m+w(i+s))/F_N(x_m+iw)$ with lower field
$L_N^{(m)}(s):=\overline{R_N^{(m)}(s)}\,e^{2i(v/\varrho_0)s}$ (which equals $F_N(x_m+w(s-i))/F_N(x_m-iw)$ for real $s$, since the product factor commutes with complex conjugation and $e^{N\beta ws}/\overline{e^{N\beta ws}}=e^{2iNvws}=e^{2i(v/\varrho_0)s}$); the growth event
$\mathcal G_T:=\{R:\ |R(s)|\le2^{\gamma'}N_1(R)(1+|s|)^{\gamma'}\ \text{for }|s|\le2T\}$ with
$N_1(R):=\sup_{|s|\le1}|R(s)|\ge|R(0)|=1$; the functionals
\begin{align}\label{eq:anc-phiK}
	\Phi^+_T:=\max_{i\in\mathcal I(\mu)}\ \sup_{\tau,\tilde h}\bigl|G^+_{T,i}(\tau,\tilde h)\bigr|\big/N_1(R),\qquad
	\Phi^-_{T,1}:=\min_{i\in\mathcal I(\mu)}\ \sup_{\tau,\tilde h}\bigl|G^-_{T,i}(\tau,\tilde h)\bigr|\big/N_1(R),
\end{align}
where $\mathcal I(\mu)$ is the set of indices $i$ for which $p_{i-1}$ and $p_{i+1}$ exist and the
gap $(p_{i-1},p_{i+1})$ meets $[-1,1]$, with $\max\varnothing=\min\varnothing:=0$, so that a
configuration with $\mathcal I(\mu)=\varnothing$ lies in $E_m$ (if it lies in $\mathcal G_T$), while
under the hypotheses of Lemma~\ref{lem:continuity} the set $\mathcal I(\mu)$ is nonempty;
$G^{\pm}_{T,i}$ is the difference functional \eqref{eq:anc-gdiff} at the centre $x_m$ for the atom
$p_i$, with $R_N^{(+)}:=R_N^{(m)}$ and $R_N^{(-)}:=L_N^{(m)}$; and the sup over $\tau,\tilde h$ is
over $0<\tilde h\le\tfrac1k$ and $[\tau,\tau+k\tilde h]\subset(p_{i-1},p_{i+1})\cap[-T/2,T/2]$,
the range of \eqref{eq:anc-xi} in rescaled units; and
$\mathrm{Long}_T:=\{\mu^{(m)}((-T/2,-1))=0\}\cup\{\mu^{(m)}((1,T/2))=0\}$. Then, for $N\ge N_0(\beta,\varepsilon,T)$:
\begin{enumerate}
\item[\textup{(i)}] on $\mathrm{sel}_m\cap\Omega_N$, if $i$ is the index of $x_\star$ defined after
\eqref{eq:anc-argmax} and $\Xi_i^{(k)}<\epsilon_T$ (the functional \eqref{eq:anc-xi} with centre
$y=x_m$), then $E_m$ occurs;
\item[\textup{(ii)}] with the exceptional event at truncation level $T$
$\mathcal B_T:=\Omega_N^c\cup\bigcup_{|m|\le m_N}(\mathrm{sel}_m\cap E_m)$,
one has
$\P(\mathcal B_T)\le\P(\Omega_N^c)+C_p\bigl[\max_{|m|\le m_N}\P(E_m)\bigr]^{1/q}$
for every $p\in(1,\delta)$ with $q:=p/(p-1)$, where $C_p$ is finite uniformly in $N$;
\item[\textup{(iii)}] for each $N$ let $m_N^\ast$ be the deterministic index attaining
$\max_{|m|\le m_N}\P(E_m)$ (ties resolved by the smallest index), and $x_N:=x_0+m_N^\ast w$; then
$x_N\to x_0$ and, along this moving centre,
the joint law of $\bigl(\mu^{(m_N^\ast)},R_N^{(m_N^\ast)}\bigr)$ converges to
$(\mathrm{Sine}_1,R_\infty)$ in the product of the vague and
the locally uniform topologies; the limiting law is independent of the particular sequence $x_N$.
\end{enumerate}
\end{lemma}

\begin{proof}
\textbf{(i).}  If $\mathrm{Long}_T$ holds, $E_m$ occurs. Otherwise there are rescaled atoms in
$(-T/2,-1)$ and in $(1,T/2)$. On $\mathrm{sel}_m$, $s_\star:=(x_\star-x_m)/w\in[0,1)$ lies in the gap
$(p_{i-1},p_{i+1})$, which contains no atom other than $p_i$ (here $2\le i\le N-1$ on $\Omega_N$ by Lemma~\ref{lem:shell-count}(i), so $p_{i\pm1}$ exist); since this gap meets $[0,1)$ and cannot
contain both an atom in $(-T/2,-1)$ and one in $(1,T/2)$, we get $|p_i|<T/2$, so
$i\in\mathcal I(\mu^{(m)})$. Three deterministic estimates hold:
(a) \textbf{normalising constant.} $A_w(x_\star)=|F_N(x_m+iw)|\,|R_N^{(m)}(s_\star)|\le|F_N(x_m+iw)|N_1(R)$;
(b) \textbf{growth.}  By Lemma~\ref{lem:penalised-argmax}(i),
$A_w(x)\le A_w(x_\star)\bigl(1+\tfrac{|x-x_\star|}{w}\bigr)^{\gamma'}$ for $x\in I$. Write
$x=x_m+ws$, divide by $|F_N(x_m+iw)|$ and use (a) together with
$1+\frac{|x_m+ws-x_\star|}{w}=1+|s-s_\star|\le2(1+|s|)$:
\begin{align}
	|R_N^{(m)}(s)|\;\le\;2^{\gamma'}N_1(R)(1+|s|)^{\gamma'}\qquad(|s|\le2T),
\end{align}
valid for $N\ge N_0(T)$ so that $x_m+ws\in I$ on the range $|s|\le2T$; this is the event
$\mathcal G_T$, and the same bound holds for the lower field since $|L_N^{(m)}|=|R_N^{(m)}|$;
(c) \textbf{gap.} since $i\in\mathcal I(\mu^{(m)})$,
$\sup_{\tau,\tilde h}|G_{T,i}^-|\ge N_1(R)\Phi^-_{T,1}$ and
$\sup_{\tau,\tilde h}|G_{T,i}^+|\le N_1(R)\Phi^+_T$.
By \eqref{eq:anc-Gk} at $y=x_m$, the near part is
$|C_N|\,w\,|F_N(x_m+iw)|\,\bigl|G_{T,i}^{+}+e^{i\theta_N}\kappa G_{T,i}^{-}\bigr|$, and
\begin{align}
	\sup_{\tau,\tilde h}\bigl|G_{T,i}^{+}+e^{i\theta_N}\kappa G_{T,i}^{-}\bigr|
	\;\ge\;\kappa\sup_{\tau,\tilde h}\bigl|G_{T,i}^{-}\bigr|-\sup_{\tau,\tilde h}\bigl|G_{T,i}^{+}\bigr|
	\;\ge\;N_1(R)\bigl(\kappa\Phi^-_{T,1}-\Phi^+_T\bigr).
\end{align}
Dividing by $|C_N|\,w\,A_w(x_\star)\le|C_N|\,w\,|F_N(x_m+iw)|N_1(R)$ (by (a)) gives
$\Xi_i^{(k)}\ge\kappa\Phi^-_{T,1}-\Phi^+_T$ (trivially if the right-hand side is negative, since $\Xi_i^{(k)}\ge0$). If
$\Xi_i^{(k)}<\epsilon_T$, then $\kappa\Phi^-_{T,1}-\Phi^+_T<\epsilon_T\le2\epsilon_T$, and together
with (b) this is the first part of $E_m$. The range $[\tau,\tau+k\tilde h]\subset(p_{i-1},p_{i+1})\cap[-T/2,T/2]$
is a nondegenerate interval for $i\in\mathcal I$, and only a subinterval of the gap is needed for the
analyticity argument of Theorem~\ref{thm:psi-nonvanishing}. The long-gap event $\mathrm{Long}_T$ is
closed in the vague topology ($\liminf_n\mu_n(O)\ge\mu(O)$ for open $O$), and its
$\mathrm{Sine}_1$ probability tends to $0$ as $T\to\infty$, since $\mathrm{Sine}_1$ has infinitely
many atoms on each side of the origin almost surely: its counting function is $x+O(|x|^\alpha)$
with $\alpha<1$ \cite[Prop.~5]{NajnudelVirag2021}. This proves (i).

\textbf{(ii).}  The cells are disjoint and, on $\Omega_N$, cover the location of $x_\star$, since
$|x_\star-x_0|\le r_0$ there by Lemma~\ref{lem:shell-count}(i); the shells cover $\{|x-x_0|\le r_0\}$, the last one truncated at $r_0$. The
shell $\mathcal S_l$ meets at most $Ce^l$ cells. For $l\ge3$, each cell $c_m$ meeting $\mathcal S_l$ has width $w<(e-1)e^{l-1}w$, so $c_m\cap\{|x-x_0|\le r_0\}\subset\mathcal S_{l-1}\cup\mathcal S_l\cup\mathcal S_{l+1}$ (with $\mathcal S_{L+1}:=\varnothing$), and hence
$\P(\mathrm{sel}_m\cap\Omega_N)\le\sum_{j\in\{l-1,l,l+1\}\cap[2,L]}\P(\{x_\star\in\mathcal S_j\}\cap\Omega_N)\le Ce^{-\delta l}$ by the shell bound
\eqref{eq:anc-shell} of Lemma~\ref{lem:shell-count}; the $O(1)$ cells meeting $\mathcal S_0\cup\mathcal S_1\cup\mathcal S_2$ are bounded with $\P(\mathrm{sel}_m\cap\Omega_N)\le1$ and contribute a constant. Hence by H\"older,
\begin{align*}
	\P\bigl(\mathcal B_T\cap\Omega_N\bigr)
	&\;\le\;\sum_{|m|\le m_N}\P(\mathrm{sel}_m\cap\Omega_N)^{1/p}\,\P(E_m)^{1/q}
	\\
	&\;\le\;\Bigl[\textstyle\sum_l Ce^{l(1-\delta/p)}\Bigr]\max_m\P(E_m)^{1/q}
	\;\le\;C_p\max_m\P(E_m)^{1/q},
\end{align*}
the sum over shells converging uniformly in $N$ because $p<\delta$; hence the requirement $\delta>1$ in
\eqref{eq:anc-shellconst}.

\textbf{(iii).}  $|x_N-x_0|\le m_Nw=N^{-1/4+2\varepsilon}/\varrho_0\to0$ with $1/\varrho_0$ a fixed constant of $\beta$, so $x_N$ is a moving bulk
point. Proposition~\ref{prop:local-limit} below is proved for every deterministic bulk centre
with $|x_N-x_0|\le C_\beta N^{-1/4+2\varepsilon}$ and every deterministic scale
$w_N=(1+o(1))/(N\rho_{\mathrm{sc}}(x_N))$, with the same limit $(\mathrm{Sine}_1,R_\infty)$ for
every such sequence; here the ratio field and the rescaled points are taken at the cell scale
$w=1/(N\rho_{\mathrm{sc}}(x_0))$, which is of this form.
\end{proof}

\bigskip
\noindent\textbf{Local convergence of the ratio field.}
Bulk universality (the eigenvalues near a bulk point $x_N$, centred at $x_N$ and measured in
units of the local mean spacing $1/(N\rho_{\mathrm{sc}}(x_N))$, converge to $\mathrm{Sine}_1$)
does not by itself give convergence of the ratio field: $\log R_N$ is a compensated sum over \emph{all}
eigenvalues, against a kernel with a $1/|y|$ tail. We introduce the limiting
object (Definition~\ref{def:compensated}), the deterministic part and
compensator (Lemma~\ref{lem:det-part}), and a far-field bound uniform in the centre
(Lemma~\ref{lem:far-variance}); Proposition~\ref{prop:local-limit} then combines them with
bulk universality.

Fix $x_0=4u$ and a deterministic bulk sequence of centres $x_N$ with
$|x_N-x_0|\le C_\beta N^{-1/4+2\varepsilon}$ (here $C_\beta=1/\varrho_0$), and let $w_N$ be any deterministic scale with
$w_N=(1+o(1))/(N\rho_{\mathrm{sc}}(x_N))$ (in the application below, the cell scale
$w=1/(N\rho_{\mathrm{sc}}(x_0))=(1+O(N^{-1/4+2\varepsilon}))\,/(N\rho_{\mathrm{sc}}(x_N))$ at the
moving centre). Put
\begin{align}\label{eq:anc-deltaN}
	\delta_N:=\bigl|Nw_N\rho_{\mathrm{sc}}(x_N)-1\bigr|+|x_N-x_0|+w_N\;\longrightarrow\;0 ,
\end{align}
the rescaled points $y_j:=(\lambda_j-x_N)/w_N$ with counting measure $\mu^{(N)}:=\sum_j\delta_{y_j}$,
the rescaled semicircle count $N_{\mathrm{sc}}^{\mathrm{resc}}(I):=N\int_{x_N+w_NI}\rho_{\mathrm{sc}}$, with density
$n_N(y):=Nw_N\rho_{\mathrm{sc}}(x_N+w_Ny)$, and $z_s:=x_N+w_N(i+s)$ for $s$ in
\begin{align}
	\Omega:=\{s\in\mathbb C:\ \operatorname{Im}s>-1\},
\end{align}
so that $\operatorname{Im}z_s=w_N(1+\operatorname{Im}s)>0$, and the ratio field
\begin{align}\label{eq:anc-RN}
	R_N(s):=\frac{F_N(x_N+w_N(i+s))}{F_N(x_N+iw_N)}\qquad(s\in\Omega);
\end{align}
at $x_N=x_m$, $w_N=w$ this is the cell field $R_N^{(m)}$ of Lemma~\ref{lem:cells-holder}. After rescaling, the kernel no longer depends on $N$:
$k_s(y):=\log(i+s-y)-\log(i-y)$ (principal logarithms, both arguments in the upper half-plane),
with $|k_s(y)|\le C_S/(1+|y|)$ and $|\partial_yk_s(y)|\le C_S/(1+|y|)^2$ for $s$ in a compact
$S\subset\Omega$. With $D_N(y):=\mu^{(N)}((0,y])-N_{\mathrm{sc}}^{\mathrm{resc}}((0,y])$ (signed for $y<0$),
\begin{align}\label{eq:anc-logR}
	\log R_N(s)=-\tfrac12\int k_s\,\dd(\mu^{(N)}-N_{\mathrm{sc}}^{\mathrm{resc}})+\mathcal T_N(s),
	\\
	\mathcal T_N(s):=N\beta w_Ns-\tfrac N2\!\int\!\bigl(\log(z_s-t)-\log(z_0-t)\bigr)\rho_{\mathrm{sc}}(t)\dd t
	. \notag
\end{align}
The first term is the random part of $\log R_N$; the second, $\mathcal T_N(s)$, is its
\emph{deterministic part}. Both vanish at $s=0$ ($k_0\equiv0$), so \eqref{eq:anc-logR} is the
continuous logarithm of the zero-free function $R_N$ on the simply connected $\Omega$ normalised
by $\log R_N(0)=0$.

\begin{definition}[Compensated products]\label{def:compensated}
Let $\mu$ be a locally finite counting measure on $\mathbb R$, let
\begin{align}
	\mathcal N_\mu(x):=\begin{cases}\mu((0,x]),&x\ge0,\\ -\mu((x,0]),&x<0,\end{cases}
	\qquad D_\mu(x):=\mathcal N_\mu(x)-x
\end{align}
be its signed count from $0$ and its discrepancy, and suppose that for some $\alpha\in(0,1)$
\begin{align}\label{eq:anc-Dreg}
	|D_\mu(x)|\;\le\;C_\mu(1+|x|)^\alpha\qquad(x\in\mathbb R).
\end{align}
Put
\begin{align}\label{eq:anc-Hdef}
	\log H_+(\zeta):=\frac12\int_{\mathbb R}\Bigl(\frac1{x-\zeta}-\frac1{x-i}\Bigr)D_\mu(x)\,\dd x
	\quad(\operatorname{Im}\zeta>0),
	\qquad
	H_-(\zeta):=\overline{H_+(\bar\zeta)}\quad(\operatorname{Im}\zeta<0).
\end{align}
\end{definition}

The integrand is $O(|\zeta-i|\,C_\mu|x|^{\alpha-2})$ at infinity, so the integral converges
absolutely and locally uniformly; $H_+$ is holomorphic and zero-free on the upper half-plane, with
$H_+(i)=1$, and $H_-$ is holomorphic and zero-free on the lower half-plane, with $H_-(-i)=1$.
Formally $H_+(\zeta)=\prod_p(1-\zeta/p)^{-1/2}$, compensated by Lebesgue measure and normalised at
$i$: indeed $\partial_\zeta\log H_+=\frac12\int D_\mu(x)(x-\zeta)^{-2}\dd x$ is the integrated-by-parts
form of $-\frac12\bigl[\sum_p(\zeta-p)^{-1}-\int(\zeta-x)^{-1}\dd x\bigr]$. Two deterministic estimates are used below.
\begin{enumerate}
\item[(a)] \textbf{Smooth truncations converge at a rate.} Let $\chi\in C_c^\infty$ with $\chi=1$ on
$[-1,1]$, $\operatorname{supp}\chi\subset[-2,2]$, $\chi_M:=\chi(\cdot/M)$. For every compact
$S\subset\Omega$ and $M\ge1$,
\begin{align}\label{eq:anc-Htrunc}
	\sup_{s\in S}\Bigl|-\tfrac12\Bigl[\sum_p\chi_M(p)k_s(p)-\int\chi_Mk_s\,\dd x\Bigr]-\log H_+(i+s)\Bigr|
	\;\le\;C_SC_\mu M^{\alpha-1}.
\end{align}
Indeed $\sum_p\chi_Mk_s(p)-\int\chi_Mk_s\,\dd x=\int\chi_Mk_s\,\dd D_\mu=-\int(\chi_Mk_s)'D_\mu\,\dd x$
($\chi_Mk_s$ is smooth with compact support), and $\partial_xk_s(x)=\frac1{x-i-s}-\frac1{x-i}$ is the
kernel of \eqref{eq:anc-Hdef} at $\zeta=i+s$. The difference in \eqref{eq:anc-Htrunc} is therefore
$\frac12\int(1-\chi_M)\partial_xk_s\,D_\mu-\frac12\int\chi_M'k_s\,D_\mu$; the first piece is at most
$C_SC_\mu\int_M^\infty x^{\alpha-2}\dd x$, the second at most
$\frac CM\cdot\frac{C_S}M\cdot C_\mu(1+2M)^\alpha\cdot 2M$.
\item[(b)] \textbf{The limiting configuration.} $\mathrm{Sine}_1$ (intensity one) satisfies
\eqref{eq:anc-Dreg} for every $\alpha\in(\frac13,1)$ almost surely, by \cite[Prop.~5]{NajnudelVirag2021}
(stated there for intensity $(2\pi)^{-1}$; the substitution $x\mapsto2\pi x$ changes only $C_\mu$).
It is almost surely simple \cite[Cor.~11]{ValkoVirag2009}, and, being stationary with intensity one,
almost surely has no atom at any given point.
\end{enumerate}

\begin{lemma}[Deterministic part and compensator, uniformly in the centre]\label{lem:det-part}
In the setting above, for every compact $S\subset\Omega$, every $M\ge1$ and $N\ge N_0(S,\beta,M)$, with $\delta_N$ of
\eqref{eq:anc-deltaN} and $b_+:=\frac v{\varrho_0}+\frac\pi2$,
\begin{align}
	\sup_{s\in S}\bigl|\mathcal T_N(s)-ib_+s\bigr|\;\le\;C_{S,\beta}\,\delta_N,
	\qquad
	\sup_{|y|\le2M}\bigl|n_N(y)-1\bigr|\;\le\;C_\beta\,(\delta_N+Mw_N).
\end{align}
\end{lemma}

\begin{proof}
Write $m:=m_{\mathrm{sc}}$. Fix a compact
neighbourhood $\mathcal N\subset(-2,2)$ of $x_0$ and $\eta_0>0$, and let
$K:=\{x+i\eta:\ x\in\mathcal N,\ 0<\eta\le\eta_0\}$. On $K$, $m'(z)=\frac12(1-z/\sqrt{z^2-4})$ is
bounded, since its only singularities $\pm2$ lie outside $\bar K$; so $m$ extends continuously to
$\bar K$ with boundary values $m(x+i0)=\frac x2-i\pi\rho_{\mathrm{sc}}(x)$, and is Lipschitz there.
The segment from $z_0$ to $z_s$ lies in $K$ for $N\ge N_0(S)$ (it is in the upper half-plane by
convexity), and $\partial_z\int\log(z-t)\rho_{\mathrm{sc}}(t)\dd t=m(z)$, so
\begin{align}
	\mathcal T_N(s)=Nw_Ns\Bigl[\beta-\tfrac12\int_0^1m\bigl(z_0+\theta(z_s-z_0)\bigr)\dd\theta\Bigr]
	=Nw_Ns\Bigl[\beta-\tfrac{x_0}4+\tfrac{i\pi}2\varrho_0+O_S(|x_N-x_0|+w_N)\Bigr].
\end{align}
Since $\beta-\frac{x_0}4=iv$ and $Nw_N=\varrho_0^{-1}(1+O(\delta_N))$ ($\rho_{\mathrm{sc}}$ is
Lipschitz near $x_0$), $\mathcal T_N(s)=is(\frac v{\varrho_0}+\frac\pi2)+O_S(\delta_N)$. For the
density, $n_N(y)=Nw_N\rho_{\mathrm{sc}}(x_N)\cdot\rho_{\mathrm{sc}}(x_N+w_Ny)/\rho_{\mathrm{sc}}(x_N)
=(1+O(\delta_N))(1+O(Mw_N))$ for $|y|\le2M$.
\end{proof}

\begin{lemma}[Far-field number variance, uniformly in the centre]\label{lem:far-variance}
Let $c_2<\infty$. There is $C=C(c_2)$ such that for every $N$, every centre $x_N\in\mathbb R$,
every scale $w_N>0$ with $Nw_N\le c_2$, and every $y\in\mathbb R$,
\begin{align}\label{eq:anc-DN-var}
	\E\bigl[D_N(y)^2\bigr]\;\le\;C\log(2+|y|).
\end{align}
Consequently, with $\chi_M$ as in Definition~\ref{def:compensated}(a) and
$B_{N,M}(s):=-\frac12\int(1-\chi_M)k_s\,\dd(\mu^{(N)}-N_{\mathrm{sc}}^{\mathrm{resc}})$,
\begin{align}\label{eq:anc-BNM}
	\E\sup_{s\in S}|B_{N,M}(s)|\;\le\;C_SM^{-1}\log^{1/2}(2+M)=:\varepsilon_M
\end{align}
for every compact $S\subset\Omega$, uniformly in $N$ and in the centre.
\end{lemma}

\begin{proof}
By \eqref{eq:goe-cov} the eigenvalue density is proportional to
$\prod_{j<k}|\lambda_j-\lambda_k|\,e^{-\frac N4\sum_j\lambda_j^2}$, so $(\sqrt N\lambda_j)_j$ has
density proportional to $\prod_{j<k}|\Lambda_j-\Lambda_k|e^{-\frac14\sum_j\Lambda_j^2}$: this is the
Gaussian $\beta$-ensemble of \cite{NajnudelVirag2021} with $\beta=1$ and $n=N$, whose spectrum
fills $[-2\sqrt N,2\sqrt N]$. Their Theorem~7 states that for all $-\infty\le\Lambda_1<\Lambda_2\le\infty$,
\begin{align}
	\E\bigl[(N_N(\Lambda_1,\Lambda_2)-N_{\mathrm{sc}}(\Lambda_1,\Lambda_2))^2\bigr]
	&=O\bigl(\log\bigl(2+(\sqrt N(\Lambda_2-\Lambda_1)\wedge N)\bigr)\bigr),
	\\
	N_{\mathrm{sc}}(\Lambda_1,\Lambda_2)&:=\frac N{2\pi}\int_{\Lambda_1/\sqrt N}^{\Lambda_2/\sqrt N}\sqrt{(4-x^2)_+}\,\dd x,
\end{align}
with no restriction on the location of the interval. For $y>0$ take
$(\Lambda_1,\Lambda_2)=(\sqrt Nx_N,\sqrt N(x_N+w_Ny))$; then $N_N(\Lambda_1,\Lambda_2)=\mu^{(N)}((0,y])$,
$N_{\mathrm{sc}}(\Lambda_1,\Lambda_2)=N\int_{x_N}^{x_N+w_Ny}\rho_{\mathrm{sc}}=N_{\mathrm{sc}}^{\mathrm{resc}}((0,y])$
(as $\rho_{\mathrm{sc}}(x)=\frac1{2\pi}\sqrt{(4-x^2)_+}$), and $\sqrt N(\Lambda_2-\Lambda_1)=Nw_Ny\le c_2y$.
This gives \eqref{eq:anc-DN-var}, and $y<0$ is the same. For \eqref{eq:anc-BNM}, integrate by parts
at fixed $N$: the spectrum is finite and $\rho_{\mathrm{sc}}$ compactly supported, so $D_N$ is
bounded and constant for $|y|$ large, while $k_s=O(1/|y|)$, and the boundary terms vanish. Thus
$B_{N,M}(s)=\frac12\int\partial_y[(1-\chi_M)k_s]D_N\,\dd y$, and
$\sup_{s\in S}|\partial_y[(1-\chi_M)k_s]|\le C_S(1+|y|)^{-2}\mathbf 1_{|y|>M}+C_SM^{-2}\mathbf 1_{M<|y|<2M}$.
Taking expectations and using $\E|D_N(y)|\le C\log^{1/2}(2+|y|)$ gives \eqref{eq:anc-BNM}.
\end{proof}

The following proposition gives the joint convergence of the microscopic point
process and the compensated field.

\begin{proposition}[Local limit of the ratio field]\label{prop:local-limit}
Fix $\beta\in F$ and a deterministic bulk sequence of centres $x_N\to x_0=4\operatorname{Re}\beta$ with
$|x_N-x_0|\le C_\beta N^{-1/4+2\varepsilon}$ and deterministic scales
$w_N=(1+o(1))/(N\rho_{\mathrm{sc}}(x_N))$. Let $H_\pm$ be the compensated products
(Definition~\ref{def:compensated}) of $\mathrm{Sine}_1$, and $b_\pm:=\frac v{\varrho_0}\pm\frac\pi2$.
\begin{enumerate}
\item[\textup{(i)}] \textbf{Logarithms.} For every compact $S\subset\Omega$,
\begin{align}\label{eq:anc-locallimit}
	\bigl(\mu^{(N)},\log R_N\bigr)\;\Longrightarrow\;
	\bigl(\mathrm{Sine}_1,\ \log R_\infty\bigr)
	\quad\text{in }\mathcal M(\mathbb R)\times C(S),
	\qquad
	\log R_\infty(s):=ib_+s+\log H_+(i+s),
\end{align}
with the vague topology on the space $\mathcal M(\mathbb R)$ of locally finite counting measures and
the uniform topology on $C(S)$, both logarithms being the branches vanishing at $s=0$.
\item[\textup{(ii)}] \textbf{Fields.} Consequently
$(\mu^{(N)},R_N)\Rightarrow(\mathrm{Sine}_1,R_\infty)$ in $\mathcal M(\mathbb R)\times C(\Omega)$,
with the topology of uniform convergence on compact subsets of $\Omega$, where
$R_\infty(s)=e^{ib_+s}H_+(i+s)$.
\item[\textup{(iii)}] \textbf{Lower field.} Jointly with \textup{(ii)}, the lower field
$L_N(s):=\overline{R_N(s)}e^{2i(v/\varrho_0)s}$ converges locally uniformly on $\mathbb R$ to
\begin{align}
	L_\infty(s)=e^{ib_-s}H_-(s-i),
\end{align}
because multiplication by $e^{2i(v/\varrho_0)s}$ changes the deterministic phase coefficient from
$b_+$ to $b_-=\frac{2v}{\varrho_0}-b_+$.
\end{enumerate}
\end{proposition}

\begin{proof}
\textbf{Split.} With $\chi_M$ as in Definition~\ref{def:compensated}(a), write
$\log R_N=A_{N,M}+B_{N,M}+\mathcal T_N$, where
$A_{N,M}(s):=-\frac12\int\chi_Mk_s\,\dd(\mu^{(N)}-N_{\mathrm{sc}}^{\mathrm{resc}})$ and $B_{N,M}$ is as in
Lemma~\ref{lem:far-variance}.

\textbf{Near field.}
$A_{N,M}(s)=-\frac12\sum_j\chi_M(y_j)k_s(y_j)+\frac12\int\chi_Mk_s\,n_N\,\dd y$. The first term is
$\Theta_M(\mu^{(N)})$ for the map $\Theta_M:\mathcal M(\mathbb R)\to C(S)$,
$\Theta_M(\mu)(s):=-\frac12\int\chi_Mk_s\,\dd\mu$, which is continuous: the family
$\{\chi_Mk_s\}_{s\in S}$ is a compact subset of $C_c(\mathbb R)$ with common support $[-2M,2M]$, and
vague convergence is uniform over such families. The second term converges to
$\frac12\int\chi_Mk_s\,\dd y$ uniformly on $S$, by Lemma~\ref{lem:det-part}.
By \cite[Thm.~1]{ValkoVirag2009} (bulk G$\beta$E $\to\mathrm{Sine}_\beta$, $\beta=1$ included;
intensity rescaled to $1$), $\mu^{(N)}\Rightarrow\mathrm{Sine}_1$ vaguely. That theorem allows an
arbitrary sequence of window centres $\mu_n$ with $n^{1/6}(2\sqrt n-|\mu_n|)\to+\infty$; here
$\mu_N=\sqrt Nx_N$ with $x_N$ eventually in a compact subset of $(-2,2)$, so that quantity is
$\asymp N^{2/3}$, and the scale $w_N$ is the local mean spacing up to the factor $1+o(1)$, which
does not change the limit. By the continuous mapping theorem, jointly,
\begin{align}
	\bigl(\mu^{(N)},A_{N,M}\bigr)\Longrightarrow\bigl(\mathrm{Sine}_1,A_M\bigr),
	\qquad
	A_M(s):=-\tfrac12\Bigl[\sum_{p\in\mathrm{Sine}_1}\chi_M(p)k_s(p)-\int\chi_Mk_s\,\dd y\Bigr].
\end{align}

\textbf{Limit as the truncation radius tends to infinity.} By Definition~\ref{def:compensated}(b),
$\mathrm{Sine}_1$ satisfies the discrepancy bound almost surely. For almost every $\mathrm{Sine}_1$
configuration, the discrepancy estimate and \eqref{eq:anc-Htrunc} imply deterministically that
$\sup_S|A_M-\log H_+(i+\cdot)|\le C_SC_\mu M^{\alpha-1}\to0$. Since $A_M$ is a function of the same configuration,
$(\mathrm{Sine}_1,A_M+ib_+\cdot)\to(\mathrm{Sine}_1,\log R_\infty)$ almost surely in
$\mathcal M(\mathbb R)\times C(S)$, hence in distribution.

\textbf{Uniform control of the finite-$N$ tail.} By Lemma~\ref{lem:far-variance} and the Markov
inequality, $\limsup_N\P(\sup_S|B_{N,M}|>\eta)\le\varepsilon_M/\eta\to0$ as $M\to\infty$, for every
$\eta>0$, and
$\sup_S|\mathcal T_N(s)-ib_+s|\to0$ by Lemma~\ref{lem:det-part}. Equip
$\mathcal M(\mathbb R)\times C(S)$ with a product metric $d$ in which the second coordinate
contributes $1\wedge\|\cdot\|_{C(S)}$, and put $Y_{N,M}:=(\mu^{(N)},A_{N,M}+\mathcal T_N)$,
$Y_N:=(\mu^{(N)},\log R_N)$. The first coordinates agree, so
$d(Y_N,Y_{N,M})\le1\wedge\|B_{N,M}\|_{C(S)}$ and, for every $\eta>0$,
\begin{align*}
	\lim_{M\to\infty}\limsup_{N\to\infty}\P\bigl(d(Y_N,Y_{N,M})>\eta\bigr)=0 .
\end{align*}
Together with $Y_{N,M}\Rightarrow(\mathrm{Sine}_1,A_M+ib_+\cdot)$ as $N\to\infty$ and the almost sure
convergence of the previous paragraph as $M\to\infty$, the approximation theorem
\cite[Thm.~3.2]{Billingsley1999} gives \eqref{eq:anc-locallimit}.

\textbf{Exponentiation and all compacts.} $\exp:C(S)\to C(S)$ is continuous, so (i) gives
$(\mu^{(N)},R_N)\Rightarrow(\mathrm{Sine}_1,R_\infty)$ in $\mathcal M(\mathbb R)\times C(S)$ for every
compact $S\subset\Omega$. Choose compact convex sets
$S_n:=\{|s|\le n,\ \operatorname{Im}s\ge-1+\frac1n\}$, which increase to $\Omega$, let
$\pi_n:\Omega\to S_n$ be the metric projection, and metrise $C(\Omega)$ by
$d(f,g)=\sum_n2^{-n}(1\wedge\|f-g\|_{S_n})$. Since $f\circ\pi_n=f$ on $S_n$,
$d(f,f\circ\pi_n)\le2^{-n}$. Let $\mathsf h$ be a bounded Lipschitz function on
$\mathcal M(\mathbb R)\times C(\Omega)$ and $\mathsf h_n(\mu,f):=\mathsf h(\mu,f\circ\pi_n)$. Then
$|\mathsf h_n-\mathsf h|\le\mathrm{Lip}(\mathsf h)2^{-n}$. Since $\pi_n$ maps $\Omega$ continuously
into the compact set $S_n$, the map $C(S_n)\ni g\mapsto g\circ\pi_n\in C(\Omega)$ is continuous
(indeed $\|g\circ\pi_n-g'\circ\pi_n\|_{S_m}\le\|g-g'\|_{S_n}$ for every $m$), so $\mathsf h_n$ is a
bounded continuous function of $(\mu,f|_{S_n})$. Hence $\E\mathsf h_n(\mu^{(N)},R_N)\to\E\mathsf h_n(\mathrm{Sine}_1,R_\infty)$
by the statement on $S_n$. Letting $n\to\infty$ gives
$\E\mathsf h(\mu^{(N)},R_N)\to\E\mathsf h(\mathrm{Sine}_1,R_\infty)$ for every bounded Lipschitz
$\mathsf h$. Applied to $\mathsf h=(1-\operatorname{dist}(\cdot,Q)/\epsilon)^+$ for
closed $Q$, this gives $\limsup_N\P((\mu^{(N)},R_N)\in Q)\le\P((\mathrm{Sine}_1,R_\infty)\in Q^\epsilon)$
for every $\epsilon>0$, hence the closed-set condition, which proves (ii)
\cite[Thm.~2.1]{Billingsley1999}.

\textbf{Lower field.} For real $s$, $L_N(s)=\overline{R_N(s)}e^{2i(v/\varrho_0)s}$ is the image of
$R_N|_{\mathbb R}$ under a continuous map of $C_{\mathrm{loc}}(\mathbb R)$, and $\mathbb R\subset\Omega$.
Hence (iii) follows from (ii) jointly, with
$L_\infty(s)=\overline{e^{ib_+s}H_+(i+s)}e^{2i(v/\varrho_0)s}=e^{ib_-s}H_-(s-i)$ by the definition of $H_-$.
\end{proof}

\bigskip
\noindent\textbf{Atoms and continuity.} The limit functional is determined by the atoms of the
limiting configuration and by the values of the cell functionals at them.

\begin{lemma}[Continuity of the cell functionals]\label{lem:continuity}
Fix $T\ge2$, let $\mu$ range over locally finite counting measures with the vague topology and $R$ over
$\{R\in C([-2T,2T]):\ N_1(R)>0\}$ with the uniform topology. The map
\begin{align}
	(\mu,R)\;\longmapsto\;\bigl(\Phi_T^+(\mu,R),\ \Phi^-_{T,1}(\mu,R)\bigr)
\end{align}
of \eqref{eq:anc-phiK} is continuous at every $(\mu,R)$ such that $N_1(R)>0$, $\mu$ is simple (no double
atoms), has no atom at $\pm1$ or at the truncation endpoints $\pm T/2$, and has at least two atoms
on each side of $[-1,1]$.
\end{lemma}

The proof, in Appendix~\ref{app:nonvanishing-lemmata}, transfers vague convergence to convergence of
the ordered atoms in a block that contains every gap meeting $[-1,1]$ and whose endpoints carry no
mass, and then uses the joint continuity of
the difference functional \eqref{eq:anc-gdiff} in the field and in the atoms.

\begin{remark}[Discontinuity set of the limit]\label{rem:discontinuity-null}
The constraints of Lemma~\ref{lem:continuity} hold $\mathrm{Sine}_1$-almost surely (and $N_1(R_\infty)\ge|R_\infty(0)|=1>0$).
$\mathrm{Sine}_1$ is simple on every bounded interval almost surely, by stationarity and finite subdivision of the local simplicity result (\cite[Cor.~11]{ValkoVirag2009}). It has
no atom at $\pm1$ or at the fixed points $\pm T/2$, by stationarity with intensity $1$. It has
infinitely many atoms on both sides of $[-1,1]$ almost surely, since the discrepancy bound
\eqref{eq:anc-Dreg} gives $\mathcal N_\mu(x)=x+O(|x|^\alpha)$ with $\alpha<1$. Hence the discontinuity set of Lemma~\ref{lem:continuity} is
$\mathrm{Sine}_1$-null, and the mapping theorem \cite[Thm.~2.7]{Billingsley1999} applies to the
joint limit of Proposition~\ref{prop:local-limit}.
\end{remark}

The event $E_m$ of Lemma~\ref{lem:cells-holder} is the union
$[\mathcal G_T\cap\{\kappa\Phi^-_{T,1}-\Phi^+_T\le2\epsilon_T\}]\cup\mathrm{Long}_T$. The
first part is the intersection of the closed growth event $\mathcal G_T$ with a sublevel set of a
functional that is almost surely continuous at the limit; the long-gap event $\mathrm{Long}_T$ is
closed.

\subsubsection{Nonvanishing of the limit functional}\label{sec:anc-nonvanishing}

The nonvanishing argument rests on three deterministic lemmata, proved in
Appendix~\ref{app:nonvanishing-lemmata}.

\begin{lemma}[Growth of compensated products]\label{lem:product-growth}
Let $\mu$ satisfy \eqref{eq:anc-Dreg} and have no atom at $0$, and let $H_\pm$ be its compensated
products (Definition~\ref{def:compensated}).
\begin{enumerate}
\item[\textup{(i)}] For every $\alpha'\in(\alpha,1)$ there is $C=C(\mu,\alpha')$ with
$|\log|H_+(\zeta)||\le C(1+|\zeta|)^{\alpha'}$ on $\{\operatorname{Im}\zeta\ge1\}$ and
$|\log|H_-(\zeta)||\le C(1+|\zeta|)^{\alpha'}$ on $\{\operatorname{Im}\zeta\le-1\}$.
\item[\textup{(ii)}] $\log|H_+(iY)|=o(Y)$ and $\log|H_-(-iY)|=o(Y)$ as $Y\to\infty$.
\end{enumerate}
\end{lemma}

\begin{lemma}[Polynomial bound under one-sided Fourier support]\label{lem:fourier-support}
Let $A\ge0$ and let $V$ be holomorphic on $\{\operatorname{Im}\zeta<-1\}$, continuous up to the boundary, with
\begin{align}
	\textup{(H1)}\quad &|V(s-i)|\;\le\;C(1+|s|)^{A}\qquad(s\in\mathbb R),\\
	\textup{(H2)}\quad &|V(s-i-iy)|\;\le\;C(1+|s|)^{A}e^{Cy}
	\qquad(y\ge0),
\end{align}
and let $\widehat V(\xi):=\int V(s-i)e^{-i\xi s}\dd s$ (in $\mathcal S'$) have support in
$(-\infty,0]$. Then $|V(-iY)|\le C_AY^{A}$ for $Y\ge2$, with $C_A$ depending only on $A$ and the constant $C$ in \textup{(H1)}.
\end{lemma}

Hypothesis (H2) alone would allow $|V(-iY)|\le Ce^{CY}$; it is used only to justify a contour shift,
and the polynomial bound comes from the one-sided Fourier support.

\begin{lemma}[The vanishing full upper line]\label{lem:upper-line}
Let $H_+$ be holomorphic on $\{\operatorname{Im}\zeta>0\}$, with
$|H_+(s+i)|\le C(1+|s|)^{\gamma'}$ on the line $\operatorname{Im}\zeta=1$ for some $\gamma'\ge0$, and
$|H_+(\zeta)|\le\exp(C'|\zeta|^{\alpha})$ for some $\alpha<1$ and $C'>0$ on $\{\operatorname{Im}\zeta\ge1\}$.
Let $b_+>0$, $p_i\in\mathbb R$, $T\ge2$ and $k\ge4$ with $k>\gamma'+1$. Put
\begin{align}
	U(\tau,\tilde h):=\int_{\mathbb R}e^{ib_+s}H_+(s+i)\,(s+i-p_i)^{1/2}\,
	\Delta^k_{\tilde h,\tau}\bigl[(s+i-\cdot)^{-1/2}\bigr]\,\dd s ,
\end{align}
which converges because $\bigl|\Delta^k_{\tilde h}(s+i-\cdot)^{-1/2}\bigr|\le C_k|s|^{-1/2-k}$ for
large $|s|$ and $|e^{ib_+s}|=1$ on the line. Then $U(\tau,\tilde h)=0$. Consequently its truncation
to $|s|\le T$ equals minus the tail, so, uniformly in $|p_i|,|\tau|\le T/2$ and
$0<\tilde h\le\frac1k$,
\begin{align}
	\Bigl|\int_{|s|\le T}e^{ib_+s}H_+(s+i)(s+i-p_i)^{1/2}
	\Delta^k_{\tilde h,\tau}\bigl[(s+i-\cdot)^{-1/2}\bigr]\dd s\Bigr|
	\;\le\;C\,C_{k,\gamma'}\,T^{\gamma'+1-k},
\end{align}
with $C_{k,\gamma'}$ depending only on $k$ and $\gamma'$.
\end{lemma}

\begin{theorem}[Nonvanishing of the lower-line functional]\label{thm:psi-nonvanishing}
Let $\beta\in F$ satisfy \eqref{eq:anc-wlog}, $k\ge4$, $\gamma'\in(1,k-1)$, and let $b_->0$ be the
Phase-$F$ margin \eqref{eq:anc-margin}. Let $\mu$ satisfy \eqref{eq:anc-Dreg} and have no atom at
$0$, and let $H_-$ be its compensated product in the lower half-plane
(Definition~\ref{def:compensated}); for $\mu=\mathrm{Sine}_1$ the lower field has limit
$L_\infty(s)=e^{ib_-s}H_-(s-i)$ for real $s$ (Proposition~\ref{prop:local-limit}(iii)). Suppose that
$\mu$ lies on the \emph{growth event}
\begin{align}\label{eq:anc-growth}
	|H_-(\zeta)|\;\le\;C(1+|\operatorname{Re}\zeta|)^{\gamma'}\quad\text{on }\operatorname{Im}\zeta=-1 .
\end{align}
Let $p_i\in\mathbb R$, put $V(\zeta):=e^{ib_-\zeta}H_-(\zeta)(\zeta-p_i)^{1/2}$ and, for real
$t,\tau$ and $\tilde h>0$,
\begin{align}
	\Psi(t):=\int_{\operatorname{Im}\zeta=-1}V(\zeta)\,(\zeta-t)^{-1/2-k}\,\dd\zeta,
	\qquad
	D_{\tilde h}(\tau):=\int_{\operatorname{Im}\zeta=-1}V(\zeta)\,
	\Delta^k_{\tilde h,\tau}\bigl[(\zeta-\cdot)^{-1/2}\bigr]\,\dd\zeta ,
\end{align}
the lower-line part of the limit of \eqref{eq:anc-Gk} and its $k$-th finite difference. Both
integrals converge absolutely, and for every nondegenerate interval $J\subset\mathbb R$:
\begin{enumerate}
\item[\textup{(i)}] $\Psi$ does not vanish identically on $J$;
\item[\textup{(ii)}] for every $h_0>0$ there are $\tilde h\in(0,h_0]$ and $\tau$ with
$[\tau,\tau+k\tilde h]\subset J$ and $D_{\tilde h}(\tau)\ne0$.
\end{enumerate}
\end{theorem}

The proof evaluates $V$ at $\zeta=-iY$ as $Y\to\infty$: if $\Psi$ vanished on $J$, the Fourier
transform of $V$ on the line would be supported on a half-axis and $V(-iY)$ would grow at most
polynomially, whereas $|e^{ib_-\zeta}|=e^{b_-Y}$ there and $H_-$ is subexponential.

\begin{proof}
\textbf{Convergence and growth of $V$.} On the line $\zeta=s-i$, $|e^{ib_-\zeta}|=e^{b_-}$ and
$|(\zeta-p_i)^{1/2}|\le C(1+|s|)^{1/2}$, so \eqref{eq:anc-growth} gives
$|V(s-i)|\le C(1+|s|)^{\gamma'+1/2}$. For $t,\tau,\tilde h$ in compacts,
$|(s-i-t)^{-1/2-k}|\le C(1+|s|)^{-1/2-k}$ and
$|\Delta^k_{\tilde h,\tau}[(s-i-\cdot)^{-1/2}]|\le C_k\tilde h^k(1+|s|)^{-1/2-k}$, so both integrands
are $O(|s|^{\gamma'-k})$, which is integrable since $k>\gamma'+1$. Off the line, apply
the Phragm\'en--Lindel\"of principle on the half-plane $\{\operatorname{Im}\zeta<-1\}$ to
$h(\zeta):=H_-(\zeta)(\zeta-2i)^{-\gamma'}$, with the branch of $\log(\zeta-2i)$ that is holomorphic
there ($\operatorname{Im}(\zeta-2i)<-3$). On the boundary line $|\zeta-2i|=|s-3i|\ge c(1+|s|)$, so
$h$ is bounded there by \eqref{eq:anc-growth}; inside, $|\zeta-2i|\ge3$ and
Lemma~\ref{lem:product-growth}(i) give $|h(\zeta)|\le\exp(C|\zeta|^{\alpha'})$ with $\alpha'<1$. Hence
\begin{align}\label{eq:anc-Hminus-poly}
	|H_-(\zeta)|\;\le\;C'(1+|\zeta|)^{\gamma'}\qquad(\operatorname{Im}\zeta\le-1).
\end{align}

\textbf{(i) implies (ii).} Let $B_k\ge0$ be the cardinal B-spline of mass $\tilde h^k$ on
$[0,k\tilde h]$. By \eqref{eq:fd-lower},
$\Delta^k_{\tilde h,\tau}[(\zeta-\cdot)^{-1/2}]=\int_0^{k\tilde h}\partial_\tau^k[(\zeta-\tau-s)^{-1/2}]
B_k(s)\,\dd s$, and $\partial_\tau^k(\zeta-\tau)^{-1/2}=c_k(\zeta-\tau)^{-1/2-k}$ with $c_k>0$. By
Fubini, justified by the absolute convergence just shown,
\begin{align}
	D_{\tilde h}(\tau)\;=\;c_k\int_0^{k\tilde h}\Psi(\tau+s)\,B_k(s)\,\dd s .
\end{align}
If $D_{\tilde h}(\tau)=0$ whenever $\tilde h\le h_0$ and $[\tau,\tau+k\tilde h]\subset J$, divide by
$\tilde h^k$ and let $\tilde h\to0$: by continuity of $\Psi$, $\Psi$ vanishes on the interior of
$J$, contradicting (i).

\textbf{Proof of (i): one-sided Fourier support.} Suppose $\Psi\equiv0$ on $J$. The integral
defining $\Psi(t)$ converges locally uniformly for $\operatorname{Im}t>-1$, with integrand
holomorphic in $t$, so $\Psi$ is holomorphic there and vanishes identically; in particular
$\Psi\equiv0$ on $\mathbb R$. Put $\alpha_k:=k+\frac12$, $V_{-1}(s):=V(s-i)$ and
$K(u):=(-i-u)^{-\alpha_k}$, so that $\Psi(t)=\int V_{-1}(s)K(t-s)\,\dd s$ for real $t$; here
$|V_{-1}(s)|\le C(1+|s|)^{\gamma'+1/2}$, $|K(u)|\le C(1+|u|)^{-\alpha_k}$ and
$\alpha_k-\gamma'-\frac12>1$. With the convention $\widehat f(\xi):=\int f(s)e^{-i\xi s}\dd s$ of
Lemma~\ref{lem:fourier-support}, the factorisation $-i-u=(-i)(1-iu)$ and the Gamma integral
$\int_0^\infty p^{\alpha_k-1}e^{-p}e^{ipu}\,\dd p=\Gamma(\alpha_k)(1-iu)^{-\alpha_k}$ (for real $u$) give
\begin{align}
	K(u)=c\int_0^\infty p^{\alpha_k-1}e^{-p}e^{ipu}\,\dd p,
	\qquad
	\widehat K(\xi)=2\pi c\,\mathbf 1_{\xi>0}\,\xi^{\alpha_k-1}e^{-\xi},
	\qquad
	c:=\frac{(-i)^{-\alpha_k}}{\Gamma(\alpha_k)}\ne0 ;
\end{align}
the transform lives on the positive half-axis because the pole of $K$ lies at $u=-i$, below the
real line. Fix $\varphi\in C_c^\infty((0,\infty))$. Then
$\tilde\varphi:=\varphi/\widehat K\in C_c^\infty((0,\infty))$, since $\widehat K$ is smooth and
nonvanishing on $(0,\infty)$, and $\psi(t):=\int\tilde\varphi(\xi)e^{-i\xi t}\dd\xi$ is a Schwartz
function. Since $\int|K|<\infty$ and $\int|K(t-s)|(1+|s|)^{\gamma'+1/2}\dd s\le C(1+|t|)^{\gamma'+1/2}$,
Fubini applies twice and gives
\begin{align}
	0=\int_{\mathbb R}\Psi(t)\psi(t)\,\dd t
	=\int_{\mathbb R}V_{-1}(s)\!\int_{\mathbb R}K(u)\psi(s+u)\,\dd u\,\dd s
	=\int_{\mathbb R}V_{-1}(s)\!\int\widehat K(\xi)\tilde\varphi(\xi)e^{-i\xi s}\,\dd\xi\,\dd s
	=\langle\widehat{V_{-1}},\varphi\rangle .
\end{align}
Hence $\widehat{V_{-1}}=0$ on $(0,\infty)$, that is, $\operatorname{supp}\widehat{V_{-1}}\subset(-\infty,0]$.

\textbf{Contradiction.} $V$ is holomorphic on $\{\operatorname{Im}\zeta<-1\}$ and continuous up to the
boundary. At $\zeta=s-i-iy$, $y\ge0$, one has $|e^{ib_-\zeta}|=e^{b_-(1+y)}$,
$|H_-(\zeta)|\le C'(2+|s|+y)^{\gamma'}$ by \eqref{eq:anc-Hminus-poly} and
$|(\zeta-p_i)^{1/2}|\le C(2+|s|+y)^{1/2}$, so (H1)--(H2) of
Lemma~\ref{lem:fourier-support} hold with $A=\gamma'+\frac12$. That lemma gives $|V(-iY)|\le CY^{A}$
for $Y\ge2$. Since $V(-iY)=e^{b_-Y}H_-(-iY)(-iY-p_i)^{1/2}$ and $|-iY-p_i|\ge Y$,
\begin{align}
	\log|H_-(-iY)|\;\le\;-b_-Y+\gamma'\log Y+C ,
\end{align}
which contradicts Lemma~\ref{lem:product-growth}(ii) because $b_->0$. This proves (i).
\end{proof}

\begin{corollary}[Positivity of the local functional]\label{cor:local-nonvanishing}
Call a locally finite simple configuration $\mu$ \emph{admissible} if it satisfies the discrepancy
bound \eqref{eq:anc-Dreg} and has no atom at $0$, at $\pm1$ or at $\pm T/2$ for any $T\in\mathbb N$. For an
admissible $\mu$, an atom $p_i$ of $\mu$ whose gap $(p_{i-1},p_{i+1})$ meets $[-1,1]$, and
$H_-$, $D_{\tilde h}$ as in Theorem~\ref{thm:psi-nonvanishing}, put
\begin{align}\label{eq:anc-Xi-infty}
	\Xi_{\infty,i}^{(k)}(\mu):=\sup\Bigl\{|D_{\tilde h}(\tau)|:\ 0<\tilde h\le\tfrac1k,\
	[\tau,\tau+k\tilde h]\subset(p_{i-1},p_{i+1})\Bigr\}.
\end{align}
On the growth event \eqref{eq:anc-growth}, $\Xi_{\infty,i}^{(k)}(\mu)>0$ for every admissible $\mu$
and every such $i$. The $\mathrm{Sine}_1$ configuration is admissible almost surely; hence, almost
surely on the growth event, $\Xi_{\infty,i}^{(k)}(\mathrm{Sine}_1)>0$ for every gap meeting $[-1,1]$.
\end{corollary}
\begin{proof}
Fix an admissible $\mu$ on the growth event and a gap $(p_{i-1},p_{i+1})$ meeting $[-1,1]$; it is
nondegenerate since $\mu$ is simple. If $\Xi_{\infty,i}^{(k)}(\mu)=0$, then $D_{\tilde h}(\tau)=0$
whenever $0<\tilde h\le\frac1k$ and $[\tau,\tau+k\tilde h]$ lies in the gap, which
Theorem~\ref{thm:psi-nonvanishing}(ii), with $J$ the gap and $h_0=\frac1k$, excludes. By
Definition~\ref{def:compensated}(b), $\mathrm{Sine}_1$ satisfies \eqref{eq:anc-Dreg} and is simple
almost surely, and almost surely has no atom at the countably many points $0$, $\pm1$, $\pm T/2$.
\end{proof}

Write $\Phi^{+,\infty}_T:=\Phi^+_T(\mathrm{Sine}_1,R_\infty)$ and
$\Phi^{-,\infty}_{T,1}:=\Phi^-_{T,1}(\mathrm{Sine}_1,R_\infty)$ for the functionals \eqref{eq:anc-phiK}
evaluated at the limit $(\mathrm{Sine}_1,R_\infty)$, and $\Phi^{-,\infty}_{\infty,1}$ for the
untruncated lower-line version with $|s|\le2T$ replaced by $\mathbb R$ and $[-T/2,T/2]$ omitted;
by \eqref{eq:anc-gdiff} and Proposition~\ref{prop:local-limit}, $\Phi^{-,\infty}_{\infty,1}$ is, up to the
positive constant factor $e^{-b_-}$, the minimum of $\Xi_{\infty,i}^{(k)}(\mathrm{Sine}_1)/N_1(R_\infty)$ over
the finitely many gaps meeting $[-1,1]$.
\subsubsection{Proof of the fixed-temperature lower bound}\label{sec:anchor-proof}

\begin{proof}[Proof of Theorem~\ref{thm:anchor-fixed}]
Fix $\beta\in F$ with \eqref{eq:anc-wlog}; let $k,\gamma',a,a',d,\delta$ be as in
\eqref{eq:anc-shellconst}, $T\ge2$, $\epsilon_T$, $E_m$ and $\mathcal B_T$ as in
Lemma~\ref{lem:cells-holder}, and fix $p\in(1,\delta)$ with $q:=p/(p-1)$. The order of limits is:
$T$ fixed, then $N\to\infty$, then $T\to\infty$; the thresholds $N_0(T)$ below may depend on $T$.

\textbf{Step 1: limiting bound for the exceptional event.} Let
$\mathcal X:=\mathcal M(\mathbb R)\times C(\Omega)$ with the product of the vague and the locally
uniform topologies, as in Proposition~\ref{prop:local-limit}; put $X_N:=(\mu^{(m_N^\ast)},R^{(m_N^\ast)}_N)$ and
$X:=(\mathrm{Sine}_1,R_\infty)$, so that $X_N\Rightarrow X$ by Lemma~\ref{lem:cells-holder}(iii).
The set $\mathcal G_T$ is closed, being an intersection of sublevel sets of functionals continuous
in the locally uniform topology ($N_1$ is continuous with $N_1\ge1$). The set $\mathrm{Long}_T$ is
closed, being the union of two events $\{\mu(O)=0\}$ with $O$ open, each vaguely closed since
$\liminf_n\mu_n(O)\ge\mu(O)$. The functional $\mathsf F_T:=\kappa\Phi^-_{T,1}-\Phi^+_T$ is
continuous off a set that is null under the law of $X$, by Lemma~\ref{lem:continuity} and
Remark~\ref{rem:discontinuity-null}. Since $m_N^\ast$ attains $\max_m\P(E_m)$,
\begin{align*}
	\max_{|m|\le m_N}\P(E_m)\;\le\;\P\bigl(X_N\in\mathcal G_T,\ \mathsf F_T(X_N)\le2\epsilon_T\bigr)
	+\P\bigl(X_N\in\mathrm{Long}_T\bigr).
\end{align*}
Let $D_T$ be that null set and $A:=\mathcal G_T\cap\{\mathsf F_T\le2\epsilon_T\}$. Since
$\mathcal G_T$ is closed, and a limit point of $A$ outside $D_T$ is a continuity point of $\mathsf F_T$
at which therefore $\mathsf F_T\le2\epsilon_T$, we have $\bar A\subset A\cup D_T$, so
$\P(X\in\bar A)=\P(X\in A)$. The closed-set portmanteau theorem \cite[Thm.~2.1]{Billingsley1999},
applied to $\bar A$ and to $\mathrm{Long}_T$, gives
\begin{align}\label{eq:anc-epsT}
	\limsup_{N\to\infty}\max_{|m|\le m_N}\P(E_m)
	\;\le\;p(T):=\P\bigl(X\in\mathcal G_T,\ \mathsf F_T(X)\le2\epsilon_T\bigr)
	+\P\bigl(X\in\mathrm{Long}_T\bigr).
\end{align}

We show $p(T)\to0$. The last term tends to $0$ because $\mathrm{Sine}_1$ has infinitely many
atoms on each side of the origin, by the discrepancy bound \eqref{eq:anc-Dreg}
($\mathcal N_\mu(x)=x+O(|x|^\alpha)$, $\alpha<1$). For the first term, let
$\mathcal G:=\bigcap_{T\in\mathbb N}\mathcal G_T=\{R:\ |R(s)|\le2^{\gamma'}N_1(R)(1+|s|)^{\gamma'}\
\text{for all }s\in\mathbb R\}$. Since $\mathcal G_T$ decreases in $T$, continuity from above gives
\begin{align}\label{eq:anc-GT-to-G}
	\P\bigl(X\in\mathcal G_T\setminus\mathcal G\bigr)\;\xrightarrow[T\to\infty]{}\;0 .
\end{align}
Let $a_+(\mu)$ and $a_-(\mu)$ be the second atoms of $\mu$ in $(1,\infty)$ and in $(-\infty,-1)$,
counted outward, and $M(\mu):=\max(|a_+|,|a_-|)$ ($M:=\infty$ if one of them is missing). Every gap
$(p_{i-1},p_{i+1})$ with $i\in\mathcal I(\mu)$ contains only the atom $p_i$ and meets $[-1,1]$, so it lies
in $[-M,M]$. Since $\mathrm{Sine}_1$ has infinitely many atoms on each side,
$\P(M(\mathrm{Sine}_1)>T/4)\to0$ as $T\to\infty$.
On $\mathcal G\cap\{M(\mu)\le T/4\}$, for admissible $\mu$, the sup in \eqref{eq:anc-phiK} runs over the
whole gap (the cut at $\pm T/2$ is void), $|p_i|,|\tau|\le T/4$, and the following three estimates hold
with deterministic constants $C$ independent of the configuration. First,
$\Phi^{+,\infty}_T\le CT^{\gamma'+1-k}$ by Lemma~\ref{lem:upper-line} (at truncation $2T$): its line
hypothesis is membership in $\mathcal G$ with constant $2^{\gamma'}N_1(R_\infty)$, because
$|R_\infty(s)|=|H_+(i+s)|$ for real $s$, its interior hypothesis is Lemma~\ref{lem:product-growth}(i),
and the factor $N_1(R_\infty)$ cancels the denominator in \eqref{eq:anc-phiK}. Second,
$|\Phi^{-,\infty}_{T,1}-\Phi^{-,\infty}_{\infty,1}|\le CT^{\gamma'+1-k}$: the two functionals take the
sup over the same set and differ only in the range $|s|>2T$ of the integral; there the lower
product obeys $|H_-(s-i)|=|H_+(s+i)|\le2^{\gamma'}N_1(R_\infty)(1+|s|)^{\gamma'}$ by membership in
$\mathcal G$ (the factor $N_1(R_\infty)$ again cancelling the denominator in \eqref{eq:anc-phiK}),
the factor $(s-i-p_i)^{1/2}$ is $O(|s|^{1/2})$, and
$|\Delta^k_{\tilde h}(s-i-\cdot)^{-1/2}|\le C_k|s|^{-1/2-k}$ since $|\tau|\le T/4$, so the integrand is
$O(|s|^{\gamma'-k})$ and its tail beyond $2T$ is $O(T^{\gamma'+1-k})$, with $k>\gamma'+1$. Third,
$\Phi^{-,\infty}_{\infty,1}>0$ almost surely on $\mathcal G$, by Corollary~\ref{cor:local-nonvanishing}
and the identification following it. By the
first two facts, $\mathsf F_T(X)\le2\epsilon_T$ on $\mathcal G\cap\{M\le T/4\}$ implies
$\kappa\Phi^{-,\infty}_{\infty,1}\le\delta_T:=2\epsilon_T+(1+\kappa)CT^{\gamma'+1-k}$, with
$\delta_T\to0$. Hence, for every $\eta>0$ and all large $T$,
\begin{align}
	\P\bigl(X\in\mathcal G_T,\ \mathsf F_T(X)\le2\epsilon_T\bigr)
	\;\le\;\P\bigl(X\in\mathcal G,\ \kappa\Phi^{-,\infty}_{\infty,1}\le\eta\bigr)
	+\P\bigl(X\in\mathcal G_T\setminus\mathcal G\bigr)+\P\bigl(M(\mathrm{Sine}_1)>T/4\bigr).
\end{align}
Let $T\to\infty$, using \eqref{eq:anc-GT-to-G}, and then $\eta\downarrow0$: by continuity from
above and the third fact, the right side tends to
$\P\bigl(X\in\mathcal G,\ \Phi^{-,\infty}_{\infty,1}\le0\bigr)=0$. Thus $p(T)\to0$, and by
Lemma~\ref{lem:cells-holder}(ii), since $\P(\Omega_N^c)\to0$,
\begin{align}\label{eq:anc-failT}
	\limsup_{N\to\infty}\P(\mathcal B_T)\;\le\;C_p\,p(T)^{1/q}
	\;\xrightarrow[T\to\infty]{}\;0 .
\end{align}

\textbf{Step 2: $\mathcal S_N^c\subset\mathcal B_T$.} On $\mathcal B_T^c$, the cell $c_m$
containing $x_\star$ satisfies $E_m^c$, so the index $i$ of $x_\star$ (defined after
\eqref{eq:anc-argmax}, a measurable function of the configuration, with $2\le i\le N-1$ on $\Omega_N$) has $\Xi_i^{(k)}\ge\epsilon_T$
by Lemma~\ref{lem:cells-holder}(i), and $|\lambda_i-x_m|<\frac{Tw}2$ since $\mathrm{Long}_T$
fails (proof of Lemma~\ref{lem:cells-holder}(i)). Choose $0<h\le w/k$ and $[t,t+kh]$ in the range of
\eqref{eq:anc-xi} with $|\Delta_h^kf_{i,\mathrm{near}}(t)|\ge\frac34\epsilon_T|C_N|\,w\,A_w(x_\star)$.
Lemma~\ref{lem:far-truncation} (with this fixed $T$, for $N\ge N_0(\beta,\varepsilon,T)$, and
$y=x_m$) bounds the far part by $C_{k,\gamma',\beta}T^{\gamma'+1-k}|C_N|\,w\,A_w(x_\star)
=\frac12\epsilon_T|C_N|\,w\,A_w(x_\star)$, so
$|\Delta_h^kf_i(t)|\ge\frac14\epsilon_T|C_N|wA_w(x_\star)$. Since
$\Delta_h^kf_i(t)=\sum_{j=0}^k(-1)^{k-j}\binom{k}{j}f_i(t+jh)$ and $|f_i|\le S_i$ on the gap,
$S_i\ge2^{-k}|\Delta_h^kf_i(t)|\ge2^{-k-2}\epsilon_T|C_N|wA_w(x_\star)$. By
Lemmata~\ref{lem:penalised-argmax}(ii) and \ref{lem:reference-point},
$A_w(x_\star)\ge2^{-\gamma'}A_w(x_0')$ and $wA_w(x_0')\ge e^{N\varphi_M-N^{3\varepsilon}}N^{-1}\varrho_0^{-1}$.
Hence
\begin{align}
	S_i\;\ge\;c_T\,|C_N|\,e^{N\varphi_M-N^{3\varepsilon}}N^{-1}
	\;\ge\;|C_N|\,e^{N\varphi_M-N^{3\varepsilon}}N^{-2}\qquad(N\ge N_0(T)),
\end{align}
with $c_T:=2^{-k-2}\epsilon_T2^{-\gamma'}\varrho_0^{-1}>0$. Thus $\mathcal S_N^c\subset\mathcal B_T$
for $N\ge N_0(T)$. The event $\mathcal S_N$ of \eqref{eq:anc-SN} does not depend on $T$, so
\eqref{eq:anc-failT} gives $\limsup_N\P(\mathcal S_N^c)\le C_p\,p(T)^{1/q}$ for each fixed $T$;
letting $T\to\infty$ gives $\P(\mathcal S_N)\to1$.

\textbf{Step 3: conclusion.} By Lemma~\ref{lem:one-eig-transfer},
$\Phi_N(\beta)\ge\Phi_F(\beta)-N^{-1/2+2\varepsilon}-o(1)$ with probability tending to one. Since
$\varepsilon<\frac1{10}$, $N^{-1/2+2\varepsilon}=o(1)$, and
\eqref{eq:anc-thm} follows under \eqref{eq:anc-wlog}; the general case follows by the symmetries
recorded before \eqref{eq:anc-wlog}.
\end{proof}

\begin{corollary}[Lower bound on discs in phase $F$]\label{cor:F-anchor}
Hypothesis \hyp{L} holds for every closed disc contained in $F$. Consequently
Theorem~\ref{thm:freeenergy} holds.
\end{corollary}
\begin{proof}
For a closed disc $\bar D\subset F$ with centre $\beta_c$,
$\sup_{\bar D}(\Phi_N-\Phi)\ge\Phi_N(\beta_c)-\Phi_F(\beta_c)$, and
Theorem~\ref{thm:anchor-fixed} at $\beta_c$ gives \hyp{L} on $\bar D$.
Corollary~\ref{cor:reduction-F} then gives $\Phi_N\to\Phi$ in $L^1_{\mathrm{loc}}(\C)$ in
probability.
\end{proof}

\begin{corollary}[Pointwise convergence in phase $F$]\label{cor:F-pointwise}
For every $\beta\in F$, $\Phi_N(\beta)\to\Phi_F(\beta)$ in probability.
\end{corollary}
\begin{proof}
Proposition~\ref{prop:free-energy-F} with $K=\{\beta\}$ bounds
$\P(\Phi_N(\beta)-\Phi_F(\beta)>\delta)$ by $N^{-D}$, and Theorem~\ref{thm:anchor-fixed} sends
$\P(\Phi_N(\beta)-\Phi_F(\beta)<-\delta)$ to $0$, for every $\delta>0$.
\end{proof}

\section{Zero density from the Laplacian of the log-partition function}
\label{sec:zeros-rigorous}

By Theorem~\ref{thm:freeenergy}, $\Phi_N\to\Phi$ in probability in $L^1_{\mathrm{loc}}(\C)$. The
Fisher-zero measure is then obtained by applying the Poincar\'e--Lelong identity and
identifying the distributional Laplacian of $\Phi$. Each $\Phi_N$ is subharmonic on $\C$, $Z_N$
being analytic and not identically zero, and if $\mu_N$ denotes the zero counting measure of
$Z_N$ with multiplicities then the
Poincar\'e--Lelong formula reads
\begin{align}\label{eq:poincare-lelong}
    \frac1N\mu_N\;=\;\frac1{2\pi N}\Delta\log|Z_N|\;=\;\frac1{2\pi}\Delta\Phi_N
\end{align}
in the sense of distributions.

\begin{proof}[Proof of Theorem~\ref{thm:zeros-intro}]

\textbf{Step 1: distributional convergence of the Laplacians.}  By Theorem~\ref{thm:freeenergy},
$\Phi_N\to\Phi$ in probability in $L^1_{\mathrm{loc}}(\C)$, so for $\psi\in C_c^\infty(\C)$ with
$K=\supp(\Delta\psi)$, $|\int(\Phi_N-\Phi)\Delta\psi|\le\sup|\Delta\psi|\,
\|\Phi_N-\Phi\|_{L^1(K)}\to0$ in probability, i.e.\
$\Delta\Phi_N\to\Delta\Phi$ in $\mathcal D'(\C)$, in probability; with
\eqref{eq:poincare-lelong}, $\frac1N\mu_N\to\frac1{2\pi}\Delta\Phi$ in $\mathcal D'(\C)$, in probability.

\textbf{Step 2: identification of the limit.}
By Proposition~\ref{prop:Phi-C1}, $\Phi\in C^1(\C)$ and $\Delta\Phi=4\cdot\mathbf 1_F$ distributionally: it is the $C^1$ matching of the gradients
across $\partial F$, proved there, that keeps the distributional Laplacian free of any line
measure carried by the phase boundaries. Dividing by $2\pi$ gives the limit
$\frac2\pi\mathbf 1_F\dd^2\beta$.

Finally, we pass from $C_c^\infty$ to $C_c$ test functions. Fix $\varphi\in C_c$ and
$\chi\in C_c^\infty$ with $0\le\chi$ and $\chi\ge1$ on a neighbourhood of $\operatorname{supp}\varphi$; for $\eta>0$ choose
$\psi\in C_c^\infty$ supported where $\chi\ge1$ with $\sup|\varphi-\psi|\le\eta$. Then
$\bigl|N^{-1}\int(\varphi-\psi)\dd\mu_N\bigr|\le\eta N^{-1}\int\chi\dd\mu_N$ and
$\bigl|\frac2\pi\int_F(\varphi-\psi)\dd^2\beta\bigr|\le\eta\frac2\pi\int_F\chi\dd^2\beta$.
Write $X_N(f):=N^{-1}\int f\,\dd\mu_N$ and $L(f):=\frac2\pi\int_Ff\,\dd^2\beta$. By the
$C_c^\infty$ case, $X_N(\chi)\to L(\chi)$ and $X_N(\psi)\to L(\psi)$ in probability. Given
$\delta>0$, choose $\eta>0$ with $\eta\,(2L(\chi)+1)<\delta$ (note that $\psi$ depends on $\eta$,
$\chi$ does not). Then
\begin{align*}
	|X_N(\varphi)-L(\varphi)|\le|X_N(\psi)-L(\psi)|+\eta X_N(\chi)+\eta L(\chi),
\end{align*}
and since $\eta X_N(\chi)+\eta L(\chi)\le\delta$ on $\{X_N(\chi)\le L(\chi)+1\}$,
$\P(|X_N(\varphi)-L(\varphi)|>2\delta)\le\P(|X_N(\psi)-L(\psi)|>\delta)
+\P(X_N(\chi)>L(\chi)+1)\to0$. As $\delta>0$ is
arbitrary, $X_N(\varphi)\to L(\varphi)$ in probability.
\end{proof}

For sets, vague convergence gives the following.

\begin{corollary}[Local zero-count asymptotics]\label{cor:local-zero-counts}
Write $|A|$ for the planar Lebesgue measure of a Borel set $A\subset\C$, and let $D\subset\C$ be
bounded with $|\partial D|=0$. Then
\begin{align}\label{eq:local-zero-count}
	\frac{\mu_N(D)}N\;\xrightarrow[N\to\infty]{\P}\;\frac2\pi\,|D\cap F| .
\end{align}
In particular $\frac1N\mu_N(D)\to\frac2\pi|D|$ for every such $D$ with $\bar D\Subset F$, and
$\frac1N\mu_N(D)\to0$ for every such $D$ with $\bar D\Subset E\cup G$. On compact subsets of $E$ and
of $G$ Propositions~\ref{prop:free-energy-E}
and~\ref{prop:free-energy-G} give the stronger conclusion $\mu_N=0$ there with probability tending to one.
\end{corollary}

\begin{proof}
By Theorem~\ref{thm:zeros-intro}, $\frac1N\mu_N\Rightarrow\rho:=\frac2\pi\mathbf 1_F\dd^2\beta$ in
probability (vaguely). Since $\rho$ is absolutely continuous, $\rho(\partial D)=0$ whenever
$|\partial D|=0$, and $\rho(D)=\frac2\pi|D\cap F|<\infty$ for $D$ bounded, so $D$ is a
$\rho$-continuity set. Squeeze: by inner and outer regularity of the Radon measure $\rho$, choose
$\varphi\in C_c(\operatorname{int}D)$ with $0\le\varphi\le\mathbf 1_{\operatorname{int}D}$ and
$\int\varphi\,\dd\rho$ close to $\rho(\operatorname{int}D)$, and $\chi\in C_c(\C)$ with
$\mathbf 1_{\bar D}\le\chi\le1$ and $\int\chi\,\dd\rho$ close to $\rho(\bar D)$; since
$\rho(\partial D)=0$, both $\rho(\operatorname{int}D)$ and $\rho(\bar D)$ equal $\rho(D)$. Then $\int\varphi\,\dd N^{-1}\mu_N\le N^{-1}\mu_N(D)\le\int\chi\,\dd N^{-1}\mu_N$, both
outer terms converging in probability to $\int\varphi\,\dd\rho$ and $\int\chi\,\dd\rho$, respectively, by
Theorem~\ref{thm:zeros-intro}, and $\int\chi\,\dd\rho-\int\varphi\,\dd\rho$ is as small as wanted;
a squeeze in probability gives \eqref{eq:local-zero-count}. The cases
$\bar D\Subset F$ and $\bar D\Subset E\cup G$ follow at once.
\end{proof}

\section*{Acknowledgements}
We thank Patrik Ferrari for his encouragement in the early stage of this project.
This work was partly funded by the Deutsche Forschungsgemeinschaft (DFG, German
Research Foundation), Project-ID 443891315, within SPP 2265. We gratefully
acknowledge the high-performance computing resources provided by the
Julius-Maximilians-Universit\"at W\"urzburg (JMU), funded by the DFG as a major
research instrumentation grant (\emph{Forschungsgro\ss ger\"at nach Art.~91b GG})
under INST 93/1145-1 FUGG.

\paragraph{Use of AI tools.} The main ideas of this
paper were developed before generative AI tools became widely available. During
the manuscript preparation, the authors used large language
models to assist with language editing, computational checks, literature
searches, and internal critical review. The authors independently verified the
mathematical arguments, computations, references, and conclusions and take full
responsibility for the accuracy and content of the manuscript.

\printbibliography[heading=bibintoc]

\appendix

\section{Branch structure and contour representations}
\label{app:branch}

Throughout this appendix, $N$, $\beta\neq0$ and $\lambda_1<\dots<\lambda_N$ are fixed. The
notation $F_N$, $\mathcal N_N$, $\widetilde C_N$ and $G_{N,\beta}$ is that of
\S\ref{sec:prelim}, and the starting point is the Baik--Lee representation \eqref{eq:BLrep}.

\begin{proof}[Proof of Lemma~\textup{\ref{lem:branch}}]
\textbf{(i)} Each principal logarithm $\log(z-\lambda_i)$ is analytic off $(-\infty,\lambda_i]$, with boundary
values $\log|x-\lambda_i|\pm i\pi$ for $x<\lambda_i$ and no jump for $x>\lambda_i$. Summing over the
$q(x)$ indices with $\lambda_i>x$ gives \eqref{eq:branch-bv}; the jump vanishes exactly when $q(x)$
is even, and then the boundary values agree, so $F_N$ continues analytically across the gap.

\textbf{(ii)} First let $\beta>0$ be real. Fix $\epsilon,\delta>0$ small and $R>\max(\gamma,2\max_i|\lambda_i|)$, put
$R':=\sqrt{R^2-\gamma^2}$, and apply Cauchy's theorem in $D_N$ to the region bounded by the segment
$[\gamma-iR',\gamma+iR']$ of \eqref{eq:BLrep}, the two arcs of $\{|z|=R\}$ joining its endpoints to
$-R\pm i\delta$, the two horizontal segments $[-R\pm i\delta,\lambda_N-\epsilon\pm i\delta]$ (which
lie strictly in $D_N$, avoiding the interior branch points $\lambda_1,\dots,\lambda_{N-1}$), and the
circle $\{|z-\lambda_N|=\epsilon\}$ (with the arc between $\lambda_N-\epsilon\pm i\delta$ omitted).
On the outer arcs $\operatorname{Re}z\le\gamma$, so $|F_N|\le e^{N\beta\gamma}(R/2)^{-N/2}$ for large
$R$ and the arcs contribute $O(R^{1-N/2})\to0$; letting $\delta\downarrow0$ by dominated
convergence (since $|F_N(x\pm i\delta)|\le e^{N\beta x}\prod_{i=1}^N|x-\lambda_i|^{-1/2}$ is
integrable on $[-R,\lambda_N]$) and then $\epsilon\downarrow0$ (the small circle contributing
$O(\epsilon^{1/2})$), the bottom endpoint
of the vertical line swings to the lower side of the cut and the top endpoint to the upper side, which gives the
first identity in \eqref{eq:hankel}; the second is \eqref{eq:branch-bv}. For general
$\operatorname{Re}\beta\ge0$, $|\beta|\le B$, split
$(-\infty,\lambda_N]=(-\infty,-R]\cup[-R,\lambda_N]$ with $R:=2\max_i|\lambda_i|$. On the compact
part $[-R,\lambda_N]$, $|e^{N\beta x}|\le e^{NBR}$ and the inverse-square-root singularities at the
$\lambda_i$ are locally integrable, so the integrand of \eqref{eq:hankel} is integrable there. On
the tail $(-\infty,-R)$, $|e^{N\beta x}|=e^{N(\operatorname{Re}\beta)x}\le1$ (as $x<0$ and
$\operatorname{Re}\beta\ge0$) while $|x-\lambda_i|\ge|x|-R/2\ge|x|/2$, so
$\prod_i|x-\lambda_i|^{-1/2}\le(|x|/2)^{-N/2}$ and $\int_{-\infty}^{-R}|x|^{-N/2}\dd x<\infty$
precisely for $N\ge3$, the restriction stated in (ii) and (iii). Hence the integral in
\eqref{eq:hankel} is analytic in $\{\operatorname{Re}\beta>0\}$ and continuous up to
$\{\operatorname{Re}\beta=0,\ \beta\neq0\}$, as is $\widetilde C_N$ (the principal power
$(N\beta)^{N/2-1}$ has its branch cut along $(-\infty,0]$); $Z_N$ is entire. The identity extends from
$(0,\infty)$ to the open half-plane by uniqueness of analytic continuation, and to its boundary by
continuity.

\textbf{(iii)} $D_N$ is simply connected and the boundary values of $F_N$ are continuous at $x_c\pm i0$. By
Cauchy's theorem in $D_N$, the part of the Hankel contour of (ii) that runs from $x_c-i0$ around
$\lambda_N$ back to $x_c+i0$ may be replaced by $\Gamma\setminus\{x_c\}$. What remains of the Hankel
contour are the two sides of the cut along $(-\infty,x_c)$, which contribute
$C_N\int_{-\infty}^{x_c}[F_N(x-i0)-F_N(x+i0)]\dd x=\mathcal J_{\rm ext}(x_c)$ by \eqref{eq:branch-bv}
with $q=N$. For the bound, $|\widetilde C_N|=2|C_N|$ and, for $x<x_c$,
$|e^{N\beta x}|\prod_i|x-\lambda_i|^{-1/2}=e^{Nux}\prod_i(\lambda_i-x)^{-1/2}$. First,
$\lambda_i-x\ge\lambda_i-x_c$, which gives the bound $e^{\frac N2\operatorname{Re}G_{N,\beta}(x_c)}
\int_{-\infty}^{x_c}e^{Nu(x-x_c)}\dd x$. Second, $e^{Nux}\le e^{Nux_c}$ and
$t\mapsto(t-x_c)/(t-x)$ is increasing on $t>x_c$, so
$\prod_i\bigl(\frac{\lambda_i-x_c}{\lambda_i-x}\bigr)^{1/2}\le\bigl(\frac{\lambda_N-x_c}{\lambda_N-x}\bigr)^{N/2}$,
whose integral over $(-\infty,x_c)$ is $\frac{2(\lambda_N-x_c)}{N-2}$.

\textbf{(iv)} $Z_N$ depends on $(\beta,M)$ only through $\beta M$, since $H_N(\sigma)=\langle \sigma,M\sigma\rangle$, and $-M\overset{d}{=}M$ by centred Gaussianity.
\end{proof}

\section{Technical lemmata}
\label{app:technical}

Lemmata~\ref{lem:edge}\textup{(ii)}, \ref{lem:bulk-rigidity} and \ref{lem:gap-lower} and
Theorem~\ref{thm:local-law} are taken from the literature, specialised to the normalisation
\eqref{eq:goe-cov} and to the parameter choices under which the quoted estimates take the stated
form. Lemma~\ref{lem:subharmonic-id} is proved from \cite[Thm.~4.1.9]{Hormander1983}. The remaining lemmata are computations with the semicircle law and with the joint eigenvalue
density, included because their constants enter later estimates. The transfer lemma of
\S\ref{subsec:remez-proof} is derived using Jensen's formula, a Blaschke factorisation, Harnack's
inequality and the Remez inequality \cite[Ch.~5]{BorweinErdelyi1995}.

\subsection{Subharmonic limits}\label{subsec:subharmonic-proof}

\begin{proof}[Proof of Lemma~\textup{\ref{lem:subharmonic-id}}]
By the compactness theorem for families of subharmonic functions that are locally uniformly
bounded above \cite[Thm.~4.1.9(a)]{Hormander1983}, applied on
the connected domain $\C$ with (a), every subsequence of $(u_j)$ has a further subsequence that
either tends to $-\infty$ locally uniformly, which (b) excludes, or converges in
$L^1_{\mathrm{loc}}$ to a subharmonic function $V$. It therefore suffices to show $V=\Phi$ almost
everywhere for every such limit $V$; we relabel the subsequence as $(u_j)$.

\textbf{Upper bound.} Let $B$ be a closed disc contained in one of the phases and $\epsilon>0$. By
(c), $u_j\le\Phi+\epsilon$ on $B$ for all large $j$, so
$\int_BV=\lim_j\int_Bu_j\le\int_B\Phi+\epsilon|B|$. By Lebesgue differentiation and the continuity
of $\Phi$, $V\le\Phi$ almost everywhere on $E\cup F\cup G$, hence almost everywhere on $\C$: the
phase boundaries $|\beta|=\frac12$ and $|\operatorname{Re}\beta|=\frac12$ are null.

\textbf{Lower bound.} Fix $\beta_0$ in one of the phases and $r>0$ with $\bar D_r(\beta_0)$
contained in that phase. Choose $\beta'\in\mathbb Q+i\mathbb Q$ with $|\beta'-\beta_0|<r/4$ and a
rational $r'\in(r/2,3r/4)$; then $\bar D_{r'}(\beta')\subset\bar D_r(\beta_0)$, so
$\bar D_{r'}(\beta')\in\mathcal R$. The upper semicontinuous function $u_j-\Phi$ attains its
supremum on $\bar D_{r'}(\beta')$, so (d) gives, for every $m$ and all large $j$, a point $\beta_j$
of $\bar D_{r'}(\beta')$ with $u_j(\beta_j)\ge\Phi(\beta_j)-\frac1m$, whence
\begin{align}\label{eq:anchor-inclusion}
	\sup_{\bar D_r(\beta_0)}u_j\;\ge\;u_j(\beta_j)\;\ge\;\inf_{\bar D_r(\beta_0)}\Phi-\tfrac1m .
\end{align}
Let $\epsilon>0$. Since $V$ is upper semicontinuous and $\bar D_r(\beta_0)$ is compact, the
constant $\sup_{\bar D_r(\beta_0)}V+\epsilon$ is finite and majorises $V$ on an open neighbourhood
of $\bar D_r(\beta_0)$. Hartogs' lemma \cite[Thm.~4.1.9(b)]{Hormander1983} therefore gives
$\limsup_j\sup_{\bar D_r(\beta_0)}u_j\le\sup_{\bar D_r(\beta_0)}V+\epsilon$, and $\epsilon$ is
arbitrary. With \eqref{eq:anchor-inclusion}, $\sup_{\bar D_r(\beta_0)}V\ge\inf_{\bar D_r(\beta_0)}\Phi$
for every small $r>0$. As $r\downarrow0$, the right side tends to $\Phi(\beta_0)$ by continuity of
$\Phi$, and the left side decreases to $V(\beta_0)$: it is at least $V(\beta_0)$, and its limit is
at most $V(\beta_0)$ by upper semicontinuity. Hence
$V\ge\Phi$ on $E\cup F\cup G$, and with the upper bound $V=\Phi$ almost everywhere.
\end{proof}

\subsection{Stieltjes identities}

\noindent\textbf{Stieltjes transforms and the Kolmogorov distance.}  Let
$\widehat\mu_N:=\frac1N\sum_{i=1}^N\delta_{\lambda_i}$ have distribution function $\widehat F_N$,
let $\kappa_N:=\sup_x|\widehat F_N(x)-F_{\mathrm{sc}}(x)|$, and let
$m_N(\zeta)=\int(\zeta-y)^{-1}\widehat\mu_N(\dd y)$. If $I\subset\R$ is a compact
interval with $\widehat F_N=F_{\mathrm{sc}}$ off $I$, integration by parts gives, for
$\operatorname{Re}\zeta\notin I$,
\begin{align}\label{eq:mdiff-tail}
        m_N(\zeta)-m_{\mathrm{sc}}(\zeta)
        =-\int_I\frac{\widehat F_N(x)-F_{\mathrm{sc}}(x)}{(\zeta-x)^2}\,\dd x,
        \qquad
        |m_N(\zeta)-m_{\mathrm{sc}}(\zeta)|
        \le\frac{|I|\,\kappa_N}{\dist(\operatorname{Re}\zeta,I)^2}.
\end{align}
\subsection{Edge rigidity}

\begin{proof}[Proof of Lemma~\textup{\ref{lem:edge}}]
	(i) The operator norm is $1$-Lipschitz for the Hilbert--Schmidt norm, hence, in the normalisation
	\eqref{eq:goe-cov}, a $CN^{-1/2}$-Lipschitz function of the independent Gaussian entries. Gaussian
	concentration gives $\P\bigl(\|M\|\ge\E\|M\|+t\bigr)\le e^{-cNt^2}$, and $\E\|M\|\to2$,
	so for $N$ large $\P(\|M\|\ge2+h)\le\P(\|M\|\ge\E\|M\|+h/2)\le e^{-cNh^2/4}$.
	(ii) It suffices to treat $\delta<\frac1{10}$, larger $\delta$ following a fortiori. Since
	$\sum_{j=1}^N\E[m_{ij}^2]=1+N^{-1}$, the rescaled matrix $M':=\sqrt{N/(N+1)}\,M$ has stochastic
	variance matrix ($\sum_j\E[(M'_{ij})^2]=1$) and satisfies the hypotheses of
	\cite[Thm.~2.2]{ErdosYauYin2012} (rigidity of eigenvalues for generalised Wigner matrices).
	Applying their estimate (2.25) at $j=N$ to $M'$ with parameter $\delta/2$ (i.e.\
	$L=(\delta/2)\log N/\log\log N$, admissible by their (2.18) for $\delta/2<\frac1{10}$, so
	$(\log N)^L=N^{\delta/2}$) gives $|\lambda_N(M')-\gamma_N|\le N^{-2/3+\delta/2}$ outside an event
	of probability $C\exp(-c(\log N)^{\varphi L})=C\exp(-cN^{\varphi\delta/2})=o(N^{-D})$ (where
	$\varphi>0$ is a fixed constant from \cite{ErdosYauYin2012}). On $\{\|M\|\le3\}$ (part (i)),
	$|\lambda_N(M)-\lambda_N(M')|=O(N^{-1})$, while $|\gamma_N-2|\le CN^{-2/3}$; combining gives
	$|\lambda_N-2|\le N^{-2/3+\delta}$ for $N$ large. Only $o(N^{-D})$ is used below.
\end{proof}

\subsection{Rigidity}
\begin{lemma}[Rigidity]\label{lem:bulk-rigidity}
	Let $\gamma_k$ be the classical locations, $\int_{-2}^{\gamma_k}\rho_{\mathrm{sc}}=k/N$, and
	$\hat k:=\min\{k,N+1-k\}$. For every $\varepsilon,D>0$ there is $N_0$ such that for $N\ge N_0$,
	with probability at least $1-N^{-D}$,
	\begin{align}
		|\lambda_k-\gamma_k|\le N^{-2/3+\varepsilon}\,\hat k^{-1/3}\quad(1\le k\le N)
	\end{align}
	and
	\begin{align}
		\kappa_N:=\sup_{x\in\R}\Bigl|\tfrac1N\#\{i:\lambda_i\le x\}
		-\int_{-\infty}^x\rho_{\mathrm{sc}}\Bigr|\le N^{-1+\varepsilon}.
	\end{align}
	In particular $\bigl|\tfrac1N\#\{\lambda_{i}\in I\}-\int_{I}\rho_{\mathrm{sc}}\bigr|\le2N^{-1+\varepsilon}$
	for every interval $I$.
\end{lemma}
\begin{proof}
	The first bound follows from \cite[Thm.~2.2, (2.25)]{ErdosYauYin2012} applied to the rescaled
	matrix $M'=\sqrt{N/(N+1)}\,M$ with parameter $\varepsilon/2$ (admissible by their (2.18) for
	$\varepsilon<\frac1{10}$; larger $\varepsilon$ follow a fortiori), as in the proof of
	Lemma~\ref{lem:edge}(ii): on $\{\|M\|\le3\}$, $|\lambda_k(M)-\lambda_k(M')|=O(N^{-1})$ (and any
	$O(1/N)$ quantile convention shift is $O(N^{-2/3}\hat k^{-1/3})$), both absorbed into
	$N^{-2/3+\varepsilon}\hat k^{-1/3}$ for large $N$, with exceptional probability
	$C\exp(-cN^{\varphi\varepsilon/2})+e^{-cN}=o(N^{-D})$. The bound on $\kappa_N$ is their (2.26)
	under the same substitution; it also follows directly from
the first bound, as follows. Apply the first bound with $\varepsilon/2$ and write
	$F_{\mathrm{sc}}(x)=\int_{-\infty}^x\rho_{\mathrm{sc}}$. If $\lambda_k\le x<\lambda_{k+1}$ then
	$\frac1N\#\{i:\lambda_i\le x\}=\frac kN=F_{\mathrm{sc}}(\gamma_k)$, and $F_{\mathrm{sc}}(x)-\frac kN$
	lies between $F_{\mathrm{sc}}(\lambda_k)-F_{\mathrm{sc}}(\gamma_k)$ and
	$F_{\mathrm{sc}}(\lambda_{k+1})-F_{\mathrm{sc}}(\gamma_{k+1})+\frac1N$ (with the obvious changes for
	$x<\lambda_1$ and $x\ge\lambda_N$). Since $\rho_{\mathrm{sc}}(y)\le\frac1\pi\dist(y,\{\pm2\})^{1/2}$
	and $\dist(\gamma_k,\{\pm2\})\le C(\hat k/N)^{2/3}$,
	$|F_{\mathrm{sc}}(\lambda_k)-F_{\mathrm{sc}}(\gamma_k)|\le CN^{-2/3+\varepsilon/2}\hat k^{-1/3}
	\bigl((\hat k/N)^{1/3}+N^{-1/3+\varepsilon/4}\bigr)\le CN^{-1+3\varepsilon/4}$, which gives
	$\kappa_N\le N^{-1+\varepsilon}$ for large $N$.
\end{proof}

\subsection{Gap lower bounds, log-potential, and one-sided sums}
\label{subsec:gap-inputs}
We isolate the estimates used in Section~\ref{sec:free-energy} that involve the disorder alone. Each is a statement about
the GOE matrix $M$ of \eqref{eq:goe-cov} alone, hence uniform in $\beta$ whenever invoked. Write $\lambda_1\le\cdots\le\lambda_N$ for the eigenvalues of
$M$, $\ell_j:=\lambda_{j+1}-\lambda_j$, $\Delta_N:=\ell_{N-1}$, $\Delta_N':=\ell_{N-2}$,
$\hat s_j:=\frac1N\sum_{i<j}(\lambda_j-\lambda_i)^{-1}$, and $\hat\jmath:=\min\{j,N+1-j\}$.
Fix $\varepsilon\in(0,\tfrac1{10})$ and put
$\hat\rho_j:=\max\bigl\{\rho_{\mathrm{sc}}(\lambda_j),N^{-1/3}\bigr\}$ and
$\eta_j:=N^{-1+\varepsilon}/\hat\rho_j$, so that $\pi N^{-1+\varepsilon}\le\eta_j\le
N^{-2/3+\varepsilon}$ for $N\ge32$ (since $\rho_{\mathrm{sc}}\le\frac1\pi$ and $\hat\rho_j\ge
N^{-1/3}$); the floor $N^{-1/3}$ is needed because $\rho_{\mathrm{sc}}(\lambda_j)$ vanishes at and
outside the edge. Define
$\mathrm{Near}_j:=\{i<j:\lambda_j-\lambda_i<\eta_j\}$,
$\mathrm{Far}_j:=\{i<j:\lambda_j-\lambda_i\ge\eta_j\}$, and
$\hat s_j^{\mathrm{far}}:=\frac1N\sum_{i\in\mathrm{Far}_j}(\lambda_j-\lambda_i)^{-1}$.

\begin{lemma}[Gap lower bounds at the soft edge]\label{lem:gap-lower}
For the GOE matrix $M$ of \eqref{eq:goe-cov}, the following hold.
\begin{enumerate}
	\item[\textup{(a)}] For every fixed $\varepsilon>0$,
	$\P\bigl(\Delta_N<N^{-2/3-\varepsilon}\bigr)\to0$.
	\item[\textup{(b)}] For every fixed $\varepsilon>0$,
	$\P\bigl(\Delta_N'<N^{-2/3-\varepsilon}\bigr)\to0$.
\end{enumerate}
\end{lemma}

\begin{proof}
By \eqref{eq:goe-cov} the joint eigenvalue density of $M$ is proportional to
$\prod_{i<j}|\lambda_i-\lambda_j|\,e^{-\frac N4\sum_i\lambda_i^{2}}$: indeed
$\P(M)\propto e^{-\frac N4\operatorname{Tr}M^{2}}$ and $\operatorname{Tr}M^{2}=\sum_i\lambda_i^{2}$.
After the scaling $\mu=\sqrt N\,\lambda$ this is exactly the density (1.1) of
\cite{RamirezRiderVirag2011} at $\beta=1$ with $n=N$, which that reference identifies as the joint
density of the Gaussian orthogonal ensemble. Their Theorem 1.1, equation (1.7), applied with
$k=3$, states that for the eigenvalues $\lambda_1\ge\cdots\ge\lambda_n$ of the Hermite
$\beta$-ensemble the vector $\bigl(n^{1/6}(2\sqrt n-\lambda_{\beta,\ell})\bigr)_{\ell=1,\dots,k}$
converges in distribution to $(\Lambda_0,\dots,\Lambda_{k-1})$, where the $\Lambda_k$ are the
lowest elements of the stochastic Airy operator spectrum; their Theorem 1.1 and Proposition 3.5
give that the $H_\beta$ eigenvalues are a.s.\ distinct, so $\Lambda_1\ne\Lambda_0$ and
$\Lambda_2\ne\Lambda_1$ almost surely. Since $\sqrt N\,\lambda_{N+1-\ell}$ has the law of their
$\lambda_{\beta,\ell}$, their (1.7) gives
\begin{align}
	\bigl(N^{2/3}(2-\lambda_N),\;N^{2/3}(2-\lambda_{N-1}),\;N^{2/3}(2-\lambda_{N-2})\bigr)
	\;\Rightarrow\;(\Lambda_0,\Lambda_1,\Lambda_2).
\end{align}
By the continuous mapping theorem $N^{2/3}\Delta_N\Rightarrow\Lambda_1-\Lambda_0$ and
$N^{2/3}\Delta_N'\Rightarrow\Lambda_2-\Lambda_1$, and neither limit has an atom at $0$. Fix
$\eta>0$; for $N$ large $N^{-\varepsilon}\le\eta$, so by the portmanteau theorem for the closed set $(-\infty,\eta]$,
$\limsup_N\P\bigl(N^{2/3}\Delta_N\le N^{-\varepsilon}\bigr)\le\P(\Lambda_1-\Lambda_0\le\eta)$,
and letting $\eta\downarrow0$ gives (a); (b) is identical.
\end{proof}

\begin{lemma}[Near-neighbour count]\label{lem:near-count}
On the event of Lemma~\ref{lem:bulk-rigidity}, $\bigl|\mathrm{Near}_j\bigr|\le N^{3\varepsilon}$
for every $j$, for $N$ large.
\end{lemma}

\begin{proof}
$\bigl|\mathrm{Near}_j\bigr|\le\#\{\lambda_i\in[\lambda_j-\eta_j,\lambda_j]\}
\le N\int_{\lambda_j-\eta_j}^{\lambda_j}\rho_{\mathrm{sc}}\dd y+2N\kappa_N$ by
Lemma~\ref{lem:bulk-rigidity}, and $N\kappa_N\le N^{\varepsilon}$. On that interval
$\rho_{\mathrm{sc}}\le C(\hat\rho_j+\sqrt{\eta_j})$: indeed $\rho_{\mathrm{sc}}\le\frac1\pi$
away from the edge, while near $2$,
$\rho_{\mathrm{sc}}(y)\le\frac1\pi\sqrt{2-y}\le\frac1\pi\sqrt{(2-\lambda_j+\eta_j)_+}
\le C(\hat\rho_j+\sqrt{\eta_j})$, while near $-2$ the density is increasing, so on the interval
$\rho_{\mathrm{sc}}\le\rho_{\mathrm{sc}}(\lambda_j)\le\hat\rho_j$. Hence the first term is at most
$CN\eta_j\hat\rho_j+CN\eta_j^{3/2}\le CN^{\varepsilon}+CN^{3\varepsilon/2}$, using
$N\eta_j\hat\rho_j=N^{\varepsilon}$ and $\eta_j\le N^{-2/3+\varepsilon}$, and
$|\mathrm{Near}_j|\le CN^{\varepsilon}+CN^{3\varepsilon/2}\le N^{3\varepsilon}$ for large $N$.
\end{proof}

\begin{lemma}[Log-potential at eigenvalue locations]\label{lem:log-potential}
Fix $\varepsilon\in(0,\tfrac1{10})$ and $u\in\R$, and put
$\psi^{\mathrm{reg}}_N(\lambda_j):=u\lambda_j-\frac1{2N}\sum_{i\ne j}\log|\lambda_j-\lambda_i|$,
$\psi(x):=ux-\frac{x^2}8+\frac14$, and
$\tilde\psi(x):=ux-\frac12\int\log|x-t|\rho_{\mathrm{sc}}(t)\dd t$.
Suppose the event of Lemma~\ref{lem:bulk-rigidity} holds and
$\min_j\ell_j\ge N^{-5}$ (the second hypothesis is \ev{E6} of Lemma~\ref{lem:G-good-event},
and holds with probability at least $1-CN^{-2}$ by Lemma~\ref{lem:min-gap}). Then:
\begin{enumerate}
	\item[\textup{(i)}] uniformly over $j$ with $\lambda_j\in[-2,2]$,
	$\psi^{\mathrm{reg}}_N(\lambda_j)=\psi(\lambda_j)+O(N^{-1+\varepsilon}\log N)$;
	\item[\textup{(ii)}] uniformly over $j$ with
	$\lambda_j\in[-2-CN^{-2/3+\varepsilon},-2)\cup(2,2+CN^{-2/3+\varepsilon}]$,
	$\psi^{\mathrm{reg}}_N(\lambda_j)=\psi(\lambda_j)+O(N^{-2/3+\varepsilon})$.
\end{enumerate}
\end{lemma}

\begin{proof}
On the rigidity event the spectrum lies in $[-2-CN^{-2/3+\varepsilon},2+CN^{-2/3+\varepsilon}]
\subset[-3,3]$. Fix $j$; all estimates below are uniform over the pole position
$\lambda_j\in[-3,3]$ (and independent of $u$, which cancels in $\psi^{\mathrm{reg}}_N-\psi$). Since all pairwise gaps are at least $N^{-5}$, every $i\ne j$ satisfies
$|\lambda_j-\lambda_i|\ge N^{-5}$, whence
\begin{align}
	\tfrac1{2N}\textstyle\sum_{i\ne j}\log|\lambda_j-\lambda_i|
	=\tfrac12\int_{|t-\lambda_j|\ge N^{-5}}\log|\lambda_j-t|\dd\widehat\mu_N(t).
\end{align}
Let $f(t):=\log|\lambda_j-t|\,\mathbf 1_{\{|t-\lambda_j|\ge N^{-5}\}}$ on $[-3,3]$, extended by
$0$. On each of the two monotone pieces $[-3,\lambda_j-N^{-5}]$ and $[\lambda_j+N^{-5},3]$ the
function $\log|\lambda_j-\cdot|$ sweeps from $-5\log N$ to $\log|\lambda_j\pm3|\le\log6$ in
variation, and the two excision jumps add $2\cdot5\log N$; altogether
$\Var(f)\le20\log N+C$. Since $\widehat F_N(\pm3)=F_{\mathrm{sc}}(\pm3)$ on the rigidity
event, summation by parts against the Kolmogorov bound $\kappa_N\le N^{-1+\varepsilon}$ of
Lemma~\ref{lem:bulk-rigidity} gives
\begin{align}
	\int_{|t-\lambda_j|\ge N^{-5}}\log|\lambda_j-t|\dd\widehat\mu_N(t)
	=\int_{|t-\lambda_j|\ge N^{-5}}\log|\lambda_j-t|\rho_{\mathrm{sc}}(t)\dd t
	+O(N^{-1+\varepsilon}\log N).
\end{align}
The integral over the excised neighbourhood is bounded by
$\bigl|\int_{|t-\lambda_j|<N^{-5}}\log|\lambda_j-t|\rho_{\mathrm{sc}}(t)\dd t\bigr|
\le2\|\rho_{\mathrm{sc}}\|_\infty\int_0^{N^{-5}}(-\log r)\,\dd r
=2\|\rho_{\mathrm{sc}}\|_\infty N^{-5}(5\log N+1)=O(N^{-5}\log N)$. Therefore
\begin{align}
	\psi^{\mathrm{reg}}_N(\lambda_j)
	=u\lambda_j-\tfrac12\int\log|\lambda_j-t|\rho_{\mathrm{sc}}(t)\dd t
	+O(N^{-1+\varepsilon}\log N)
	=\tilde\psi(\lambda_j)+O(N^{-1+\varepsilon}\log N).
\end{align}
On $[-2,2]$, $\tilde\psi=\psi$ (both equal $ux-\frac{x^2}8+\frac14$), which proves (i). For (ii),
let $x\in[-2-CN^{-2/3+\varepsilon},-2)$ and put $\delta=-2-x\in(0,CN^{-2/3+\varepsilon}]$. The
function $g:=\psi-\tilde\psi$ vanishes at $-2$, and
$g'(x)=\frac{2+\delta}4-\frac12\int_0^4\frac{\rho_{\mathrm{sc}}(-2+r)}{\delta+r}\dd r$; writing
$\int_0^4\frac{\rho_{\mathrm{sc}}(-2+r)}{\delta+r}\dd r
=\int_0^4\frac{\rho_{\mathrm{sc}}(-2+r)}r\dd r
	-\delta\int_0^4\frac{\rho_{\mathrm{sc}}(-2+r)}{r(\delta+r)}\dd r$
with $\int_0^4\frac{\rho_{\mathrm{sc}}(-2+r)}r\dd r
=\frac1{2\pi}\int_0^4\sqrt{\frac{4-r}r}\dd r=1$, we get
$g'(x)=\frac{\delta}4+\frac{\delta}2\int_0^4\frac{\rho_{\mathrm{sc}}(-2+r)}{r(\delta+r)}\dd r$.
Since $\rho_{\mathrm{sc}}(-2+r)\le\frac1\pi\sqrt r$ and
$\int_0^4\frac{\sqrt r\,\dd r}{r(\delta+r)}
\le\int_0^{\delta}\frac{\dd r}{\sqrt r\,\delta}+\int_\delta^4\frac{\dd r}{r^{3/2}}
\le\frac C{\sqrt\delta}$,
we have $|g'(x)|\le C\sqrt\delta$, so $|g(x)|\le C\delta^{3/2}
\le CN^{-1+\frac32\varepsilon}\le CN^{-2/3+\varepsilon}$. The right window is symmetric: for
$x=2+\delta$ the substitution $t\mapsto-t$ gives
$g'(x)=-\frac{\delta}4-\frac{\delta}2\int_0^4\frac{\rho_{\mathrm{sc}}(2-r)}{r(\delta+r)}\dd r$, with the
same bound. This proves (ii).
\end{proof}

\begin{lemma}[One-sided inverse-spacing sums]\label{lem:onesided-stieltjes}
Fix $\varepsilon\in(0,\tfrac1{10})$. Suppose the event of Lemma~\ref{lem:bulk-rigidity} holds.
\begin{enumerate}
	\item[\textup{(i)}] For every $j$, $\ell_j\le CN^{-2/3+\varepsilon}\hat\jmath^{-1/3}$; in particular
	$\ell_j\le CN^{-2/3+\varepsilon}$ for every $j$.
	\item[\textup{(ii)}] On the same event:
	\begin{enumerate}
		\item[\textup{(ii-a)}] for every $j$ with $2-\lambda_j\le N^{-1/3}$,
		$\hat s_j^{\mathrm{far}}\le1+N^{-1/8}$ for large $N$;
		\item[\textup{(ii-b)}] for every $j$, $\hat s_j^{\mathrm{far}}\le C\log N$.
	\end{enumerate}
\end{enumerate}
\end{lemma}

\begin{proof}
(i). By Lemma~\ref{lem:bulk-rigidity} and $\widehat{j+1}\ge\frac12\hat\jmath$,
$\ell_j\le(\gamma_{j+1}-\gamma_j)+3N^{-2/3+\varepsilon}\hat\jmath^{-1/3}$, so only the quantile
spacing has to be bounded. With $\gamma_0:=-2$, the symmetry of $\rho_{\mathrm{sc}}$ gives
$\gamma_j=-\gamma_{N-j}$ ($0\le j\le N$). For $j=N-1$, $\gamma_N-\gamma_{N-1}=2+\gamma_1=O(N^{-2/3})$;
for $j>N/2$ with $j\le N-2$, $\gamma_{j+1}-\gamma_j=\gamma_{N-j}-\gamma_{N-j-1}$, reducing to
$j\le N/2$. For $1\le j\le N/2$, the quantile identity
$N\int_{-2}^{\gamma_j}\rho_{\mathrm{sc}}\dd t=j$ and $\rho_{\mathrm{sc}}(-2+r)\le
\frac1\pi\sqrt r$ give $j\le\frac{2N}{3\pi}(2+\gamma_j)^{3/2}$, whence
$2+\gamma_j\ge c(j/N)^{2/3}$ and therefore
$\rho_{\mathrm{sc}}(\gamma_j)\ge c\sqrt{2+\gamma_j}\ge c'(j/N)^{1/3}$, using
$\rho_{\mathrm{sc}}(-2+r)=\frac1{2\pi}\sqrt{r(4-r)}\ge\frac1{2\pi}\sqrt{2r}$ for $r\le2$. If
$\gamma_{j+1}\le0$ then $\rho_{\mathrm{sc}}$ is increasing on $[\gamma_j,\gamma_{j+1}]$, so
$1=N\int_{\gamma_j}^{\gamma_{j+1}}\rho_{\mathrm{sc}}\dd t\ge
N(\gamma_{j+1}-\gamma_j)\rho_{\mathrm{sc}}(\gamma_j)$ and hence
$\gamma_{j+1}-\gamma_j\le CN^{-2/3}j^{-1/3}$; if $\gamma_{j+1}>0$ then $j\asymp N$ and the same
identity with $\rho_{\mathrm{sc}}\ge\rho_{\mathrm{sc}}(0)/2$ on $[\gamma_j,\gamma_{j+1}]$ gives the
smaller bound $\gamma_{j+1}-\gamma_j\le CN^{-1}$. Adding the rigidity term gives (i).
(ii). Fix $j$; on the rigidity event
$\frac1N\sum_{i\in\mathrm{Far}_j}(\lambda_j-\lambda_i)^{-1}=\int f\dd\widehat\mu_N$ with
$f(y):=(\lambda_j-y)^{-1}\mathbf 1_{\{y\le\lambda_j-\eta_j\}}$, whose total variation on $\R$ is at
most $2\eta_j^{-1}$. Summation by parts against $\kappa_N\le N^{-1+\varepsilon}$ of
Lemma~\ref{lem:bulk-rigidity} gives the error $2\eta_j^{-1}\kappa_N\le2\hat\rho_j$, so
\begin{align}
	\hat s_j^{\mathrm{far}}
	\le\int_{-2}^{\lambda_j-\eta_j}\frac{\rho_{\mathrm{sc}}(y)}{\lambda_j-y}\dd y
	+2\hat\rho_j .
\end{align}
(ii-a): if $\lambda_j\ge2$ then $\lambda_j-y\ge2-y$ for every $y<2$, so the integral is at most
$\int_{-2}^{2}\frac{\rho_{\mathrm{sc}}(y)}{2-y}\dd y=m_{\mathrm{sc}}(2)=1$, while
$\rho_{\mathrm{sc}}(\lambda_j)=0$ makes $2\hat\rho_j=2N^{-1/3}\le N^{-1/8}$, and the claim holds.
So assume $\lambda_j<2$ and let $d=2-\lambda_j\in(0,N^{-1/3}]$. Using
$\frac1{\lambda_j-y}=\frac1{2-y}+\frac{d}{(2-y)(\lambda_j-y)}$, the integral is
$\int_{-2}^{\lambda_j-\eta_j}\frac{\rho_{\mathrm{sc}}(y)}{2-y}\dd y$ plus a correction: over
$[-2,\min(2-2d,\lambda_j-\eta_j)]$ the correction is at most
$2d\int_{-2}^{2-2d}\frac{\rho_{\mathrm{sc}}(y)}{(2-y)^2}\dd y\le C\sqrt d$, since
$\rho_{\mathrm{sc}}(y)\le\frac1\pi\sqrt{2-y}$; over $(2-2d,\lambda_j-\eta_j]$ (empty if $\eta_j\ge d$), writing
$u=\lambda_j-y\in[\eta_j,d)$ and $s=2-y=d+u$, it is at most
$\int_{\eta_j}^{d}\frac{d\,\rho_{\mathrm{sc}}(2-s)}{(d+u)u}\dd u
\le\int_{\eta_j}^{d}\frac{Cd}{\sqrt{d+u}\,u}\dd u\le C\sqrt d\log(1/\eta_j)$. The first integral is
at most $\int_{-2}^{2}\frac{\rho_{\mathrm{sc}}(y)}{2-y}\dd y=m_{\mathrm{sc}}(2)=1$, as in the \ev{E3}
argument below and in Lemma~\ref{lem:contour-G-rigorous}; since $d\le N^{-1/3}$, the correction is
at most $C\rho_{\mathrm{sc}}(\lambda_j)\log(1/\eta_j)\le CN^{-1/6}\log N$. With
$2\hat\rho_j\le CN^{-1/6}$, altogether $\hat s_j^{\mathrm{far}}\le1+CN^{-1/6}\log N\le1+N^{-1/8}$
for large $N$.
(ii-b): the integral over $(-\infty,\lambda_j-\eta_j]\cap[-2,2]$ vanishes if
$\lambda_j-\eta_j\le-2$; otherwise $\lambda_j+2>\eta_j>0$ and it is at most
$\frac1\pi\log\frac{\lambda_j+2}{\eta_j}\le C\log N$, which with $2\hat\rho_j\le C$ gives
$\hat s_j^{\mathrm{far}}\le C\log N$.
\end{proof}

\begin{proof}[Proof of Lemma~\textup{\ref{lem:min-gap}}]
Fix $j$ and $s>0$, and let $T$ shift the ordered coordinates
$\lambda_{j+1},\dots,\lambda_N$ by $L:=N^{-2}$, leaving $\lambda_1,\dots,\lambda_j$ fixed. $T$ is
injective, has Jacobian $1$ and preserves the order. Each Vandermonde factor
$|\lambda_l-\lambda_m|$ with $m\le j<l$ increases, and the factor $\lambda_{j+1}-\lambda_j=:g$
becomes $g+L$; all other factors are unchanged. If $\max_l|\lambda_l|\le3$, then $|(\lambda_l+L)^2-\lambda_l^2|=|2L\lambda_l+L^2|\le6L+L^2$ for
every $l$, whatever the sign of $\lambda_l$, so the Gaussian factor changes by a ratio of at most
$e^{\frac N4\sum_{l>j}(6L+L^2)}\le e^{2}$ in either direction. So the joint density $p$ satisfies
$p(\lambda)\le e^{2}\frac{g}{g+L}\,p(T\lambda)\le e^2sN^2\,p(T\lambda)$ on
$\{g\le s,\ \max|\lambda_l|\le3\}$. Writing the change of variables explicitly, with
$A:=\{g\le s,\ \max|\lambda_l|\le3\}$ and $T(A)$ its image,
\begin{align}
	\int_Ap(\lambda)\,\dd\lambda\;\le\;e^2sN^2\int_Ap(T\lambda)\,\dd\lambda
	\;=\;e^2sN^2\int_{T(A)}p(\mu)\,\dd\mu\;\le\;e^2sN^2 ,
\end{align}
the last inequality holding because $T(A)$ lies in the ordered chamber, where $p\ge0$, so the
integral is at most $1$. This gives
$\P(\lambda_{j+1}-\lambda_j\le s,\ \max|\lambda_l|\le3)\le e^2sN^2$. A union bound over $j$ with
$s=N^{-5}$, together with $\P(\max|\lambda_l|>3)\le e^{-c(1)N}$
(Lemma~\ref{lem:edge}(i) with $h=1$), gives $\P(\min_j(\lambda_{j+1}-\lambda_j)<N^{-5})\le CN^{-2}$.
\end{proof}

\subsection{Local semicircle law for the resolvent trace}
We will use the following standard local law for Wigner matrices (in particular, GOE);
the averaged version down to $N^{-1+\varepsilon}$ with $N^\varepsilon/(N\eta)$ error is the classical
local semicircle law, see \cite{ErdosYauYin2012} and the optimal form in
\cite{BourgadeModyPain2022} (a $\beta$-ensemble result covering GOE); the sharp uniform variant used
in mesoscopic CLTs is \cite{LiSchnelliXu2021}; for the early resolvent method see
\cite{LytovaPastur2009}.

\begin{theorem}[Local semicircle law for $m_N$]
	\label{thm:local-law}
	Fix $\varepsilon>0$ and $C>0$, and put $G(z):=(z-M)^{-1}$. Uniformly for spectral parameters
	\begin{align}
		z = E+i\eta, \qquad |E|\le C,\qquad N^{-1+\varepsilon}\le \eta\le 10,
	\end{align}
	we have with overwhelming probability (that is, with probability at least $1-N^{-D}$ for every
	$D>0$ and $N\ge N_0(D,\varepsilon,C)$)
	\begin{align}
		\bigl|m_N(z)-m_{\mathrm{sc}}(z)\bigr| \ \le\ \frac{N^\varepsilon}{N\eta},
		\label{eq:local-law-m}
	\end{align}
	and moreover $\|G(z)\|\le 1/\eta$ deterministically. (Passing from $M'=\sqrt{N/(N+1)}\,M$ to $M$
	changes $m_N$ by $O(1/(N\eta))$ on $\{\|M\|\le3\}$, absorbed by applying \cite{ErdosYauYin2012}
	with $\varepsilon/2$.)
\end{theorem}

\subsection{Remez transfer at a given local degree}
\label{subsec:remez-proof}

\begin{proof}[Proof of Lemma~\textup{\ref{lem:remez}}]
Replacing $f(z)$ by $f(\beta_0+\varrho z)$ we may assume $\beta_0=0$ and $\varrho=1$; both sides of
\eqref{eq:remez} then have $|E|$ measured in the rescaled variable. Pick $z_1\in I$ with
$|f(z_1)|=m$; then $m>0$, and $|z_1|\le1$, so $D(z_1,6)\subset D(0,8)$ and $I\subset\bar D(z_1,2)$
because $|I|\le2$.

\textbf{Zero count.}  Choose $r\in(4,5)$ with $f$ having no zero on $\partial D(z_1,r)$ (possible:
the zeros of $f$ in the compact annulus $4\le|z-z_1|\le5$ are finite in number, that annulus being
compactly contained in $D(z_1,6)$, so all but finitely many $r$ work). Let $n$ be the number of zeros
of $f$ in the \emph{open} disc $D(z_1,r)$, counted with multiplicity. Jensen's formula on the
concentric discs $D(z_1,r)\subset D(z_1,6)$ gives
\begin{align}
    n\log\tfrac6r\;\le\;\log\bigl(\sup_{D(z_1,6)}|f|\,/\,|f(z_1)|\bigr)\;\le\;\mathcal D ,
\end{align}
whence $n\le C\mathcal D$ with $C:=1/\log\frac65$, an absolute constant, uniformly for $r\le5$.

\textbf{Factorisation.}  Let $w=(z-z_1)/r$, let $a_1,\dots,a_n\in D(0,1)$ be the images of those
zeros, each with $|a_j|<1$ by the choice of $r$, and let
$B(w):=\prod_{j\le n}\frac{w-a_j}{1-\bar a_jw}$ be the corresponding finite Blaschke
product, transported to $D(z_1,r)$ by $w=(z-z_1)/r$. Since $|B|\equiv1$ on $|w|=1$, and $g=f/B$ extends continuously to the boundary
circle $|z-z_1|=r$ with $|g|=|f|\le\mathfrak M$ there (the boundary circle carries no zeros of $f$ by the
choice of $r$), the maximum principle gives $|g|\le\mathfrak M$ on $D(z_1,r)$.

\textbf{A lower bound for $g$.}  As $g$ is zero-free, $h:=\log\mathfrak M-\log|g|$ is a nonnegative harmonic
function on $D(z_1,r)\supset D(z_1,2)$, so Harnack's inequality on $D(z_1,r)$ gives
$h(z)\le\frac{r+2}{r-2}h(z_1)\le3h(z_1)$ for
$|z-z_1|\le2$. Since $|B|\le1$, $h(z_1)=\log\bigl(\mathfrak M/|f(z_1)|\bigr)+\log|B(0)|\le\mathcal D$; note
$B(0)\ne0$, since $B(0)=0$ would force $f(z_1)=0$, contradicting $|f(z_1)|=m>0$, so $\log|B(0)|$
is finite and $\le0$, and
therefore
\begin{align}\label{eq:g-lower}
    |g(z)|\;\ge\;\mathfrak Me^{-3\mathcal D}\;\ge\;m\,e^{-3\mathcal D}
    \qquad\text{for }|z-z_1|\le2 ,
\end{align}
in particular on all of $I$.

\textbf{Remez for the Blaschke factor.}  In the $w$-coordinate $I$ and $E$ become a segment $\hat I$
and a subset $\hat E$ of lengths $|I|/r$ and $|E|/r$, contained in $\{|w|\le2/r\le\frac12\}$. Since
$|1-\bar a_jw|\le2$ there, $|B(w)|\ge2^{-n}|Q(w)|$ with $Q(w):=\prod_{j\le n}(w-a_j)$.
Parametrising $\hat I$ by arclength and multiplying by a unimodular constant turns $Q$ into a
monic polynomial $P$ of degree $n$ in the real parameter, with $|P|=|Q|$ along $\hat I$. The
classical Remez inequality
$\sup_{\hat I}|p|\le T_n\bigl(2|\hat I|/|\hat E|-1\bigr)\sup_{\hat E}|p|\le(4|\hat I|/|\hat E|)^n\sup_{\hat E}|p|$
\cite[Ch.~5]{BorweinErdelyi1995} requires $p$ to have \emph{real} coefficients, whereas those of
$P$ are complex; so write $P=u+iv$ with $u,v$ real polynomials of degree at most $n$. Since
$|P|\le|u|+|v|$, one of the two, say $u$, satisfies
$\sup_{\hat I}|u|\ge\frac12\sup_{\hat I}|P|$, and this is the only source of the factor $\frac12$
below. Applying Remez to $u$ alone and using $|P|\ge|u|$ pointwise on $\hat E$, together with the
Chebyshev bound $\sup_{\hat I}|Q|\ge(|\hat I|/4)^n$ for monic polynomials (valid for complex
coefficients since $\operatorname{Re}P$ is real monic and $|P|\ge|\operatorname{Re}P|$), gives
\begin{align}
    \sup_{\hat E}|Q|
      &\;\ge\;\tfrac12\Bigl(\frac{|\hat E|}{4|\hat I|}\Bigr)^{n}\sup_{\hat I}|Q|
      \;\ge\;\tfrac12\Bigl(\frac{|\hat E|}{16}\Bigr)^{n}
      \;\ge\;\tfrac12\Bigl(\frac{|E|}{80}\Bigr)^{n} ,
    \\
    \text{hence}\qquad
    \sup_E|f|&\;\ge\;\tfrac12\Bigl(\frac{|E|}{160}\Bigr)^{n}m\,e^{-3\mathcal D}
\end{align}
by taking $\sup_{z\in E}$ in $|f(z)|=|g(z)||B(w)|\ge m e^{-3\mathcal D}2^{-n}|Q(w)|$ via \eqref{eq:g-lower}. This is
\eqref{eq:remez} with $C_{\mathrm R}=160$: indeed $n\le C\mathcal D$ with $C=1/\log\frac65$ and
$x:=160/|E|\ge80$, so the factor $2e^{3\mathcal D}x^{n}$ is at most
$x^{1+(3+C)\mathcal D}\le x^{C_{\mathrm R}(1+\mathcal D)}$. For \eqref{eq:remez-sublevel} let $E$ be the sublevel set; if it has positive
measure then $\sup_E|f|\le e^{-\theta}m$, and \eqref{eq:remez} forces
$|E|\le C_{\mathrm R}\varrho\exp\bigl(-\theta/(C_{\mathrm R}(1+\mathcal D))\bigr)$.
\end{proof}

\section{Exponential moments of scale increments}
\label{app:scale-increments}

This appendix proves Proposition~\ref{prop:Ew}. The tools are It\^o's formula for
$\log\det$ along the semicircle characteristic (Lemma~\ref{lem:anc-ito}), supermartingale bounds,
and the local law of \cite{BourgadeModyPain2022}.

\textbf{The dynamics.}  Let $(H_t)_{t\ge0}$ be the stationary matrix Ornstein--Uhlenbeck process
\begin{align}\label{eq:anc-ou}
	\dd H_t=-\tfrac12H_t\,\dd t+\dd B_t,
	\qquad
	\E\,\dd B_{ij}\,\dd B_{kl}=(\delta_{ik}\delta_{jl}+\delta_{il}\delta_{jk})\,\dd t/N,
\end{align}
with $H_0$ distributed as the disorder (GOE, semicircle on $[-2,2]$, eigenvalue density
$\propto\prod_{j<k}|\lambda_j-\lambda_k|e^{-\frac N4\sum_j\lambda_j^2}$). Then
$\dd\E h_{ij}^2=(-\E h_{ij}^2+\tfrac1N)\dd t$ off the diagonal, so the law is stationary: $H_t$ has
the same law for every $t$. Write $G:=(z-H)^{-1}$ (symmetric), $g:=N^{-1}\operatorname{tr}G$,
and $m:=m_{\mathrm{sc}}$, so $m^2-zm+1=0$. The Stieltjes transforms in \cite{BourgadeModyPain2022}
are $-g$ and $-m$; only $|g-m|$ enters below.
Set $\mathcal L_N(z):=\log\det(z-H)-N\!\int\!\log(z-s)\rho_{\mathrm{sc}}(s)\,\dd s$ with a continuous
analytic branch along each characteristic \eqref{eq:anc-char} used below, and along the segment
joining their two starting points in \eqref{eq:anc-match}, so that
$X^{(\eta)}(x)=-\tfrac12\operatorname{Re}\mathcal L_N(x+i\eta)$ (note
$\operatorname{Re}\log(z-s)=\log|z-s|$, so no factor of $2$ and no sign is lost), and
$Y(z):=N\operatorname{Im}z\,(g-m)(z)$.

Three tools are used below: the Jensen bound \eqref{eq:jensen-finite-random}; the exact stochastic identity of
Lemma~\ref{lem:anc-ito}, obtained from It\^o's formula and the relation $m^2-zm+1=0$; and the
deterministic geometry of the two characteristics \eqref{eq:anc-char} (Lemma~\ref{lem:anc-geometry}),
which determines the constants when two fields are compared at the same time on the same matrix.
For $f=|Y|^2$, whose square-exponential moment is valid up to $\varepsilon_0$, the right side of
\eqref{eq:jensen-finite-random} is finite whenever $s\|\nu\|<\varepsilon_0$; for $f=|Y|$ it is
finite for every $s$, by the second bound of \eqref{eq:anc-bmp}. In every application $\|\nu\|$ is
bounded by \eqref{eq:anc-nu-mass}.

\begin{lemma}[Log-characteristic polynomial along the semicircle characteristic]\label{lem:anc-ito}
Let $(H_t)$ be the process \eqref{eq:anc-ou} and let $t\mapsto z_t$ be a $C^1$ path in the open
upper half-plane solving the semicircle characteristic equation
\begin{align}\label{eq:anc-char}
	\dot z=m(z)-\tfrac z2\qquad\bigl(=-\tfrac12\sqrt{z^2-4}\bigr).
\end{align}
Then, with $G=(z_t-H_t)^{-1}$, $g=N^{-1}\operatorname{tr}G$ and $\mathcal L_N$ as above,
\begin{align}\label{eq:anc-exact}
	\dd\mathcal L_N(z_t)=\Bigl[-\tfrac N2(g-m)^2+\tfrac{m'}2+\tfrac{(g-m)'}2\Bigr]\dd t+\dd M ,
	\qquad
	\dd M:=-\operatorname{tr}(G\,\dd B),
\end{align}
where $M$ is a continuous local martingale with
\begin{align}\label{eq:anc-brackets}
	\dd\langle M,\bar M\rangle=\frac2N\operatorname{tr}(GG^*)\,\dd t
	=\frac{2|\operatorname{Im}g|}{\operatorname{Im}z}\,\dd t ,
	\qquad
	\dd\langle M,M\rangle=\frac2N\operatorname{tr}G^2\,\dd t .
\end{align}
Consequently $\operatorname{Re}M$ is a real continuous local martingale and
\begin{align}\label{eq:anc-realbracket}
	\dd\langle\operatorname{Re}M\rangle_t
	=\tfrac12\operatorname{Re}\bigl(\dd\langle M,\bar M\rangle_t+\dd\langle M,M\rangle_t\bigr)
	\;\le\;\dd\langle M,\bar M\rangle_t .
\end{align}
\end{lemma}

\begin{proof}
\textbf{Step 1: the differential of $\log\det$.}  Put $A_t:=z_t-H_t$, so that by \eqref{eq:anc-ou}
$\dd A=(\dot z+\tfrac12H)\,\dd t-\dd B$, and let $\Phi_t:=\log\det A_t$ along a continuous branch.
It\^o's formula for $\log\det$ of a matrix semimartingale reads
$\dd\log\det A=\operatorname{tr}(A^{-1}\dd A)-\frac12\operatorname{tr}(A^{-1}\dd A\,A^{-1}\dd A)$,
the second term being the It\^o correction.

\textbf{Step 2: the first-order term.}  Since $A^{-1}=G$ and $\operatorname{tr}(GH)
=\operatorname{tr}\bigl(G(z-A)\bigr)=z\operatorname{tr}G-N$,
\begin{align*}
	\operatorname{tr}(G\,\dd A)
	=\Bigl[\dot z\operatorname{tr}G+\tfrac12\operatorname{tr}(GH)\Bigr]\dd t-\operatorname{tr}(G\,\dd B)
	=\Bigl[Ng\bigl(\dot z+\tfrac z2\bigr)-\tfrac N2\Bigr]\dd t+\dd M .
\end{align*}

\textbf{Step 3: the It\^o contraction.}  Only the $\dd B$ part of $\dd A$ contributes. By the
covariance in \eqref{eq:anc-ou}, contracting the two Gaussian increments in the two possible ways
gives $\operatorname{tr}(G\,\dd B\,G\,\dd B)=N^{-1}\bigl[\operatorname{tr}(GG^{T})
+(\operatorname{tr}G)^2\bigr]\dd t$, and $G$ is symmetric, so
$\operatorname{tr}(GG^{T})=\operatorname{tr}G^2=-Ng'$. Hence
$-\frac12\operatorname{tr}(G\,\dd A\,G\,\dd A)=\bigl[\frac{g'}2-\frac{Ng^2}2\bigr]\dd t$, and
adding Step 2,
\begin{align}\label{eq:anc-ito}
	\dd\Phi=\Bigl[Ng\bigl(\dot z+\tfrac z2\bigr)-\tfrac N2-\tfrac{Ng^2}2+\tfrac{g'}2\Bigr]\dd t+\dd M .
\end{align}

\textbf{Step 4: the brackets.}  From $\dd M=-\operatorname{tr}(G\,\dd B)$ and the same covariance,
$\dd\langle M,\bar M\rangle=\frac2N\operatorname{tr}(GG^*)\dd t$ and
$\dd\langle M,M\rangle=\frac2N\operatorname{tr}G^2\dd t$. The resolvent identity
$G-G^*=(\bar z-z)GG^*$, i.e.\ $GG^*=\frac{G^*-G}{2i\operatorname{Im}z}$, turns the first into
$\frac{-2\operatorname{Im}g}{\operatorname{Im}z}\dd t$, and
$\operatorname{Im}g<0$ in the upper half-plane, since
$\operatorname{Im}\frac1{z-\lambda_j}=-\operatorname{Im}z/|z-\lambda_j|^2<0$ for every eigenvalue
$\lambda_j$; so $-\operatorname{Im}g=|\operatorname{Im}g|$ and \eqref{eq:anc-brackets} follows.
Here $\langle M,\bar M\rangle$ and $\langle M,M\rangle$ are the brackets of the complex local
martingale $M$, extended complex-bilinearly from the real case. Writing $M=\operatorname{Re}M+i\operatorname{Im}M$ and expanding both,
$\dd\langle M,\bar M\rangle=\dd\langle\operatorname{Re}M\rangle+\dd\langle\operatorname{Im}M\rangle$
and $\operatorname{Re}\dd\langle M,M\rangle
=\dd\langle\operatorname{Re}M\rangle-\dd\langle\operatorname{Im}M\rangle$; adding these gives the
identity in \eqref{eq:anc-realbracket}, and the inequality follows from
$\dd\langle\operatorname{Im}M\rangle\ge0$.

\textbf{Step 5: subtracting the log-potential, and the cancellation.}  Let
$l(z):=N\!\int\!\log(z-s)\rho_{\mathrm{sc}}(s)\,\dd s$, so that $l'=Nm$ and, along the path,
$\frac{\dd}{\dd t}l(z_t)=Nm\dot z$. Using \eqref{eq:anc-char} and then $zm=m^2+1$,
\begin{align*}
	Nm\dot z=Nm^2-\tfrac{Nzm}2=\tfrac N2(m^2-1) .
\end{align*}
The same substitution in \eqref{eq:anc-ito} turns its drift into
$Ngm-\frac{Ng^2}2-\frac N2+\frac{g'}2$, and completing the square,
\begin{align*}
	Ngm-\tfrac{Ng^2}2-\tfrac N2=\tfrac N2(m^2-1)-\tfrac N2(g-m)^2 .
\end{align*}
Since $\mathcal L_N(z_t)=\Phi_t-l(z_t)$ along the branch fixed above, subtracting the two displays
cancels the deterministic term $\frac N2(m^2-1)$ of order $N$; the choice
\eqref{eq:anc-char} of characteristic is used here. What remains is
$\dd\mathcal L_N=\bigl[-\frac N2(g-m)^2+\frac{g'}2\bigr]\dd t+\dd M$, and writing
$g'=m'+(g-m)'$ gives \eqref{eq:anc-exact}.
\end{proof}

\begin{lemma}[Geometry of the matched characteristics]\label{lem:anc-geometry}
Let $\kappa_0\in(0,1)$, let $r_\ast>0$ be small enough (depending on $\kappa_0$ only, with $r_\ast\le\kappa_0$), and let
$|x|\le2-\kappa_0$, $0<w\le r\le r_\ast$. Run the solution of \eqref{eq:anc-char} that equals $x+iw$ at
time $t_{\mathrm f}$ backward in time until its height reaches $r$, let $t_1\ge0$ be the duration and
$z^1=x_1+ir$ the point so reached; run the solution that equals $x+ir$ at time $t_{\mathrm f}$
backward for the same duration $t_1$, reaching $z^2=x_2+ir_2$. There are constants
$0<c_1\le C_1<\infty$ and $C_2<\infty$, depending only on $\kappa_0$, such that
\begin{enumerate}
\item[\textup{(a)}] $c_1(r-w)\le t_1\le C_1(r-w)$, so $t_1\le C_1r_\ast$;
\item[\textup{(b)}] $r\le r_2\le3r$;
\item[\textup{(c)}] $|x_j-x|\le C_2r^2$ for $j=1,2$; in particular $|x_j|\le2-\frac{\kappa_0}2$, so
both starting points lie in the fixed bulk compact
$\mathcal K:=\{|\operatorname{Re}\zeta|\le2-\frac{\kappa_0}2,\ 0\le\operatorname{Im}\zeta\le3r_\ast\}$, as do both
characteristics in their entirety;
\item[\textup{(d)}] every point $\zeta$ of the segment $[z^1,z^2]$ has
$\operatorname{Im}\zeta\ge r$, the segment has length at most $2r+2C_2r^2$, and consequently
\begin{align}\label{eq:anc-seg}
	\int_{[z^1,z^2]}\frac{|\dd\zeta|}{\operatorname{Im}\zeta}\;\le\;2+2C_2r_\ast\;\le\;3 .
\end{align}
\end{enumerate}
\end{lemma}

\begin{proof}
Along \eqref{eq:anc-char} the height obeys
$\frac{\dd\eta}{\dd t}=\operatorname{Im}\dot z=\operatorname{Im}m-\frac\eta2
=-\bigl(|\operatorname{Im}m|+\frac\eta2\bigr)$, since $\operatorname{Im}m<0$ in the upper
half-plane. On $\mathcal K$ the quantity
$|\operatorname{Im}m|+\frac\eta2$ is continuous and bounded above and below by positive constants
$c,C$ depending only on $\kappa_0$ (at $\eta=0$ it equals $\pi\rho_{\mathrm{sc}}(\operatorname{Re}\zeta)>0$ there).
As long as both backward trajectories stay in $\mathcal K$ (which holds on the whole interval $[t_{\mathrm f}-t_1,t_{\mathrm f}]$ by a standard exit-time continuity argument once $r_\ast$ is chosen small enough below),
running backward from height $w$ to height $r$ takes
$t_1=\int_w^r\frac{\dd\eta}{|\operatorname{Im}m|+\eta/2}\in[(r-w)/C,(r-w)/c]$, which is (a); the
same bounds give (b) up to the comparison of the two flows, which is Gr\"onwall. With
$d_t:=z^1_t-z^2_t$ and $L:=\sup_{\mathcal K}|m'|+\frac12<\infty$ (the characteristics stay at
distance $\ge w>0$ from the real axis, and $|m'|$ is bounded on $\mathcal K$ since $|\operatorname{Re}\zeta|$ stays away
from $\pm2$), $\dot d=\bigl(m(z^1)-m(z^2)\bigr)-\frac12d$ gives $|d_t|\le e^{Lt_1}|d_{t_{\mathrm f}}|$.
Here $|d_{t_{\mathrm f}}|=r-w$ and $t_1\le C_1r_\ast$, so
$|r_2-r|\le|d_{t_{\mathrm f}-t_1}|\le(r-w)e^{LC_1r_\ast}\le2(r-w)\le2r$ once $r_\ast$ is small enough,
and $r_2\ge r$ because the backward flow increases the height; this is (b). For (c), the
horizontal speed is $\operatorname{Re}\dot z=\operatorname{Re}m-\frac{\operatorname{Re}z}2=O(\operatorname{Im}z)
=O(r)$ on $\mathcal K$, and the elapsed time is $t_1=O(r)$ by (a), so the horizontal displacement
along either characteristic is $O(r^2)$; since $r\le r_\ast$ and $r_\ast$ is small,
$|x_j-x|\le C_2r^2\le C_2r_\ast^2<\frac{\kappa_0}2$ (confirming that neither trajectory exits $\mathcal K$). For (d), the segment joins two points of heights $r$ and
$r_2\ge r$, so its points have height at least $\min(r,r_2)=r$; its length is at most
$|r_2-r|+|x_1-x_2|\le2r+2C_2r^2$ by (b) and (c), and dividing by the minimal height $r$ gives
\eqref{eq:anc-seg}.
\end{proof}

\begin{proof}[Proof of Proposition~\textup{\ref{prop:Ew}}]
Take $N_0$ so large that $5r_0\le r_\ast\wedge\tilde\eta$ ($r_0=N^{-1/4+2\varepsilon}$; the
characteristics reach height $3r_0$ and the Cauchy circles in (ii) height $\frac92r_0$), with $r_\ast$ the
constant of Lemma~\ref{lem:anc-geometry} and $\tilde\eta$ the height threshold of
\eqref{eq:anc-loclaw} below.
\textbf{The local law.}  Write $[A,B]=[-2,2]$ for the support of $\rho_{\mathrm{sc}}$.  Here $V(x)=x^2/2$
is quadratic, and the $\beta=1$ Gaussian $\beta$-ensemble is the GOE eigenvalue density of
\eqref{eq:anc-ou}, the law of $H_t$ at every fixed $t$.  For such ensembles the optimal local
law holds with \emph{Gaussian} moment growth and with no second term: there exist
$\tilde\eta,C>0$ such that for every $q\ge1$, every $N\ge1$ and every $z=E+i\eta$ with
$0<\eta\le\tilde\eta$ and $A-\eta\le E\le B+\eta$,
\begin{align}\label{eq:anc-loclaw}
	\E\bigl|g(z)-m(z)\bigr|^q
	\;\le\;\frac{(Cq)^{q/2}}{(N\eta)^q} .
\end{align}
This is \cite[Thm.~1.1 and Rem.~1.3]{BourgadeModyPain2022}.  Theorem~1.1 there gives, for a
general one-cut off-critical $V$ and in exactly the stated range of $q$ and $z$, the bound
$\frac{(Cq)^{q/2}}{(N\eta)^q}+\frac{(Cq)^q}{N^q|z-A|^{q/2}|z-B|^{q/2}}$, and Remark~1.3 states
that for quadratic $V$, that is, for the Gaussian $\beta$-ensembles, the second term can be
removed, which is \eqref{eq:anc-loclaw}.  Their ensemble has density proportional to
$\prod_{i<j}|\lambda_i-\lambda_j|^\beta e^{-\frac{\beta N}2\sum_kV(\lambda_k)}$, so $\beta=1$ and
$V(x)=x^2/2$ is the GOE eigenvalue density in the normalisation \eqref{eq:goe-cov} used here, and
then $\mu_V=\mu_{\mathrm{sc}}$ with $A=-2$, $B=2$ and square-root vanishing at both endpoints, as
their one-cut and off-criticality assumptions require.  A sharper variant appears as
\cite[Thm.~2.4]{BourgadeLopattoZeitouni2025}; it is a secondary reference, the proof below running
on \eqref{eq:anc-loclaw}.

The exponent $q/2$ is what makes this argument specific to the Gaussian ensemble: $(Cq)^{q/2}$
yields the square-exponential moment that the quadratic drift $\int|Y|^2\dd\nu$ produced below
uses, where the generic $\beta$-ensemble growth $(Cq)^q$ gives $\E e^{s|Y|}<\infty$.
Putting $q=2k$, so that $|Y|=N\eta\,|g-m|$, \eqref{eq:anc-loclaw} reads $\E|Y|^{2k}\le(2Ck)^k$ for every $k\ge1$.
Hence for $t>0$, using $k!\ge(k/e)^k$,
\begin{align}\label{eq:anc-series}
	\E e^{t|Y|^2}
	\;\le\;\sum_{k\ge0}\frac{t^k}{k!}\,\E|Y|^{2k}
	\;\le\;\sum_{k\ge0}\frac{t^k(2Ck)^k}{k!}
	\;\le\;\sum_{k\ge0}\bigl(2Cet\bigr)^k ,
\end{align}
which converges as soon as $t<\varepsilon_0:=1/(2Ce)$.  Therefore
\begin{align}\label{eq:anc-bmp-pf}
	\E e^{t|Y|^2}\le C_t\ \ (0<t<\varepsilon_0:=1/(2Ce)),
	\qquad
	\E e^{s|Y|}\le C_s\ \ (s\in\mathbb R),
\end{align}
the second by Young's inequality ($s|Y|\le t|Y|^2+s^2/(4t)$) from the first; both uniformly in $N$, in the bulk energy $E$ and in
$0<\eta\le\tilde\eta$; this is part (a) of the proposition.  By stationarity, \eqref{eq:anc-bmp} holds for $H_u$ at every $u$ and
every deterministic $z$ in the bulk with $\operatorname{Im}z\le\tilde\eta$, and $N\ge N_0$
puts $r_0=N^{-1/4+2\varepsilon}$ below $\tilde\eta$, so every height used below is admissible.  In particular the bound holds at heights $N\eta$ of order one (both
at $w\asymp N^{-1}$ and on the height-$\eta/2$ Cauchy circles of item (ii) below), since
\eqref{eq:anc-loclaw} is valid for all $0<\eta\le\tilde\eta$.  The bound is applied only at
deterministic times and deterministic points $z$, inside integrals evaluated by Fubini's theorem, while the stopping
times of step (iv) localise the martingale.

\textbf{It\^o along characteristics.}  Apply Lemma~\ref{lem:anc-ito}: along any characteristic
\eqref{eq:anc-char} the exact identity \eqref{eq:anc-exact} holds, with the martingale $M$ and its
brackets \eqref{eq:anc-brackets}, \eqref{eq:anc-realbracket}.  Only the geometry of the
characteristic is still needed here.
The height decreases at speed $-\dd\eta/\dd t=-\operatorname{Im}\dot z=|\operatorname{Im}m|+\eta/2$,
which lies in $[c,C]$ in the bulk for $\eta\le3r_0$; the
horizontal speed is $\operatorname{Re}\dot z=\operatorname{Re}m-\frac x2=O(\eta)$, so the horizontal
displacement over a time $O(r)$ is $O(r^2)$.

\textbf{The four terms.}  Fix $r_b\ge w$ and $r_a\le3r$ and run a characteristic from height $r_a$
down to $r_b$; by the change of variables $\dd t=\dd\eta/(|\operatorname{Im}m|+\eta/2)$ and the
definition of $\nu$,
\begin{align}\label{eq:anc-nu}
	\nu(\dd\eta):=\frac{\dd\eta}{N\eta^2\bigl(|\operatorname{Im}m|+\eta/2\bigr)}
	\quad\text{on }[w,3r] .
\end{align}
The mass of $\nu$ is bounded by an explicit constant, and that constant fixes how small $\theta_0$
must be. The function
$(x,\eta)\mapsto|\operatorname{Im}m(x+i\eta)|$ is continuous and strictly positive on the compact
set $[-2+\kappa_0/2,2-\kappa_0/2]\times[0,3r_0]$, which contains the characteristics (they move
horizontally by $O(r^2)$ and reach height $3r$), equalling $\pi\rho_{\mathrm{sc}}(x)>0$ at $\eta=0$;
let $c_{\kappa_0}>0$ denote its minimum there. Then, using $w\ge c/N$,
\begin{align}\label{eq:anc-nu-mass}
	\|\nu\|
	\;\le\;\frac1{c_{\kappa_0}N}\int_w^{3r}\frac{\dd\eta}{\eta^2}
	\;\le\;\frac1{c_{\kappa_0}Nw}
	\;\le\;\frac1{c\,c_{\kappa_0}}\;=:\;\nu_{\max} ,
\end{align}
uniformly in $x$, $w$ and $r$ in the stated ranges. Every exponential-moment condition below
reads $s\,\nu_{\max}<\varepsilon_0$, and $\theta_0$ is chosen accordingly at the end of the proof.

The four terms are now estimated, all on the stationary law at each time:
\begin{enumerate}
\item[\textup{(i)}] $\int N|g-m|^2\,\dd t=\int|Y|^2\,\dd\nu$, so by
\eqref{eq:jensen-finite-random} and \eqref{eq:anc-bmp},
$\E e^{s\int|Y|^2\dd\nu}\le\sup_z\E e^{s\|\nu\||Y(z)|^2}\le C$ whenever
$s\,\nu_{\max}<\varepsilon_0$, by \eqref{eq:anc-nu-mass};
\item[\textup{(ii)}] by Cauchy's estimate on the circle $|\zeta-z|=\eta/2$ (on which
$\operatorname{Im}\zeta\ge\eta/2$, so $|g-m|(\zeta)=|Y(\zeta)|/(N\operatorname{Im}\zeta)\le
2|Y(\zeta)|/(N\eta)$),
$|(g-m)'(z)|\le\frac2\eta\,\average_{|\zeta-z|=\eta/2}|g-m|(\zeta)\le\frac4{N\eta^2}\average|Y(\zeta)|$,
hence $\int|(g-m)'|\,\dd t\le4\int\average|Y|\,\dd\nu$, and $\E e^{s\int\average|Y|\dd\nu}\le C_s$
for every $s$ (Jensen's inequality, twice, once for $\nu$ and once for the uniform
probability measure on each circle, then the second bound of \eqref{eq:anc-bmp} at each
$\zeta$, which holds for every $s\in\R$);
\item[\textup{(iii)}] $\int|m'|\,\dd t=O(r)$, deterministic;
\item[\textup{(iv)}] by \eqref{eq:anc-realbracket},
$\langle\operatorname{Re}M\rangle\le\langle M,\bar M\rangle
=2\int\frac{|\operatorname{Im}g|}\eta\dd t\le2\int\frac{|\operatorname{Im}m|+\ |g-m|}\eta\dd t
\le2\log(r_a/r_b)+2\int|Y|\,\dd\nu$.
\end{enumerate}
For (iv), let
$\tau_n:=\inf\{t:\ |\operatorname{Re}M_t|\vee\langle\operatorname{Re}M\rangle_t\ge n\}$, both
quantities being attached to the \emph{real} continuous local martingale $\operatorname{Re}M$, so
that $\tau_n$ is a well-defined stopping time, $\tau_n\uparrow\infty$ by continuity, and
$(\operatorname{Re}M)^{\tau_n}$ is bounded.  The stopped stochastic exponential
$e^{2s(\operatorname{Re}M)^{\tau_n}-2s^2\langle\operatorname{Re}M\rangle^{\tau_n}}$ is a nonnegative
local martingale starting at $1$, and it is bounded by $e^{2(|s|+s^2)n}$, since both stopped
processes are bounded by $n$, hence a true supermartingale; at the fixed horizon,
$\E e^{2s(\operatorname{Re}M)^{\tau_n}_{t_{\mathrm f}}-2s^2\langle\operatorname{Re}M\rangle_{t_{\mathrm f}}^{\tau_n}}\le1$.
Letting $n\to\infty$ and passing to the limit by Fatou's lemma,
$\E e^{2s\operatorname{Re}M_{t_{\mathrm f}}-2s^2\langle\operatorname{Re}M\rangle_{t_{\mathrm f}}}\le1$, and Cauchy--Schwarz gives
$\E e^{s\operatorname{Re}M}\le\bigl(\E e^{2s^2\langle\operatorname{Re}M\rangle}\bigr)^{1/2}
\le C_s(r_a/r_b)^{2s^2}$, the last factor using the sub-Gaussian bound of type (ii) for
$\int|Y|\,\dd\nu$ (\eqref{eq:jensen-finite-random} for the finite measure $\nu$, then
$\E e^{s|Y|}\le C_s$ from \eqref{eq:anc-bmp}, valid for every $s\in\R$), not (i). Each estimate uses the one-time marginals plus Fubini, the joint law in time entering at
the martingale step (iv), which uses the supermartingale property of the exponential, proved for a localised
version and then obtained by Fatou's lemma.

\textbf{Matching at a common time.}  Fix bulk $x$, $w\le r\le r_0$ and a time $t_{\mathrm f}\ge t_1$;
stationarity makes $t_{\mathrm f}$ irrelevant. Let $t_1$, $z^1=x_1+ir$ and $z^2=x_2+ir_2$ be the
duration and the two starting points given by Lemma~\ref{lem:anc-geometry}, so that both
characteristics live in one fixed bulk compact, $r_2\in[r,3r]$, and \eqref{eq:anc-seg} holds; in
particular the heights swept lie in $[w,3r]$, which is the range on which the measure
\eqref{eq:anc-nu} and its mass bound \eqref{eq:anc-nu-mass} were defined. Subtracting the
two exact identities
\eqref{eq:anc-exact}, both starting on the same matrix $H_{t_{\mathrm f}-t_1}$,
\begin{align}\label{eq:anc-match}
	\operatorname{Re}\mathcal L_{N,t_{\mathrm f}}(x+iw)-\operatorname{Re}\mathcal L_{N,t_{\mathrm f}}(x+ir)
	=D+\bigl(\operatorname{Re}M^1-\operatorname{Re}M^2\bigr)+\bigl(\mathrm{Err}^1-\mathrm{Err}^2\bigr),
	\\
	D:=\operatorname{Re}\mathcal L_{N,t_{\mathrm f}-t_1}(z^1)
	-\operatorname{Re}\mathcal L_{N,t_{\mathrm f}-t_1}(z^2)
	, \notag
\end{align}
where $\mathcal L_{N,t}$ is $\mathcal L_N$ computed on the matrix $H_t$, and $\mathrm{Err}^j$
collects the terms (i)--(iii) along characteristic $j$. By
Lemma~\ref{lem:anc-geometry}(d),
$|D|\le\int_{[z^1,z^2]}N|g-m|\,|\dd\zeta|=\int_{[z^1,z^2]}\frac{|Y|}{\operatorname{Im}\zeta}\,|\dd\zeta|$
is an integral of $|Y|$ against a positive measure of mass at most $3$ by \eqref{eq:anc-seg}, a
bound that does not depend on $x$, $w$, $r$ or $N$. Hence
$\E e^{\pm sD}\le C_s$ for every $s\in\R$, by \eqref{eq:jensen-finite-random} with that measure and
the linear exponential moments of \eqref{eq:anc-bmp}, which hold for all $s$, so that no
smallness is needed for this piece. Likewise
$\langle\operatorname{Re}M^2\rangle\le2\log3+2\int|Y|\dd\nu=O(1)$ in exponential moment and
$\langle\operatorname{Re}M^1\rangle\le2\log(r/w)+2\int|Y|\dd\nu$.

\textbf{H\"older.}  Since
$X^{(w)}(x)-X^{(r)}(x)=-\tfrac12\operatorname{Re}\bigl[\mathcal L_{N,t_{\mathrm f}}(x+iw)-
\mathcal L_{N,t_{\mathrm f}}(x+ir)\bigr]$, \eqref{eq:anc-match} exhibits
$\pm\theta_0[X^{(w)}-X^{(r)}](x)$ as $\frac{\theta_0}2$ times a sum of the five pieces $D$,
$\operatorname{Re}M^1$, $\operatorname{Re}M^2$, $\mathrm{Err}^1$, $\mathrm{Err}^2$, each
$\mathrm{Err}^j$ being in turn the sum of the three terms (i)--(iii). H\"older's inequality in its
equal-exponent tower form ($\E e^{\theta S}\le\prod_j(\E e^{n\theta S_j})^{1/n}$ for
$S=\sum_jS_j$), applied with $n=5$ and then with $n=3$ inside each $\mathrm{Err}^j$,
reduces the claim to exponential moments of the top-level pieces at exponent $\frac52\theta_0$ and
of the error terms at exponent $\frac{15}2\theta_0$. Those two numbers, and the three constants
they are weighed against, are
\begin{align}\label{eq:anc-constants}
	\varepsilon_0=\frac1{2Ce},\qquad
	\nu_{\max}=\frac1{c\,c_{\kappa_0}},\qquad
	\theta_0<\min\Bigl\{\tfrac14,\,\frac{2\varepsilon_0}{15\,\nu_{\max}}\Bigr\},
	\qquad
	C_0:=\tfrac{25}2\theta_0^2 .
\end{align}
The condition on $\theta_0$ comes from term (i): at exponent $\frac{15}2\theta_0$ it requires
$\frac{15}2\theta_0\,\nu_{\max}<\varepsilon_0$ by \eqref{eq:anc-nu-mass}; (ii), (iv) and $D$ have
exponential moments of every order, and (iii) is deterministic. It depends on the constant $C$ of
\eqref{eq:anc-loclaw}, on the bulk parameter $\kappa_0$ through $c_{\kappa_0}$, and on the constant
$c$ in $w\ge c/N$, each fixed independently of $N$, $x$, $w$ and $r$. With $\theta_0$ so chosen, $\E e^{\frac{15}2\theta_0\int|Y|^2\dd\nu}\le C$ by (i), the
$\average|Y|$ sub-pieces are bounded by (ii) at the same exponent, and the $|m'|$ sub-piece is
deterministic by (iii); the martingale pieces give, by (iv),
$\E e^{\frac52\theta_0\operatorname{Re}M^1}\le C(r/w)^{2(\frac52\theta_0)^2}=C(r/w)^{C_0}$ (whose
$1/5$-th power is at most $C(r/w)^{C_0}$ since $r/w\ge1$), and
$\operatorname{Re}M^2$ contributes $O(1)$. Hence
$\E e^{\pm\theta_0[X^{(w)}-X^{(r)}](x)}\le C(r/w)^{C_0}$, uniformly in bulk $x$,
$w\le r\le r_0$ and $N$.
\end{proof}

\begin{remark}
\eqref{eq:Ew} is a one-point, two-height, non-sharp bound, valid at all heights
$w\le r\le N^{-1/4+2\varepsilon}$ including $Nw$ of order one, with polynomial growth $(r/w)^{C_0}$
in place of sharp variance constants. Only the finiteness of $C_0$ enters the applications:
the choice \eqref{eq:anc-shellconst} accommodates any finite $C_0$ in the penalty exponents $a,a'$ by
increasing $\gamma'$ and the finite-difference order $k$.
\end{remark}

\section{Estimates for the fixed-temperature lower bound}
\label{app:F-estimates}

This appendix proves Lemmata~\ref{lem:moving-eig}, \ref{lem:cond-density}, \ref{lem:reference-point},
\ref{lem:upper-field} and \ref{lem:shell-events}.

\begin{proof}[Proof of Lemma~\textup{\ref{lem:moving-eig}}]
\textbf{(a) Geometry of $U$ relative to $\Gamma_N$.}  On $\Omega_N$ the gaps satisfy
$b-a\le CN^{-2/3+\varepsilon}$ (Lemma~\ref{lem:far-field} rigidity, edges included), so
$9\rho\le CN^{-2/3+\varepsilon}\le\eta_N/4$ for $N$ large. Every $t\in\bar D(c,9\rho)$ has
$|\operatorname{Im}t|\le9\rho\le\eta_N/4$ and
$\operatorname{Re}t\in[-2-h_N-9\rho,\,2+h_N+9\rho]$, at distance $\ge1$ from the left vertical side
$\operatorname{Re}z=-4$ and $\ge\delta_K-h_N-9\rho\ge\delta_K/2\ge\eta_N$ from the right vertical
side $\operatorname{Re}z=2+\delta_K$ (for $N$ large); so $\bar D(c,9\rho)$ lies at distance
$\ge\eta_N-9\rho\ge\eta_N/2$ from $\Gamma_N$, and $\operatorname{Re}t\ge-3$ on $\bar D(c,9\rho)$.

\textbf{(b) The representation.}  As a function of the eigenvalues, $Z_N$ is the spherical integral
$\int_{\mathcal S_N(\sqrt N)}\exp\bigl(\beta\sum_j\lambda_j\sigma_j^2\bigr)\dd\omega_N(\sigma)$ in the
eigenbasis of $M$, entire in each eigenvalue and bounded on compact sets. Hence $f_i$ is entire in $t$. For
$t$ real in $(a,b)$ the configuration $(\lambda_1,\dots,t,\dots,\lambda_N)$ has
$\lambda_1^{(t)}=\lambda_1$. Hence $\Gamma_N$ meets $(-\infty,\lambda_1^{(t)})$ exactly at
$x_c=-4$. The closed-contour representation of Lemma~\ref{lem:branch}(iii) (with
Lemma~\ref{lem:contour-appendix}(iii), since $\operatorname{Re}\beta\ge0$ by \eqref{eq:anc-wlog}) gives
\eqref{eq:anc-frep} at $t=s\in(a,b)$. Replacing $\lambda_i$ by $s$ multiplies $F_N$ by
$((z-\lambda_i)/(z-s))^{1/2}$. The ray term $\mathcal J_{\rm ext}(-4)$ evaluated at the new
configuration equals the second term of \eqref{eq:anc-frep} at $t=s$, since for $x\le-4<s$ the
powers $(\lambda_k-x)^{-1/2}$ and $(s-x)^{-1/2}$ are real and positive. We now extend both terms
holomorphically to $U$. For the contour term, for every $z\in\Gamma_N$ the factor $z-t\ne0$ on
$U$. We fix the branch explicitly. For $z\in\Gamma_N$ and $t\in U$ we have
$|t-c|<9\rho\le\eta_N/4<\eta_N/2<\operatorname{dist}(c,\Gamma_N)\le|z-c|$, so we may set
\begin{align}
	\Bigl(\frac{z-\lambda_i}{z-t}\Bigr)^{1/2}
	:=\Bigl(\frac{z-\lambda_i}{z-c}\Bigr)^{1/2}
	 \Bigl(1-\frac{t-c}{z-c}\Bigr)^{-1/2}.
\end{align}
The first factor is the one carried by \eqref{eq:anc-frep} at $t=c$, the ratio of the two principal
half-powers; their jumps across $x_c$ cancel, so it is continuous on the closed curve $\Gamma_N$, as
it must be, $\frac{z-\lambda_i}{z-c}$ having winding number
$\operatorname{Ind}_{\Gamma_N}(\lambda_i)-\operatorname{Ind}_{\Gamma_N}(c)=0$ about the origin. The
second factor takes values in $\{|\omega-1|<1\}$, which does not wind about the origin either, so
its principal power is holomorphic in $t$ and is given by the binomial series. The product is
jointly continuous on $\Gamma_N\times U$ and holomorphic in $t$, and for real $t\in U\cap(a,b)$ it
agrees with the branch of \eqref{eq:anc-frep}: both are continuous in $t$, have the same square,
never vanish and agree at $t=c$. Hence, the contour integral is holomorphic on $U$. For the ray term, on $U$
one has $\operatorname{Re}(t-x)=\operatorname{Re}t-x\ge-3-x\ge1>0$ for every $x\le-4$, so the
principal branch $(t-x)^{-1/2}$ is holomorphic in $t$ on $U$, and the integral converges locally
uniformly and absolutely in $t$ (since $|e^{N\beta x}|=e^{Nux}\le1$ for $u\ge0$, $x\le-4$, while
$\lambda_k\ge-3$ and $\operatorname{Re}t\ge-3$ give $|\prod_{k\ne i}(\lambda_k-x)^{-1/2}(t-x)^{-1/2}|\le(-3-x)^{-N/2}$,
integrable on $(-\infty,-4]$ for $N\ge3$). Thus $\mathfrak J_i$ is holomorphic on $U$. On the nonempty open interval $U\cap(a,b)$ (recall $c\in(a,b)$),
$\mathfrak J_i$ agrees with $f_i$. By the identity theorem,  they agree on the connected set $U$.
These steps use $\operatorname{dist}(t,\Gamma_N)>\eta_N/2$ and $\operatorname{Re}t\ge-3$ on $U$,
both provided by (a).

\end{proof}
\begin{proof}[Proof of Lemma~\textup{\ref{lem:cond-density}}]
\textbf{The conditional density.}  The joint eigenvalue density of the disorder is proportional to
$\prod_{j<k}|\lambda_j-\lambda_k|\,e^{-\frac N4\sum_j\lambda_j^2}$, so conditioning on
$\lambda_{-i}$ leaves $q(t)\propto\prod_{k\ne i}|t-\lambda_k|\,e^{-Nt^2/4}
=(t-a)(b-t)R(t)$ on $(a,b)$.

\textbf{Small gaps.}  Lemma~\ref{lem:min-gap} gives $\min_j(\lambda_{j+1}-\lambda_j)\ge N^{-5}$
outside a set of probability at most $CN^{-2}$, and $\max_l|\lambda_l|\le3$ holds on $\Omega_N$;
hence the inclusion and the bound on $\P(\mathcal M_{-i}^c)$ stated in the lemma. Dropping the
two gaps adjacent to $\lambda_i$ from the minimum leaves $\mathcal M_{-i}$ in
$\sigma(\lambda_{-i})$, and the two bounds of \eqref{eq:anc-cond} are proved on it.

Let $t_\star$ be a point where $q$ attains its maximum. On $\mathcal M_{-i}$, for $t\in(a,b)$,
$|(\log R)'(t)|\le\frac N2|t|+\sum_{|k|\ge2}|t-\lambda_{i+k}|^{-1}\le 2N+N\cdot N^{5}$: for
$k\ge2$, $|t-\lambda_{i+k}|\ge\lambda_{i+2}-\lambda_{i+1}$, and for $k\le-2$,
$|t-\lambda_{i+k}|\ge\lambda_{i-1}-\lambda_{i-2}$, both gaps at indices other than $i-1$ and $i$.
Hence $\Lambda(b-a)\le N^7$, using $b-a\le6$ on $\mathcal M_{-i}$. Any bound polynomial in $N$
would do here, since in \eqref{eq:anc-cond} the factor $1+\Lambda(b-a)$ multiplies
$e^{-N^\varepsilon/C}$.
We bound $q(t_\star)$ by a local argument around $t_\star$. Put $L:=b-a$, $m:=\frac{a+b}2$ and
$\ell:=\min\{L/8,\Lambda^{-1}\}$ (with $\Lambda^{-1}:=\infty$ if $\Lambda=0$). The factor
$p(t):=(t-a)(b-t)$ is concave and symmetric about $m$, with $p\le L^2/4$. If $|t_\star-m|\le L/4$,
let $J:=[t_\star-\ell,t_\star+\ell]$; it lies in $[a,b]$ because
$t_\star+\ell\le m+L/4+L/8<m+L/2=b$ and $t_\star-\ell\ge m-3L/8>a$, and $|t-m|\le\frac38L$ on $J$,
so $p(t)\ge\frac7{64}L^2\ge\frac7{16}p(t_\star)$ there. If $t_\star<m-L/4$, then
$m-t_\star>L/4>\ell$, so $J:=[t_\star,t_\star+\ell]\subset[a,m]$, on which $p$ is nondecreasing and
$p(t)\ge p(t_\star)$. The case $t_\star>m+L/4$ is symmetric, with
$J:=[t_\star-\ell,t_\star]\subset[m,b]$. In all cases $J\subset[a,b]$ and $|J|\ge\ell$. On
$J$ we also have $R(t)\ge e^{-\Lambda|t-t_\star|}R(t_\star)\ge e^{-1}R(t_\star)$, so
$q(t)\ge c\,q(t_\star)$. Hence $1=\int_a^bq\ge c\,\ell\,q(t_\star)$, and
\begin{align}
	\sup_{(a,b)}q\;\le\;C\ell^{-1}\;\le\;C\bigl((b-a)^{-1}+\Lambda\bigr).
\end{align}
Therefore
$\P(\lambda_i\in B_i\mid\lambda_{-i})\le\sup q\cdot|B_i|\le C(1+\Lambda(b-a))|B_i|/(b-a)$, which
is \eqref{eq:anc-cond}; on $\mathcal G_i$ it is at most $\epsilon_N$.
\end{proof}

\begin{proof}[Proof of Lemma~\textup{\ref{lem:reference-point}}]
On $\Omega_N$ the counting error is
$\kappa_N:=\sup_x\bigl|N^{-1}\mathcal N_N(x)-\int_{-\infty}^x\rho_{\mathrm{sc}}\bigr|\le N^{-1+\varepsilon}$
(since $\Omega_N\subset\Omega_{N,K}^{(F)}$ and Step~1 of the proof of Lemma~\ref{lem:contour-appendix}
includes Lemma~\ref{lem:bulk-rigidity}), so
$n:=\#\{\lambda_j\in[x_0-w,x_0+2w]\}\le C(1+N^\varepsilon)$. There are at most $n$
eigenvalues in $[x_0,x_0+w]$; hence they partition this interval into at most $n+1$ subintervals, one of length $\ge\frac{w}{n+1}$. Its midpoint
$x_0'\in[x_0,x_0+w]$ is at distance $\ge\frac{w}{2(n+1)}$ from every eigenvalue in $[x_0,x_0+w]$
(the endpoints of the subinterval are eigenvalues or $x_0$, $x_0+w$). Every other eigenvalue $\lambda$
lies outside $[x_0,x_0+w]$, say $\lambda<x_0$ (the case $\lambda>x_0+w$ is symmetric). If the left
endpoint of the subinterval is an eigenvalue $\lambda'$, then $\lambda<x_0\le\lambda'<x_0'$ and
$|x_0'-\lambda|>|x_0'-\lambda'|$. If the left endpoint is $x_0$, then $|x_0'-\lambda|>x_0'-x_0$. In
both cases, $|x_0'-\lambda|$ exceeds half the length of the subinterval. So every eigenvalue is at
distance $\ge\frac{w}{2(n+1)}\ge\frac{w}{4(n+1)}$ from $x_0'$, as stated. Then, $x_0'\in(-2,2)$ for $N$ large, and
Lemma~\ref{lem:far-field} with $I=\varnothing$ and $\varsigma:=\min\{\frac12,\frac12\operatorname{dist}(x_0,\{\pm2\})\}\in(0,1)$ applies at $t=x_0'$: its \eqref{eq:far-field}
holds simultaneously on $\mathcal R_N(\varepsilon)$ for \emph{every} $t\in[-2+\varsigma,2-\varsigma]$, so it holds at the
random $x_0'$. Write, $d_j:=|x_0'-\lambda_j|$ and,
from the exact identity $|x_0'+iw-\lambda_j|^2=(x_0'-\lambda_j)^2+w^2$,
\begin{align}
	\log A_w(x_0')=Nu x_0'-\frac v{\varrho_0}-\frac12\sum_j\log|x_0'-\lambda_j|
	-\frac14\sum_j\log\Bigl(1+\frac{w^2}{(x_0'-\lambda_j)^2}\Bigr),
\end{align}
where the last term lowers $\log A_w(x_0')$, so for the lower bound the nonnegative sum in it
must be bounded from above. For the first three terms, Lemma~\ref{lem:far-field} gives
$\sum_j\log|x_0'-\lambda_j|\le N\!\int\!\log|x_0'-y|\rho_{\mathrm{sc}}(y)\dd y
+N^{3\varepsilon}
=N(\frac{x_0'^2}4-\frac12)+N^{3\varepsilon}$, using
$\int\log|x-t|\rho_{\mathrm{sc}}(t)\dd t=\frac{x^2}4-\frac12$ on $(-2,2)$, so
$Nu x_0'-\frac N2(\frac{x_0'^2}4-\frac12)=N\psi(x_0')\ge N\varphi_M-Nw^2/8=N\varphi_M-O(1/N)$
($\psi'(x_0)=0$ and $|x_0'-x_0|\le w$). We next bound the nonnegative sum
$\sum_j\log\bigl(1+w^2/(x_0'-\lambda_j)^2\bigr)$: its far part, over $|x_0'-\lambda_j|>w$, is
$\le\sum_{m\ge0}C(2^m+N^\varepsilon)2^{-2m}\le CN^\varepsilon$, since the dyadic shell
$|x_0'-\lambda_j|\in[2^mw,2^{m+1}w)$ contains at most $C(2^m+N^\varepsilon)$ eigenvalues by
$\kappa_N\le N^{-1+\varepsilon}$ (uniformly in $x_0'\in[x_0,x_0+w]$); the near part has $O(1+N^\varepsilon)$
eigenvalues within $w$ of $x_0'$, each contributing
$\log(1+w^2/d_j^2)\le\log\bigl(1+4(n+1)^2\bigr)\le C\log(n+1)\le C\varepsilon\log N$ by the choice
of $x_0'$, so $\le C(1+N^\varepsilon)\varepsilon\log N$. Collecting,
$\log A_w(x_0')\ge N\varphi_M-\frac12N^{3\varepsilon}-CN^\varepsilon\log N-\frac v{\varrho_0}-O(\frac1N)
\ge N\varphi_M-N^{3\varepsilon}$ for $N$ large, which is \eqref{eq:anc-target}.
\end{proof}

\begin{proof}[Proof of Lemma~\textup{\ref{lem:upper-field}}]
We compare the heights $w$ and $\eta_N$, writing $A_{\eta_N}(x):=|F_N(x+i\eta_N)|$ and $d_j:=|x-\lambda_j|$.
\begin{align}
	\log A_w(x)-\log A_{\eta_N}(x)
	=Nv(\eta_N-w)+\textstyle\sum_j\tfrac14\log\frac{d_j^2+\eta_N^2}{d_j^2+w^2}
	\;\le\;C(N\eta_N+N^\varepsilon)\log N ,
\end{align}
since $|Nv(\eta_N-w)|\le N|v|\eta_N$, each remaining term is $\le\log(\eta_N/w)\le C\log N$, and
$\le\frac{\eta_N^2}{2d_j^2}$ once
$d_j\ge\eta_N$, while on $\Omega_N$ the counting bound $\#\{j:d_j\le s\}\le C(Ns+N^\varepsilon)$
holds for $s\ge\eta_N$ (from $\kappa_N\le N^{-1+\varepsilon}$): the $j$ with $d_j<\eta_N$
contribute $\le C(N\eta_N+N^\varepsilon)\log N$, and the dyadic shells
$d_j\in[2^m\eta_N,2^{m+1}\eta_N)$, $m\ge0$, contribute
$\le\sum_{m\ge0}C(N2^{m+1}\eta_N+N^\varepsilon)\frac{\eta_N^2}{(2^m\eta_N)^2}
\le C(N\eta_N+N^\varepsilon)$. Then apply Lemma~\ref{lem:contour-appendix}(iv) on the
height-$\eta_N$ line: $|\frac1N\sum_j\log(x+i\eta_N-\lambda_j)-\int\log(x+i\eta_N-t)\rho_{\mathrm{sc}}\dd t|
\le CN^{-1/2}$ for $x\in I$. Since
$\operatorname{Re}\int\log(x+i\eta_N-t)\rho_{\mathrm{sc}}\dd t=\int\log|x-t|\rho_{\mathrm{sc}}\dd t+O(\eta_N)$ and
$|Nv\eta_N|\le CN^{1/2+\varepsilon}$, this gives \eqref{eq:anc-upperfield}.
On $[-2,2]$, $\tilde\psi=\psi$ (both equal $ux-\frac{x^2}8+\frac14$), whose maximum over $[-2,2]$
is $\varphi_M$ at $x_0=4u$; on $[-4,-2]$, $\tilde\psi'=u-\frac12m_{\mathrm{sc}}(x)\ge u\ge0$ since
$m_{\mathrm{sc}}(x)<0$, so $\tilde\psi$ is increasing and
$\tilde\psi(x)\le\psi(-2)\le\varphi_M$; on $[2,2+\delta_K]$ we argue by monotonicity. There
$\tilde\psi'=u-\frac12m_{\mathrm{sc}}(x)$, and $m_{\mathrm{sc}}$ decreases on $[2,\infty)$ from $m_{\mathrm{sc}}(2)=1$. By the choice of $\delta_K$ in Lemma~\ref{lem:contour-appendix},
$m_{\mathrm{sc}}(x)\ge m_{\mathrm{sc}}(2+\delta_K)>2u_K\ge2u$ on $[2,2+\delta_K]$, so
$\tilde\psi'\le-\frac{c_\beta}2$ throughout, with $c_\beta:=m_{\mathrm{sc}}(2+\delta_K)-2u>0$; hence $\tilde\psi$ is
decreasing there and
\begin{align}\label{eq:anc-rightedge}
	\tilde\psi(x)\;\le\;\psi(2)-\tfrac{c_\beta}2(x-2)\;\le\;\varphi_M-\tfrac{c_\beta}2(x-2)
	\qquad(2\le x\le2+\delta_K),
\end{align}
using $\psi(2)\le\varphi_M$ since $\varphi_M-\psi(2)=2(u-\frac12)^2\ge0$.
Since also $\varphi_M-\psi(-2)=\frac18(2+x_0)^2>0$ and $\varphi_M-\psi(2)=2(u-\frac12)^2>0$, this
proves the second statement.
\end{proof}

\begin{proof}[Proof of Lemma~\textup{\ref{lem:shell-events}}]
Write $r:=r_l$, so $w\le r\le r_0$. Chernoff on \eqref{eq:Ew} gives
$\P\bigl(\pm[X^{(w)}-X^{(r)}](x)\ge T\bigr)\le C(r/w)^{C_0}e^{-\theta_0T}$
for $T>0$, uniformly in the bulk point $x$ and in $w\le r\le r_0$.
$\P(\mathcal A_l)\le Ce^l\cdot C(r/w)^{C_0}e^{-\theta_0al}
\le Ce^{(1+C_0-\theta_0a)l}$, by the union over the at most $Ce^l$ cells meeting the shell (here
$r=r_l$, so $(r/w)^{C_0}\le e^{(l+1)C_0}$);
$\P(\mathcal A'_l)\le C(r/w)^{C_0}e^{-\theta_0a'l}
\le Ce^{(C_0-\theta_0a')l}$. Both are
$\le Ce^{-\delta l}$ by the choice $\theta_0a>1+C_0+\delta$ and
$\theta_0a'>C_0+\delta$.
For $\mathcal B_l$ and $\mathcal C_l$ we use $|\partial_xX^{(\eta)}|\le|Y|/(2\eta)$. For a left
endpoint $x_m$ of a cell meeting $\mathcal S_l$,
$|X^{(r)}(x_m)-X^{(r)}(x_0)|\le\int|Y|\,\dd\nu$ with $Y$ at height $r$ and
$\nu:=\frac1{2r}\mathbf 1_{[x_0\wedge x_m,\,x_0\vee x_m]}\,\dd s$, of mass
$\|\nu\|=\frac{|x_m-x_0|}{2r}\le1$; similarly
$\sup_{y\in c_m}|X^{(w)}(y)-X^{(w)}(x_m)|\le\int|Y|\,\dd\nu$ with $Y$ at height $w$ and
$\nu:=\frac1{2w}\mathbf 1_{c_m}\,\dd s$, of mass $\frac12$. In both cases
\eqref{eq:jensen-finite-random} and \eqref{eq:anc-bmp} with $s=1$ give
$\E e^{\int|Y|\,\dd\nu}\le\sup_\sigma\E e^{|Y(\sigma)|}\le C_1$, so by Markov's inequality each of the
at most $Ce^l$ events in the union defining $\mathcal B_l$, respectively $\mathcal C_l$, has
probability at most $C_1e^{-dl}$. Hence $\P(\mathcal B_l)+\P(\mathcal C_l)\le Ce^{(1-d)l}\le Ce^{-\delta l}$
by the choice $d>1+\delta$.
\end{proof}

\section{Analytic lemmata for the nonvanishing argument}
\label{app:nonvanishing-lemmata}

This appendix proves Lemma~\ref{lem:continuity} and Lemmata~\ref{lem:product-growth},
\ref{lem:fourier-support} and \ref{lem:upper-line} of \S\ref{sec:anc-nonvanishing}. The proof of
Lemma~\ref{lem:continuity} uses the following transfer
of atoms under vague convergence.

\begin{lemma}[Atom convergence under vague limits]\label{lem:atoms}
Let $\mu_n\to\mu$ vaguely, with integer-valued Radon measures on $\mathbb R$, let $B=[a,b]$ with
$\mu(\{a,b\})=0$. Then for all large $n$, $\mu_n(B)=\mu(B)$, and the ordered atoms of $\mu_n$ in
$B$, counted with multiplicity, converge to those of $\mu$.
\end{lemma}

\begin{proof}
Vague convergence gives, via Urysohn functions in $C_c$,
$\limsup_n\mu_n(F)\le\mu(F)$ for compact $F$ and $\liminf_n\mu_n(G)\ge\mu(G)$ for relatively
compact open $G$. Let $r_1<\dots<r_l$ be the distinct atoms of $\mu$ in $B$, with multiplicities
$m_j$. Choose $\varepsilon>0$ so small that the intervals $I_j=[r_j-\varepsilon,r_j+\varepsilon]$
are disjoint, carry no other mass, and $I_j\subset(a,b)$ for interior $r_j$ (for $r_j=a$ or $b$
this is void since $\mu(\{a,b\})=0$; then $r_j$ is not an atom). Then
$\mu_n(I_j)\to m_j$ by the two bounds applied to $I_j$ and its interior. The set
$B\setminus\bigcup_j(r_j-\varepsilon,r_j+\varepsilon)$ is compact with $\mu$-mass $0$, so
$\mu_n$ of it is eventually $0$ (integer values and $\limsup\le0$). Hence eventually exactly
$m_j$ atoms of $\mu_n$ lie in each $I_j$ and none elsewhere in $B$, so $\mu_n(B)=\mu(B)$
eventually; since $\varepsilon$ is arbitrary, the ordered atoms converge.
\end{proof}

\begin{proof}[Proof of Lemma~\textup{\ref{lem:continuity}}]
\textbf{(a) Atoms.}  Let $M(\mu)<\infty$ be as in Step~1 of \S\ref{sec:anchor-proof} (the larger
modulus of the second atoms beyond $\pm1$), and choose $M'>\max(M(\mu),T/2)$ with
$\mu(\{\pm M'\})=0$. By Lemma~\ref{lem:atoms} applied to $B=[-M',M']$ and to the blocks
$[-M',-1]$, $[-1,1]$, $[1,M']$ (whose endpoints carry no $\mu$-mass), for $\mu_n\to\mu$ and $n$
large, $\mu_n$ has as many atoms as $\mu$ in each block, and the ordered atoms converge. As $\mu$ is
simple, the index sets $\mathcal I(\mu_n)$ and $\mathcal I(\mu)$ correspond, and for each
$i\in\mathcal I(\mu)$ the atoms $p_{i-1},p_i,p_{i+1}$ of $\mu_n$ converge to those of $\mu$.
\textbf{(b) Inner map.}
$(R,p,\tau,\tilde h)\mapsto G_T^\pm(\tau,\tilde h)$, the difference
functional \eqref{eq:anc-gdiff}, is jointly continuous, and
$|G(R)-G(R')|\le C_{T}\sup|R-R'|$ uniformly in $p,\tau,\tilde h$ on compacts. The integrands
$(s\pm i-p)^{1/2}(s\pm i-\cdot)^{-1/2}$ are uniformly bounded and equicontinuous on compacts,
since $\operatorname{Im}(s\pm i-p)=\pm1$, so $s\pm i-p$ never meets the cut. The difference
$\Delta^k_{\tilde h}$ in $\tau$ is a finite signed sum of translates. The same holds for the
lower line, whose field $L(s)=\overline{R(s)}e^{2i(v/\varrho_0)s}$ depends continuously on $R$.
\textbf{(c) Sup over a moving domain.}  At $\tilde h=0$ the difference $\Delta^k_0$ is
$\sum_{j=0}^k(-1)^{k-j}\binom kj$ times the same translate, hence $0$, so $G^\pm_{T,i}$ extends
jointly continuously to $\tilde h=0$ with value $0$. The sup of $|G^\pm_{T,i}|$ over the domain in
\eqref{eq:anc-phiK} therefore equals its sup over the closure
$\mathcal K(a,b):=\{(\tau,\tilde h):\ 0\le\tilde h\le\frac1k,\ [\tau,\tau+k\tilde h]\subset[a,b]\}$
with $[a,b]:=[p_{i-1},p_{i+1}]\cap[-T/2,T/2]$. This interval is nondegenerate and its endpoints
depend continuously on $(p_{i-1},p_{i+1})$, since the gap meets $[-1,1]$ and $\pm T/2$ are not
atoms; hence $\mathcal K(a,b)$ is compact and Hausdorff-continuous in $(p_{i-1},p_{i+1})$, and the
sup of a jointly continuous function over a Hausdorff-continuous family of compacts is continuous.
\textbf{(d) Max and min over gaps.}  By (a), $\mathcal I$ is locally constant near such a $\mu$, and
each gap's endpoints converge; so the maximum and the minimum over $\mathcal I$ are continuous.
Finally, $R\mapsto N_1(R)=\sup_{|s|\le1}|R(s)|$ is continuous on $C([-2T,2T])$ (since $T\ge2$) and
strictly positive at $R$, so dividing by $N_1(R)$ preserves continuity.
Combining (a)--(d), the map is continuous at every such $(\mu,R)$.
\end{proof}

\begin{proof}[Proof of Lemma~\textup{\ref{lem:product-growth}}]
Write $D:=D_\mu$, and let
\begin{align}
	\log|H(\zeta)|\;:=\;\frac12\int_{\mathbb R}
	\bigl(\operatorname{Re}\tfrac1{x-\zeta}-\tfrac1x\bigr)D(x)\dd x
	\qquad(\operatorname{Im}\zeta\ne0)
\end{align}
be the symmetric compensated product, so that $\log|H(\bar\zeta)|=\log|H(\zeta)|$. By
\eqref{eq:anc-Hdef}, $\log|H_+(\zeta)|=\log|H(\zeta)|+c_\mu$ on the upper half-plane and
$\log|H_-(\zeta)|=\log|H_+(\bar\zeta)|=\log|H(\zeta)|+c_\mu$ on the lower one, with
$c_\mu:=\frac12\int(\frac1x-\operatorname{Re}\frac1{x-i})D\,\dd x=\frac12\int\frac{D(x)}{x(x^2+1)}\dd x$,
which is finite because $D(x)=-x$ near $0$ (see below) and by \eqref{eq:anc-Dreg} at infinity. It
therefore suffices to show $|\log|H(\zeta)||\le C|\zeta|^\alpha\log|\zeta|$ for
$|\operatorname{Im}\zeta|\ge1$, $|\zeta|\ge2$, and $\log|H(-iY)|=o(Y)$: since
$\log R\le C_{\alpha'}R^{\alpha'-\alpha}$, the first gives (i) for $|\zeta|\ge2$, and on the compact
set $\{|\operatorname{Im}\zeta|\ge1,\ |\zeta|\le2\}$ the functions $\log|H_\pm|$ are continuous,
hence bounded; the second gives (ii) by the symmetry of $H$.
For $0<x<p_1$, where $p_1$ is the first point of $\mu$ in $(0,\infty)$, one has
$\mathcal N_\mu(x)=0$ and hence $D(x)=-x$, which cancels the $1/x$ singularity of
$\operatorname{Re}\tfrac1{x-\zeta}-\tfrac1x$: indeed $(\operatorname{Re}\tfrac1{x-\zeta}-\tfrac1x)D(x)\to1$
as $x\downarrow0$, so the integrand extends continuously through $0$. On the negative side,
for $p_{-1}<x<0$ with $p_{-1}$ the first point of $\mu$ in $(-\infty,0)$, one has
$\mathcal N_\mu(x)=0$ (no atom between $x$ and $0$) and so $D(x)=-x$ once more, giving the
identical cancellation as $x\uparrow0$.

\textbf{Global bound for (i).}  Combining the two kernel terms,
$\operatorname{Re}\bigl(\tfrac1{x-\zeta}-\tfrac1x\bigr)
=\operatorname{Re}\frac{\zeta}{x(x-\zeta)}
=\frac{\operatorname{Re}(\zeta x)-|\zeta|^2}{x|x-\zeta|^2}$, and with
$\sigma:=\operatorname{Re}\zeta$, $\eta:=|\operatorname{Im}\zeta|\ge1$,
$|\operatorname{Re}(\zeta x)-|\zeta|^2|=|\sigma(x-\sigma)-\eta^2|
\le|\sigma||x-\sigma|+\eta^2$. Write $R:=|\zeta|\ge2$ and
$\varrho_\mu:=\operatorname{dist}(0,\operatorname{supp}\mu)$, positive by the hypothesis
$0\notin\operatorname{supp}\mu$, and split, using
$|D(x)|\le C_\mu(1+|x|)^\alpha$:
\begin{enumerate}
\item[\textup{(1)}] $|x|>2R$: $|x-\zeta|\ge|x|/2$ and $|\sigma(x-\sigma)-\eta^2|\le R|x|+R^2\le2R|x|$.
The integrand is $\le C C_\mu R\,|x|^{\alpha-2}$, and
$\int_{|x|>2R}R\,|x|^{\alpha-2}\dd x\le CR^{\alpha}$ (here $\alpha<1$ enters).
\item[\textup{(2)}] For $\varrho_\mu\le|x|\le2R$ with $|x-\sigma|>2\eta$:
$(1+|x|)^\alpha\le(1+\varrho_\mu^{-1})^\alpha|x|^\alpha=C'_\mu|x|^\alpha$, and
the bounds $\frac{|x-\sigma|}{(x-\sigma)^2+\eta^2}\le\frac1{|x-\sigma|}$ and
$\frac{\eta^2}{(x-\sigma)^2+\eta^2}\le1$ give
$|\operatorname{Re}\frac{\zeta}{x(x-\zeta)}|\le\frac1{|x|}\bigl(\frac{|\sigma|}{|x-\sigma|}+1\bigr)$.
The $+1$ term integrates to $\le C(\mu)\int_{\varrho_\mu\le|x|\le2R}|x|^{\alpha-1}\dd x\le C(\mu)R^{\alpha}$, and the
$\frac{|\sigma|}{|x||x-\sigma|}$ term to
$\le C(\mu)|\sigma|\int_{\varrho_\mu\le|x|\le2R,\,|x-\sigma|>2\eta}\frac{|x|^{\alpha-1}}{|x-\sigma|}\dd x
\le C(\mu)R^{\alpha}\log R$ (splitting into $|x|\le|\sigma|/2$, $|x|\ge2|\sigma|$ and $|\sigma|/2<|x|<2|\sigma|$),
the logarithm being attained when $\sigma\asymp R$ and $\eta$ is bounded.
\item[\textup{(3)}] Near $0$ and near the vertical $|x-\sigma|\le2\eta$: on the origin side
($|x|<\varrho_\mu$, and more generally where $\mathcal N_\mu(x)=0$) the cancellation $D(x)=-x$
gives a bounded integrand, a contribution $O_\mu(1)$ in $\zeta$. On the rest of the strip (where $|x|\ge\varrho_\mu$), write
$y:=x-\sigma$. If $|\sigma|\ge4\eta$ then $|x|\asymp|\sigma|$ throughout the strip (as
$2\eta\le|\sigma|/2$), $(1+|x|)^\alpha\le CR^\alpha$, and the two numerator terms give
\begin{align}
	\frac{|\sigma||y|}{|x|(y^2+\eta^2)}(1+|x|)^\alpha\le\frac{C|y|R^{\alpha}}{y^2+\eta^2},
	\qquad
	\frac{\eta^2}{|x|(y^2+\eta^2)}(1+|x|)^\alpha\le\frac{C\eta^2R^{\alpha}}{|\sigma|(y^2+\eta^2)},
\end{align}
with $\int_{|y|\le2\eta}\frac{|y|\dd y}{y^2+\eta^2}\le\log5$ and
$\int_{|y|\le2\eta}\frac{\eta^2\dd y}{y^2+\eta^2}\le2\pi\eta$, so both contributions are
$\le CR^{\alpha}$ (the second since $\eta\le|\sigma|$); if $|\sigma|<4\eta$ then
$|x-\zeta|\ge\eta\ge R/\sqrt{17}$, so the crude bound
$|\operatorname{Re}\frac{\zeta}{x(x-\zeta)}|\le\frac{R}{|x||x-\zeta|}\le\frac C{|x|}$ together with
$(1+|x|)^\alpha\le C'_\mu|x|^\alpha$ on $|x|\ge\varrho_\mu$ gives
$\int_{\varrho_\mu\le|x|\le6\eta}C(\mu)|x|^{\alpha-1}\dd x\le C(\mu)R^{\alpha}$ over the rest of the strip.
\end{enumerate}
Altogether $|\log|H(\zeta)||\le CR^{\alpha}\log R$ for $|\operatorname{Im}\zeta|\ge1$, $R\ge2$.

\textbf{Part (ii).}  At $\zeta=-iY$ the kernel is exact:
$\operatorname{Re}\bigl(\tfrac1{x+iY}-\tfrac1x\bigr)=\frac{x}{x^2+Y^2}-\frac1x
=-\frac{Y^2}{x(x^2+Y^2)}=:k_Y(x)$, so $\log|H(-iY)|=\frac12\int k_Y(x)D(x)\dd x$ with
$|k_Y(x)|=\frac{Y^2}{|x|(x^2+Y^2)}$. With $|D(x)|\le\delta|x|+C_\delta$ (from
$|D|\le C_\mu(1+|x|)^\alpha$, $\alpha<1$, for any $\delta>0$): on the origin side the
cancellation $D(x)=-x$ turns the integrand into $\frac{Y^2}{x^2+Y^2}$, bounded and integrable over
the fixed neighbourhood (a contribution depending on the configuration only); on the rest,
\begin{align}
	\int\frac{Y^2}{|x|(x^2+Y^2)}\bigl(\delta|x|+C_\delta\bigr)\dd x
	\;\le\;\pi\delta Y\;+\;2C_\delta Y^2\int_{\varrho_\mu}^{\infty}\frac{\dd x}{x(x^2+Y^2)}
	\;\le\;\pi\delta Y+C_\delta\log Y ,
\end{align}
the last integral being $\le C\log Y/Y^2$ (substitute $x=Yt$). Choosing $\delta\to0$ gives
$\log|H(-iY)|=o(Y)$.
\end{proof}

\begin{proof}[Proof of Lemma~\textup{\ref{lem:fourier-support}}]
\textbf{1. A cutoff multiplier at scale $y$.}  Fix $\chi\in C^\infty$ with $0\le\chi\le1$, $\chi=1$ on
$(-\infty,1]$ and $\chi=0$ on $[2,\infty)$, put $g(\eta):=\chi(\eta)e^{\eta}$ and, for
$y\ge1$, $m_y(\xi):=g(y\xi)$. Then $g\in\mathcal S$: it equals
$e^{\eta}$ for $\eta\le1$, so it and all its derivatives decay exponentially as $\eta\to-\infty$,
and it vanishes for $\eta\ge2$. The cutoff scales with $y$, which keeps the
bound of step 3 polynomial: $m_y(\xi)=e^{y\xi}$ on $\{\xi\le1/y\}$,
while $|m_y|\le e^{2}$ everywhere. By scaling,
$\check m_y(s)=y^{-1}\check g(s/y)$, so for every $A\ge0$
\begin{align}
	\int_{\mathbb R}(1+|s|)^{A}\,\bigl|\check m_y(s)\bigr|\,\dd s
	=\int_{\mathbb R}(1+y|t|)^{A}\,\bigl|\check g(t)\bigr|\,\dd t
	\;\le\;C_A\,y^{A},
\end{align}
since $\check g$ is Schwartz.

\textbf{2. Contour shift.}  For $\varphi\in C_c^\infty(\mathbb R)$ in the frequency variable $\xi$,
let $\widehat V_y\in\mathcal S'$ be the distributional Fourier transform of $s\mapsto V(s-i-iy)$,
so by definition $\langle\widehat V_y,\varphi\rangle=\int_{\mathbb R}V(s-i-iy)\,\widehat\varphi(s)\,\dd s$
with $\widehat\varphi(s)=\int\varphi(\xi)e^{-i\xi s}\dd\xi$. If $\operatorname{supp}\varphi\subset[-R,R]$
then $\widehat\varphi$ is entire with $|\widehat\varphi(s+it)|\le C_Me^{R|t|}(1+|s|)^{-M}$ for every $M$
(Paley--Wiener). The integrand $\zeta\mapsto V(\zeta-i)\widehat\varphi(\zeta+iy)$ is holomorphic on
$\{-y<\operatorname{Im}\zeta<0\}$ and continuous on its closure; by (H2) and the decay of
$\widehat\varphi$ along horizontal lines, the vertical sides of $[-L,L]\times[-iy,0]$ vanish as
$L\to\infty$. Cauchy's theorem therefore shifts the integral from $\operatorname{Im}\zeta=-y$ to
$\operatorname{Im}\zeta=0$, where $\widehat\varphi(s+iy)=\int\varphi(\xi)e^{y\xi}e^{-i\xi s}\dd\xi
=\widehat{(e^{y\cdot}\varphi)}(s)$, giving
$\langle\widehat V_y,\varphi\rangle=\langle\widehat V,e^{y\xi}\varphi\rangle$ for all
$\varphi\in C_c^\infty(\mathbb R)$.

\textbf{3. Convolution identity at depth.}  The smooth functions $m_y$ and
$e^{y\xi}$ agree on the open set $\{\xi<1/y\}$, a neighbourhood of
$\operatorname{supp}\widehat V\subset(-\infty,0]$, so the right side of step 2 equals
$\langle\widehat V,m_y\varphi\rangle$; since $m_y$ is smooth and bounded with
all derivatives bounded, this defines the tempered distribution $m_y\widehat V$. Hence
$\widehat V_y=m_y\widehat V$ on $C_c^\infty$, and so in $\mathcal S'$ by
density.
Taking the inverse Fourier transform gives
$V(\cdot-i-iy)=V(\cdot-i)*\check m_y$ in $\mathcal S'$. Both sides are
continuous functions, so the equality holds pointwise. The exponent $A\ge0$ is that of (H1)--(H2).
By $(1+|s-t|)^{A}\le(1+|s|)^{A}(1+|t|)^{A}$ and the kernel bound of step 1,
\begin{align}
	|V(s-i-iy)|\;\le\;C\!\int_{\mathbb R}(1+|s-t|)^{A}\bigl|\check m_y(t)\bigr|\,\dd t
	\;\le\;C_A\,y^{A}\,(1+|s|)^{A} .
\end{align}

\textbf{4. Evaluation.}  For $Y\ge2$ take $y=Y-1\ge1$ and $s=0$: then
$-i-iy=-i-i(Y-1)=-iY$, so $|V(-iY)|\le C_A(Y-1)^{A}\le C_AY^{A}$.
\end{proof}

\begin{proof}[Proof of Lemma~\textup{\ref{lem:upper-line}}]
\textbf{Growth in the interior.}  The principal branch of $\zeta\mapsto(-i\zeta)^{\gamma'}$ is
holomorphic and zero-free on $\{\operatorname{Im}\zeta>0\}$, with
$|(-i\zeta)^{\gamma'}|=|\zeta|^{\gamma'}$. Hence $h:=H_+\cdot(-i\zeta)^{-\gamma'}$ is holomorphic
on $\{\operatorname{Im}\zeta>1\}$ and continuous on its closure. On the boundary line
$|\zeta|\ge\max(1,|s|)\ge\frac12(1+|s|)$, so $|h|\le2^{\gamma'}C$ there, while
$|h|\le\exp(C|\zeta|^{\alpha})$ inside. Since $\alpha<1$, the Phragm\'en--Lindel\"of principle on the half-plane gives $|h|\le2^{\gamma'}C$
throughout, that is,
\begin{align}
	|H_+(\zeta)|\;\le\;2^{\gamma'}C\,|\zeta|^{\gamma'}\qquad\text{on }\{\operatorname{Im}\zeta\ge1\},
\end{align}
which is the bound used on the arc below.

\textbf{The contour.}  Close the line $\operatorname{Im}\zeta=1$ with the arc
$\Gamma_\rho:=\{i+\rho e^{i\theta}:\ \theta\in[0,\pi]\}$, so that the closed contour
$[-\rho+i,\rho+i]\cup\Gamma_\rho$ lies in $\{\operatorname{Im}\zeta\ge1\}$, where the growth bound
just proved is available. The integrand
$\zeta\mapsto e^{ib_+\zeta}H_+(\zeta)(\zeta-p_i)^{1/2}\Delta^k_{\tilde h,\tau}[(\zeta-\cdot)^{-1/2}]$
is holomorphic in $\{\operatorname{Im}\zeta>1\}$ (its only possible branch points are $p_i$ and
$\tau+j\tilde h$ for $0\le j\le k$, all on $\mathbb R$), so the closed contour integral vanishes for every $\rho$. On the arc,
$|\zeta|\asymp\rho$, $|e^{ib_+\zeta}|=e^{-b_+\operatorname{Im}\zeta}\le1$, $(\zeta-p_i)^{1/2}$ is $O(\rho^{1/2})$, and
$|\Delta^k_{\tilde h}(\zeta-\cdot)^{-1/2}|\le C_k\rho^{-1/2-k}$, so the arc term is
$O(\rho^{1+\gamma'+1/2-1/2-k})=O(\rho^{\gamma'-k+1})\to0$, since $k>\gamma'+1$ makes
$\gamma'-k+1<0$ (the factor $e^{-b_+\operatorname{Im}\zeta}$ only improves this on the arc where
$\operatorname{Im}\zeta$ is large). On $\operatorname{Im}\zeta=1$, $e^{ib_+\zeta}=e^{-b_+}e^{ib_+s}$,
so letting $\rho\to\infty$ gives $e^{-b_+}U=0$, hence $U=0$. Then
$\int_{|s|\le T}=\int_{\mathbb R}-\int_{|s|>T}=-\int_{|s|>T}$. On $|s|>T\ge2$, with $|p_i|,|\tau|\le T/2$
and $0<\tilde h\le\frac1k$, one has $1+|s|\le2|s|$, $|s+i-p_i|\le2|s|$, and $|s+i-\tau'|\ge|s|/4$ for
$\tau'\in[\tau,\tau+k\tilde h]$ (indeed $|\tau'|\le T/2+1$, so $|s-\tau'|\ge|s|/4$ if $T\ge4$ or $|s|>4$,
while $|s+i-\tau'|\ge1\ge|s|/4$ if $|s|\le4$), so the integrand is at most
$C\,C_k2^{\gamma'}|s|^{\gamma'+1/2-1/2-k}=C\,C_k2^{\gamma'}|s|^{\gamma'-k}$, and the tail is
$\le C\,C_k2^{\gamma'}\int_{|s|>T}|s|^{\gamma'-k}\dd s\le C\,C_{k,\gamma'}T^{\gamma'+1-k}$.
\end{proof}

\bigskip

\section{Contour deformation proof for Phase \texorpdfstring{$E$}{E}}
\label{app:contour-E}

This appendix uses, at complex $\beta$, the steepest-descent scheme used at real $\beta$ in
\cite{BaikLee2016}: the saddle $z_\star(\beta)=2\beta+(2\beta)^{-1}$ of the exponent is now a point
of the plane away from the cut, the admissible contour is the confocal ellipse through it, and the
Laplace estimate is made uniform on compacts of $E$. The geometry
(Lemmata~\ref{lem:saddle-E-rigorous}, \ref{lem:contour-E-rigorous}) is an elementary computation with
the Joukowski map; the probabilistic content is the rigidity quoted in
Appendix~\ref{app:technical}, entering only through the uniform approximation of
Lemma~\ref{lem:G-approx-E-rigorous}.

\subsection{Geometry of the saddle point in Phase \texorpdfstring{$E$}{E}}

\begin{lemma}[Uniform separation of the saddle from the cut]
\label{lem:saddle-E-rigorous}
Let $\beta=re^{i\theta}$ with $0<r<\frac12$ and $z_\star(\beta)=2\beta+\frac1{2\beta}$. Then
$z_\star(\beta)$ lies on the confocal ellipse $\{\zeta+\zeta^{-1}:|\zeta|=(2r)^{-1}\}$ with foci
$\pm2$, and every point $z$ of that ellipse satisfies
\begin{align}\label{eq:saddle-sep}
    \dist\bigl(z,[-2,2]\bigr)\;\ge\;\frac{(1-2r)^2}{2r}.
\end{align}
In particular, for every compact $K \Subset E=\{|\beta|<1/2\}$ there is a $\varsigma_K>0$ with
\begin{align}
    \inf_{\beta\in K\setminus\{0\}}\dist\bigl(z_\star(\beta),[-2,2]\bigr)\;\ge\;\varsigma_K .
\end{align}
\end{lemma}

\begin{proof}
Put $\rho:=2r\in(0,1)$. Then
$z_\star(\beta)=\rho e^{i\theta}+\rho^{-1}e^{-i\theta}=(\rho+\rho^{-1})\cos\theta
-i(\rho^{-1}-\rho)\sin\theta$ traces the ellipse $x^2/a^2+y^2/b^2=1$ with
$a:=\rho+\rho^{-1}$, $b:=\rho^{-1}-\rho$; since $a^2-b^2=4$ its foci are $\pm2$. If the nearest point
of $[-2,2]$ is interior, the distance is $|y|=b\sqrt{1-x^2/a^2}$ with $|x|\le2$, minimal at $|x|=2$,
where it equals
\begin{align}
    \frac{b^2}a=\frac{(1-\rho^2)^2}{\rho(1+\rho^2)}\;\ge\;\frac{(1-\rho)^2}\rho .
\end{align}
If it is an endpoint, by symmetry take $2$: with $c=\cos\theta$ and $a^2-b^2=4$ the squared distance is
$D^2(c)=(ac-2)^2+b^2(1-c^2)=4c^2-4ac+4+b^2$ on $c\in[2/a,1]$, and $\frac{\dd}{\dd c}D^2=8c-4a\le0$
there, so the minimum is at $c=1$: $\min D=a-2=(1-\rho)^2/\rho$. Both cases give
\eqref{eq:saddle-sep}.
\end{proof}

\subsection{The small-\texorpdfstring{$\beta$}{beta} regime}

For $\beta$ in a neighbourhood of $0$, the saddle $z_\star(\beta)=2\beta+(2\beta)^{-1}$ recedes to
$\infty$ and the Hessian $G_\beta''(z_\star(\beta))=4\beta^2/(1-4\beta^2)$ degenerates. We
therefore rescale, substituting $z=\zeta/(2\beta)$: this moves the saddle to
$\zeta_\star=1+O(\beta^2)$, where it is uniformly non-degenerate, and the whole regime
$|\beta|\le\delta_E$ is treated by a single steepest-descent estimate.

\begin{lemma}[Small-$\beta$ log-partition function in Phase $E$]\label{lem:E-small-beta}
There exists $\delta_E>0$ with the following property. For every $\varepsilon\in(0,\frac12)$ there are
$c,C>0$ and $N_0$ such that for $N\ge N_0$, with probability at least $1-e^{-cN^{2\varepsilon}}$,
\begin{align}\label{eq:E-small-beta}
    \sup_{|\beta|\le\delta_E}
    \Bigl|\frac1N\log|Z_N(\beta)|-\operatorname{Re}(\beta^2)\Bigr|\le CN^{-1+\varepsilon}.
\end{align}
In particular, almost surely, $\sup_{|\beta|\le\delta_E}|\frac1N\log|Z_N(\beta)|-\operatorname{Re}(\beta^2)|\to0$.
\end{lemma}

\begin{proof}
By Lemma~\ref{lem:branch}(iv) applied to $M$ and to $-M$ (which satisfy the same spectral
estimates), and since $Z_N(0)=1$, it suffices to treat $\operatorname{Re}\beta\ge0$, $\beta\neq0$ (at $\beta=0$ both sides of
\eqref{eq:E-small-beta} vanish); then
\eqref{eq:closed-contour} is available. Work on the event $\{\operatorname{spec}(M)\subset[-3,3]\}$ of
Lemma~\ref{lem:edge}(i), whose complement has probability at most $e^{-cN}$.

Put $w:=2\beta$ and substitute $z=\zeta/w$ in \eqref{eq:closed-contour}. Let
\begin{align}\label{eq:BL-rescaled}
    H_{N,w}(\zeta):=\zeta-\frac1N\sum_{i=1}^N\log(\zeta-w\lambda_i),
    \qquad
    \widehat C_N:=C_N w^{N/2-1},\quad |\widehat C_N|=\frac{\Gamma(N/2)}{2\pi}\Bigl(\frac2N\Bigr)^{N/2-1}.
\end{align}
Only $\operatorname{Re}H_{N,w}(\zeta)=\operatorname{Re}\zeta-\frac1N\sum_i\log|\zeta-w\lambda_i|$ and the
derivatives of $H_{N,w}$ are single-valued; along an arc avoiding the rays $w(-\infty,\lambda_i]$ any
continuous branch may be used. Since $F_N(\zeta/w)^2=w^Ne^{NH_{N,w}(\zeta)}$, along such an arc
$F_N(\zeta/w)=\pm w^{N/2}e^{\frac N2H_{N,w}(\zeta)}$ with a constant sign, and $\dd z=\dd\zeta/w$. The
factor $w^{N/2-1}$ thus combines with $C_N$ into the \emph{$\beta$-free} modulus $|\widehat C_N|$, and
by Stirling,
\begin{align}\label{eq:BL-rescaled-const}
    \frac1N\log|\widehat C_N|=-\frac12+O\Bigl(\frac{\log N}N\Bigr),
    \qquad\text{uniformly in }\beta .
\end{align}

\textbf{A uniform non-degenerate saddle.}  Fix $\delta_E\le\frac1{24}$ and let $0<|w|\le2\delta_E$. The
rescaled eigenvalues $w\lambda_i$ lie in the segment $S_w:=\{tw:|t|\le3\}$, at distance $\ge\frac12-3|w|
\ge\frac14$ from the circle $|\zeta-1|=\frac12$, so $H_{N,w}'$ is analytic in a fixed neighbourhood of
the disc $|\zeta-1|\le\frac12$, where
$H_{N,w}'(\zeta)=1-\frac1N\sum_i(\zeta-w\lambda_i)^{-1}=1-\zeta^{-1}+O(|w|)$. Rouch\'e applied to $1-\zeta^{-1}$ on $|\zeta-1|=\frac12$ gives, for $\delta_E$ small enough,
a unique zero $\zeta_\star=\zeta_\star(w,M)=1+O(|w|)$ of $H_{N,w}'$ in that disc, and
$H_{N,w}''(\zeta_\star)=\frac1N\sum_i(\zeta_\star-w\lambda_i)^{-2}=1+O(|w|)$ is bounded away from $0$.
The saddle is thus \emph{non-degenerate uniformly} in $0<|w|\le2\delta_E$ and in $N$.

\textbf{The contour.}  Let $\mathcal C:=\{\zeta(\theta):=\zeta_\star-1+e^{i\theta}:\ -\pi<\theta\le\pi\}$,
the unit circle through $\zeta_\star=\zeta(0)$. Its centre is $O(|w|)$, so it encloses $S_w$ at
distance $\ge1-C|w|\ge\frac12$. The positively oriented circle $\Gamma:=w^{-1}\mathcal C$ therefore
contains $[\lambda_1,\lambda_N]$ in its interior. The ray $w(-\infty,\lambda_1)$ starts inside
$\mathcal C$ (as $w\lambda_1\in S_w$) and tends to infinity, hence crosses $\mathcal C$; dividing
by $w$ gives a real crossing point $x_c<\lambda_1$, and $\Gamma$ is admissible in
Lemma~\ref{lem:branch}(iii). Put $a_i:=\zeta_\star-1-w\lambda_i$, so $|a_i|\le C|w|$ and
$\operatorname{Re}H_{N,w}(\zeta(\theta))=\operatorname{Re}(\zeta_\star-1)+\cos\theta-\frac1N\sum_i\phi_{a_i}(\theta)$
with $\phi_a(\theta):=\log|e^{i\theta}+a|=\operatorname{Re}\log(1+ae^{-i\theta})$. Since
$\frac{\dd}{\dd\theta}H_{N,w}(\zeta(\theta))|_{\theta=0}=iH_{N,w}'(\zeta_\star)=0$, the terms linear in $\theta$
cancel, and $|\phi_a''|\le C|a|$ gives
\begin{align}\label{eq:small-beta-circle}
    \operatorname{Re}H_{N,w}(\zeta(\theta))-\operatorname{Re}H_{N,w}(\zeta_\star)
    =(\cos\theta-1)+r(\theta),
    \qquad |r(\theta)|\le C|w|\theta^2,
\end{align}
which is $\le-\theta^2/\pi^2$ on $(-\pi,\pi]$ for $\delta_E$ small. The cut crossing $\theta_c$
satisfies $\cos\theta_c\le C|w|$ (verified in the next paragraph), hence stays away from $\theta=0$. Near $\theta=0$,
$H_{N,w}(\zeta(\theta))=H_{N,w}(\zeta_\star)-\frac12H_{N,w}''(\zeta_\star)\theta^2+O(\theta^3)$ with
$\operatorname{Re}H_{N,w}''(\zeta_\star)\ge\frac12$ and $|H_{N,w}''(\zeta_\star)|\le C$, and the
$O(\theta^3)$ uniform, because $H_{N,w}'$ is
analytic within distance $\frac12$ of $\mathcal C$ with bounds independent of $N,w,M$. Setting
$a_{N,w}:=H_{N,w}''(\zeta_\star)$ (so $\operatorname{Re}a_{N,w}\ge\frac12$ and $|a_{N,w}|\le C$
uniformly) and choosing the branch of $a_{N,w}^{-1/2}$ continuously on this compact subset of the
right half-plane, the local Gaussian integral over a fixed small arc $[-\theta_0,\theta_0]$ (avoiding $\theta_c$) is
\begin{align}
	\int_{-\theta_0}^{\theta_0} e^{-\frac N4 a_{N,w}\theta^2+N\,O(\theta^3)}\,ie^{i\theta}\,\dd\theta \;=\; i\sqrt{\frac{4\pi}{N a_{N,w}}}\,\bigl(1+O(N^{-1/2})\bigr),
\end{align}
the cubic remainder giving the relative $O(N^{-1/2})$ error; its modulus is $\asymp N^{-1/2}$ uniformly,
so it does not cancel. The standard Laplace estimate for a single non-degenerate saddle therefore
gives, with two-sided control and no cancellation,
\begin{align}\label{eq:E-saddle-value}
    \frac1N\log\Bigl|\oint_{\mathcal C}e^{\frac N2H_{N,w}(\zeta)}\dd\zeta\Bigr|
    =\frac12\operatorname{Re}H_{N,w}(\zeta_\star)+O\Bigl(\frac{\log N}N\Bigr),
\end{align}
uniformly for $0<|w|\le2\delta_E$, and $|C_N\oint_\Gamma F_N|=|\widehat C_N||\oint_{\mathcal C}e^{\frac
N2H_{N,w}}\dd\zeta|$.

\textbf{The exterior ray.}  In the variable $\zeta$, the bound \eqref{eq:Jext-bound} (second alternative)
reads $|\mathcal J_{\rm ext}(x_c)|\le\frac{4|\widehat C_N|}{N-2}|\zeta_c-w\lambda_N|\,e^{\frac
N2\operatorname{Re}H_{N,w}(\zeta_c)}$, where $\zeta_c=wx_c=\zeta(\theta_c)\in\mathcal C$ lies on the ray
$w(-\infty,\lambda_1)$. That ray points in the direction $-w/|w|$ from a point of $S_w$, so
$e^{i\theta_c}=-w/|w|+O(|w|)$ and $\cos\theta_c\le-\operatorname{Re}w/|w|+C|w|\le C|w|$ because
$\operatorname{Re}w\ge0$. By \eqref{eq:small-beta-circle},
$\operatorname{Re}H_{N,w}(\zeta_c)\le\operatorname{Re}H_{N,w}(\zeta_\star)-1+C|w|
\le\operatorname{Re}H_{N,w}(\zeta_\star)-\frac12$, and $|\zeta_c-w\lambda_N|\le3$. Compared with
\eqref{eq:E-saddle-value}, $\mathcal J_{\rm ext}$ is smaller than the contour term by a factor
$O(N^{-1/2}e^{-N/4})$, so \eqref{eq:E-saddle-value} holds with the left-hand side replaced by
$\frac1N\log(|Z_N(\beta)|/|\widehat C_N|)$, uniformly for $0<|w|\le2\delta_E$, $\operatorname{Re}w\ge0$.

\textbf{Replacing the spectrum by the semicircle.}  Let $H_w(\zeta):=\zeta-\int\log(\zeta-wx)\,
\rho_{\mathrm{sc}}(x)\dd x$ and $D:=\{(\zeta,w):|\zeta-1|\le\frac12,\ |w|\le2\delta_E\}$. For
$(\zeta,w)\in D$ and $x\in[-3,3]$ one has $|\zeta-wx-1|\le\frac34$, so
$f_{\zeta,w}(x):=\log(\zeta-wx)$ (principal branch) is analytic there, with $|f_{\zeta,w}|\le C$,
$|\partial_xf_{\zeta,w}|\le4|w|$ and $|\partial_\zeta f_{\zeta,w}|+|\partial_wf_{\zeta,w}|\le16$. Let
$\phi$ be the clamp of $\R$ onto $[-3,3]$ and
$S_N(\zeta,w):=\frac1N\sum_i f_{\zeta,w}(\phi(\lambda_i))$; on the event of Lemma~\ref{lem:edge}(i),
$H_{N,w}-H_w=-(S_N-\int f_{\zeta,w}\rho_{\mathrm{sc}})$.

\emph{Concentration.} By the Hoffman--Wielandt inequality, the real and imaginary parts of $S_N$
are $(4|w|N^{-1/2})$-Lipschitz functions of $M$ in the Frobenius norm, and $M$ is a linear
function of the i.i.d.\ standard Gaussians $Z_{ij}:=g_{ij}/\sqrt{1+\mathbf 1_{i=j}}$ ($i\le j$) of norm $\sqrt{2/N}$. Gaussian
concentration gives $\P(|S_N-\E S_N|>t)\le4e^{-cN^2t^2}$ at each fixed $(\zeta,w)$.

\emph{Mean.} On the intersection $A$ of the events of Lemma~\ref{lem:edge}(i) and
Lemma~\ref{lem:bulk-rigidity}, both measures are supported in $[-3,3]$ and integration by parts gives
$|S_N-\int f_{\zeta,w}\rho_{\mathrm{sc}}|\le\int_{-3}^3|\partial_xf_{\zeta,w}|\,\kappa_N\le24|w|N^{-1+\varepsilon}$.
Off $A$ both terms are bounded by $C$, and $\P(A^c)\le N^{-1}$, so
$|\E S_N-\int f_{\zeta,w}\rho_{\mathrm{sc}}|\le CN^{-1+\varepsilon}$.

Taking $t=N^{-1+\varepsilon}$, a union bound over a net of $D$ of mesh $N^{-2}$ (at most $CN^{8}$
points), and the derivative bounds on $f_{\zeta,w}$ to pass from the net to $D$, give
\begin{align}
    \sup_{(\zeta,w)\in D}|H_{N,w}(\zeta)-H_w(\zeta)|\le CN^{-1+\varepsilon}
\end{align}
outside an event of probability at most $CN^8e^{-cN^{2\varepsilon}}+e^{-cN}\le e^{-c'N^{2\varepsilon}}$.
The same bound holds for the saddle values, $|H_{N,w}(\zeta_\star)-H_w(\zeta_\star^{\mathrm{sc}})|\le
CN^{-1+\varepsilon}$, by the non-degeneracy just established.

\textbf{Evaluation.}  The deterministic saddle is $\zeta_\star^{\mathrm{sc}}=w\,z_\star=1+w^2$, and by
\eqref{eq:log-stieltjes} with $\sqrt{z_\star^2-4}=w^{-1}-w$ at $z_\star=w+w^{-1}$,
\begin{align}
    \int\log(z_\star-x)\rho_{\mathrm{sc}}(x)\dd x
    =\frac{z_\star^2}4-\frac12-\frac{z_\star\sqrt{z_\star^2-4}}4+\log\frac{z_\star+\sqrt{z_\star^2-4}}2
    =\frac{w^2}2-\log w ,
\end{align}
whence, using $\int\log(\zeta-wx)\rho_{\mathrm{sc}}(\dd x)=\log w+\int\log(z-x)\rho_{\mathrm{sc}}(\dd x)$
at $\zeta=wz$,
$H_w(\zeta_\star^{\mathrm{sc}})=w z_\star-\log w-\bigl(\frac{w^2}2-\log w\bigr)=1+\frac{w^2}2$. Combining this with \eqref{eq:BL-rescaled-const}, \eqref{eq:E-saddle-value} and the exterior-ray bound,
\begin{align}
    \frac1N\log|Z_N(\beta)|
    =-\frac12+\frac12\operatorname{Re}\Bigl(1+\frac{w^2}2\Bigr)
      +O\Bigl(N^{-1+\varepsilon}+\frac{\log N}N\Bigr)
    =\operatorname{Re}(\beta^2)+O\bigl(N^{-1+\varepsilon}\bigr),
\end{align}
uniformly for $0<|\beta|\le\delta_E$, since $w^2/4=\beta^2$. This is \eqref{eq:E-small-beta}; the
almost-sure statement follows by Borel--Cantelli, $e^{-cN^{2\varepsilon}}$ being summable.
\end{proof}

\subsection{Admissible contour through the saddle}

\begin{lemma}[The confocal ellipse through the saddle]
\label{lem:contour-E-rigorous}
Let $0<|\beta|<\frac12$, put $\zeta_\star:=(2\beta)^{-1}$, so $|\zeta_\star|>1$, and let $\Gamma_\beta$ be the
positively oriented confocal ellipse $\{\zeta+\zeta^{-1}:|\zeta|=|\zeta_\star|\}$, parametrised by
\begin{align}
    z(\psi):=\zeta_\star e^{i\psi}+\zeta_\star^{-1}e^{-i\psi},\qquad \psi\in(-\pi,\pi].
\end{align}
\begin{enumerate}
\item[\textup{(i)}] $z(0)=z_\star(\beta)$, $z'(0)=i(1-4\beta^2)/(2\beta)$,
      $G_\beta''(z_\star(\beta))=4\beta^2/(1-4\beta^2)$,
      $\operatorname{Re}G_\beta(z_\star(\beta))=1+2\operatorname{Re}(\beta^2)+\log|2\beta|$, and
      $\dist(\Gamma_\beta,[-2,2])\ge(1-2|\beta|)^2/(2|\beta|)$.
\item[\textup{(ii)}] Along $\Gamma_\beta$, with $G_\beta$ continued continuously in $\psi$,
      \begin{align}\label{eq:ellipse-exact}
          G_\beta(z(\psi))-G_\beta(z_\star(\beta))
          =(e^{i\psi}-1-i\psi)-2\beta^2(e^{-i\psi}-1)^2
          =-\tfrac12(1-4\beta^2)\psi^2+O(\psi^3),
      \end{align}
      and for all $\psi$,
      \begin{align}\label{eq:ellipse-gap}
          \operatorname{Re}G_\beta(z(\psi))-\operatorname{Re}G_\beta(z_\star(\beta))
          \le-(1-4|\beta|^2)(1-\cos\psi).
      \end{align}
\item[\textup{(iii)}] $\Gamma_\beta$ meets $\R$ exactly at $\pm(|\zeta_\star|+|\zeta_\star|^{-1})$. The left
      crossing $x_c:=-(|\zeta_\star|+|\zeta_\star|^{-1})<-2$ is $z(\psi_c)$ with $e^{i\psi_c}=-\beta/|\beta|$;
      hence, if $\operatorname{Re}\beta\ge0$, then $\cos\psi_c\le0$ and
      $\operatorname{Re}G_\beta(x_c)\le\operatorname{Re}G_\beta(z_\star(\beta))-(1-4|\beta|^2)$.
\end{enumerate}
\end{lemma}

\begin{proof}
The Joukowski map $J(\zeta)=\zeta+\zeta^{-1}$ is a conformal bijection of $\{|\zeta|>1\}$ onto
$\C\setminus[-2,2]$, and $m_{\mathrm{sc}}(J(\zeta))=\zeta^{-1}$. Hence
$\frac{\dd}{\dd\zeta}\int\log(J(\zeta)-x)\rho_{\mathrm{sc}}(x)\dd x=\zeta^{-1}(1-\zeta^{-2})$, and since both sides
below behave like $\log\zeta+o(1)$ at infinity,
\begin{align}
    \int\log(J(\zeta)-x)\rho_{\mathrm{sc}}(x)\dd x=\log\zeta+\frac1{2\zeta^2},
    \qquad
    G_\beta(J(\zeta))=2\beta\zeta+\frac{2\beta}\zeta-\log\zeta-\frac1{2\zeta^2}
\end{align}
(with matching continuous branches; this is \eqref{eq:log-stieltjes} in the variable $\zeta$). Then
$\frac{\dd}{\dd\zeta}G_\beta(J(\zeta))=(1-\zeta^{-2})(2\beta-\zeta^{-1})$ vanishes in $|\zeta|>1$ only at
$\zeta_\star$, and $J(\zeta_\star)=z_\star(\beta)$. Substituting $\zeta=\zeta_\star e^{i\psi}$ and using
$2\beta\zeta_\star=1$ gives the identity in \eqref{eq:ellipse-exact}, together with
$G_\beta(z_\star(\beta))=1+2\beta^2-\log\zeta_\star$; Taylor expansion gives the quadratic term, and comparing
it with $\frac12G_\beta''(z_\star)z'(0)^2$, where $z'(0)=i(\zeta_\star-\zeta_\star^{-1})$, gives $G_\beta''(z_\star)$.
For \eqref{eq:ellipse-gap}, $\operatorname{Re}(e^{i\psi}-1-i\psi)=\cos\psi-1$ and
$(e^{-i\psi}-1)^2=-4\sin^2(\psi/2)e^{-i\psi}$, so
$\operatorname{Re}[-2\beta^2(e^{-i\psi}-1)^2]\le8|\beta|^2\sin^2(\psi/2)=4|\beta|^2(1-\cos\psi)$. The
distance bound in (i) is Lemma~\ref{lem:saddle-E-rigorous}. For (iii), $J(\rho e^{i\phi})$ with
$\rho=|\zeta_\star|$ is real iff $\sin\phi=0$; the left crossing is $\zeta_\star e^{i\psi_c}=-\rho$, i.e.\
$e^{i\psi_c}=-\rho/\zeta_\star=-\beta/|\beta|$, so $\cos\psi_c=-\operatorname{Re}\beta/|\beta|$, and
\eqref{eq:ellipse-gap} applies.
\end{proof}

\subsection{Uniform approximation of the random exponent}

\begin{lemma}[Uniform approximation near the Phase-$E$ contours]
\label{lem:G-approx-E-rigorous}
Let $K \Subset E$ be compact with $0\notin K$, put $d_K:=\min_{\beta\in K}(1-2|\beta|)^2/(2|\beta|)>0$,
$R_K:=\max_{\beta\in K}(2|\beta|+(2|\beta|)^{-1})+d_K$, and
$\Omega_K:=\{z:\dist(z,[-2,2])\ge d_K/2,\ |z|\le R_K\}$, a compact set containing the
$d_K/2$-neighbourhood of every $\Gamma_\beta$, $\beta\in K$ (Lemma~\ref{lem:contour-E-rigorous}(i)).
The difference $G_{N,\beta}-G_\beta$ does not depend on $\beta$. For every $\varepsilon\in(0,1)$ there exist
constants $c_K,C_{K,\varepsilon}>0$ and $N_0=N_0(K,\varepsilon)$ such that for all $N\ge N_0$,
\begin{align}
    \P\left(
        \sup_{z\in\Omega_K}
        |G_{N,\beta}(z)-G_\beta(z)|
        >
        C_{K,\varepsilon}N^{-1/2+\varepsilon}
    \right)
    \le
    e^{-c_K N^\varepsilon}.
\end{align}
\end{lemma}

\begin{proof}
Set $h_K:=\min(d_K/4,1)$. On the event $\operatorname{spec}(M)\subset[-2-h_K,2+h_K]$ (Lemma~\ref{lem:edge}(i)), the difference
$G_{N,\beta}-G_\beta$ is analytic and single-valued on a neighbourhood of $\Omega_K$ and tends to $0$ at
infinity (see the discussion after Lemma~\ref{lem:branch}). Since $\Omega_K$ is at distance at least
$d_K/2$ from the cut,
\begin{align}\label{eq:mN-omegaK}
    \sup_{z\in\Omega_K}
    |m_N(z)-m_{\mathrm{sc}}(z)|
    \le
    C_{K,\varepsilon}N^{-1+\varepsilon}
\end{align}
with probability at least $1-e^{-c_KN^\varepsilon}$. The exponential rate in \eqref{eq:mN-omegaK} is
not the rate of Theorem~\ref{thm:local-law}, which is only $1-N^{-D}$; at a distance bounded below
from the spectrum it comes from Gaussian concentration instead, as follows.

Let $\phi$ be the $1$-Lipschitz map equal to the identity on $[-2-h_K,2+h_K]$ and constant
outside it, and put $\tilde M:=\phi(M)$ and $\tilde m_N(z):=\frac1N\operatorname{tr}(z-\tilde M)^{-1}=\frac1N\sum_i(z-\phi(\lambda_i))^{-1}$. Then
$\dist(z,\operatorname{spec}(\tilde M))\ge d_K/4$ for every $z\in\Omega_K$, whatever $M$ is, and
$\tilde M=M$ on the event of Lemma~\ref{lem:edge}(i), whose complement has probability at most
$e^{-c(h_K)N}$. Fix $z\in\Omega_K$. Since $x\mapsto(z-\phi(x))^{-1}$ is $(d_K/4)^{-2}$-Lipschitz on $\R$,
the Hoffman--Wielandt inequality makes $\tilde m_N(z)$ a $(N^{-1/2}(d_K/4)^{-2})$-Lipschitz function of
$M$ in the Frobenius norm, and $M$ depends on the i.i.d.\ standard Gaussians
$Z_{ij}=g_{ij}/\sqrt{1+\mathbf 1_{i=j}}$ ($i\le j$) through a linear map of norm $\sqrt{2/N}$, so the
real and imaginary parts of $\tilde m_N(z)$ are Lipschitz functions of those Gaussians with constant at
most $CN^{-1}d_K^{-2}$. Gaussian concentration therefore gives
\begin{align}
    \P\bigl(|\tilde m_N(z)-\E\tilde m_N(z)|>t\bigr)\le4e^{-cd_K^{4}N^{2}t^{2}} .
\end{align}
On the intersection of the events of
Lemma~\ref{lem:edge}(i) and Lemma~\ref{lem:bulk-rigidity}, whose complement has probability at most
$N^{-1}$, $M=\tilde M$, so $\tilde m_N=m_N$, and the Kolmogorov bound $\kappa_N\le N^{-1+\varepsilon}$
gives, uniformly in $z\in\Omega_K$ at distance $\ge d_K/2$ from the support
$[-2,2]$, writing $f_z(t)=(z-t)^{-1}$ with $\|f_z'\|_\infty\le Cd_K^{-2}$,
$|m_N(z)-m_{\mathrm{sc}}(z)|\le C_Kd_K^{-2}N^{-1+\varepsilon}$. Since $\tilde m_N$ is deterministically bounded
on $\Omega_K$ ($|\tilde m_N|\le4/d_K$, $|m_{\mathrm{sc}}|\le C$ with no exception) and the complement of
that event has probability at most $N^{-1}$,
$|\E\tilde m_N(z)-m_{\mathrm{sc}}(z)|\le C'_{K,\varepsilon}N^{-1+\varepsilon}$. Setting
$C_{K,\varepsilon}:=3C'_{K,\varepsilon}$, Gaussian concentration around
$\E\tilde m_N(z)$ with $t=C'_{K,\varepsilon}N^{-1+\varepsilon}$ makes the deviation probability at most
$4e^{-c_KN^{2\varepsilon}}$ at the fixed $z$. Finally, $|\tilde m_N'(z)|\le(d_K/4)^{-2}$ on
$\Omega_K$, so evaluating on a net of $CN^{2}$ points of $\Omega_K$ and taking a union bound gives
\eqref{eq:mN-omegaK} for $\tilde m_N$, the factor $CN^{2}$ being absorbed by
$e^{-c_KN^{2\varepsilon}}$; on the event of Lemma~\ref{lem:edge}(i) it is a statement about $m_N$.

Fix the reference point $z_0:=R_K\in\Omega_K$, which lies to the right of $2+d_K$. Since
\begin{align}
    G_{N,\beta}'(z)-G_\beta'(z)
    =
    -(m_N(z)-m_{\mathrm{sc}}(z)),
\end{align}
we may write
\begin{align}
    G_{N,\beta}(z)-G_\beta(z)
    =
    G_{N,\beta}(z_0)-G_\beta(z_0)
    -
    \int_{z_0}^z
    \bigl(
        m_N(\zeta)-m_{\mathrm{sc}}(\zeta)
    \bigr)\,\dd\zeta.
\end{align}
The reference term is controlled in the same way via the clamped function $x\mapsto\log(z_0-\phi(x))$
(giving $|G_{N,\beta}(z_0)-G_\beta(z_0)|\le C_{K,\varepsilon}N^{-1+\varepsilon}$ outside an event of
probability $\le4e^{-c_KN^{2\varepsilon}}$), and the integration paths can be taken inside the
connected compact set $\Omega_K$ with length bounded in terms of $K$. Therefore,
\begin{align}
    \sup_{z\in\Omega_K}
    |G_{N,\beta}(z)-G_\beta(z)|
    \le
    C_{K,\varepsilon}N^{-1+\varepsilon}
\end{align}
on the intersection of the event of \eqref{eq:mN-omegaK}, the reference-point event and that of
Lemma~\ref{lem:edge}(i), whose
complement has probability at most $e^{-c_KN^\varepsilon}+4e^{-c_KN^{2\varepsilon}}+e^{-c(h_K)N}\le e^{-c_K'N^\varepsilon}$
(using $\varepsilon<1$);
a fortiori the weaker bound stated in the lemma holds with that probability.
\end{proof}

\subsection{Laplace asymptotics in Phase \texorpdfstring{$E$}{E}}

We prove Proposition~\ref{prop:free-energy-E} in full here: the two-sided estimate derived below
gives both the uniform upper bound in its statement and, via \eqref{eq:E-twosided}, the uniform
nonvanishing lower bound and the zero-freeness.
\begin{proof}[Proof of Proposition~\ref{prop:free-energy-E}]
Write $K=K_0\cup K_1$ where $K_0:=\{\beta\in K:|\beta|\le\delta_E\}$ and
$K_1:=\{\beta\in K:|\beta|\in[\delta_E,\tfrac12-\delta_3]\}$ for a small $\delta_3>0$. On $K_0$, the
statement is Lemma~\ref{lem:E-small-beta}. It remains to treat $K_1$, on which $0\notin K_1$ and
$\dist(K_1,\partial E)>0$, so the hypotheses of Lemma~\ref{lem:contour-E-rigorous} hold.

By Lemma~\ref{lem:branch}(iv), applied to $M$ and to $-M$, we may replace $K_1$ by
$(K_1\cup-K_1)\cap\{\operatorname{Re}\beta\ge0\}$, again a compact subset of $E\setminus\{0\}$, and assume
$\operatorname{Re}\beta\ge0$. Let $d_K$, $\Omega_K$ be as in Lemma~\ref{lem:G-approx-E-rigorous} for this set,
$h_K:=\min(d_K/4,1)$ and $\epsilon_N:=C_{K,\varepsilon}N^{-1/2+\varepsilon}$. Work on the event on which
$\operatorname{spec}(M)\subset[-2-h_K,2+h_K]$ (Lemma~\ref{lem:edge}(i)) and
$\sup_{\Omega_K}|G_{N,\beta}-G_\beta|\le\epsilon_N$ (Lemma~\ref{lem:G-approx-E-rigorous}); its complement has
probability at most $e^{-c_KN^\varepsilon}$. The probability estimate uses only the macroscopic confinement of
the spectrum, which the contour encloses, so the exponential rate is that of
Lemma~\ref{lem:G-approx-E-rigorous}. All constants below depend only on $K$
and $\varepsilon$.

\textbf{The random saddle.} Every disc of radius $d_K/2$ centred on some $\Gamma_\beta$ lies in $\Omega_K$, so
by Cauchy's estimates $|G_{N,\beta}^{(k)}-G_\beta^{(k)}|\le C\epsilon_N$, $k=1,2,3$, on the
$d_K/4$-neighbourhood of $\Gamma_\beta$, where moreover $G_{N,\beta}^{(k)}$ and $G_\beta^{(k)}$ are bounded
($G_{N,\beta}'=2\beta-m_N$). By Lemma~\ref{lem:contour-E-rigorous}(i), $|G_\beta''(z_\star(\beta))|$ is
bounded away from $0$ on $K_1$, so there is $\rho_K\in(0,d_K/4)$ with $|G_\beta'(z)|\ge
c|z-z_\star(\beta)|$ on the disc $B(z_\star(\beta),\rho_K)$. By Rouch\'e's theorem, for $N$ large
$G_{N,\beta}'$ has exactly one zero $z_\star^N$ in this disc, and $\tau_N:=z^N_\star-z_\star(\beta)$ satisfies
$|\tau_N|\le C\epsilon_N$.

\textbf{The contour.} Let $\Gamma^N_\beta:=\Gamma_\beta+\tau_N$, parametrised by $z_N(\psi):=z(\psi)+\tau_N$. It
is a convex closed curve whose interior contains $[-2-h_K,2+h_K]\supset[\lambda_1,\lambda_N]$, so it
meets $\R$ in exactly two points, one of which, $x^N_c$, lies in $(-\infty,\lambda_1)$; it is admissible
in Lemma~\ref{lem:branch}(iii), and $Z_N(\beta)=C_N\oint_{\Gamma^N_\beta}F_N(z)\,\dd z+\mathcal
J_{\rm ext}(x^N_c)$. Since $|G_\beta'|\le2|\beta|+1$ off $[-2,2]$, \eqref{eq:ellipse-gap} and the approximation give, for all
$\psi$,
\begin{align}\label{eq:E-gap-random}
    \operatorname{Re}G_{N,\beta}(z_N(\psi))-\operatorname{Re}G_{N,\beta}(z^N_\star)
    \le-(1-4|\beta|^2)(1-\cos\psi)+C\epsilon_N .
\end{align}

\textbf{Laplace asymptotics.} The first $\psi$-derivative of $G_{N,\beta}(z_N(\psi))$ vanishes at $\psi=0$,
and the second equals $G_{N,\beta}''(z^N_\star)z'(0)^2=:-b_N$ with $b_N=(1-4\beta^2)+O(\epsilon_N)$ by
Lemma~\ref{lem:contour-E-rigorous}(i); note $\operatorname{Re}(1-4\beta^2)\ge1-4|\beta|^2$. Fix
$\psi_0\in(0,\pi/3)$, depending on $K$, such that the cubic Taylor remainder is at most half of
$\frac14\operatorname{Re}b_N\psi^2$ on $|\psi|\le\psi_0$. The arc $|\psi|\le\psi_0$ does not contain the
crossing (see below), and along it
$F_N(z_N(\psi))=F_N(z^N_\star)\exp\{-\frac N4b_N\psi^2+N\,O(|\psi|^3)\}$. The standard Laplace estimate
gives
\begin{align}
    \int_{-\psi_0}^{\psi_0}F_N(z_N(\psi))z'(\psi)\,\dd\psi
    =F_N(z^N_\star)\,z'(0)\Bigl(\frac{4\pi}{Nb_N}\Bigr)^{1/2}\bigl(1+O(N^{-1/2})\bigr),
\end{align}
while by \eqref{eq:E-gap-random} the rest of $\Gamma^N_\beta$ contributes at most
$C|F_N(z^N_\star)|e^{-\frac N2[(1-4|\beta|^2)(1-\cos\psi_0)-C\epsilon_N]}$. Since $|z'(0)|$ and $|b_N|$ are
bounded above and below, $|F_N(z^N_\star)|=e^{\frac N2\operatorname{Re}G_{N,\beta}(z^N_\star)}$, and
$\operatorname{Re}G_{N,\beta}(z^N_\star)=\operatorname{Re}G_\beta(z_\star(\beta))+O(\epsilon_N)$,
\begin{align}
    \frac1N\log\Bigl|\oint_{\Gamma^N_\beta}F_N(z)\,\dd z\Bigr|
    =\frac12\operatorname{Re}G_\beta(z_\star(\beta))+O\Bigl(\frac{\log N}N+\epsilon_N\Bigr).
\end{align}

\textbf{The exterior ray.} The point $x^N_c-\tau_N\in\Gamma_\beta$ has real part $<-2$ and imaginary part
$O(\epsilon_N)$, so it equals $z(\psi)$ with $|\psi-\psi_c|\le C\epsilon_N$; by
Lemma~\ref{lem:contour-E-rigorous}(iii), $1-\cos\psi\ge1-C\epsilon_N$ (in particular $|\psi|>\psi_0$). By
\eqref{eq:E-gap-random} and \eqref{eq:Jext-bound} (second alternative, with $\lambda_N-x^N_c\le C$),
$|\mathcal J_{\rm ext}(x^N_c)|\le\frac{C|C_N|}N\exp\bigl\{\frac N2\operatorname{Re}
G_{N,\beta}(z^N_\star)-\frac N2(1-4|\beta|^2)+CN\epsilon_N\bigr\}$, which is exponentially smaller
than the contour term. Hence, uniformly on $K_1$,
\begin{align}
    \frac1N\log|Z_N(\beta)|=\frac1N\log|C_N|+\frac12\operatorname{Re}G_\beta(z_\star(\beta))
    +O\Bigl(\frac{\log N}N+N^{-1/2+\varepsilon}\Bigr),
\end{align}
and $\frac12\operatorname{Re}G_\beta(z_\star(\beta))=\operatorname{Re}(\beta^2)+\frac12+\frac12\log|2\beta|$ by
Lemma~\ref{lem:contour-E-rigorous}(i).

By \eqref{eq:C-N-asymptotics}, $\frac1N\log|C_N|=-\frac12-\frac12\log|2\beta|+O(\log N/N)$,
uniformly on $K_1$. Adding the two
contributions, the terms $\pm\frac12$ and $\pm\frac12\log|2\beta|$ cancel exactly and
\begin{align}
    \frac1N\log|Z_N(\beta)|=\operatorname{Re}(\beta^2)
      +O_K\Bigl(\frac{\log N}N+N^{-1/2+\varepsilon}\Bigr)
\end{align}
uniformly on $K_1$, which is the claimed log-partition function $\Phi_E(\beta)=\operatorname{Re}(\beta^2)$.
Exponentiating this two-sided estimate, and using Lemma~\ref{lem:E-small-beta} (also two-sided) on
$K\cap\{|\beta|\le\delta_E\}$, yields \eqref{eq:E-twosided} and the zero-freeness on $K$. The
exceptional events have probability at most $e^{-c_KN^\varepsilon}$ and
$e^{-cN^{2\varepsilon}}$, which are summable in $N$, so Borel--Cantelli gives the almost-sure
statements, uniformly on $K$.
\end{proof}

\section{Contour deformation proof for Phase \texorpdfstring{$G$}{G}}
\label{app:contour-G}

We follow \cite{BaikLee2016}, with the contour placed at the spectral edge, where the exponent is
maximised; this gives the upper bound (Lemma~\ref{lem:contour-G-rigorous}). For the lower bound the
contour is collapsed onto the cut: the contribution of the topmost gap reduces to a Gamma integral
rather than a Gaussian one (Lemma~\ref{lem:G-peak}), and the main estimate is that the remaining
gaps are exponentially smaller (Lemma~\ref{lem:G-remainder}). The edge regularity event (Lemma~\ref{lem:G-good-event}) gathers the
cited spectral estimates in the form required below, and the deformation
(Lemma~\ref{lem:contour-G-rigorous}) follows from Cauchy's theorem.

\begin{remark}[Branch convention]\label{rem:G-branch}
The branch structure of the integrand $F_N=e^{\frac N2G_{N,\beta}}$ is that of Lemma~\ref{lem:branch}: $F_N$
is analytic on $\C\setminus(-\infty,\lambda_N]$, and its cut set consists of the gaps with an odd number of
eigenvalues to their right together with, for odd $N$, the exterior ray $(-\infty,\lambda_1)$.
Moreover $\operatorname{Re}G_{N,\beta}$ is single-valued off the spectrum. The contours in this appendix and in
Appendix~\ref{app:contour-F} are closed curves admissible in Lemma~\ref{lem:branch}(iii), so the only
term besides the contour integral is the explicit exterior-ray term $\mathcal J_{\rm ext}$.
\end{remark}

Throughout this appendix we fix a compact set
$K\subset G\cap\{u>0\}=\{\beta=u+iv\in\C:\ u>\frac12\}$; an arbitrary compact subset of $G$ splits
into its intersections $K_\pm$ with $\{\pm u>\frac12\}$, and applying the right half-plane results
to $(K_+,M)$ and $(-K_-,-M)$ via Lemma~\ref{lem:branch}(iv) (intersecting the two events) yields the
general case. Since $K$ is compact,
\begin{align}\label{eq:varkappaK}
    \varkappa_K:=\min_{\beta\in K}\Bigl(\operatorname{Re}\beta-\tfrac12\Bigr)>0 .
\end{align}

\subsection{Edge contour deformation and localisation}

\begin{lemma}[Edge contour deformation in Phase $G$]
\label{lem:contour-G-rigorous}
Fix $\varepsilon\in(0,1/10)$ and set $h_N:=N^{-2/3+\varepsilon}$, the rigidity window, and
$\rho_N:=2h_N$, the contour offset, strictly larger than the window. Then there are constants
$C_K>0$ such that for every $D>0$ and all $N\ge N_0(D,K,\varepsilon)$ there is an event
$\Omega_{N,K}^{(G)}$ with $\P\bigl((\Omega_{N,K}^{(G)})^c\bigr)\le N^{-D}$ on which the following
hold for every $\beta=u+iv\in K$.

\begin{enumerate}
\item[\textup{(i)}] \textbf{Spectral localisation.}
$\operatorname{spec}(M)\subset[-2-h_N,\,2+h_N]$.

\item[\textup{(ii)}] \textbf{Deformed contour.}
Write $x_\ast:=2$ and $x_{\mathrm{rem}}:=-2$ for the dominant and the remote edge (recall $u>0$), put
$I_N:=[x_{\mathrm{rem}}-\rho_N,\,x_\ast]$, and let
\begin{align}
    \Gamma_{N,\pm}&:=\{x\pm i\rho_N:\ x\in I_N\},
    &\Gamma_{N,\mathrm{dom}}&:=\bigl\{x_\ast+\rho_Ne^{i\theta}:\ |\theta|\le\pi/2\bigr\},
    \\
    \Gamma_{N,\mathrm{rem}}&:=\bigl\{x_{\mathrm{rem}}-\rho_N+it:\ |t|\le\rho_N\bigr\},
    &\Gamma_{N,\beta}^{(G)}&:=\Gamma_{N,+}\cup\Gamma_{N,\mathrm{dom}}\cup\Gamma_{N,-}
      \cup\Gamma_{N,\mathrm{rem}},
\end{align}
so that $\Gamma_{N,\mathrm{dom}}$ is the semicircle of radius $\rho_N$ around the dominant edge,
lying outside the realised spectrum, and $\Gamma_{N,\mathrm{rem}}$ the short vertical segment
at the remote side. Then $\Gamma_{N,\beta}^{(G)}$, oriented counterclockwise, is a closed convex piecewise smooth curve
admissible in Lemma~\ref{lem:branch}(iii): it encloses $[\lambda_1,\lambda_N]$ and meets
$(-\infty,\lambda_1)$ exactly at $x_c:=x_{\mathrm{rem}}-\rho_N$, the midpoint of
$\Gamma_{N,\mathrm{rem}}$. Moreover $\operatorname{dist}(\Gamma_{N,\beta}^{(G)},
\operatorname{spec}(M))\ge h_N$, because the offset $\rho_N=2h_N$ exceeds the rigidity window. On
$\Omega_{N,K}^{(G)}$ the spectrum lies in $[-2-h_N,2+h_N]$. The extreme real point of
$\Gamma_{N,\mathrm{dom}}$ is $x_\ast+\rho_N=2+2h_N$, at distance at least
$h_N$ from the enlarged spectral edge $2+h_N$. The horizontal pieces lie at
imaginary height $\rho_N\ge h_N$ above the enlarged interval. The remote vertical segment is at
transverse distance at least $h_N$.

\item[\textup{(iii)}] \textbf{Contour representation.}
For every $\beta\in K$,
\begin{align}
    Z_N(\beta)
    =
    C_N
    \oint_{\Gamma_{N,\beta}^{(G)}}
    \exp\!\left(\frac N2 G_{N,\beta}(z)\right)\,\dd z
    +
    \mathcal Y_{N,\beta},
\end{align}
where $\mathcal Y_{N,\beta}=\mathcal J_{\rm ext}(x_c)$ is the exterior-ray term of \eqref{eq:closed-contour}
(zero for even $N$) and, with $c_K$ from (v),
\begin{align}
    |\mathcal Y_{N,\beta}|
    \le \frac{2|C_N|}{Nu}\exp\!\Bigl(\frac N2\bigl(f_\beta(x_\ast)-\tfrac12c_K\bigr)\Bigr).
\end{align}

\item[\textup{(iv)}] \textbf{Approximation of the exponent on the horizontal pieces.}
With $f_\beta(x):=2ux-\frac{x^2}4+\frac12$ one has, uniformly in $\beta\in K$ and $x\in I_N$,
\begin{align}
    \operatorname{Re}G_{N,\beta}(x\pm i\rho_N)
    =
    f_\beta(x)
    +
    O_K\!\bigl(N^{-1/3+\varepsilon}\bigr).
\end{align}

\item[\textup{(v)}] \textbf{Edge localisation.}
There are constants $\rho_K,c_K>0$ such that, uniformly in $\beta\in K$, on the horizontal pieces
\begin{align}
    \operatorname{Re}G_{N,\beta}(x\pm i\rho_N)
    &\le f_\beta(x_\ast)-c_K
    &&\text{if }|x-x_\ast|\ge\rho_K,
    \tag{a}\\
    \operatorname{Re}G_{N,\beta}(x\pm i\rho_N)
    &\le f_\beta(x_\ast)-c_K|x-x_\ast|+O_K\bigl(N^{-1/3+\varepsilon}\bigr)
    &&\text{if }|x-x_\ast|\le\rho_K,
    \tag{b}
\end{align}
and on the two connectors
\begin{align}
    \operatorname{Re}G_{N,\beta}(z)&\le f_\beta(x_\ast)+C_KN^{-1/3+\varepsilon}
    &&(z\in\Gamma_{N,\mathrm{dom}}),
    \tag{c}\\
    \operatorname{Re}G_{N,\beta}(z)&\le f_\beta(x_\ast)-\tfrac12c_K
    &&(z\in\Gamma_{N,\mathrm{rem}}).\notag
\end{align}
The dominant connector has no margin below $f_\beta(x_\ast)$, because it is joined to the
horizontal pieces at $x_\ast\pm i\rho_N$, where \textup{(iv)} has an error
$N^{-1/3+\varepsilon}\gg\rho_N$; it has length $O(\rho_N)$.
\end{enumerate}
\end{lemma}

\begin{proof}
We divide the proof into five steps.

\medskip
\noindent
\textbf{Step 1: Spectral localisation.}
Let $\Omega_{N,K}^{(G)}$ be the intersection of the edge event of Lemma~\ref{lem:edge}, applied to
$M$ and to $-M$, the rigidity event of Lemma~\ref{lem:bulk-rigidity}, and the event of
Theorem~\ref{thm:local-law} with $C=5$. For every $D>0$ one has
$\P((\Omega_{N,K}^{(G)})^c)\le N^{-D}$ once $N\ge N_0(D,K,\varepsilon)$, and on $\Omega_{N,K}^{(G)}$,
\begin{align}
    \lambda_{\max}\le 2+h_N,
    \qquad
    \lambda_{\min}\ge -2-h_N,
    \qquad
    \kappa_N:=\sup_x\Bigl|\tfrac1N\mathcal N_N(x)-\int_{-\infty}^x\rho_{\mathrm{sc}}\Bigr|\le N^{-1+\varepsilon},
\end{align}
which proves (i).

\medskip
\noindent
\textbf{Step 2: Contour representation.}
On $\Omega_{N,K}^{(G)}$ the interior of $\Gamma_{N,\beta}^{(G)}$ contains $[-2-h_N,2+h_N]$, at distance at
least $h_N$ from the curve, as verified in (ii); the curve is convex and meets $\R$ only at
$x_\ast+\rho_N$ and at $x_c=-2-\rho_N$. Since $N\ge3$ and $u>0$, Lemma~\ref{lem:branch}(iii) gives the
representation in (iii) with $\mathcal Y_{N,\beta}=\mathcal J_{\rm ext}(x_c)$ and, by the first alternative
in \eqref{eq:Jext-bound}, $|\mathcal Y_{N,\beta}|\le\frac{2|C_N|}{Nu}e^{\frac N2\operatorname{Re}G_{N,\beta}(x_c)}$.
The crossing point $x_c$ is the midpoint of the remote connector, so (v)(c), proved in Step~5
independently of (iii), gives $\operatorname{Re}G_{N,\beta}(x_c)\le f_\beta(x_\ast)-\frac12c_K$. This
proves (ii) and (iii).

\medskip
\noindent
\textbf{Step 3: Deterministic approximation on the horizontal pieces.}
Let $z=x\pm i\rho_N$ lie on $\Gamma_{N,+}\cup\Gamma_{N,-}$.
Since $\operatorname{Im} z=\pm\rho_N$ and $|x|\le 2+\rho_N$, the local semicircle law gives
\begin{align}
    \sup_{z\in \Gamma_{N,+}\cup\Gamma_{N,-}}
    |m_N(z)-m_{\mathrm{sc}}(z)|
    \le
    \frac{N^\varepsilon}{N\rho_N}
    =
    O\!\bigl(N^{-1/3+\varepsilon}\bigr).
\end{align}
As in Step~3 of the proof of Lemma~\ref{lem:contour-appendix}, $G_{N,\beta}-G_\beta$ is independent
of $\beta$, is analytic off $[-2-h_N,2+h_N]$ and vanishes at infinity. Hence it may be recovered from
its derivative $-(m_N-m_{\mathrm{sc}})$ by integrating along the horizontal line
$\operatorname{Im}\zeta=\pm\rho_N$ from $+\infty$. The tail beyond $\operatorname{Re}\zeta=3$
contributes, by \eqref{eq:mdiff-tail} with
$I=[-2-h_N,2+h_N]$ (on which $\widehat F_N=F_{\mathrm{sc}}$ off $I$ and $|I|<5$), at most
$5\kappa_N\le5N^{-1+\varepsilon}$, and the remaining
segment has length at most $6$ and carries the local-law bound. Hence
\begin{align}
    \sup_{\beta\in K}\sup_{z\in \Gamma_{N,+}\cup\Gamma_{N,-}}
    |G_{N,\beta}(z)-G_\beta(z)|
    \le
    C_K N^{-1/3+\varepsilon}.
\end{align}

Next, for $x\in[-2,2]$ the boundary value identity for the semicircle logarithmic potential gives
$\operatorname{Re}G_\beta(x+i0^+)=2ux-\frac{x^2}4+\frac12=f_\beta(x)$, and $\operatorname{Re}G_\beta$
is continuous on $\C$ with $|\nabla\operatorname{Re}G_\beta|=|2\beta-m_{\mathrm{sc}}|\le2|\beta|+1$
on $\C\setminus[-2,2]$ (as $|m_{\mathrm{sc}}|\le1$), so
$\operatorname{Re}G_\beta(x\pm i\rho_N)=f_\beta(x)+O_K(\rho_N)$ uniformly on $[-2,2]$. For
$x\in[-2-\rho_N,-2)$, comparing both $\operatorname{Re}G_\beta(x\pm i\rho_N)$ and $f_\beta(x)$ to
their common value at $x=-2$ gives the same $O_K(\rho_N)$ bound. Combining with the display above,
$\operatorname{Re}G_{N,\beta}(x\pm i\rho_N)=f_\beta(x)+O_K(N^{-1/3+\varepsilon})$, which proves (iv).

\medskip
\noindent
\textbf{Step 4: Localisation at the dominant edge.}
By the concavity of $f_\beta$ (unconstrained maximiser $4\operatorname{Re}\beta$ outside $[-2,2]$),
$f_\beta$ has a unique maximiser on $[-2,2]$, at $x_\ast=2$, with
$f_\beta(x_\ast)=4u-\frac12$ and $f_\beta'(x_\ast)=2u-1\ge2\varkappa_K$ uniformly on $K$. Being a
concave quadratic, $f_\beta$ therefore admits $\rho_K\in(0,4]$ and $c_K>0$, uniform in $\beta\in K$, with
\begin{align}
    f_\beta(x)\le f_\beta(x_\ast)-c_K|x-x_\ast|\quad\text{for }|x-x_\ast|\le\rho_K,
    \qquad
    f_\beta(x)\le f_\beta(x_\ast)-2c_K\quad\text{for }|x-x_\ast|\ge\rho_K.
\end{align}
With the approximation of Step~3 (for $N$ large so that $O_K(N^{-1/3+\varepsilon})\le c_K$) this proves (v)(a) and (v)(b).

\medskip
\noindent
\textbf{Step 5: Bounds on the short connector pieces.}
We first bound $|G_{N,\beta}'|=|2\beta-m_N|$ on the connectors. Let $z\in\Gamma_{N,\mathrm{dom}}$,
i.e.\ $z=2+\rho_Ne^{i\theta}$ with $|\theta|\le\pi/2$. If $\lambda_i\le2$ then
$|z-\lambda_i|\ge\max\{2-\lambda_i,h_N\}$ because $\operatorname{Re}z\ge2$ and
$\dist(\Gamma_{N,\beta}^{(G)},\operatorname{spec}(M))\ge h_N$; if $\lambda_i\in(2,2+h_N]$ then
$|z-\lambda_i|\ge h_N$. In both cases $|z-\lambda_i|\ge\frac12(|2-\lambda_i|+h_N)$, so
$|m_N(z)|\le\frac2N\sum_ig(\lambda_i)$ with $g(y):=(|2-y|+h_N)^{-1}$. Now $g$ is of bounded variation
with $\|g\|_{\mathrm{TV}}\le2/h_N$ and vanishes at infinity, so summation by parts against the
Kolmogorov distance gives
\begin{align}
    \frac1N\sum_ig(\lambda_i)
    \le\int g\,\rho_{\mathrm{sc}}+\frac{2\kappa_N}{h_N}
    \le\int_{-2}^2\frac{\rho_{\mathrm{sc}}(y)}{2-y}\,\dd y+2N^{-1/3}
    =1+2N^{-1/3}\le2 ,
\end{align}
whence $|G_{N,\beta}'(z)|\le2|\beta|+4$ on $\Gamma_{N,\mathrm{dom}}$. The same computation at the
lower edge, with $g(y)=(|y+2|+h_N)^{-1}$, gives the same bound on $\Gamma_{N,\mathrm{rem}}$.

The dominant connector has length $\pi\rho_N$ and meets the horizontal pieces at $x_\ast\pm i\rho_N$,
where $\operatorname{Re}G_{N,\beta}\le f_\beta(x_\ast)+O_K(N^{-1/3+\varepsilon})$ by (iv); hence
$\operatorname{Re}G_{N,\beta}\le f_\beta(x_\ast)+C_KN^{-1/3+\varepsilon}$ on all of it. The remote
connector has length $2\rho_N$ and meets the horizontal pieces at $x_c\pm i\rho_N$, where
$|x_c-x_\ast|\ge\rho_K$ and therefore $\operatorname{Re}G_{N,\beta}\le f_\beta(x_\ast)-c_K$ by (v)(a);
hence $\operatorname{Re}G_{N,\beta}\le f_\beta(x_\ast)-c_K+(2|\beta|+4)\rho_N\le f_\beta(x_\ast)-\frac12c_K$
on all of it, for $N$ large. This proves (v)(c).
\end{proof}

\begin{proof}[Proof of Proposition~\textup{\ref{prop:free-energy-G}(i)}]
Work on the event of Lemma~\ref{lem:contour-G-rigorous}, whose complement has
probability at most $N^{-D}$. By part (iii) of Lemma~\ref{lem:contour-G-rigorous} and the triangle inequality,
\begin{align}
    |Z_N(\beta)|
    \le
    |C_N|\,\bigl|\Gamma^{(G)}_{N,\beta}\bigr|
    \exp\Bigl(\frac N2\sup_{\Gamma^{(G)}_{N,\beta}}\operatorname{Re}G_{N,\beta}\Bigr)
    +|\mathcal Y_{N,\beta}| .
\end{align}
Parts (v)(a)--(c) of the lemma give
$\sup_{\Gamma^{(G)}_{N,\beta}}\operatorname{Re}G_{N,\beta}\le f_\beta(x_\ast)+C_KN^{-1/3+\varepsilon}$,
the $N^{-1/3+\varepsilon}$ being the spectral-approximation error of (iv). The exterior-ray term
$\mathcal Y_{N,\beta}$ is smaller than the first term by a factor
$e^{-Nc_K/4}$, again by (iii). Since $\bigl|\Gamma^{(G)}_{N,\beta}\bigr|=O(1)$ and
$\frac1N\log|C_N|=-\frac12-\frac12\log|2\beta|+O(\frac{\log N}N)$ uniformly on $K$ by \eqref{eq:C-N-asymptotics},
taking $\frac1N\log$ turns $\frac12f_\beta(x_\ast)$ into $\Phi_G(\beta)$ and yields
\eqref{eq:G-upper}.
\end{proof}

\subsection{The matching lower bound: the top edge peak}
\label{subsec:G-lower}

This subsection proves Proposition~\ref{prop:free-energy-G}(ii); its conclusion is
Proposition~\ref{prop:G-lower}. Lemma~\ref{lem:contour-G-rigorous} produces the \emph{upper} bound: it localises the exponent and
shows that no part of the deformed contour exceeds $f_\beta(x_\ast)$. For the lower bound we
collapse the contour onto the cut and work with the representation on the cut of
Lemma~\ref{lem:cut-rep}, whose \emph{amplitude}
$e^{N\psi_N}$ is real and positive and whose phase is explicit.

In Phase $G$ the deterministic real-axis exponent $\psi(x)=ux-\frac{x^2}8+\frac14$, the limit of
$\psi_N(x)=ux-\frac1{2N}\sum_i\log|x-\lambda_i|$, is strictly increasing on $[-2,2]$, since
$\psi'(x)=u-\frac x4\ge u-\frac12>0$. Correspondingly, on the edge regularity event below, the
regularised random exponent has a uniform positive drift towards $\lambda_N$, quantified by
\ev{E5}. Consequently the integral in
\eqref{eq:cut-rep} concentrates in a left neighbourhood of $\lambda_N$ of width $O(1/N)$, deep inside
the topmost gap, whose length is of order $N^{-2/3}$. On that gap the counting function is constant,
so the gap sign is constant as well, and the remaining oscillation $e^{iNvx}$ is
integrated explicitly against the inverse square-root endpoint singularity. In Phase $F$, by
contrast, $\asymp\sqrt N$ gaps (in a window of length
$\asymp N^{-1/2}$ about the bulk maximiser) contribute at the same exponential
order and their gap signs alternate; here a single gap dominates all the others by a factor
$e^{\Theta(N^{1/3})}$.

Write, for the ordered eigenvalues $\lambda_1<\dots<\lambda_N$,
\begin{align}\label{eq:edge-data}
    \Delta_N:=\lambda_N-\lambda_{N-1},
    \qquad
    R_0:=\prod_{i<N}(\lambda_N-\lambda_i)^{-1/2},
    \qquad
    s_N:=\frac1N\sum_{i<N}\frac1{\lambda_N-\lambda_i}.
\end{align}

\begin{lemma}[The edge regularity event]\label{lem:G-good-event}
Fix $\varepsilon\in(0,\tfrac1{100})$ and let $\mathcal E_N=\mathcal E_N(\varepsilon,K)$ be the event on
which the following statements hold:
\begin{enumerate}
\item[\evdef{E0}] the rigidity event of Lemma~\ref{lem:bulk-rigidity} with parameter $\varepsilon$:
      $|\lambda_k-\gamma_k|\le N^{-2/3+\varepsilon}\hat k^{-1/3}$ for $1\le k\le N$ and
      $\kappa_N\le N^{-1+\varepsilon}$; in particular
      $\operatorname{spec}(M)\subset[-2-N^{-2/3+\varepsilon},2+N^{-2/3+\varepsilon}]$, which gives the
      edge confinement at both edges;
\item[\evdef{E1}] $|\lambda_N-2|\le N^{-2/3+\varepsilon}$;
\item[\evdef{E2}] $\Delta_N\ge N^{-2/3-\varepsilon}$;
\item[\evdef{E3}] $|s_N-1|\le N^{-1/8}$;
\item[\evdef{E3'}] $\sup\{\hat s_j^{\mathrm{far}}:\ j<N,\ 2-\lambda_j\le N^{-1/3}\}\le1+N^{-1/8}$;
\item[\evdef{E4}] $\bigl|\tfrac1N\log R_0+\tfrac14\bigr|\le N^{-1/8}$;
\item[\evdef{E5}] with $\psi_N^{\mathrm{reg}}(\lambda_j):=u\lambda_j-\frac1{2N}\sum_{i\ne j}\log|\lambda_j-\lambda_i|$,
      \begin{align}\label{eq:G-drift}
          \psi^{\mathrm{reg}}_N(\lambda_N)-\psi^{\mathrm{reg}}_N(\lambda_j)
          \ \ge\ \tfrac{\varkappa_K}2\,(\lambda_N-\lambda_j)
          \qquad\text{for every }j<N\text{ and every }\beta\in K;
      \end{align}
\item[\evdef{E6}] $\min_{j}(\lambda_{j+1}-\lambda_j)\ge N^{-5}$;
\item[\evdef{E7}] $N\ell_j\hat s_j^{\mathrm{far}}\le N^{1/2}$ for every $j<N$;
\item[\evdef{E8}] $\hat s_{N-1}\le1+\varkappa_K$, with $\varkappa_K$ as in \eqref{eq:varkappaK}.
\end{enumerate}
Then $\P(\mathcal E_N)\to1$. The event depends on $\varepsilon$ and $K$ only, $\beta$ being
quantified inside \ev{E5}, so a single event suffices for every $\beta\in K$.
\end{lemma}

\begin{proof}
\ev{E0} is Lemma~\ref{lem:bulk-rigidity}. Lemmata~\ref{lem:near-count},
\ref{lem:onesided-stieltjes} and \ref{lem:log-potential}, used below and in
Lemma~\ref{lem:G-remainder}, hold on \ev{E0} (the last one together with \ev{E6}).
\ev{E1} is Lemma~\ref{lem:edge}. \ev{E2} is Lemma~\ref{lem:gap-lower}(a).
\ev{E6} is Lemma~\ref{lem:min-gap}. Its exponent is not sharp; \ev{E6} is used only
through logarithms of $\min_j\ell_j$, in \eqref{eq:G-drift-split} below and in
Lemma~\ref{lem:log-potential}, and through the crude near-neighbour factor in the proof of
Lemma~\ref{lem:G-remainder}, so any fixed polynomial threshold would serve.

For \ev{E3} we use edge rigidity in its rank-dependent form: with
$\gamma_{N-k}=2-c_\star(k/N)^{2/3}(1+o(1))$ the classical location of the $k$-th eigenvalue from the
top, Lemma~\ref{lem:bulk-rigidity} gives
$|\lambda_{N-k}-\gamma_{N-k}|\le N^{-2/3+\varepsilon}k^{-1/3}$ for all $k\le N/2$, with probability
at least $1-N^{-D}$ for every fixed $D$ (the lemma is stated with $\hat\jmath^{-1/3}$, and
$\hat\jmath=k+1$ for $\jmath=N-k$ with $k\le N/2$); consequently
\begin{align}\label{eq:G-rankgap}
    \lambda_N-\lambda_{N-k}\ \ge\ \tfrac{c_\star}2\,(k/N)^{2/3}
    \qquad\text{for }N^{3\varepsilon}\le k\le N/2 .
\end{align}
Split $s_N$ at $k=N^{3\varepsilon}$ and at $k=N^{1/2}$. The first $N^{3\varepsilon}$ terms
contribute at most $N^{-1}N^{3\varepsilon}\Delta_N^{-1}\le N^{-1/3+4\varepsilon}$ by \ev{E2}. The
terms with $N^{3\varepsilon}\le k\le N^{1/2}$ contribute, by \eqref{eq:G-rankgap}, at most
\begin{align}
    C N^{-1/3}\!\!\sum_{k\le N^{1/2}}\!\!k^{-2/3}\;\le\;CN^{-1/3}N^{1/6}\;=\;CN^{-1/6}.
\end{align}
For the remaining terms ($k>N^{1/2}$), put $y_0:=\lambda_{N-\lfloor N^{1/2}\rfloor}$, so that
$2-y_0\asymp N^{-1/3}$ by \ev{E0}; the function
$y\mapsto(\lambda_N-y)^{-1}\mathbf 1_{\{y<y_0\}}$ is monotone on $(-\infty,y_0)$ with total variation
$O(N^{1/3})$, so summation by parts against the Kolmogorov distance
\begin{align}
    \sup_y\bigl|\widehat\mu_N((-\infty,y])-\mu_{\mathrm{sc}}((-\infty,y])\bigr|=O(N^{-1+\varepsilon})
\end{align}
given by Lemma~\ref{lem:bulk-rigidity} turns their sum into
$\int_{-\infty}^{y_0}\frac{\rho_{\mathrm{sc}}(y)}{\lambda_N-y}\dd y+O(N^{-2/3+\varepsilon})$. Replacing
$\lambda_N$ by $2$ contributes $O(N^{-2/3+\varepsilon}\cdot N^{1/3})$ by \ev{E1}, and the remaining
integral differs from $m_{\mathrm{sc}}(2)=1$ by
$\int_{y_0}^{2}\frac{\rho_{\mathrm{sc}}(y)}{2-y}\dd y=O(N^{-1/6})$. Altogether
$|s_N-1|\le CN^{-1/6}\le N^{-1/8}$. \ev{E4} is the same computation for
$-\frac1{2N}\sum_{i<N}\log(\lambda_N-\lambda_i)$, whose limit is
$-\frac12\int\log(2-y)\rho_{\mathrm{sc}}(y)\dd y=-\frac14$ by \eqref{eq:log-stieltjes} at $z=2$; the
integrand now has only an integrable logarithmic singularity, so the near-edge terms are again
negligible, and every error term is polynomially small. The indices with
$\lambda_N-\lambda_i\le N^{-1/3}$ number $O(N^{1/2})$ by \eqref{eq:G-rankgap}, and each term is at
most $\frac1{2N}\log N$ in modulus by \ev{E2}, so they contribute $O(N^{-1/2}\log N)$; so does
the integral of $|\log(2-y)|\rho_{\mathrm{sc}}(y)$ over $2-y\le N^{-1/3}$. On the remaining range
$y\mapsto\log(\lambda_N-y)$ is monotone with total variation $O(\log N)$, so summation by parts
against the Kolmogorov distance contributes $O(N^{-1+\varepsilon}\log N)$, and replacing $\lambda_N$ by
$2$ contributes $O(N^{-2/3+\varepsilon}\cdot N^{1/3})$ by \ev{E1}. Altogether the error is
$O(N^{-1/3+\varepsilon})\le N^{-1/8}$.

\ev{E3'} is Lemma~\ref{lem:onesided-stieltjes}(ii-a).
Unlike $s_N$, the sum $\hat s_{N-1}$ does not contain the inverse top gap
$(\lambda_N-\lambda_{N-1})^{-1}$, so the comparison below only moves the pole from $\lambda_N$ to
$\lambda_{N-1}$. For \ev{E8}, since $\lambda_N>\lambda_{N-1}$ implies
$(\lambda_{N-1}-\lambda_i)^{-1}(\lambda_N-\lambda_i)^{-1}\le(\lambda_{N-1}-\lambda_i)^{-2}$,
\begin{align}
    \hat s_{N-1}-s_N
    &=\frac1N\sum_{i<N-1}\frac{\lambda_N-\lambda_{N-1}}{(\lambda_{N-1}-\lambda_i)(\lambda_N-\lambda_i)}
     -\frac1{N(\lambda_N-\lambda_{N-1})}
    \\
    &\le(\lambda_N-\lambda_{N-1})\cdot\frac1N\sum_{i<N-1}(\lambda_{N-1}-\lambda_i)^{-2}.
\end{align}
By edge rigidity \cite{ErdosYauYin2012}, $\Delta_N\le3N^{-2/3+\varepsilon}$ with probability $\to1$.
By Lemma~\ref{lem:gap-lower}(b), $\lambda_{N-1}-\lambda_{N-2}\ge N^{-2/3-\varepsilon}$ with
probability $\to1$. On these events we bound $\frac1N\sum_{i<N-1}(\lambda_{N-1}-\lambda_i)^{-2}$ in
three ranges of $k:=N-i$. The terms with $2\le k<N^{3\varepsilon}$ satisfy
$\lambda_{N-1}-\lambda_{N-k}\ge\lambda_{N-1}-\lambda_{N-2}$, so they contribute at most
$N^{-1}N^{3\varepsilon}N^{4/3+2\varepsilon}=N^{1/3+5\varepsilon}$. For $N^{3\varepsilon}\le k\le N/2$,
\eqref{eq:G-rankgap} and $\Delta_N\le3N^{-2/3+\varepsilon}$ give
$\lambda_{N-1}-\lambda_{N-k}\ge\frac{c_\star}4(k/N)^{2/3}$ for $N$ large. So these terms contribute at
most $CN^{1/3}\sum_kk^{-4/3}\le CN^{1/3}$. For $k>N/2$, rigidity gives
$\lambda_{N-1}-\lambda_{N-k}\ge1$, and these terms contribute $O(1)$. Hence
$\hat s_{N-1}-s_N\le3N^{-2/3+\varepsilon}\cdot CN^{1/3+5\varepsilon}\le N^{-1/3+7\varepsilon}$. By \ev{E3},
$\hat s_{N-1}\le1+N^{-1/8}+N^{-1/3+7\varepsilon}\le1+\varkappa_K$ for $N$ large, since $\varkappa_K>0$ is
fixed.

For \ev{E5}, write $t:=\lambda_N-\lambda_j$ and, cancelling the two omitted diagonal terms (both equal to
$\log t$),
\begin{align}\label{eq:G-drift-split}
    \psi^{\mathrm{reg}}_N(\lambda_N)-\psi^{\mathrm{reg}}_N(\lambda_j)
    =ut
     -\frac1{2N}\sum_{i<j}\log\frac{\lambda_N-\lambda_i}{\lambda_j-\lambda_i}
     -\frac1{2N}\sum_{j<i<N}\log\frac{\lambda_N-\lambda_i}{\lambda_i-\lambda_j} .
\end{align}
For $t\ge N^{-1/2}$ we use Lemma~\ref{lem:log-potential} (on \ev{E6}): by \ev{E1},
$2-\lambda_j\ge t-N^{-2/3+\varepsilon}\ge\frac12N^{-1/2}$, so $\lambda_j<2$; if
$\lambda_j\ge-2$, its (i) gives $\psi^{\mathrm{reg}}_N(\lambda_j)=\psi(\lambda_j)
+O(N^{-1+\varepsilon}\log N)$, and if $\lambda_j<-2$, its (ii) gives the same with error
$O(N^{-2/3+\varepsilon})$. At $\lambda_N\in[2-N^{-2/3+\varepsilon},2+N^{-2/3+\varepsilon}]$ (by \ev{E1}),
its (i) or (ii) gives the same. All these errors are $\ll t$. And
$\psi(\lambda_N)-\psi(\lambda_j)=\int_{\lambda_j}^{\lambda_N}(u-\tfrac x4)\dd x
\ge(u-\tfrac12-\tfrac14N^{-2/3+\varepsilon})t\ge\tfrac34\varkappa_Kt$ for $N$ large, which dominates
the errors since $t\ge N^{-1/2}$. For $t<N^{-1/2}$ the
index $j$ satisfies $N-j=O(N^{1/4+\varepsilon})$ by rigidity, and rigidity then gives
$2-\lambda_j=O\bigl(((N-j)/N)^{2/3}\bigr)=O(N^{-1/2+\varepsilon})\le N^{-1/3}$, so \ev{E3'} applies at
$j$. Split the first sum of \eqref{eq:G-drift-split} at $\eta_j$. Over $i\in\mathrm{Far}_j$ every
term is nonnegative and bounded by $t/(\lambda_j-\lambda_i)$, so that part is at most
$\frac t2\hat s_j^{\mathrm{far}}\le\frac t2(1+N^{-1/8})$ by \ev{E3'}. Over $i\in\mathrm{Near}_j$
each term is nonnegative and, by \ev{E6} and $\lambda_N-\lambda_i\le6$, bounded by
$\log(6/\min_m\ell_m)\le6\log N$, and there are at most $N^{3\varepsilon}$ of them by
Lemma~\ref{lem:near-count}, so that part contributes
$O(N^{-1+3\varepsilon}\log N)=o(t)$, because $t\ge\Delta_N\ge N^{-2/3-\varepsilon}$ by \ev{E2} and
$-1+3\varepsilon<-\frac23-\varepsilon$ for $\varepsilon<\frac1{12}$; the second sum has $O(N^{1/4+\varepsilon})$ terms, each of
modulus at most $\log(t/N^{-5})\le6\log N$ by \ev{E6}, hence contributes
$O(N^{-3/4+2\varepsilon})=o(N^{-2/3-\varepsilon})=o(t)$ by \ev{E2}, as
$-\frac34+2\varepsilon<-\frac23-\varepsilon$ for $\varepsilon<\frac1{36}$. Both conditions hold since
$\varepsilon<\frac1{100}$. Altogether the
right-hand side of \eqref{eq:G-drift-split} is at least
$\bigl(u-\frac12-o(1)\bigr)t\ge\frac{\varkappa_K}2t$.

Finally \ev{E7}. Fix $j<N$. Lemma~\ref{lem:onesided-stieltjes}(i) gives
$\ell_j\le CN^{-2/3+\varepsilon}$ and its (ii-b) gives $\hat s_j^{\mathrm{far}}\le C\log N$, so
$N\ell_j\hat s_j^{\mathrm{far}}\le CN^{1/3+\varepsilon}\log N\le N^{1/2}$ for $N$ large, uniformly
in $j$.
\end{proof}

\medskip
\noindent
\textbf{The top peak.}
Put $\theta_N:=N^{-1/4}$ and $\sigma_N:=\theta_N\Delta_N$, and split the integral in
\eqref{eq:cut-rep} at $\lambda_N-\sigma_N$,
\begin{align}\label{eq:G-split}
    \mathcal J:=\int_{-\infty}^{\lambda_N}\chi_N(x)\,e^{N\psi_N(x)}e^{\,iNvx}\,\dd x
    =\mathcal J_{\mathrm{pk}}+\mathcal J_{\mathrm{rem}},
    \qquad
    \mathcal J_{\mathrm{pk}}:=\int_{\lambda_N-\sigma_N}^{\lambda_N}\chi_N(x)\,
        e^{N\psi_N(x)}e^{\,iNvx}\,\dd x,
\end{align}
so that $Z_N(\beta)=\widetilde C_N(\beta)\,\mathcal J$ by \eqref{eq:cut-rep}. On the topmost gap
$(\lambda_{N-1},\lambda_N)$ exactly one eigenvalue lies to the right of $x$, so by
Lemma~\ref{lem:cut-rep} the gap sign equals $\sin(\pi/2)=1$ there, for every $N$
and whatever the parity. Substituting $x=\lambda_N-t$ and using
$e^{N\psi_N(x)}e^{iNvx}=e^{N\beta x}\prod_i|x-\lambda_i|^{-1/2}$,
\begin{align}\label{eq:G-peak-form}
    \mathcal J_{\mathrm{pk}}
    =e^{N\beta\lambda_N}R_0\,W_N,
    \qquad
    W_N:=\int_0^{\sigma_N}t^{-1/2}e^{-N\beta t}\,\frac{R(t)}{R_0}\,\dd t,
\end{align}
where $R(t):=\prod_{i<N}(\lambda_N-t-\lambda_i)^{-1/2}$. On the peak the gap sign
equals $1$, so $|\mathcal J_{\mathrm{pk}}|=e^{Nu\lambda_N}R_0|W_N|$ and the phase-$G$ lower bound
concerns a modulus alone.

\begin{lemma}[Evaluation of the peak]\label{lem:G-peak}
Let $\alpha:=u-\frac{s_N}2$. On $\mathcal E_N$, for all large $N$ and uniformly in $\beta\in K$,
\begin{align}\label{eq:G-peak}
    \Bigl|\,W_N-\sqrt\pi\,\bigl(N(\alpha+iv)\bigr)^{-1/2}\Bigr|
    \ \le\
    C_K\,\theta_N\,\bigl(N|\alpha+iv|\bigr)^{-1/2} .
\end{align}
In particular $\alpha\in[\frac{\varkappa_K}2,\,u]$, $|W_N|\ge\frac12\sqrt\pi(N|\alpha+iv|)^{-1/2}$, and
\begin{align}\label{eq:G-peak-arg}
    \arg W_N=-\tfrac12\arg\bigl(u-\tfrac12+iv\bigr)+O(N^{-1/8}),
\end{align}
the implied constant depending only on $K$.
\end{lemma}

\begin{proof}
Write $\frac{R(t)}{R_0}=e^{\frac N2\Lambda(t)}$ with
$\Lambda(t)=\frac1N\sum_{i<N}\log\frac{\lambda_N-\lambda_i}{\lambda_N-t-\lambda_i}$, so that
$\Lambda(0)=0$ and
$\Lambda'(t)=\frac1N\sum_{i<N}(\lambda_N-t-\lambda_i)^{-1}$ is positive and increasing on
$[0,\sigma_N]$, since $\sigma_N<\Delta_N$. Thus $\Lambda'(0)=s_N$ and, using
$\lambda_N-t-\lambda_i\ge(1-\theta_N)(\lambda_N-\lambda_i)$ for $t\le\theta_N\Delta_N$,
\begin{align}\label{eq:G-Lambda}
    s_N\ \le\ \Lambda'(t)\ \le\ \frac{s_N}{1-\theta_N},
    \qquad 0\le t\le\sigma_N .
\end{align}
Hence, with $a(t):=ut-\frac12\Lambda(t)$, one has $W_N=\int_0^{\sigma_N}t^{-1/2}e^{-Na(t)-iNvt}\dd t$
and
\begin{align}\label{eq:G-drift-a}
    \alpha\,t\ \ge\ a(t)\ \ge\ \Bigl(u-\frac{s_N}{2(1-\theta_N)}\Bigr)t\ =\ (\alpha-\nu_N)\,t,
    \qquad \nu_N:=\frac{s_N\,\theta_N}{2(1-\theta_N)} .
\end{align}
By \ev{E3}, $|\alpha-(u-\frac12)|\le\frac12N^{-1/8}$, so $\alpha\ge\frac{\varkappa_K}2$ for large $N$,
and $\nu_N\le\theta_N$.

Compare $W_N$ with $W^\star:=\int_0^\infty t^{-1/2}e^{-N(\alpha+iv)t}\dd t=\sqrt\pi(N(\alpha+iv))^{-1/2}$.
The tail beyond $\sigma_N$ contributes at most
$\sigma_N^{-1/2}(N\alpha)^{-1}e^{-N\alpha\sigma_N}$, and $N\alpha\sigma_N\ge
\frac{\varkappa_K}2N^{1/12-\varepsilon}$ by \ev{E2}, so this is $O(e^{-cN^{1/12-\varepsilon}})$, super-polynomially small for every $\varepsilon<1/12$. On $[0,\sigma_N]$, by
\eqref{eq:G-drift-a},
\begin{align}
    \bigl|e^{-Na(t)}-e^{-N\alpha t}\bigr|
    =e^{-N\alpha t}\bigl(e^{N(\alpha t-a(t))}-1\bigr)
    \le e^{-N\alpha t}\bigl(e^{N\nu_Nt}-1\bigr),
\end{align}
so the corresponding error is bounded by
\begin{align}
    \int_0^\infty t^{-1/2}e^{-N\alpha t}\bigl(e^{N\nu_Nt}-1\bigr)\dd t
    =\sqrt\pi\Bigl[(N(\alpha-\nu_N))^{-1/2}-(N\alpha)^{-1/2}\Bigr]
    \le \sqrt\pi\,\frac{\nu_N}{\alpha}\,(N\alpha)^{-1/2},
\end{align}
using $(1-x)^{-1/2}-1\le x$ for $x\le\frac12$. Since $\alpha\ge\frac{\varkappa_K}2$ and
$|\alpha+iv|\le\alpha(1+2\max_K|v|/\varkappa_K)$, this proves \eqref{eq:G-peak} with
$C_K=C(1+\max_K|\beta|)/\varkappa_K^{2}$. As $\theta_N\to0$, the displayed error is eventually below
$\frac12|W^\star|$, which gives the stated modulus bound and an argument bound
$\arg W_N=-\frac12\arg(\alpha+iv)+O(\theta_N)$; \eqref{eq:G-peak-arg} then follows from
$|\alpha-(u-\frac12)|\le\frac12N^{-1/8}$ and $\alpha\ge\frac{\varkappa_K}2$.
\end{proof}

\begin{lemma}[The remainder is exponentially smaller]\label{lem:G-remainder}
On $\mathcal E_N$, for all large $N$ and uniformly in $\beta\in K$,
\begin{align}\label{eq:G-rem}
    |\mathcal J_{\mathrm{rem}}|
    \ \le\
    e^{-\frac{\varkappa_K}4N^{1/12-\varepsilon}}\;e^{Nu\lambda_N}R_0 .
\end{align}
\end{lemma}

\begin{proof}
Since $|\chi_N|\le1$ we may bound $|\mathcal J_{\mathrm{rem}}|\le
\int_{-\infty}^{\lambda_N-\sigma_N}e^{N\psi_N(x)}\dd x$ and estimate one gap at a time, together
with the exterior ray. Fix
$j<N$, write $\ell_j=\lambda_{j+1}-\lambda_j$, $x=\lambda_j+s\ell_j$ and $\tau=(1-s)\ell_j$.
Separating the two endpoint factors,
\begin{align}\label{eq:G-gapratio}
    \frac{e^{N\psi_N(x)}}{e^{N\psi^{\mathrm{reg}}_N(\lambda_{j+1})}}
    =e^{-Nu\tau}\,\ell_j^{-1/2}\bigl(s(1-s)\bigr)^{-1/2}
     \prod_{i\ne j,j+1}\Bigl|\frac{\lambda_{j+1}-\lambda_i}{x-\lambda_i}\Bigr|^{1/2}.
\end{align}
For $i>j+1$ the corresponding factor is $\le1$, because $\lambda_i-x>\lambda_i-\lambda_{j+1}$. We
bound the product over $i<j$ by splitting $\{i<j\}$ into $\mathrm{Near}_j$ and $\mathrm{Far}_j$.
For $i\in\mathrm{Far}_j$, one has $x-\lambda_i\ge\lambda_j-\lambda_i$ and hence
$\log\frac{\lambda_{j+1}-\lambda_i}{x-\lambda_i}\le\frac{\tau}{\lambda_j-\lambda_i}$, so the far
product is at most $\exp(\frac12N\hat s_j^{\mathrm{far}}\tau)$. For $i\in\mathrm{Near}_j$, the
exact factor obeys
\begin{align}
	\frac{\lambda_{j+1}-\lambda_i}{x-\lambda_i}
	\le\frac{\lambda_{j+1}-\lambda_i}{\lambda_j-\lambda_i}
	=1+\frac{\ell_j}{\lambda_j-\lambda_i}
	\le1+4N^{5}\le9N^{5},
\end{align}
using $\ell_j\le4$ (Lemma~\ref{lem:onesided-stieltjes}(i)) and \ev{E6}. Each factor enters \eqref{eq:G-gapratio} with the exponent
$\frac12$, hence contributes at most $(9N^5)^{1/2}=3N^{5/2}$; since
$|\mathrm{Near}_j|\le N^{3\varepsilon}$ by Lemma~\ref{lem:near-count}, the near product is at most
$(3N^{5/2})^{N^{3\varepsilon}}
\le e^{3N^{3\varepsilon}\log N}$, the inequality holding for $N\ge9$, where
$\log3\le\frac12\log N$. Therefore, for $j\le N-2$,
\begin{align}
    \int_{\lambda_j}^{\lambda_{j+1}}e^{N\psi_N}\dd x
    \le \pi\,e^{3N^{3\varepsilon}\log N}\,e^{N\psi^{\mathrm{reg}}_N(\lambda_{j+1})}\,
        \ell_j^{1/2}\,e^{N\ell_j\varpi_j^{\mathrm{far}}},
    \qquad \varpi_j^{\mathrm{far}}:=\Bigl(\frac{\hat s_j^{\mathrm{far}}}2-u\Bigr)_+ .
\end{align}
For the topmost gap, \ev{E8} bounds the full sum $\hat s_{N-1}$, so no near/far split (and no factor
$e^{3N^{3\varepsilon}\log N}$) is needed: $\bigl(\frac{\hat s_{N-1}}2-u\bigr)_+=0$, and the same computation
restricted to
$x\le\lambda_N-\sigma_N$, i.e.\ to $\tau\ge\sigma_N$, carries the extra decay
$e^{-N\sigma_N(u-\frac{\hat s_{N-1}}2)}\le e^{-\frac{\varkappa_K}2N\sigma_N}
\le e^{-\frac{\varkappa_K}2N^{1/12-\varepsilon}}$; this gap alone therefore contributes at most
$\pi e^{-\frac{\varkappa_K}2N^{1/12-\varepsilon}}e^{Nu\lambda_N}R_0$.
Split the sum over $j\le N-2$ at the edge threshold. For the edge indices, $2-\lambda_j\le
N^{-1/3}$, \ev{E3'} gives $\hat s_j^{\mathrm{far}}\le1+N^{-1/8}<2u$ (because $2u\ge1+2\varkappa_K$ and
$\varkappa_K>0$ is fixed), so $\varpi_j^{\mathrm{far}}=0$ and there is no exponential factor; these
terms carry the drift $e^{N\psi^{\mathrm{reg}}_N(\lambda_{j+1})}\le
e^{Nu\lambda_N}R_0\,e^{-\frac{\varkappa_K}2N\Delta_N}\le
e^{Nu\lambda_N}R_0\,e^{-\frac{\varkappa_K}2N^{1/3-\varepsilon}}$ from \ev{E5} and \ev{E2}, which
dominates $e^{3N^{3\varepsilon}\log N}$ since $3\varepsilon<\frac13-\varepsilon$. For the non-edge
indices, $2-\lambda_j>N^{-1/3}$, \ev{E7} gives $N\ell_j\varpi_j^{\mathrm{far}}\le N^{1/2}$; moreover
$\ell_j\le CN^{-2/3+\varepsilon}$ by Lemma~\ref{lem:onesided-stieltjes}(i), so
$2-\lambda_{j+1}\ge N^{-1/3}-CN^{-2/3+\varepsilon}\ge\frac12N^{-1/3}$, and with
$\lambda_N\ge2-N^{-2/3+\varepsilon}$ from \ev{E1} this gives $\lambda_N-\lambda_{j+1}\ge
\frac14N^{-1/3}$, hence a drift factor $e^{-\frac{\varkappa_K}8N^{2/3}}$, which outweighs both
$e^{N^{1/2}}$ and $e^{3N^{3\varepsilon}\log N}$. The exterior ray obeys a compatible bound: for
$x<\lambda_1$ one has $\lambda_i-x\ge\lambda_i-\lambda_1$ for $i\ge2$, so
\begin{align}
    \int_{-\infty}^{\lambda_1}e^{N\psi_N}\dd x
    \le\prod_{i\ge2}(\lambda_i-\lambda_1)^{-1/2}\int_{-\infty}^{\lambda_1}
      e^{Nux}(\lambda_1-x)^{-1/2}\dd x
    =\sqrt{\frac{\pi}{Nu}}\;e^{N\psi^{\mathrm{reg}}_N(\lambda_1)},
\end{align}
which is absorbed into the same total. Altogether, since there are at most $N$ indices in each
range,
\begin{align}
    \int_{-\infty}^{\lambda_{N-1}}e^{N\psi_N}\dd x
    \le \pi N\,e^{3N^{3\varepsilon}\log N}
      \Bigl[e^{-\frac{\varkappa_K}2N^{1/3-\varepsilon}}
        +e^{N^{1/2}-\frac{\varkappa_K}8N^{2/3}}\Bigr]e^{Nu\lambda_N}R_0 ,
\end{align}
which is dominated by the topmost-gap contribution
$\pi e^{-\frac{\varkappa_K}2N^{1/12-\varepsilon}}e^{Nu\lambda_N}R_0$; adding the two gives
\eqref{eq:G-rem}.
\end{proof}

\medskip
\noindent
\textbf{Combination.}

\begin{proposition}[Lower bound in Phase $G$, uniformly on compacts]\label{prop:G-lower}
Let $K \Subset G$ be compact. Then,
\begin{align}\label{eq:G-lower}
    \sup_{\beta\in K}\Bigl|\frac1N\log|Z_N(\beta)|-\Phi_G(\beta)\Bigr|\ \longrightarrow\ 0
    \qquad\text{in probability.}
\end{align}
Moreover, $\P\bigl(Z_N\text{ has no zero in }K\bigr)\to1$.
\end{proposition}

\begin{proof}
By Lemma~\ref{lem:branch}(iv) we may assume $K \Subset\{\operatorname{Re}\beta>\frac12\}$, and
$\varkappa_K>0$ is given by \eqref{eq:varkappaK}. The statement does not involve $\varepsilon$, so
we may fix $\varepsilon:=\frac1{200}$ for this proof and work on the event
$\mathcal E_N=\mathcal E_N(\frac1{200},K)$ of Lemma~\ref{lem:G-good-event}, which has
$\P(\mathcal E_N)\to1$ and does not depend on $\beta$.

By \eqref{eq:G-peak-form} and Lemma~\ref{lem:G-peak}, for every $\beta\in K$,
\begin{align}\label{eq:G-peak-lower}
    \bigl|\mathcal J_{\mathrm{pk}}\bigr|
    \;=\;e^{Nu\lambda_N}R_0\,|W_N|
    \;\ge\;\tfrac12\sqrt\pi\,\bigl(N|\beta|\bigr)^{-1/2}\,e^{Nu\lambda_N}R_0 ,
\end{align}
using $|\alpha+iv|\le|\beta|$. The topmost gap carries the gap sign $+1$ and the Gamma
integral $W_N$ is nonzero. By Lemma~\ref{lem:G-remainder} the
right-hand side of \eqref{eq:G-peak-lower} exceeds $2|\mathcal J_{\mathrm{rem}}|$ for all large $N$,
uniformly on $K$, since $e^{-\frac{\varkappa_K}4N^{1/12-\varepsilon}}$ is smaller than any power of
$N$. Hence $|\mathcal J|\ge\frac12|\mathcal J_{\mathrm{pk}}|$ and, by \eqref{eq:cut-rep},
\begin{align}\label{eq:G-Zlower}
    |Z_N(\beta)|
    \ \ge\ \tfrac14\sqrt\pi\,\bigl(N|\beta|\bigr)^{-1/2}\,
            \bigl|\widetilde C_N(\beta)\bigr|\,e^{Nu\lambda_N}R_0
    \ >\ 0
    \qquad\text{for every }\beta\in K .
\end{align}
In particular, $Z_N$ has no zero in $K$ on $\mathcal E_N$, which proves the second assertion. Taking
$\frac1N\log$ in \eqref{eq:G-Zlower} and using \ev{E1}, \ev{E4} and
\begin{align}\label{eq:G-Ctilde}
    \frac1N\log\bigl|\widetilde C_N(\beta)\bigr|
    =\frac1N\log\Gamma(\tfrac N2)-\tfrac12\log|N\beta|+O(\tfrac{\log N}N)
    =-\frac12-\frac12\log|2\beta|+o(1),
\end{align}
uniformly on $K$, gives
\begin{align}
    \frac1N\log|Z_N(\beta)|
    \ \ge\ -\frac12-\frac12\log|2\beta|+2u-\frac14-o(1)
    \ =\ \Phi_G(\beta)-o(1),
\end{align}
uniformly on $K$. The matching upper bound, uniform on $K$ with probability tending to one, is
Proposition~\ref{prop:free-energy-G}(i); together they give
\eqref{eq:G-lower}.
\end{proof}

\section{Contour deformation proof for Phase \texorpdfstring{$F$}{F}}
\label{app:contour-F}

This appendix proves Lemma~\ref{lem:contour-appendix}: the deformation of
Appendix~\ref{app:contour-G}, with the contour placed in the bulk instead of at the edge.

\begin{proof}[Proof of Lemma~\textup{\ref{lem:contour-appendix}}]
We divide the argument into four steps.

\medskip
\noindent
\textbf{Step 1: The event.}
Let $\Omega_{N,K}^{(F)}$ be the intersection of (a) the events $|\lambda_N-2|\le h_N$ and
$|\lambda_1+2|\le h_N$ of Lemma~\ref{lem:edge}(ii), applied to $M$ and to $-M$; (b) the rigidity event of
Lemma~\ref{lem:bulk-rigidity} applied to $M$ and to $-M$, on which
$\kappa_N:=\sup_x\bigl|N^{-1}\mathcal N_N(x)-\int_{-\infty}^x\rho_{\mathrm{sc}}\bigr|\le N^{-1+\varepsilon}$;
and (c) the event of Theorem~\ref{thm:local-law} with $C=5$, for $M$ and for $-M$. Each has
complementary probability at most $N^{-D}/3$ for large $N$, and each is invariant under $M\mapsto-M$
by construction. (a) is (i). By
Lemma~\ref{lem:branch}(iv), it therefore suffices to prove (ii)--(v) for $\beta\in K_+$; from now on
$u:=\operatorname{Re}\beta\in[0,u_K]$, and $N$ is so large that $h_N\le\delta_K/2$ and
$\eta_N\le\delta_K/2$. Then, the horizontal sides of $\Gamma_N$ are at distance $\eta_N$ from the
spectrum, the right side at distance $\ge\delta_K-h_N\ge\eta_N$ and the left side at distance
$\ge1$, and $|\Gamma_N|=2(6+\delta_K)+4\eta_N\le16$. This is (ii).

Note that $N^\varepsilon/(N\eta_N)=N^{-1/2}$.

\medskip
\noindent
\textbf{Step 2: Contour representation.}
By (ii), $\Gamma_N$ is a closed curve in $\C\setminus[\lambda_1,\lambda_N]$ which winds once
counterclockwise around $[\lambda_1,\lambda_N]$ and meets $(-\infty,\lambda_1)$ exactly at $x_c=-4$;
traversed from $-4-i0$ on the lower side of the cut, it satisfies the hypotheses of Lemma~\ref{lem:branch}(iii). Hence
$Z_N(\beta)=C_N\oint_{\Gamma_N}F_N\,\dd z+\mathcal J_{\rm ext}(-4)$. In \eqref{eq:Jext-bound},
$\lambda_i+4\ge1$ gives $\operatorname{Re}G_{N,\beta}(-4)\le-8u$, and
$2(\lambda_N+4)/(N-2)\le14/(N-2)\le\frac12$ for $N\ge30$; so
$|\mathcal J_{\rm ext}(-4)|\le|C_N|e^{-4Nu}$. This is (iii).

\medskip
\noindent
\textbf{Step 3: Uniform approximation of $G_{N,\beta}$ by $G_\beta$ on $\Gamma_N$.}
Write $\widehat\mu_N=N^{-1}\sum_i\delta_{\lambda_i}$ and $m_N(\zeta):=\int(\zeta-y)^{-1}\widehat\mu_N(\dd y)$, so that
\eqref{eq:local-law-m} bounds $|m_N-m_{\mathrm{sc}}|$ with $m_{\mathrm{sc}}$ as in \S\ref{subsec:saddle}, and put $I_N:=[-2-h_N,2+h_N]$. The
difference $G_{N,\beta}-G_\beta=-\int\log(\zeta-y)(\widehat\mu_N-\mu_{\mathrm{sc}})(\dd y)$ is independent of
$\beta$ and analytic on $(\C\cup\{\infty\})\setminus I_N$: the boundary values $\pm i\pi$ of the
logarithms on $(-\infty,-2-h_N)$ cancel because both measures have mass one, and for $|\zeta|>3$ it
equals $-\int\log(1-y/\zeta)(\widehat\mu_N-\mu_{\mathrm{sc}})(\dd y)$, which vanishes at $\infty$. Its derivative is
$-(m_N-m_{\mathrm{sc}})$. The distribution functions of $\widehat\mu_N$ and $\mu_{\mathrm{sc}}$ agree outside
$I_N$. By \eqref{eq:mdiff-tail} with $I=I_N$ (on which $\widehat F_N=F_{\mathrm{sc}}$ off $I_N$, since
$\lambda_1\ge-2-h_N$ and $\lambda_N\le2+h_N$ on the event), for $\operatorname{Re}\zeta\notin I_N$,
$|m_N(\zeta)-m_{\mathrm{sc}}(\zeta)|\le\frac{|I_N|\kappa_N}{\dist(\operatorname{Re}\zeta,I_N)^2}\le\frac{5\kappa_N}{\dist(\operatorname{Re}\zeta,I_N)^2}$.
We integrate $-(m_N-m_{\mathrm{sc}})$ along horizontal lines from $\pm\infty$.
If $\operatorname{Re}z=-4$, starting from $-\infty+i\operatorname{Im}z$,
$|G_{N,\beta}(z)-G_\beta(z)|\le\int_{-\infty}^{-4}\frac{5\kappa_N}{(-2-h_N-s)^2}\dd s\le5\kappa_N$.
If $\operatorname{Re}z\ge2+\delta_K$, starting from $+\infty+i\operatorname{Im}z$,
$|G_{N,\beta}(z)-G_\beta(z)|\le\int_{2+\delta_K}^{\infty}\frac{5\kappa_N}{(s-2-h_N)^2}\dd s
\le\frac{10\kappa_N}{\delta_K}$.
If $z=x\pm i\eta_N$ with $x\in[-4,2+\delta_K]$, we continue from $2+\delta_K\pm i\eta_N$ along a
horizontal segment of length at most $7$ at height $\pm\eta_N$, on which
$|m_N-m_{\mathrm{sc}}|\le N^{\varepsilon}/(N\eta_N)=N^{-1/2}$ by \eqref{eq:local-law-m} (and
$m(\bar\zeta)=\overline{m(\zeta)}$). Altogether,
$\sup_{\Gamma_N}|G_{N,\beta}-G_\beta|\le7N^{-1/2}+10\kappa_N/\delta_K\le8N^{-1/2}$ for large $N$.
This is (iv).

\medskip
\noindent
\textbf{Step 4: Deterministic asymptotics on $\Gamma_N$.}
For $x\in[-2,2]$, \eqref{eq:log-stieltjes} with the boundary-value convention for
$\sqrt{z^2-4}$ gives $\operatorname{Re}\int\log(x-y)\rho_{\mathrm{sc}}(y)\dd y=\frac{x^2}4-\frac12$
(the last logarithm there has modulus $|x+i\sqrt{4-x^2}|/2=1$), so
\begin{align}
    \operatorname{Re}G_\beta(x)=f_\beta(x)=2ux-\frac{x^2}{4}+\frac12,\qquad x\in[-2,2],
\end{align}
which is maximal at $x_0=4u\in[0,2)$ with value $4u^2+\frac12$. For real $x\notin[-2,2]$,
$\frac{\dd}{\dd x}\operatorname{Re}G_\beta(x)=2u-m_{\mathrm{sc}}(x)$. Since $m_{\mathrm{sc}}<0$ on
$(-\infty,-2)$, $\operatorname{Re}G_\beta\le f_\beta(-2)=-4u-\frac12$ on $[-4,-2]$; since
$m_{\mathrm{sc}}(x)\ge m_{\mathrm{sc}}(2+\delta_K)>2u$ on $(2,2+\delta_K]$,
$\operatorname{Re}G_\beta\le f_\beta(2)=4u-\frac12$ there. Both values are below $4u^2+\frac12$, so
$\max_{[-4,2+\delta_K]}\operatorname{Re}G_\beta=4u^2+\frac12$. Every point of $\Gamma_N$ is joined to
$[-4,2+\delta_K]$ by a vertical segment of length at most $\eta_N$ that meets $[-2,2]$ at most in an
endpoint; $\operatorname{Re}G_\beta$ is continuous on $\C$ and
$|\nabla\operatorname{Re}G_\beta|=|2\beta-m_{\mathrm{sc}}|\le2|\beta|+1$ off $[-2,2]$, because
$|m_{\mathrm{sc}}|\le1$. Hence, $\sup_{\Gamma_N}\operatorname{Re}G_\beta\le4u^2+\frac12+(2|\beta|+1)\eta_N$, which is (vi);
with (iii), (iv) and $|\Gamma_N|\le16$,
\begin{align}
    |Z_N(\beta)|
    \le|C_N|\Bigl(16\,e^{N(2u^2+\frac14)+C_KN\eta_N}+e^{-4Nu}\Bigr)
    \le17\,|C_N|\,e^{N(2u^2+\frac14)+C_KN\eta_N}.
\end{align}
This is an \emph{upper} bound: the different portions of the oscillatory integral may cancel, and no
matching lower bound is claimed here. By Stirling's formula,
$\frac1N\log|C_N|=-\frac12-\frac12\log|2\beta|+O(\frac{\log N}N)$ uniformly on $K_+$ (on which
$|\beta|$ is bounded above and away from $0$), and
$2u^2+\frac14-\frac12-\frac12\log|2\beta|=\Phi_F(\beta)$. Therefore
\begin{align}
    \sup_{\beta\in K}\Bigl\{\tfrac1N\log|Z_N(\beta)|-\Phi_F(\beta)\Bigr\}
    \le
    C_K\Bigl(\eta_N+\frac{\log N}{N}\Bigr)
    \le
    C_K N^{-1/2+\varepsilon},
\end{align}
the case $\operatorname{Re}\beta<0$ following from Step~1 since $\Phi_F(-\beta)=\Phi_F(\beta)$. This proves (v), and hence the exponential upper bound of Proposition~\ref{prop:free-energy-F}.
\end{proof}

\end{document}